\documentclass[10pt]{article}
\usepackage{amsfonts,amssymb,amsmath,comment}
\usepackage{graphicx,graphics,color}
 \makeatletter
 \@addtoreset{equation}{section}
 \makeatother

 \newcounter{enunciato}[section]

 \newtheorem{ittheorem}{Theorem}
 \newtheorem{itlemma}{Lemma}
 \newtheorem{itproposition}{Proposition}
 \newtheorem{itdefinition}{Definition}
 \newtheorem{itcorollary}{Corollary}
 \newtheorem{itconjecture}{Conjecture}
 \newtheorem{itremark}{Remark}
 \newtheorem{itclaim}{Claim}

 \newenvironment{theorem}{\addtocounter{enunciato}{1}
 \begin{ittheorem}}{\end{ittheorem}}

 \newenvironment{lemma}{\addtocounter{enunciato}{1}
 \begin{itlemma}}{\end{itlemma}}

 \newenvironment{proposition}{\addtocounter{enunciato}{1}
 \begin{itproposition}}{\end{itproposition}}

 \newenvironment{corollary}{\addtocounter{enunciato}{1}
 \begin{itcorollary}}{\end{itcorollary}}

 \newenvironment{remark}{\addtocounter{enunciato}{1}
 \begin{itremark}}{\end{itremark}}

\newcommand{\halmos}{\rule{1ex}{1.4ex}}

\makeatletter
\newenvironment{proof}[1][]{\def\@tempa{#1}\noindent {\em Proof\ifx\@tempa\@empty\else\ of #1\fi}.\,\,}
{\hspace*{\fill}$\halmos$\medskip}
\makeatother

\def \qed {{\hspace*{\fill}$\halmos$\medskip}}

\def \ba {\begin{array}}
\def \ea {\end{array}}

\def \Z {{\mathbb Z}}
\def \R {{\mathbb R}}

\def \N {{\mathbb N}}

\def \X {{\mathbb X}}
\def \P {{\mathbb P}}
\def \E {{\mathbb E}}

\def \var {{\mathbb{V}\mathrm{ar}}}

\def \cP {{\mathcal P}}

\def \cE {{\mathcal E}}
\def \cI {{\mathcal I}}

\def \cC {{\mathcal C}}
\def \cD {{\mathcal D}}

\def \da {\downarrow}

\def \cp {\mathrm{cap}\,}

\def\eps {\varepsilon}
\def \Var {\mathbb{V}\mathrm{ar}}
\def \Cov {\mathbb{C}\mathrm{ov}}
\def\dd {\mathrm{d}}
\def\ee {\mathrm{e}}

\begin{document}
\title{Large deviations for the capacity of the Wiener sausage}

\author{\renewcommand{\thefootnote}{\arabic{footnote}}
M.\ van den Berg
\footnotemark[1]
\\
\renewcommand{\thefootnote}{\arabic{footnote}}
E.\ Bolthausen
\footnotemark[2]
\\
\renewcommand{\thefootnote}{\arabic{footnote}}
F.\ den Hollander
\footnotemark[3]
}

\footnotetext[1]{School of Mathematics, University of Bristol,
Fry Building, Woodland Road, Bristol BS8 1UG, United Kingdom. }

\footnotetext[2]{
Institut f\"ur Mathematik, Universit\"at Z\"urich,
Winterthurerstrasse 190, CH-8057 Z\"urich, Switzerland.
}

\footnotetext[3]{
Mathematical Institute, Leiden University, Einsteinweg 55,
2333 CC Leiden, The Netherlands.
}
\date{\today}

\maketitle

\begin{abstract}
Let $\cC_t$ denote the Newtonian capacity of the Wiener sausage of unit radius in $\R^d$ at time $t$. We show that, for all supercritical dimensions $d \geq 5$, $\cC_t$ satisfies a downward large deviation principle on the scale of its mean with rate $t^{(d-4)/(d-2)}$. We identify the associated rate functions in terms of a variational formula, and quantify their scaling properties. The variational formula is intricate because it depends on the solution of an implicit Schr\"odinger equation. The optimal strategy for the underlying Brownian motion to achieve the large deviation is to move below the diffusive space-time scale and on that scale adopt a local drift towards the origin that depends on the solution of the variational formula.

\vskip 0.5truecm
\noindent
{\it MSC2020} {\it subject classifications.}
35J20, %Variational methods for second-order elliptic equations
60F10, %Large deviations
60J65. %Brownian motion

\medskip\noindent
{\it Acknowledgment.} The research in this paper, which started in August 2017, was supported by The Leverhulme Trust, through International Network Grant \emph{Laplacians, Random Walks, Bose Gas, Quantum Spin Systems} (2012--2017). In addition, MvdB was supported by The Leverhulme Trust through Emeritus Fellowship EM-2018-011-9 (2018--2022), and FdH by the Netherlands Organisation for Scientific Research (NWO) through Gravitation-grant NETWORKS-024.002.003 (2014--2024). The authors are grateful to the Mathematisches Forschungsinstitut Oberwolfach, Germany, for hospitality in October 2021, and to the Heilbronn Institute for Mathematical Research in Bristol, United Kingdom, for hospitality in April 2022.

\medskip\noindent
{\it Role of AI.} This paper was built up without the help of AI. Claude was used to eliminate logical inconsistencies and to assist in working out a number of technical details.
\end{abstract}

\scriptsize
\tableofcontents
\normalsize

%%%%%%%%%%%%%%%%% SECTION 1 %%%%%%%%%%%%%%%%%%%%

\section{Introduction and main results}

The Wiener sausage is an important mathematical object because it is one of the simplest examples of a non-Markovian functional of Brownian motion. It plays a key role in the study of various stochastic phenomena, such as heat conduction and trapping in random media, as well as in the analysis of spectral properties of random Schr\"odinger operators. In this paper we derive a downward large deviation principle for the \emph{capacity} of the Wiener sausage. We use the \emph{skeleton approach} developed in \cite{vdBBdH01}, where we derived a downward large deviation principle for the \emph{volume} of the Wiener sausage. It turns out that the capacity is much harder to deal with than the volume, because it is a global rather than a local functional of the Wiener sausage. The associated rate function is more intricate as well.

The skeleton approach consists of a \emph{coarse-graining} of the underlying Brownian motion that allows us to exploit a standard large deviation principle for the empirical pair distribution of a discrete-time Markov process. We introduce an \emph{auxiliary} Brownian motion to represent the capacity of the Wiener sausage, and provide a detailed analysis of the probability that the latter manages to escape to infinity without hitting the Wiener sausage when it starts on the surface of the Wiener sausage. The analysis combines concentration of measure estimates with sharp control on \emph{local and global escape probabilities} of the auxiliary Brownian motion from the surface of the Wiener sausage. A key ingredient is that these local and global escape probabilities are \emph{essentially independent}, which allows us to implement certain refined estimates associated with the large deviation principle for the empirical measure of the underlying Brownian motion after appropriate mollification.

This section is organised as follows. In Section~\ref{subsec:def} we define the Wiener sausage and recall what is known about the scaling behaviour of its capacity in dimensions $d \geq 4$. In Section~\ref{subsec:LDPgeq5} we state our downward large deviation principle for the capacity in the supercritical dimensions $d \geq 5$. In Section~\ref{subsec:ratefunc} we write the associated rate functions in a standardised form and state their key properties. In Section~\ref{subsec:disc} we discuss our results and give an outline of the remainder of the paper.

%%%

\subsection{Definitions and background}
\label{subsec:def}

Let $\beta = (\beta_s)_{s \geq 0}$ be Brownian motion on $\R^d$ (the Markov process with generator $\Delta$, the Laplacian). Note that $\beta$ runs at twice the speed of standard Brownian motion (which has generator $\tfrac12\Delta$). Write $\P_x$ to denote the law of $\beta$ starting from $x$, and put $\P=\P_0$. The \emph{Wiener sausage} at time $t$ is the set
\begin{equation}
\label{WS}
W_t = \cup_{s \in [0,t]} B_1(\beta_s),  \qquad t \geq 0,
\end{equation}
where $B_1(x)$ is the closed ball of unit radius centred at $x$.

For $d \geq 3$, let $\cC_t=\cp(W_t)$ be the \emph{Newtonian capacity} of $W_t$, defined as
\begin{equation}
\label{Ctdef}
\cC_t = \int_{\partial W_t} \nu_{\partial W_t}(\dd y), \qquad t \geq 0,
\end{equation}
where $\nu_{\partial W_t}$ is the \emph{equilibrium measure} on $\partial W_t$. A variational representation of $\cC_t$ is
\begin{equation}
\label{capvf}
\frac{1}{\cC_t} = \inf_{\mu \in \cP(\partial W_t)} \int_{\R^d} \mu(\dd x) \int_{\R^d} \mu(\dd y)\,G(x,y),
\end{equation}
where $\cP(\partial W_t)$ is the set of probability measures on $\partial W_t$ and
\begin{equation}
\label{green}
G(x,y) = \frac{1}{\kappa_d|x-y|^{d-2}}, \qquad x,y \in \R^d,
\end{equation}
is the Green kernel, with $\kappa_d$ the Newtonian capacity of $B_1(0)$ given by
\begin{equation}
\label{kappa}
\kappa_d = 4\pi^{d/2}/\,\Gamma(\tfrac{d-2}{2}),
\end{equation}
where $\Gamma$ is the Gamma-function. We write
\begin{equation}
\label{omega}
\omega_d = |B_1(0)| = \frac{\pi^{d/2}}{\Gamma(\frac{d+2}{2})}
\end{equation}
for the volume of $B_1(0)$, so that $\kappa_d = d(d-2)\omega_d$. The infimum in \eqref{capvf} is uniquely achieved at $\mu=\nu_{\partial W_t}/\cC_t$.

An alternative representation of $\cC_t$ is in terms of an \emph{auxiliary} Brownian motion $\bar\beta = (\bar\beta_s)_{s \geq 0}$ on $\R^d$, independent of $\beta$. Write $\bar\P_x$ to denote the law of $\bar\beta$ starting from $x$. Let $\bar\tau_{W_t} = \inf\{s>0\colon\,\bar\beta_s \in W_t\}$ be the first time when $\bar\beta$ hits $W_t$. Then
\begin{equation}
\label{Phitrepr}
\bar\P_x(\bar\tau_{W_t} < \infty) = \int_{\partial W_t} \nu_{\partial W_t}(\dd y)\,G(x,y), \qquad x \in \R^d,\,t \geq 0,
\end{equation}
and
\begin{equation}
\label{caphitrel}
\cC_t = \lim_{|x|\to\infty}\kappa_d |x|^{d-2}\, \bar\P_x(\bar\tau_{W_t} < \infty).
\end{equation}
(In what follows it would be possible to replace the closed unit ball in \eqref{WS} by an arbitrary non-polar compact set, but we will refrain from seeking this generalisation. The identities in \eqref{Ctdef}--\eqref{capvf} and \eqref{Phitrepr}--\eqref{caphitrel} hold for an arbitrary non-polar compact set instead of $W_t$. See \cite[Chapter 3]{PS78}.)

It was observed in \cite{vdBBdH17} and \cite{ASSpr3} that for $d \geq 5$ the following \emph{strong law of large numbers} holds:
\begin{equation}
\label{capSLLNgeq5}
\lim_{t\to\infty} \frac{1}{t}\,\cC_t = c_d \in (0,\infty) \qquad \P\text{-a.s.\ and in } L^1(\P).
\end{equation}
The existence of a finite limit is immediate from the subadditivity property of capacity \cite[Chapter 3, Proposition 1.12]{PS78}: $\cp(A \cup B) \leq \cp(A) + \cp(B)$ for all Borel sets $A,B \subseteq \R^d$. The fact that the limit is strictly positive follows from a
straightforward estimate on $\E(\cC_t)$. No explicit formula is known for $c_d$. The case $d=4$ is \emph{critical}. It was shown in \cite{ASSpr3} that
\begin{equation*}
\lim_{t\to\infty} \frac{\log t}{t}\,\cC_t = c_4 = (4\pi)^2 \qquad \P\text{-a.s.\ and in } L^1(\P).
\end{equation*}
The \emph{central limit theorem} is expected to hold with
\begin{equation*}
\begin{aligned}
&\var(\cC_t) \asymp \left\{\begin{array}{ll}
t^2/\log^4 t, &d=4,\\
t \log t, &d=5,\\
t, &d \geq 6.
\end{array}
\right.
\end{aligned}
\end{equation*}
The limit law is expected to be \emph{Gaussian} for $d \geq 5$ and \emph{non-Gaussian} for $d=4$. Partial proofs have been given in the discrete setting, i.e., for simple random walk on $\Z^d$ \cite{ASSpr1}, \cite{ASSpr2}. Moreover, rough bounds for the probability of a downward large deviation of the capacity of simple random walk on $\Z^d$ with $d \geq 5$ have been derived in \cite{ASpr4}. These bounds capture the right order of magnitude, but are off in the constants, and are valid only for large deviations that are near the average capacity. Upper bounds on $\cC_t$ for finite $t$ are derived in \cite{B25}.

The goal of the present paper is to derive \emph{downward large deviation principles} for $(\cC_t)_{t \geq 0}$ in dimensions $d \geq 5$. Along the way the following fact will be needed (whose proof is given in Appendix~\ref{appA}):
\begin{equation}
\label{expmomgeq5}
\sup_{t \geq 1} \E\left(\exp\left[\frac{c}{t}\,\cC_t\right]\right) < \infty \qquad \forall\,c \in (0,\infty).
\end{equation}
The case $d=4$ is critical and will not be considered: it requires a different scaling and is more involved. The cases $d=2,3$ will be left aside as well. In both these cases the path $\beta[0,t]= (\beta_s)_{s \in [0,t]}$ has a positive capacity for every $t>0$, even without the blow up to a Wiener sausage. For $d=3$, $\cp(\beta[0,t])$ is equal in distribution to $\cp(\beta[0,1])\,\sqrt{t}$. For  $d=2$ the definition of capacity requires an adaptation of \eqref{Ctdef}--\eqref{kappa}, and $\cp(\beta[0,t])$ grows like $\log t$ as $t\to\infty$. In both cases the law of large numbers fails.

%%%

\subsection{Downward LDP for $d \geq 5$: Theorem~\ref{capscalgeq5}}
\label{subsec:LDPgeq5}

Consider the Sobolev spaces \cite[pp.\ 171, 201]{LL97}
\begin{equation*}
\begin{aligned}
H^1(\R^d) &= \big\{f\colon\,\R^d \to \R\colon\,f, \nabla f\in L^2(\R^d)\big\},\\[0.2cm]
D^1(\R^d) &= \big\{f\colon\,\R^d \to \R\colon\,f \in L^1_{\mathrm{loc}}(\R^d),\,|\{|f|>\delta\}|<\infty\,\,\forall\,\delta>0,
\,\nabla f\in L^2(\R^d)\big\},\\
\end{aligned}
\end{equation*}
and note that $H^1(\R^d) \subsetneq D^1(\R^d)$.

Our first result is a downward large deviation principle for the \emph{supercritical} dimensions $d \geq 5$.

\begin{theorem}
\label{capscalgeq5}
Let $d \geq 5$. For $b \in (0,\infty)$,
\begin{equation*}
\lim_{t\to\infty} \frac{1}{t^{(d-4)/(d-2)}} \log \P(\cC_t \leq bt) = - I_d(b),
\end{equation*}
where
\begin{equation}
\label{Idb}
I_d(b) = \inf_{\phi \in \Phi_d(b)} \int_{\R^d} \dd x\,|\nabla\phi|^2(x)
\end{equation}
with
\begin{equation}
\label{Phidb}
\Phi_d(b) = \left\{\phi \in H^1(\R^d)\colon\,\int_{\R^d} \dd x\, \phi^2(x) = 1,\,
\int_{\R^d} \dd x\,c_d\,\phi^2(x)\,u_\phi(x) \leq b\right\},
\end{equation}
where $u_\phi$ is the unique solution of the Schr\"odinger equation
\begin{equation}
\label{PAM}
\Delta u = \left(c_d\phi^2\right)\,u, \qquad 1-u \in D^1(\R^d).
\end{equation}
\end{theorem}

%%%

\subsection{Properties of the rate functions: Theorems~\ref{thm:standard}--\ref{thm:scal}}
\label{subsec:ratefunc}

Our second result brings the rate functions into a \emph{standardised} form.

\begin{theorem}
\label{thm:standard}
{\rm (i)} For $d \geq 5$,
\begin{equation*}
I_d(b) = c_d^{-2/(d-2)}\,\chi_d\left(\frac{b}{c_d}\right),
\qquad b \in (0,\infty),
\end{equation*}
where
\begin{equation}
\label{chiddef}
\chi_d(\theta) = \inf\Big\{\|\nabla\psi\|_2^2\colon\,\psi \in H^1(\R^d),\,
\|\psi\|^2_2 = 1,\,\int_{\R^d} \psi^2 u_\psi \leq \theta\Big\}, \qquad \theta \in (0,\infty),
\end{equation}
with $u_\psi$ the unique solution of the standardised Schr\"odinger equation $\Delta u = \psi^2u$, $1- u \in D^1(\R^d)$.\\
{\rm (ii)} $\theta\mapsto\chi_d(\theta)$ is non-increasing and continuous on $(0,1]$, uniformly continuous on compact subsets of $(0,1)$, and zero on $[1,\infty)$.
\end{theorem}

Our third result identifies the asymptotic behaviour of $\chi_d(\theta)$ as $\theta \uparrow 1$, and provides bounds for $\chi_d(\theta)$, $\theta\in(0,1]$, $d \geq 5$. These bounds involve the principal Dirichlet eigenvalue $\lambda_d$ of $-\Delta$ on $B_1(0)$, the volume $\omega_d$ of $B_1(0)$ (recall \eqref{omega}), and the constant $S_d$ in the Sobolev inequality (see \eqref{e11} below), given by
\begin{equation}
\label{e12}
S_d = \pi d(d-2)\Big(\frac{\Gamma(d/2)}{\Gamma(d)}\Big)^{2/d}.
\end{equation}

\begin{theorem}
\label{thm:scal}
{\rm (i)}
For $d=5,6$,
\begin{equation}
\label{e4}
\lim_{\theta \uparrow 1}\,(1-\theta)^{-2/(d-2)}\chi_d(\theta) = \mathfrak{C}_d ,
\end{equation}
where
\begin{equation}
\label{e5}
\mathfrak{C}_d = \inf\big\{\Vert\nabla\psi\Vert_2^2\colon\,
\psi\in H^1(\R^d),\,\Vert\psi\Vert_2^2=1,\, G_\psi \geq 1\big\},
\end{equation}
with
\begin{equation}
\label{e6}
G_\psi = \int_{\R^d} \dd x\, \int_{\R^d} \dd y\,\,\psi^2(x)\,G(x,y)\,\psi^2(y).
\end{equation}
Moreover,
\begin{equation}
\label{e6a}
S_d^{d/(d-2)} \le \mathfrak{C}_d\le \frac{2d(d+2)}{d+4}\big(S_d\omega_d^2\big)^{2/(d-2)}.
\end{equation}
{\rm (ii)}
Let $d \ge 7$. If the variational problem
\begin{equation}
\label{e8}
\mathfrak{D}_d = \inf\Big\{\Vert\nabla\psi\Vert_2^2\colon\,
\psi\in D^1(\R^d),\, \int_{\R^d} \psi^2v_{\psi} \geq 1\Big\},
\end{equation}
where $v_\psi=1-u_\psi$ (see Lemma~\ref{lem:SE} below), has a minimiser, then it has a minimiser $\psi_d$ that is radially symmetric and non-increasing, and for this minimiser
\begin{equation}
\label{e8a}
1< \|\psi_d\|_2^2\le \frac{4d(d-4)}{d^2-4}\Big(\frac{(d-2)^2}{8(d-4)}\Big)^{6/(d-4)}
S_d^{-3d/(d-4)}\mathfrak{D}_d^{3(d-2)/(d-4)}.
\end{equation}
Moreover,
\begin{equation}
\label{e7**}
\chi_d(\theta)=\mathfrak{D}_d(1-\theta)^{(d-4)/(d-2)}, \qquad \theta \in [1-\|\psi_d\|_2^{-2},1],
\end{equation}
and
\begin{equation}
\label{e8b}
S_d^{d/(d-2)}\le \mathfrak{D}_d.
\end{equation}
{\rm (iii)}
For $d \geq 5$,
\begin{equation}
\label{e9}
S_d^{d/(d-2)}(1-\theta)^2 \leq \theta^{2/(d-2)}\chi_d(\theta) \leq \kappa_d^{2/(d-2)} \lambda_d,
\qquad \theta \in (0,1].
\end{equation}
\end{theorem}

We note that the variational problem in \eqref{chiddef} is well defined for $d=4$. The assertions in Theorem \ref{thm:scal}(i) hold for $d=4$ as well.

%%%

\subsection{Discussion and outline}
\label{subsec:disc}

{\bf 1.}
The idea behind Theorem~\ref{capscalgeq5} is that the \emph{optimal strategy} for $\beta$ to realise the event $\{\cC_t \leq bt\}$ is to behave like a Brownian motion in a \emph{drift field} parametrised by $\phi \in \Phi_d(b)$, namely,
\begin{equation*}
\text{the drift at }\,\, t^{1/(d-2)}\,x\,\, \text{ equals }\,\, 2\,t^{-1/(d-2)}\left(\frac{\nabla\phi}{\phi}\right)(x)
\end{equation*}
(recall that the generator is $\Delta$). This drift field varies on scale $t^{1/(d-2)}$, which is \emph{far below the diffusive scale}. The cost of adopting the drift $\phi$ during a time $t$ is the exponential of minus $t^{(d-4)/(d-2)}$ times the integral in \eqref{Idb}, to leading order. \emph{Conditional} on adopting the drift $\phi$, the path spends time $t\phi^2(x)\dd x$ in the volume element $t^{1/(d-2)}\dd x$, and the capacity of the Wiener sausage in this volume element is $u_\phi(x)c_d\,(t\phi^2(x)\dd x)$, again to leading order. This explains the integral constraints in \eqref{Phidb}. The factor $c_d$ in \eqref{Phidb} is the capacity per unit time of the Wiener sausage. It accounts for the event that an \emph{auxiliary} Brownian motion $(\bar\beta_s)_{s \geq 0}$ hits the Wiener sausage in the volume element and then \emph{escapes locally} from $W_t$, i.e., moves out of the volume element $t^{1/(d-2)}\dd x$ without hitting $W_t$ again, while the factor $u_\phi(x)$ in \eqref{Phidb} is the probability that it \emph{escapes globally} from $W_t$, i.e., moves to infinity without hitting the part of $W_t$ that lies outside this volume element. The proof of Theorem~\ref{capscalgeq5} is given in Section~\ref{sec:geq5} and is based on five key propositions whose proofs are given in Sections~\ref{sec:badex}--\ref{sec:avexcLDP}. The Feynman-Kac representation of $u_\phi$ reads
\begin{equation}
\label{FKform}
u_\phi(x) = \bar\E_x\left(\exp\left[-c_d \int_0^\infty \dd s\,\phi^2(\bar\beta_s)\right]\right),
\qquad x \in \R^d.
\end{equation}

\medskip\noindent
{\bf 2.}
The above optimal strategy can be phrased by saying that $W_t$ \emph{looks like Italian spaghetti}: up to time $t$ it stays inside the box
\begin{equation*}
t^{1/(d-2)}\Lambda_N, \qquad \Lambda_N = [-\tfrac{N}{2},\tfrac{N}{2}]^d, \quad N \gg 1,
\end{equation*}
which has volume $t^{d/(d-2)}N^d \gg t$, and spends a fraction $\phi^2(x)\dd x$ of the available time $t$ in the volume element $t^{1/(d-2)}\dd x$. The proof of Theorem~\ref{capscalgeq5} will proceed via upper and lower bounds. For the upper bound we use a Brownian motion on $t^{1/(d-2)}\Lambda_N$ that is \emph{reflected} at the boundary, for the lower bound a Brownian motion that is \emph{killed} at the boundary, and we let $t\to\infty$ followed by $N\to\infty$. Both bounds make use of the \emph{skeleton approach} introduced in \cite{vdBBdH01} to study the downward large deviations for the \emph{volume} of the Wiener sausage. We need to face multiple technical hurdles when applying the skeleton approach to the \emph{capacity}. In particular, the probability that the auxiliary Brownian motion escapes locally and globally from $W_t$ turns out to be particularly delicate, and controlling this probability requires deriving refined estimates on hitting probabilities, as explained in Section~\ref{sec:avexcLDP}.

\medskip\noindent
{\bf 3.}
Theorem~\ref{thm:standard} shows that the rate function is strictly positive and finite below the mean. Theorems~\ref{thm:scal}(i)--(ii) show that the scaling behaviour \emph{near} the mean depends in a delicate way on the dimension. In particular, the slope at the mean is infinite. Theorem~\ref{thm:scal}(iii) shows that the rate function diverges as the large deviation moves \emph{far below} the mean. Here the optimal strategy is to stay confined to a ball whose radius grows like $(\theta t)^{1/(d-2)}$ as $t\to\infty$ followed by $\theta\downarrow 0$.

\medskip\noindent
{\bf 4.}
In Theorem~\ref{thm:scal}(ii), the pure power law in \eqref{e7**} corresponds to \emph{leakage of $L^2$-mass} for $\theta \in (\theta_d,1)$ with $\theta_d = 1-\|\psi_d\|_2^{-2}$, and indicates that a \emph{time-inhomogeneous optimal strategy} is in play. Heuristically, until time $[1-\rho(\theta)]t$ with $\rho(\theta) = (\theta-\theta_d)/(1-\theta_d)$ the Wiener sausage builds up Italian spaghetti on scale $t^{1/(d-2)}$ parametrised by $\psi_d(\cdot\,(1-\theta)^{-1/(d-2)})$, while after time $[1-\rho(\theta)]t$ it behaves like a typical Wiener sausage on scale $\sqrt{t}$. (In \cite{vdBBdH01} the phenomenon of leakage of $L^2$-mass in the variational formula for the rate function in the LDP for the \emph{volume} of the Wiener sausage is explained in detail.)

\medskip\noindent
{\bf 5.}
For the downward large deviations of the \emph{volume} of the Wiener sausage derived in \cite{vdBBdH01}, we found a standardised variational formula for the rate function similar to \eqref{chiddef}, but with the constraint $\int_{\R^d} (1-\ee^{-\psi^2})\leq \theta$ instead of $\int_{\R^d} \psi^2 u_\psi \leq \theta$. The latter is much harder to work with than the former, because it depends on the solution $u_\psi$ of the \emph{implicit} Schr\"odinger equation $\Delta u=\psi^2 u$. We show that $1-u_\psi \in D^1(\R^d)$ for all $\psi \in H^1(\R^d)$ when $d \geq 4$ (see Lemma~\ref{lem:SE}).

\medskip\noindent
{\bf 6.}
The behaviour of the rate function is analogous to the one found in \cite{vdBBdH01} for the downward large deviations of the \emph{volume} of the Wiener sausage. There the critical dimension was $d=2$ rather than $d=4$, and leakage occurred for $d \geq 5$ rather than $d\geq 7$. The cost of the large deviation on an exponential scale was $t^{(d-2)/d}$ for $d \geq 3$ rather than $t^{(d-4)/(d-2)}$ for $d \geq 5$. Thus, \emph{qualitatively} the scaling behaviour of the volume in $\R^{d-2}$ is the same as that of the capacity in $\R^d$. The reason is that the volume involves the probability that a \emph{random point} hits the Wiener sausage, whereas the capacity involves the probability that a \emph{Brownian motion} hits the Wiener sausage (as is seen from \eqref{caphitrel}). The drop from $d$ to $d-2$ comes from the fact that a Brownian path has Hausdorff dimension 2. But the analogy stops there. Whereas under volume large deviations the Wiener sausage looks like a \emph{Swiss cheese} (a positive fraction of the space is covered), under capacity large deviations it looks like an \emph{Italian spaghetti} (most of the space is not covered). Moreover, \emph{quantitatively} the variational formulas for the rate function are much more delicate for the capacity than for the volume, because of the second constraint in \eqref{chiddef}. Consequently, the scaling behaviour for $\theta \uparrow 1$ and $\theta\downarrow 0$ is more delicate as well. We expect the upper bound in \eqref{e9} to be sharp for $\theta \downarrow 0$.

\medskip\noindent
{\bf 7.}
What about upward large deviations? For the \emph{volume} an upward large deviation principle was proved in \cite{HK01}, both for the range of simple random walk and for the Wiener sausage. The probabilities of the large deviations were found to decay exponentially fast with time, but the rate function was \emph{not} identified. Bounds and asymptotics for the scaling limit of the cumulant generating function of the volume were derived in \cite{BT91}, \cite{BB94}. In \cite{ASpr4} an upward large deviation principle was proved for the \emph{capacity} of the range of simple random walk, again with exponentially decaying probabilities and \emph{no} identification of the rate function. No doubt a similar result can be derived for the capacity of the Wiener sausage.

\medskip\noindent
{\bf Outline.}
The remainder of the paper is organised as follows. In Section~\ref{sec:geq5} we prove the LDP for $d \geq 5$. This section exposes the main ideas that go into the \emph{probabilistic} part of the paper and gives a full picture of the structure behind the proof of the LDP. The proof is based on five key propositions, whose proofs are given in Sections~\ref{sec:badex}--\ref{sec:avexcLDP}. While Sections~\ref{sec:badex}--\ref{sec:removeclumps} are relatively short, Section~\ref{sec:avexcLDP} is long, technical and delicate. A key ingredient is the fact that the probability for the auxiliary Brownian motion to escape from $W_t$ as function of its starting point is given by the solution of the \emph{Schr\"odinger equation} with a potential that is controlled by the \emph{local density profile} of $W_t$ relative to the starting point. The escape consists of two parts: local and global. A key ingredient in the argument is to show that the local and the global escape probabilities are \emph{essentially independent}, which allows us to implement certain refined estimates associated with the LDP of the local density profile after appropriate mollification. Section~\ref{sec:vp} is devoted to the analysis of the variational formula for the rate function in the LDP and exposes the main ideas that go into the \emph{analytic} part of the paper.

Appendices \ref{appO}--\ref{app:clumpBM} collect various technical facts that are needed in Sections
\ref{sec:geq5}--\ref{sec:avexcLDP}. Appendix~\ref{appO} shows that the variational formula is a limit of a truncated variational formula, a property that is needed in the proof of the LDP. Appendices \ref{appA}--\ref{appB} collect several properties of the capacity of the Wiener sausage that are needed along the way, including control on exponential moments. Appendix~\ref{appstabmol} shows that the LDP for the empirical distribution of the skeleton is stable under a mollification induced by the auxiliary Brownian motion. Appendix~\ref{app:clumpBM} derives clumping and local escape estimates for the Brownian motion. Appendices~\ref{appstabmol}--\ref{app:clumpBM} are needed to compute the escape probability of the auxiliary Brownian motion.

%%%%%%%%%%%%%  SECTION 2 %%%%%%%%%%%%%%%%%

\section{Proof of Theorem~\ref{capscalgeq5}: Downward LDP for $d \geq 5$}
\label{sec:geq5}

In Section~\ref{ssec:compact} we \emph{compactify} the problem by reflecting, respectively, killing the Brownian motion at the boundary of the set $t^{1/(d-2)}\Lambda_N$ with $\Lambda_N = [-\tfrac{N}{2},\tfrac{N}{2}]^d$. For the upper bound, the reflection is carried out simultaneously with respect to \emph{finitely many shifted copies} of $\Lambda_N$. This is needed in order to make the upper bound sharp in the limit as $N\to\infty$ and the number of shifted copies tends to infinity. Our estimates will provide us with large deviation upper bounds and large deviation lower bounds on the capacity, of which we will show that they match in the limit as $N\to\infty$. In Section~\ref{ssec:threekeyprop} we state \emph{five key propositions} that form the core of the proof of our large deviation principle for the capacity of the Wiener sausage after the Brownian motion is \emph{scaled down} to $\Lambda_N$. In Section~\ref{ssec:proofLDP} we explain why and how these propositions imply Theorem~\ref{capscalgeq5}.

%%%

\subsection{Compactification: LDP on the $N$-box and its limit as $N\to\infty$}
\label{ssec:compact}

%%%

\paragraph{$\bullet$ Upper bound.}

$\mbox{}$

\medskip\noindent
{\bf 1.}
The upper bound is obtained via \emph{reflection}. Choose $N>0$, and let $\Lambda_N = [-\tfrac{N}{2},\tfrac{N}{2}]^d$. By successive reflections of $\beta$ with respect to the faces of $t^{1/(d-2)}\Lambda_N$, we get
\begin{equation}
\label{caprefl}
\cp(W_t) \geq \cp(W_{N,t}),
\end{equation}
where $W_{N,t}$ is the Wiener sausage at time $t$ of Brownian motion on $t^{1/(d-2)} \Lambda_N$ with reflecting boundary, intersected with $t^{1/(d-2)}\Lambda_N$. Indeed, let $F\colon\,\R^d \to t^{1/(d-2)}\Lambda_N$ be the folding map obtained by successive reflections in the faces of $t^{1/(d-2)}\Lambda_N$. Then $F$ is $1$-Lipschitz, $F(\beta)$ is Brownian motion on $t^{1/(d-2)}\Lambda_N$ with reflecting boundary, and $F(B_1(x)) = B_1(F(x)) \cap t^{1/(d-2)}\Lambda_N$ for every $x\in\R^d$. (Note that if $R$ is the element of the reflection group with $R(F(x))=x$, then $y=F(Ry)$ and $|Ry-x|=|y-F(x)|$ for $y \in t^{1/(d-2)}\Lambda_N$.) Hence $W_{N,t}=F(W_t)$ pathwise. Newtonian capacity does not increase under $1$-Lipschitz maps: every probability measure on $F(W_t)$ is the image $F_\#\mu$ of a probability measure $\mu$ on $W_t$, and, since $G$ is a decreasing function of the distance,
\begin{equation*}
\int_{W_t}\int_{W_t} G(F(x),F(y))\,\mu(\dd x)\mu(\dd y)
\geq \int_{W_t} \int_{W_t} G(x,y)\,\mu(\dd x)\mu(\dd y).
\end{equation*}
Therefore \eqref{capvf} implies the bound. (Here, as everywhere in the paper, capacity refers to the Newtonian capacity in $\R^d$, because the auxiliary Brownian motion lives in $\R^d$. The same coupling $\beta \mapsto F(\beta)$ will be used repeatedly below to compare reflected excursions with free excursions.)

\medskip\noindent
{\bf 2.}
We will work with \emph{several reflections simultaneously}. For $a \in \R^d$, let $F_a\colon\,\R^d\to t^{1/(d-2)}(a+\Lambda_N)$ be the folding map obtained by successive reflections in the faces of the shifted box $t^{1/(d-2)}(a+\Lambda_N)$ ($F=F_0$). The argument above applies to every $F_a$: $F_a(\beta)$ is Brownian motion on $t^{1/(d-2)}(a+\Lambda_N)$ with reflecting boundary, starting at $F_a(0)$, and $W^a_{N,t}=F_a(W_t)$ satisfies $\cp(W_t)\ge\cp(W^a_{N,t})$ pathwise. Consequently, for every finite set $A\subset\R^d$,
\begin{equation*}
\{\cC_t\le bt\} \subseteq \bigcap_{a\in A}\big\{\cp(W^a_{N,t})\le bt\big\}.
\end{equation*}
The point is that all the sets $W^a_{N,t}$, $a\in A$, are built from the \emph{same} free Brownian path $\beta$. Since $F_a$ is periodic with period $2t^{1/(d-2)}N$ in each coordinate, it is a function of the projection of $\beta$ onto the \emph{torus} $t^{1/(d-2)}\mathbb{T}_{2N}$, with $\mathbb{T}_{2N} = \R^d/(2N\Z)^d$. For $A$ we choose the diagonal set
\begin{equation*}
A_m = \Big\{\tfrac{jN}{m}\,(1,\ldots,1)\colon\,j=0,\ldots,m-1\Big\}, \qquad m\in\N,
\end{equation*}
and afterwards let $m\to\infty$.

By Brownian scaling, the family $(t^{-1}\cp(W^a_{N,t}))_{a\in A}$ has the same joint distribution as the family $(\widehat\cC^a_{N,\tau,r_\tau})_{a\in A}$ with $\widehat\cC^a_{N,\tau,r_\tau} = \cp(\widehat W^a_{N,\tau,r_\tau})$, where
\begin{equation*}
\widehat W^a_{N,\tau,r_\tau} = \Big[\cup_{s \in [0,\tau]}  B_{r_\tau}(\widehat \beta^a_{s})\Big]\cap(a+\Lambda_N),
\end{equation*}
with
\begin{equation}
\label{taudef}
\tau = t^{(d-4)/(d-2)}, \qquad r_\tau = \tau^{-1/(d-4)},
\end{equation}
$\widehat\beta = (\widehat\beta_s)_{s\ge0}$ is the free Brownian motion on $\R^d$ starting from $0$, and $\widehat\beta^a = F_a(\widehat\beta)$, with $F_a$ denoting the folding map onto $a+\Lambda_N$. Note that $\widehat\beta^a$ is Brownian motion on $a+\Lambda_N$ with reflecting boundary, starting from $F_a(0)$, and that $\widehat\beta^a=f_a(\pi(\widehat\beta))$, where $\pi\colon\,\R^d\to\mathbb{T}_{2N}$ is the canonical projection and $f_a\colon\,\mathbb{T}_{2N}\to a+\Lambda_N$ is the induced $2^d$-to-$1$ folding map. Hence, writing $\P$ for the law of $\widehat\beta$, we have
\begin{equation}
\label{capub}
\P(\cC_t \leq bt) \leq \P\Big(\max_{a\in A}\widehat \cC^a_{N,\tau,r_\tau} \leq b\Big).
\end{equation}
The right-hand side involves Wiener sausages on shifted copies of $\Lambda_N$ \emph{up to time $\tau$ with a radius $r_\tau$ that shrinks with $\tau$}. For $\phi\in H^1(\mathbb{T}_{2N})$ and $a\in\R^d$, let $\sigma_a\phi\in H^1(a+\Lambda_N)$ be the folded function defined by
\begin{equation*}
(\sigma_a\phi)^2(x) = \sum_{y\in\mathbb{T}_{2N}\colon\,f_a(y)=x} \phi^2(y), \qquad x\in a+\Lambda_N,
\end{equation*}
i.e., $(\sigma_a\phi)^2\,\dd x$ is the image of $\phi^2\,\dd x$ under $f_a$. Note that $\|\sigma_a\phi\|_2=\|\phi\|_2$ and $\|\nabla\sigma_a\phi\|_2\le\|\nabla\phi\|_2$ (because $|\nabla\sqrt{f^2+g^2}|^2\le|\nabla f|^2+|\nabla g|^2$). Put
\begin{equation*}
\Gamma_a(\phi^2) = c_d\int_{a+\Lambda_N}\dd x\,(\sigma_a\phi)^2(x)\,u_{\sigma_a\phi}(x),
\end{equation*}
with $u_{\sigma_a\phi}$ the solution of \eqref{PAM} on $\R^d$ when $\sigma_a\phi$ is extended by $0$ outside $a+\Lambda_N$, and
\begin{equation*}
\widehat I^A_{d,N}(b) = \inf\Big\{\|\nabla\phi\|^2_{L^2(\mathbb{T}_{2N})}\colon\,\phi\in H^1(\mathbb{T}_{2N}),\,\|\phi\|_2=1,\,\max_{a\in A}\Gamma_a(\phi^2)\le b\Big\}.
\end{equation*}
In Section~\ref{ssec:proofLDP} we prove the following proposition (subject to the five key propositions stated in Section~\ref{ssec:threekeyprop}).

\begin{proposition}
\label{propNub1}
Let $d \geq 5$, and let $A\subset\R^d$ be finite. For every $b \in (0,\infty)$ and $\delta>0$,
\begin{equation*}
\limsup_{\tau\to\infty} \frac{1}{\tau} \log \P\Big(\max_{a\in A}\widehat\cC^a_{N,\tau,r_\tau} \leq b\Big) \leq - \widehat I^A_{d,N}(b+\delta).
\end{equation*}
\end{proposition}

\noindent
{\bf 3.}
In Appendix~\ref{appO} we prove the following proposition.

\begin{proposition}
\label{propNub2}
Let $d \geq 5$. For every $b \in (0,\infty)$,
\begin{equation*}
\liminf_{m\to\infty}\,\liminf_{N\to\infty} \widehat I^{A_m}_{d,N}(b) \geq I_d(b).
\end{equation*}
\end{proposition}

\noindent
Combining \eqref{capub} with Propositions~\ref{propNub1}--\ref{propNub2}, we get, for every $N\ge1$, $m\in\N$ and $\delta>0$,
\begin{equation*}
\limsup_{t\to\infty} \frac{1}{t^{(d-4)/(d-2)}} \log \P(\cC_t \leq bt) \leq -\widehat I^{A_m}_{d,N}(b+\delta).
\end{equation*}
Letting $N\to\infty$, $m\to\infty$ and $\delta\downarrow0$ (in this order), and using that $b\mapsto I_d(b)$ is continuous (Theorem~\ref{thm:standard}(ii)), we obtain the upper bound in Theorem~\ref{capscalgeq5}.

%%%

\paragraph{$\bullet$ Lower bound.}

$\mbox{}$

\medskip\noindent
{\bf 1.}
The lower bound is obtained via \emph{killing}. Indeed, let
\begin{equation*}
K_{N,t} = \big\{B_1(\beta_s) \subseteq t^{1/(d-2)}\Lambda_N\,\, \forall\, s \in [0,t]\big\}.
\end{equation*}
Clearly,
\begin{equation}
\label{caplb1}
\P(\cC_t \leq bt) \geq \P(\cC_t \leq bt, K_{N,t}).
\end{equation}
As already noted earlier, by Brownian scaling, $t^{-1}\cp(W_t)$ when $\beta$ lives on $t^{1/(d-2)}\Lambda_N$ has the same distribution as $\cp(W_{N,\tau,r_\tau})$ with (recall \eqref{taudef})
\begin{equation*}
W_{N,\tau,r_\tau} = \cup_{s \in [0,\tau]}  B_{r_\tau}(\beta_s)
\end{equation*}
when $\beta$ lives on $\Lambda_N$. Hence, putting $\cC_{N,\tau,r_\tau} = \cp(W_{N,\tau,r_\tau})$, we have
\begin{equation}
\label{caplb}
\P(\cC_t \leq bt, K_{N,t}) = \P(\cC_{N,\tau,r_\tau} \leq b, K_{N,\tau,r_\tau})
\end{equation}
with
\begin{equation*}
K_{N,\tau,r_\tau} = \big\{B_{r_\tau}(\beta_s) \subseteq \Lambda_N\,\, \forall\, s \in [0,\tau]\big\}.
\end{equation*}
We know that
\begin{equation*}
\lim_{\tau\to\infty} \frac{1}{\tau} \log \P(K_{N,\tau,r_\tau}) = -\lambda_N,
\end{equation*}
with $\lambda_N$ the principal Dirichlet eigenvalue of $-\Delta$ on $\Lambda_N$.

\medskip\noindent
{\bf 2.}
In Section~\ref{ssec:proofLDP} we prove the following proposition (subject to the five key propositions stated in Section~\ref{ssec:threekeyprop}).

\begin{proposition}
\label{propNlb1}
Let $d \geq 5$. For every $b \in (0,\infty)$,
\begin{equation*}
\lim_{\tau\to\infty} \frac{1}{\tau} \log \P(\cC_{N,\tau,r_\tau} \leq b,\, K_{N,\tau,r_\tau})
= - \widetilde I_{d,N}(b)
\end{equation*}
with $\widetilde I_{d,N}(b)$ given by the same formula as in \eqref{Idb}, except that $\R^d$ is
replaced by $\Lambda_N$ with killing boundary, i.e., $\phi = 0$ on $\partial\Lambda_N$,
and with $u_\phi$ given by the same equation as in \eqref{PAM} on $\R^d$.
\end{proposition}

\noindent
To prove Proposition~\ref{propNlb1} we can simply repeat the argument for the upper bound. The only difference is that the LDP for $L^{(1)}_{\tau,\eps}$ needs to be taken on the event $K_{N,\tau,r_\tau}$, which is what gives rise to the constraint that $\phi = 0$ on $\partial\Lambda_N$ via the contraction principle.

\medskip\noindent
{\bf 3.}
In Appendix~\ref{appO} we prove the following proposition.

\begin{proposition}
\label{propNlb2}
Let $d \geq 5$. For every $b \in (0,\infty)$,
\begin{equation*}
\lim_{N\to\infty} \widetilde I_{d,N}(b) = I_d(b).
\end{equation*}
\end{proposition}

\noindent
Combining Propositions~\ref{propNlb1}--\ref{propNlb2} with \eqref{caplb1}--\eqref{caplb}, we obtain the matching lower bound in Theorem~\ref{capscalgeq5}.

%%%

\subsection{Five key propositions on the $N$-box: Propositions~\ref{prop:bad} and \ref{prop:cut}--\ref{prop:skeletonLDP}}
\label{ssec:threekeyprop}

The proofs of Propositions \ref{propNub1} and \ref{propNlb1} rely on five approximation steps, formulated in Propositions~\ref{prop:bad} and \ref{prop:cut}--\ref{prop:skeletonLDP} below. Each of these propositions provides an estimate that is \emph{superexponentially} small in $\tau$ as $\tau\to\infty$.

Throughout the sequel $N$ is fixed. In order to lighten the notation, we \emph{suppress} $N$ from the notation by writing $\beta$ and $\P$, but we keep in mind that we are dealing with Brownian motion on $\Lambda_N$ with reflecting or killing boundary. For the upper bound, the propositions below are applied to each of the folded processes $\widehat\beta^a-a$, $a\in A$, of Section~\ref{ssec:compact}. Each of these is a Brownian motion on $\Lambda_N$ with reflecting boundary starting from $F_a(0)-a$. The starting point plays no role in what follows: all statements below hold uniformly in the starting point in $\Lambda_N$ (see also the comment following \eqref{convention} below). Accordingly, we write
\begin{equation*}
W_\tau,\cC_\tau,
\end{equation*}
and we keep in mind that these concern the Wiener sausage on $\Lambda_N$ up to time $\tau$ with radius $r_\tau$ (recall \eqref{taudef}).

We make use of the \emph{skeleton approach} introduced in \cite{vdBBdH01}, in which we \emph{decompose} the Brownian path into a large number of small excursions. For $\eps>0$, let
\begin{equation}
\label{skeleton}
\X_{\tau,\eps} = \{\beta_{i\eps}\}_{1 \leq i \leq \tau/\eps}
\end{equation}
be the starting points of the $\eps$-excursions of $\beta$ up to time $\tau$, which we view as the \emph{skeleton} of $\beta$. For ease of notation we pretend that $\tau/\eps$ is integer. Write
\begin{equation*}
\E_{\tau,\eps}(\cdot) = \E(\,\cdot \mid \X_{\tau,\eps}), \qquad \P_{\tau,\eps}(\cdot) = \P(\,\cdot \mid \X_{\tau,\eps}),
\end{equation*}
to denote \emph{conditional} expectation and probability given $\X_{\tau,\eps}$. Let
\begin{equation}
\label{Lemp}
L^{(2)}_{\tau,\eps} = \frac{1}{\tau/\eps} \sum_{i=1}^{\tau/\eps}
\delta_{(\beta_{(i-1)\eps},\beta_{i\eps})}
\end{equation}
be the \emph{empirical pair distribution of the successive skeleton points}, which is an element of $\cP(\Lambda_N \times \Lambda_N)$, the set of probability measures on $\Lambda_N \times \Lambda_N$. With the \emph{convention}
\begin{equation}
\label{convention}
\beta_\tau=\beta_0=0,
\end{equation}
the left- and right-marginal of $L^{(2)}_{\tau,\eps}$ are the same, and are denoted by $L^{(1)}_{\tau,\eps}$, the \emph{empirical distribution of the skeleton points}. This convention is chosen for convenience only. It is \emph{not} a constraint on the Brownian path, which remains free: it only means that the value $\beta_\tau$ is read as $\beta_0$ in the quantities defined below. Since this affects a single excursion out of $\tau/\eps$ many, the quantities are not affected on the scale of interest, uniformly in the starting point. When the starting point is $x \neq 0$ (as for the folded processes $\widehat\beta^a-a$), the convention reads $\beta_\tau=\beta_0=x$.

%%%

\paragraph{$\bullet$ Two standard LDPs.}

The following two standard LDPs follow from \cite{DV75I}, are valid for $d \geq 1$, and play a central role in the skeleton approach. (Later on we will need certain refined estimates associated with these LDP.)

\begin{proposition}
\label{prop:LDPemp}
Under the law $\P$, for every $\eps>0$, $(L^{(2)}_{\tau,\eps})_{\tau>0}$ satisfies the LDP on $\cP(\Lambda_N \times \Lambda_N)$ with rate $\tau$ and with rate function $\frac{1}{\eps} I_\eps^{(2)}$ given by
\begin{equation*}
I_\eps^{(2)}(\mu) = \left\{\begin{array}{ll}
h(\mu \mid \mu_1 \otimes \pi_\eps), &\text{if } \mu_1 = \mu_2,\\
\infty, &\text{otherwise},
\end{array}
\right.
\qquad \mu \in \cP(\Lambda_N \times \Lambda_N),
\end{equation*}
where $h(\cdot \mid \cdot)$ denotes relative entropy between measures, $\mu_1$ and $\mu_2$ are the left- and right-marginal of $\mu$, and $\pi_\eps(x,\dd y) = p_\eps(y-x)\dd y$ is the Brownian transition kernel on $\Lambda_N$, either with reflecting boundary or killing boundary.
\end{proposition}

\begin{proposition}
\label{prop:LDPempcontr}
Under the law $\P$, for every $\eps>0$, $(L^{(1)}_{\tau,\eps})_{\tau>0}$ satisfies the LDP on $\cP(\Lambda_N)$ with rate $\tau$ and with rate function $\frac{1}{\eps} I_\eps^{(1)}$ given by
\begin{equation}
\label{I1I2marg}
I_\eps^{(1)}(\nu) = \inf\{I_\eps^{(2)}(\mu)\colon\,\mu_1=\nu\}, \qquad \nu \in \cP(\Lambda_N).
\end{equation}
Moreover, for every $\nu \in \cP(\Lambda_N)$, $\eps \mapsto I^{(1)}_\eps(\nu)$ is subadditive and $\lim_{\eps \da 0} \frac{1}{\eps} I_\eps^{(1)}(\nu) = \widehat{I}(\nu)$, where for reflecting boundary
\begin{equation}
\label{Idefsrf}
\widehat{I}(\nu) = \left\{\begin{array}{ll}
\int_{\Lambda_N} \dd x\,|\nabla\phi|^2(x),
&\mbox{if $\frac{\dd\nu}{\dd x}=\phi^2$ with $\phi \in H^1(\Lambda_N)$ and $n \cdot \nabla
\phi = 0$ on $\partial\Lambda_N$},\\
\infty, &\mbox{otherwise},
\end{array}
\right.
\end{equation}
and for killing boundary
\begin{equation}
\label{Idefsrfalt}
\widehat{I}(\nu) = \left\{\begin{array}{ll}
\int_{\Lambda_N} \dd x\,|\nabla\phi|^2(x),
&\mbox{if $\frac{\dd\nu}{\dd x}=\phi^2$ with $\phi \in H^1(\Lambda_N)$ and
$\phi = 0$ on $\partial\Lambda_N$},\\
\infty, &\mbox{otherwise}.
\end{array}
\right.
\end{equation}
\end{proposition}

\noindent
The limit $\widehat{I}$ is the standard large deviation rate function for the empirical distribution of Brownian motion on $\Lambda_N$ with reflecting boundary, respectively, killing boundary. By subadditivity, $\frac{1}{\eps} I^{(1)}_\eps(\nu) \leq \widehat{I}(\nu)$ for all $\eps>0$ and $\frac{1}{\eps_n} I_{\eps_n}^{(1)}(\nu) \uparrow \widehat{I}(\nu)$ monotonically as $n\to\infty$ along the dyadic sequence $(\eps_n)_{n\in\N}$ with $\eps_n=2^{-n}$ (see the proof of \cite[Lemma 7]{vdBBdH01}). Throughout the remainder of the paper we will \emph{tacitly} assume that the limit $\eps \downarrow 0$ is taken \emph{along} this sequence.

\begin{remark}
{\rm The Laplacian with reflecting boundary (or Neumann boundary) acting in $L^2(\Lambda)$, where $\Lambda$ is an arbitrary non-empty open set in $\R^d$, is most conveniently defined by using the method of quadratic forms. In the special case where $\Lambda=\Lambda_N$, the open set is the Cartesian product of $d$ open intervals of length $N$. Specifying the normal derivative at an endpoint of such an interval is equivalent to specifying the normal derivative of the corresponding open face. This leads to the normal derivative prescribed on all the $2d$ open faces of $\Lambda_N$ and does not involve corners. For references, see \cite[Theorem 1.2.10]{D89} and \cite[Section 7.2]{D95}.}
\end{remark}

%%%

\paragraph{$\bullet$ Five key propositions.}

The proofs of Propositions~\ref{propNub1} and \ref{propNlb1} are organised into five steps, labelled (I)--(V). In these steps, on top of the two parameters $\tau,\eps$ controlling the skeleton, three more parameters appear, namely, $\zeta \in (0,\tfrac12)$ and $\eta \in (0,\infty)$ that will later tend to zero and $K \in (0,\infty)$ that will later tend to infinity.

%%%

\paragraph{(I) Trimming of the spread-out excursions.}

The excursions have length $\varepsilon $ and therefore typically spread out over a distance of order $\sqrt{\varepsilon }$. It is expedient to remove the excursions that spread out far on scale $\sqrt{\varepsilon}$. To that end, for $K \in (0,\infty )$ define
\begin{equation}
\label{gammaidef}
\gamma _{i,\varepsilon } = \tfrac12(\beta_{(i-1)\varepsilon} + \beta_{i\varepsilon})
\end{equation}
and
\begin{equation}
\label{JtauepsKdef}
J_{\tau ,\varepsilon }^K = \left\{ 1\leq i\leq \tau /\varepsilon \colon\,\left\vert
\beta_{i\varepsilon } - \beta_{(i-1)\varepsilon }\right\vert
\leq K\sqrt{\varepsilon },\, \beta_{\lbrack (i-1)\varepsilon ,i\varepsilon]}
\subseteq B_{K\sqrt{\varepsilon }}\left( \gamma _{i,\varepsilon }\right) \right\}.
\end{equation}
Let $W_{i}$ denote the Wiener sausage of the $i$-th excursion (which has length $\varepsilon $ and radius $r_\tau$), and define
\begin{equation}
\label{capKdef}
\mathcal{C}_{\tau ,\varepsilon }^K = \cp\left( W_{\tau ,\varepsilon}^K\right),
\qquad W_{\tau ,\varepsilon }^K = \bigcup_{i\in J_{\tau,\varepsilon }^K} W_i.
\end{equation}
In Section~\ref{sec:badex} we will show that, for $K$ large enough, $\mathcal{C}_\tau$ is close to $\mathcal{C}_{\tau,\varepsilon}^K$ in the limit as $\tau \to \infty $ and $\varepsilon \downarrow 0$ (in this order).

\begin{proposition}
\label{prop:bad}
Let $d\geq 5$. For every $\delta >0$ and $K\geq K_0(\delta )$,
\[
\lim_{\varepsilon \downarrow 0} \limsup_{\tau \rightarrow \infty}
\frac{1}{\tau} \log \mathbb{P}\left(\left\vert \mathcal{C}_{\tau } - \mathcal{C}_{\tau,\varepsilon}^K \right\vert \geq \delta \right) = -\infty.
\]
\end{proposition}

\begin{remark}
\label{rem:Jprob}
{\rm Note that $J_{\tau ,\varepsilon }^K$ is \emph{not} $\sigma(\mathbb{X}_{\tau,\varepsilon})$-measurable. Therefore sums of the type $\sum_{i\in J_{\tau ,\varepsilon }^K}$ need to stay \emph{inside} the expectation $\mathbb{E}_{\tau ,\varepsilon } = \mathbb{E}(\,\cdot\, \mid \mathbb{X}_{\tau,\varepsilon })$. On the other hand,
\[
\bar{J}_{\tau,\varepsilon }^K = \left\{1\leq i\leq \tau /\varepsilon\colon\,
\left\vert \beta _{i\varepsilon} - \beta _{(i-1)\varepsilon}\right\vert \leq K\sqrt{\varepsilon}\right\} \supset J_{\tau ,\varepsilon}^K
\]
evidently is $\sigma(\mathbb{X}_{\tau,\varepsilon}) $-measurable and, conditionally on $\sigma(\mathbb{X}_{\tau,\varepsilon})$, the events $\{i \in J_{\tau ,\varepsilon}^K\} _{1\leq i\leq \tau/\varepsilon}$ are independent. Moreover, by Brownian scaling,
\[
\mathbb{P}_{\tau ,\varepsilon}\left( i\in J_{\tau ,\varepsilon }^K\right)
= \left\{
\begin{array}{cc}
0, & \text{if } i \notin \bar{J}_{\tau,\varepsilon}^K, \\
\varphi _{d,K}\left(\frac{\left\vert \beta _{i\varepsilon} - \beta_{(i-1)\varepsilon}\right\vert}{K\sqrt{\varepsilon }}\right),
& \text{if } i \in \bar{J}_{\tau ,\varepsilon }^K,
\end{array}
\right.
\]
where, for $s\in [0,1]$,
\[
\varphi _{d,K}(s) = \P\left(\sup_{t \in [0,1]} |\beta_t| \leq K ~\Bigg|~ \beta_0 = -\tfrac12sKe_1,\quad \beta_1 = \tfrac12sKe_1\right)
\]
with $e_1$ the $d$-dimensional unit vector $(1,0,\ldots,0)$. The latter satisfies
\[
\lim_{K \to \infty} \inf_{s \in [0,1]} \varphi_{d,K}(s) =1.
\]
In particular, there is a constant $\delta_d>0$ such that
\[
\inf_{s \in [0,1]} \varphi _{d,K}(s) \geq \delta_d \qquad \forall\,K\geq 1.
\]
}
\end{remark}

%%%

\paragraph{(II) Trimming of the Wiener sausage near the skeleton points.}

It is expedient to remove the parts of the Wiener sausage near the skeleton points. To that end, for $K \in (0,\infty)$, $\zeta \in (0,\tfrac12)$ define
\begin{equation}
\label{capKzetadef}
C^{K,\zeta}_{\tau,\eps} = \cp(W^{K,\zeta}_{\tau,\eps}),
\qquad W^{K,\zeta}_{\tau,\eps} = \bigcup_{i \in J^K_{\tau,\eps}} W^\zeta_i,
\qquad W^\zeta_i = \bigcup_{s \in [((i-1)+\zeta)\eps,(i-\zeta)\eps]} B_{r_\tau}(\beta_s).
\end{equation}
In Section~\ref{sec:cut} we will show that, for any $K>0$ and $\zeta$ small enough, $C^K_{\tau,\eps}$ is close to $C^{K,\zeta}_{\tau,\eps}$ in the limit as $\tau\to\infty$ and $\eps \downarrow 0$ (in this order).

\begin{proposition}
\label{prop:cut}
Let $d \geq 5$. For every $\delta>0$, $K>0$ and $0 < \zeta \leq \zeta_0(\delta)$,
\begin{equation*}
\lim_{\eps \downarrow 0}\, \limsup_{\tau\to\infty} \frac{1}{\tau} \log
\P(|C^K_{\tau,\eps} - C^{K,\zeta}_{\tau,\eps}| > \delta) = - \infty.
\end{equation*}
\end{proposition}

%%%

\paragraph{(III) Concentration of the capacity.}

For short excursions, conditional on the skeleton the capacity concentrates around its mean. In Section~\ref{sec:conc} we will show that, for any $K>0$ and $\zeta>0$, $\cC^{K,\zeta}_{\tau,\eps}$ is close to $\E_{\tau,\eps}(\cC^{K,\zeta}_{\tau,\eps})$ in the limit as $\tau\to\infty$ and $\eps \downarrow 0$ (in this order).

\begin{proposition}
\label{prop:conc}
Let $d \geq 5$. For every $\delta>0$, $K>0$ and $\zeta>0$,
\begin{equation}
\label{conc}
\lim_{\eps \da 0}\,\limsup_{\tau\to\infty} \frac{1}{\tau}
\log \P\big( |\cC^{K,\zeta}_{\tau,\eps} - \E_{\tau,\eps}(\cC^{K,\zeta}_{\tau,\eps})| \geq \delta\big) = - \infty.
\end{equation}
\end{proposition}

%%%

\paragraph{(IV) Removal of the dense clumps of excursions.}

It is expedient to remove the dense clumps of excursions. The auxiliary Brownian motion has a hard time to escape from these clumps, but we show that they are so rare that their contribution to the capacity is negligible.

Fix $0<\alpha<\tfrac{4}{d-2}$. For $K \in (0,\infty)$, $\zeta \in (0,\tfrac12)$ and $\eta \in (0,\infty)$ such that $K\sqrt{\eps} \leq \eta$, call excursion $i \in J^K_{\tau,\eps}$ $(K,\zeta,\eta)$\emph{-good} when $\Upsilon^{K,\zeta,\eta}_{\tau,\eps,i} \leq \eta^\alpha$ with
\begin{equation}
\label{chidef}
\Upsilon^{K,\zeta,\eta}_{\tau,\eps,i} = \sup_{z \in B_{K\sqrt{\eps}}(\gamma_i)}
\E_{\tau,\eps}\Big(\bar\P_z\big(\bar\tau_{W^{K,\zeta,[i]}_{\tau,\eps}}
< \bar\tau_{\partial B_\eta(\gamma_i)}\big)\Big), \qquad W^{K,\zeta,[i]}_{\tau,\eps}
= \bigcup_{j \in J^K_{\tau,\eps},\,j\neq i} W^\zeta_j.
\end{equation}
Here, $\bar\P_z$ is the law of the auxiliary Brownian motion starting at $z$, $\bar\tau_{W^{K,\zeta,[i]}_{\tau,\eps}}$ is the first hitting time of $W^{K,\zeta,[i]}_{\tau,\eps}$, and $\bar\tau_{\partial B_\eta(\gamma_i)}$ is the first exit time of $B_\eta(\gamma_i)$. In words, excursion $i \in J^K_{\tau,\eps}$ is $(K,\zeta,\eta)$-good when the auxiliary Brownian motion, starting anywhere in the ball of radius $K\sqrt{\eps}$ around $\gamma_i$ (the ball of radius $K\sqrt{\eps}+r_\tau$ around $\gamma_i$ contains $W^\zeta_i$ because $i \in J^K_{\tau,\eps}$) has probability at most $\eta^\alpha$ to hit any of the $W^\zeta_j$, $j \neq i$, before exiting the ball of radius $\eta$ around $\gamma_i$. Note that $\Upsilon^{K,\zeta,\eta}_{\tau,\eps,i}$ does \emph{not} depend on the $i$-th excursion, and depends on the excursions with label $j \neq i$ only.

Let
\begin{equation*}
J^{K,\zeta,\eta}_{\tau,\eps} = \big\{i \in J^K_{\tau,\eps}\colon\, i \text{ is $(K,\zeta,\eta)$-good}\big\}.
\end{equation*}
Define
\begin{equation}
\label{capKzetaetadef}
C^{K,\zeta,\eta}_{\tau,\eps} = \cp\big(W^{K,\zeta,\eta}_{\tau,\eps}\big),
\qquad W^{K,\zeta,\eta}_{\tau,\eps} = \bigcup_{i \in J^{K,\zeta,\eta}_{\tau,\eps}} W^\zeta_i.
\end{equation}
In Section~\ref{sec:removeclumps} we will show that, for any $K>0$ and $\zeta>0$, $\E_{\tau,\eps}(\cC^{K,\zeta,\eta}_{\tau,\eps})$ is close to $\E_{\tau,\eps}(\cC^{K,\zeta}_{\tau,\eps})$ in the limit as $\tau\to\infty$, $\eps \downarrow 0$ and $\eta \downarrow 0$ (in this order).

\begin{proposition}
\label{prop:removeclumps}
Let $d \geq 5$. For every $\delta>0$, $K>0$ and $\zeta>0$,
\begin{equation*}
\lim_{\eta \downarrow 0}\,\limsup_{\eps \da 0}\, \limsup_{\tau\to\infty}
\frac{1}{\tau} \log \P\big(|\E_{\tau,\eps}(\cC^{K,\zeta}_{\tau,\eps})
- \E_{\tau,\eps}(\cC^{K,\zeta,\eta}_{\tau,\eps})|
\geq \delta \big) = -\infty.
\end{equation*}
\end{proposition}

%%%

\paragraph{(V) LDP along the skeleton.}
The conditional expectation $\E_{\tau,\eps}(\cC^{K,\zeta,\eta}_{\tau,\eps})$ is a functional of the empirical pair distribution defined in \eqref{Lemp}. In Section~\ref{sec:avexcLDP} we will show that, for $K$ large enough, $\E_{\tau,\eps}(\cC^{K,\zeta,\eta}_{\tau,\eps})$ can be \emph{approximated}, in the limit as $\tau\to\infty$, $\eps \downarrow 0$ (in this order) and $\eta,\zeta \downarrow 0$ (in any order), by a functional of the \emph{truncated} empirical pair distribution
\begin{equation}
\label{Lemptrunc}
L^{(2),K,\zeta,\eta}_{\tau,\eps} = \frac{1}{\tau/\eps} \sum_{i \in J_{\tau,\eps}^{K,\zeta,\eta}}
\delta_{(\beta_{(i-1)\eps},\beta_{i\eps})}
\end{equation}
(recall \eqref{convention}). This functional involves the solution of the Schr\"odinger equation in \eqref{PAM} integrated over balls of radius $\eta$. The precise statement is as follows.

\begin{proposition}
\label{prop:skeletonLDP}
Let $d \geq 5$. For every $\delta>0$ and $K \geq K_0(\delta)$,
\begin{equation*}
\lim_{\eta,\zeta \da 0}\,\limsup_{\eps \da 0}\, \limsup_{\tau\to\infty}
\frac{1}{\tau} \log \P\big(|\E_{\tau,\eps}(\cC^{K,\zeta,\eta}_{\tau,\eps}) - \Xi_\eta(L_{\tau,\eps}^{(1),K,\zeta,\eta})|
\geq \delta \big) = -\infty,
\end{equation*}
where
\begin{equation}
\label{XiKdef}
\Xi_\eta(L_{\tau,\eps}^{(1),K,\zeta,\eta}) = c_d \int_{\Lambda_N}
L_{\tau,\eps}^{(1),K,\zeta,\eta}(\dd z)\,u_{\phi_\eta[L^{(1),K,\zeta,\eta}_{\tau,\eps}]}(z)
\end{equation}
with $L^{(1),K,\zeta,\eta}_{\tau,\eps}$ the left-marginal of $L^{(2),K,\zeta,\eta}_{\tau,\eps}$, and $u_{\phi_\eta[L^{(1),K,\zeta,\eta}_{\tau,\eps}]}$ the unique solution of \eqref{PAM} in which the square of the potential is given by
\begin{equation}
\label{potchoice}
\phi^2_\eta[L^{(1),K,\zeta,\eta}_{\tau,\eps}](z)
= \int_{B_\eta(z)} L_{\tau,\eps}^{(1),K,\zeta,\eta}(\dd z')\,\psi_\eta(z'-z),
\qquad z \in \Lambda_N,
\end{equation}
where $\psi_\eta(\cdot) = \eta^{-d}\psi(\eta^{-1}\cdot)$ with $\psi$ any smooth and rotationally symmetric probability density on $B_1(0)$ that vanishes at $\partial B_1(0)$.
\end{proposition}

In the proof of Proposition~\ref{prop:skeletonLDP} we will see that $z \mapsto u_{\phi_\eta[L^{(1),K,\zeta,\eta}_{\tau,\eps}]}(z)$ is continuous on $\Lambda_N$, and also that the precise choice of the potential in \eqref{potchoice} is flexible. \emph{Heuristically}, what \eqref{XiKdef} says is that if
\begin {equation*}
L_{\tau,\eps}^{(1),K,\zeta,\eta} \approx \nu \in \cP(\Lambda_N)
\end{equation*}
for $\tau \to \infty$, $\eps \da 0$ (in this order), $\eta,\zeta \downarrow 0$ (in any order) and $K$ large enough, with $\frac{\dd\nu}{\dd x} = \phi^2$ for some $\phi \in H^1(\Lambda_N)$, then the functional of $L_{\tau,\eps}^{(1),K,\zeta,\eta}$ approximating $\E_{\tau,\eps}(\cC^{K,\zeta,\eta}_{\tau,\eps})$ is
\begin{equation*}
\Xi_\eta(L_{\tau,\eps}^{(1),K,\zeta,\eta}) \approx c_d \int_{\Lambda_N} \dd z\,\phi^2(z) u_\phi(z).
\end{equation*}
The right-hand side is the integral in the constraint of the variational formula for the rate function in Propositions~\ref{propNub1} and \ref{propNlb1} (in the former for each of the folded functions $\sigma_a\phi$).

%%%

\subsection{Proof of the LDP on the $N$-box}
\label{ssec:proofLDP}

We use Propositions~\ref{prop:LDPemp}--\ref{prop:LDPempcontr}, \ref{prop:bad} and \ref{prop:cut}--\ref{prop:skeletonLDP} to derive the upper bound claimed in Proposition~\ref{propNub1} and the LDP claimed in Proposition~\ref{propNlb1}. The proof requires a string of arguments, which are spelled out below.

%%%

\paragraph{$\blacktriangleright$ Upper bound for a single reflection.}

We first carry out the core computation for a \emph{single} box with reflecting boundary. Afterwards we extend the computation to \emph{multiple} reflections. The argument applies verbatim to the killing boundary (see the lower bound below). For any $f \colon [0,\infty) \to \R$ \emph{bounded and globally Lipschitz continuous}, we prove the following \emph{string of equalities}, which are explained below:
\begin{equation}
\label{Bryc1}
\begin{aligned}
\lim_{\tau\to\infty} \frac{1}{\tau}
\log \E\Big(\exp\big[\tau f(C_\tau)\big]\Big)
&= \lim_{K \to \infty} \lim_{\epsilon \da 0} \lim_{\tau\to\infty}
\frac{1}{\tau} \log \E\Big(\exp\big[\tau f\big(C^K_{\tau,\eps}\big)\big]\Big)\\
&= \lim_{K \to \infty} \lim_{\zeta \downarrow 0} \lim_{\epsilon \da 0} \lim_{\tau\to\infty}
\frac{1}{\tau} \log \E\Big(\exp\big[\tau f\big(C^{K,\zeta}_{\tau,\eps}\big)\big]\Big)\\
&= \lim_{K \to \infty} \lim_{\zeta \downarrow 0} \lim_{\epsilon \da 0} \lim_{\tau\to\infty}
\frac{1}{\tau} \log \E\Big(\exp\big[\tau f\big(\E_{\tau,\epsilon}
\big(C^{K,\zeta}_{\tau,\eps}\big)\big)\big]\Big)\\
&= \lim_{K \to \infty} \lim_{\zeta \downarrow 0} \lim_{\eta \downarrow 0} \lim_{\epsilon \da 0} \lim_{\tau\to\infty}
\frac{1}{\tau} \log \E\Big(\exp\big[\tau f\big(\E_{\tau,\epsilon}
\big(C^{K,\zeta,\eta}_{\tau,\eps}\big)\big)\big]\Big)\\
&= \lim_{K \to \infty} \lim_{\zeta \downarrow 0} \lim_{\eta \da 0}\, \lim_{\epsilon \da 0} \lim_{\tau\to\infty}
\frac{1}{\tau} \log \E\Big(\exp\big[\tau f\big(\Xi_\eta(L_{\tau,\eps}^{(1),K,\zeta,\eta})\big)\big]\Big)\\
&= \lim_{\eta \da 0}\, \lim_{\epsilon \da 0} \lim_{\tau\to\infty}
\frac{1}{\tau} \log \E\Big(\exp\big[\tau f\big(\Xi_\eta(L_{\tau,\eps}^{(1)})\big)\big]\Big)\\
&= \lim_{\eta \da 0}\, \lim_{\epsilon \da 0} \sup_{\nu \in \cP(\Lambda_N)}
\Big[f\big(\Xi_\eta(\nu)\big)-\frac{1}{\eps}I_\eps^{(1)}(\nu)\Big]\\
&= \lim_{\eta \da 0} \sup_{\nu \in \cP(\Lambda_N)}
\big[f\big(\Xi_\eta(\nu)\big)-\widehat{I}(\nu)\big]\\
&= \lim_{\eta \da 0} \sup_{ \substack{\phi \in H^1(\Lambda_N) \\ \|\phi\|^2_2=1,\,n \cdot \nabla \phi = 0 \text{ on } \partial\Lambda_N} }
\big[f\big(\Gamma_\eta(\phi^2)\big)-\|\nabla\phi\|^2_2\big]\\
&= \sup_{ \substack{\phi \in H^1(\Lambda_N) \\ \|\phi\|^2_2=1,\,n \cdot \nabla \phi = 0 \text{ on } \partial\Lambda_N} }
\big[f\big(\Gamma(\phi^2)\big)-\|\nabla\phi\|^2_2\big].
\end{aligned}
\end{equation}
From \eqref{Bryc1}, via the inverse of Varadhan's lemma proved in \cite{Br90}, it follows that $(C_\tau)_{\tau>0}$ under the law $\P$ satisfies the \emph{weak} LDP with rate function
\begin{equation*}
I_{d,N}(b) = \inf\{\|\nabla\phi\|_2^2\colon\,\phi \in H^1(\Lambda_N),\,\|\phi\|_2=1,\,\Gamma(\phi^2) \leq b\},
\end{equation*}
where $\Gamma(\phi^2) = c_d \int_{\Lambda_N} \dd x\,\phi^2(x)\, u_\phi(x)$, $\phi \in H^1(\Lambda_N)$
(see \cite[Chapter 4]{DZ98} for topological details). The \emph{full} LDP follows from the weak LDP via \emph{exponential tightness} of $(C_\tau)_{\tau>0}$, which is trivial because $0 \leq C_\tau \leq \cp(\Lambda_{N+1})$.

\begin{remark}
{\rm For the reflecting boundary, no LDP and no continuity of the rate function are needed. Below, only the upper bound in Proposition~\ref{propNub1} is used, which is derived from an estimate for a closed set. For the killing boundary, applying the LDP to the closed set $[0,b]$ and to the open set $[0,b)$ gives the claim in Proposition~\ref{propNlb1}, provided $b\mapsto\widetilde I_{d,N}(b)$ is continuous at $b$. However, the proof of the continuity of $b \mapsto I_{d,N}(b)$ (Theorem~\ref{thm:standard}(ii), Section~\ref{ssec:standard}) carries over, because dilations $\phi(\cdot)\mapsto q^{d/2}\phi(q\,\cdot)$ with $q\geq1$ map $H^1(\Lambda_N)$ into itself.}
\end{remark}

Without loss of generality we may assume that $f$ is non-negative. The string of equalities in \eqref{Bryc1} uses \emph{notations and estimates} explained in steps (a)--(f) below:

\medskip\noindent
(a) The first five equalities use Propositions~\ref{prop:bad} and \ref{prop:cut}--\ref{prop:skeletonLDP}, respectively.

\medskip\noindent
(b) The sixth equality uses that, for every $\delta>0$ there exists a $K_0(\delta) < \infty$ such that, for every $K \geq K_0(\delta)$ and $\zeta>0$,
\begin{equation*}
\lim_{\eta\downarrow0}\limsup_{\varepsilon \downarrow 0} \limsup_{\tau \to \infty} \frac{1}{\tau}
\log \mathbb{P}\Big(\big|\Xi_\eta(L_{\tau,\eps}^{(1)}) - \Xi_\eta(L_{\tau,\eps}^{(1),K,\zeta,\eta})\big| \geq \delta\Big) = -\infty,
\end{equation*}
in combination with the trivial estimate
\begin{equation*}
\big| f(\Xi_\eta(L_{\tau,\eps}^{(1)})) - f(\Xi_\eta(L_{\tau,\eps}^{(1),K,\zeta,\eta})) \big|
\leq L_f\, \big|\Xi_\eta(L_{\tau,\eps}^{(1)}) - \Xi_\eta(L_{\tau,\eps}^{(1),K,\zeta,\eta})\big|,
\end{equation*}
where $L_f<\infty$ is the global Lipschitz constant of $f$. The proof goes as follows.

\medskip\noindent
{\bf 1.}
Abbreviate $L_{\tau,\eps}^{(1)} = \nu$ and $L_{\tau,\eps}^{(1),K,\zeta,\eta} = \nu'$, and recall that
\begin{equation}
\label{whXidef}
\begin{aligned}
\Xi_\eta(\nu) &= c_d \int_{\Lambda_N} \nu(\dd x)\, u_{\Phi_\eta[\nu]}(x),\\
\Phi^2_\eta[\nu](x) &= \int_{B_\eta(x)} \nu(\dd y)\,\psi_\eta(y-x),
\end{aligned}
\end{equation}
with $\psi_\eta$ as in Proposition~\ref{prop:skeletonLDP} (recall \eqref{potchoice}). Estimate, using \eqref{FKform},
\begin{equation*}
\begin{aligned}
&\sup_{x \in \Lambda_N} \big| u_{\Phi_\eta[\nu]}(x) - u_{\Phi_\eta[\nu']}(x) \big|
\leq \sup_{x \in \Lambda_N} c_d\,\bar\E_x\left( \int_0^\infty \dd s\,
\big| \Phi^2_\eta[\nu](\bar\beta_s) - \Phi^2_\eta[\nu'](\bar\beta_s) \big| \right)\\
&\leq c_d \sup_{z \in \Lambda_N} \big| \Phi^2_\eta[\nu](z) - \Phi^2_\eta[\nu'](z) \big|
\times C_N, \qquad C_N = \sup_{x \in \R^d} \int_{\Lambda_N} \dd y\,G(x,y) < \infty,
\end{aligned}
\end{equation*}
where we use that both potentials have support in $\Lambda_N$, while the auxiliary Brownian motion lives in $\R^d$ and spends an expected time at most $C_N$ in $\Lambda_N$. Estimate, using \eqref{whXidef},
\begin{equation*}
\sup_{z \in \Lambda_N} \big| \Phi^2_\eta[\nu](z) - \Phi^2_\eta[\nu'](z) \big|
= \sup_{z \in \Lambda_N} \big|\int_{B_\eta(z)} (\nu-\nu')(\dd y)\,\psi_\eta(y-z)\big|
\leq \eta^{-d}\|\psi\|_\infty\,\|\nu-\nu'\|_{tv},
\end{equation*}
where we note that $\nu \geq \nu'$ as measures. Since also
\begin{equation*}
|\Xi_\eta(\nu)-\Xi_\eta(\nu')| \leq c_d\|\nu-\nu'\|_{tv} + c_d\sup_{x\in\Lambda_N}|u_{\Phi_\eta[\nu]}(x) - u_{\Phi_\eta[\nu']}(x)|,
\end{equation*}
it suffices to show that
\begin{equation*}
\lim_{\varepsilon \downarrow 0} \lim_{\tau \to \infty} \frac{1}{\tau}
\log \mathbb{P}\Big(\|\nu-\nu'\|_{tv} \geq \delta\Big) = -\infty
\end{equation*}
for every $\delta>0$ and $K \geq K_0(\delta)$, $\zeta>0$.

\medskip\noindent
{\bf 2.}
To that end, write
\begin{equation*}
\|\nu-\nu'\|_{tv} = \frac{1}{\tau/\eps} \sum_{i=1}^{\tau/\eps} 1_{\{i \notin J_{\tau,\eps}^{K,\zeta,\eta}\}},
\end{equation*}
and estimate $1_{\{i \notin J_{\tau,\eps}^{K,\zeta,\eta}\}} \leq 1_{\{i \notin J_{\tau,\eps}^K\}}
+ 1_{\{\Upsilon^{K,\zeta,\eta}_{\tau,\eps,i} > \eta^\alpha\}}$, to get
\begin{equation*}
\mathbb{P}\Big(\|\nu-\nu'\|_{tv} \geq \delta\Big) \leq \mathbb{P}\bigg(\frac{1}{\tau/\eps} \sum_{i=1}^{\tau/\eps} 1_{\{i \notin J_{\tau,\eps}^K\}} \geq \tfrac12\delta\bigg)
+  \mathbb{P}\bigg(\frac{1}{\tau/\eps} \sum_{i=1}^{\tau/\eps} 1_{\{\Upsilon^{K,\zeta,\eta}_{\tau,\eps,i} > \eta^\alpha\}} \geq \tfrac12\delta\bigg).
\end{equation*}
The first term in the right-hand side is easy, namely, realise the Brownian motion on $\Lambda_N$ as $F(\beta^{\rm free})$, with $F$ the folding map (for reflecting boundary), or as free Brownian motion (for killing boundary). Since $F$ is $1$-Lipschitz, we have $|F(\gamma)-\tfrac12(F(x)+F(y))| \leq \tfrac12|x-y|$, and so $\{i\in J^{K/2}_{\tau,\eps}(\beta^{\rm free})\} \subseteq \{i \in J^K_{\tau,\eps}\}$. The events $\{i \notin J^{K/2}_{\tau,\eps}(\beta^{\rm free})\}$ are i.i.d.\, up to the convention \eqref{convention}. (In what follows we write $J^K_{\tau,\eps}$ for $J^{K/2}_{\tau,\eps}(\beta^{\rm free})$.) Therefore, by the exponential Markov inequality,
\begin{equation*}
\mathbb{P}\bigg(\frac{1}{\tau/\eps} \sum_{i=1}^{\tau/\eps} 1_{\{i \notin J_{\tau,\eps}^K\}} \geq \tfrac12\delta\bigg)
\leq \ee^{-\delta\tau/2\eps}\, \mathbb{E}\Big(\ee^{\sum_{i=1}^{\tau/\eps} 1_{\{i \notin J_{\tau,\eps}^K\}}}\Big)
= \ee^{-\delta\tau/2\eps}\, \big[1 + (\ee-1)\,\mathbb{P}(1 \notin J_{\tau,\eps}^K)\big]^{\tau/\eps}.
\end{equation*}
Since, by \eqref{JtauepsKdef}, $\mathbb{P}(1 \in J_{\tau,\eps}^K) = \mathbb{P}(|\beta_1| \leq K,\,\beta_{[0,1]} \subseteq B_K(\tfrac12\beta_1))$, we have $\lim_{K\to\infty} \mathbb{P}(1 \notin J_{\tau,\eps}^K) = 0$ uniformly in $\tau$ and $\eps$. Hence, for $K$ large enough depending on $\delta$, the first term is bounded from above by $\ee^{-\delta\tau/4\eps}$, which gives
\begin{equation*}
\lim_{\eps \da 0} \limsup_{\tau\to\infty} \frac{1}{\tau} \log \mathbb{P}\bigg(\frac{1}{\tau/\eps} \sum_{i=1}^{\tau/\eps} 1_{\{i \notin J_{\tau,\eps}^K\}} \geq \tfrac12\delta\bigg) = -\infty.
\end{equation*}
The second term in the right-hand side is more delicate because the events $\{\Upsilon^{K,\zeta,\eta}_{\tau,\eps,i} > \eta^\alpha\}$ are dependent for different $i$. However, since $1_{\{\Upsilon^{K,\zeta,\eta}_{\tau,\eps,i} > \eta^\alpha\}} \leq \Upsilon^{K,\zeta,\eta}_{\tau,\eps,i}/\eta^\alpha$, we can use \eqref{target1} in Section~\ref{sec:removeclumps}, which says that, for $K,\zeta$ fixed,
\begin{equation*}
\lim_{\eta \downarrow 0} \limsup_{\eps \da 0} \limsup_{\tau\to\infty} \frac{1}{\tau} \log \P\left(\frac{1}{\tau/\eps}
\sum_{i=1}^{\tau/\eps} \Upsilon^{K,\zeta,\eta}_{\tau,\eps,i} \geq \tfrac12\delta \eta^\alpha\right) = -\infty.
\end{equation*}
Combining the estimates on both terms we get the claim.

\medskip\noindent
(c) The seventh equality uses Proposition~\ref{prop:LDPempcontr}. Note from \eqref{whXidef} that $\nu \mapsto \Phi^2_\eta[\nu](z^*)$ is continuous on $\cP(\Lambda_N)$ in the weak topology for given $z^* \in \Lambda_N$. Moreover, $\nu \mapsto \Xi_\eta(\nu)$ is continuous on $\cP(\Lambda_N)$ in the weak topology, because $\nu_n \to \nu$ weakly implies $\Phi^2_\eta[\nu_n] \to \Phi^2_\eta[\nu]$ uniformly on $\Lambda_N$ (the family $\{\psi_\eta(\cdot-z)\colon\,z\in\Lambda_N\}$ is uniformly bounded and equicontinuous). By \eqref{FKform}, $\sup_x|u_V-u_W|(x) \leq c_dC_N\|V-W\|_\infty$, so $u_{\Phi_\eta[\nu_n]} \to u_{\Phi_\eta[\nu]}$ uniformly, and these functions are continuous.

\medskip\noindent
(d) The eighth equality again uses Proposition~\ref{prop:LDPempcontr}. First we show that, for fixed $\eta$,
\begin{equation}
\label{eqvars}
\lim_{\eps \da 0} \sup_{ \substack{\nu \in \cP(\Lambda_N) \\ \frac{1}{\eps} I_\eps^{(1)}(\nu) \leq \|f\|_\infty} }
\Big[f\big(\Xi_\eta(\nu)\big)-\frac{1}{\eps}I_\eps^{(1)}(\nu)\Big]
= \sup_{ \substack{\nu \in \cP(\Lambda_N) \\ \widehat{I}(\nu) \leq \|f\|_\infty} }
\Big[f\big(\Xi_\eta(\nu)\big)-\widehat{I}(\nu)\Big].
\end{equation}
The left-hand side of \eqref{eqvars} is trivially bounded from below by the right-hand side because $\frac{1}{\eps} I_\eps^{(1)}(\nu) \leq \widehat{I}(\nu)$ for all $\eps>0$ and all $\nu \in \cP(\Lambda_N)$ (recall Proposition~\ref{prop:LDPempcontr}). To get the reverse inequality we argue as follows.
\begin{itemize}
\item
Note that $f$ is bounded and continuous on $\R$ (by assumption), $\Xi_\eta$ for every $\eta>0$ is continuous on $\cP(\Lambda_N)$, while both $\widehat{I}$ and $\tfrac{1}{\eps} I^{(1)}_\eps$ for every $\eps>0$ are lower semicontinuous on $\cP(\Lambda_N)$ with compact level sets, such that $\frac{1}{\eps_n} I_{\eps_n}^{(1)}(\nu) \uparrow \widehat{I}(\nu)$ as $n\to\infty$ for all $\nu \in \cP(\Lambda_N)$ along the dyadic subsequence $(\eps_n)_{n\in\N}$ with $\eps_n = 2^{-n}$ (recall Proposition~\ref{prop:LDPempcontr}).
\item
Abbreviate
\begin{equation*}
g_n(\nu) = \frac{1}{\eps_n} I_{\eps_n}^{(1)}(\nu) - f\big(\Xi_\eta(\nu)\big), \quad
K_n = \big\{\nu\in\cP(\Lambda_N)\colon\,\frac{1}{\eps_n} I_{\eps_n}^{(1)}(\nu) \leq \|f\|_\infty\big\},  \quad n \in \N,
\end{equation*}
and
\begin{equation*}
g(\nu) = \widehat{I}(\nu) - f\big(\Xi_\eta(\nu)\big), \quad
\widehat{K} = \big\{\nu\in\cP(\Lambda_N)\colon\,\widehat{I}(\nu) \leq \|f\|_\infty\big\}.
\end{equation*}
We will show that
\begin{equation}
\label{infcomp}
\inf_{\nu \in K_n} g_n(\nu)
\uparrow \inf_{\nu \in \widehat{K}} g(\nu),
\qquad n\to\infty,
\end{equation}
which is the claim in \eqref{eqvars}.
\item
Denote the right-hand side of \eqref{infcomp} by $\cI$. Pick $\delta>0$, put
\begin{equation*}
K^\delta_n = \left\{\nu\in K_n\colon\,g_n(\nu) \leq \cI - \delta\right\}, \qquad n\in\N,
\end{equation*}
and note that $K^\delta_n$ is compact and non-increasing in $n$. There is no $\nu$ that falls in $K^\delta_n$ for all $n$ large enough, because $\lim_{n\to\infty} g_n(\nu) = g(\nu) \geq \cI$. Hence  $\cap_{n\in\N} K^\delta_n = \emptyset$, and so there is an $m$ depending on $\delta$ such that $K^\delta_n = \emptyset$ for all $n \geq m$. The latter implies that, for all $n \geq m$, $g_n(\nu) > \cI-\delta$ for all $\nu \in K_n$, i.e., $\inf_{\nu \in K_n} g_n(\nu) > \cI-\delta$. Since $\delta>0$ is arbitrary, this yields the claim in \eqref{infcomp}.
\end{itemize}
Finally, the constraint $\widehat{I}(\nu) \leq \|f\|_\infty$ can be trivially removed from the supremum in the right-hand side of \eqref{eqvars}. Indeed, since $f$ is non-negative (by assumption) and $\widehat{I}$ achieves the value zero, the supremum in the right-hand side of \eqref{eqvars} is non-negative, while the term under the supremum when $\widehat{I}(\nu) > \|f\|_\infty$ is strictly negative. Hence
\begin{equation*}
\lim_{\eps \downarrow 0} \sup_{\nu \in \cP(\Lambda_N)}
\Big[f\big(\Xi_\eta(\nu))-\frac{1}{\eps}I_\eps^{(1)}(\nu)\Big]
= \sup_{\nu \in \cP(\Lambda_N)} \Big[f\big(\Xi_\eta(\nu))-\widehat{I}(\nu)\Big].
\end{equation*}

\medskip\noindent
(e) The ninth equality uses the formula for $\widehat{I}(\nu)$ in \eqref{Idefsrf} and the notation
\begin{equation*}
\Gamma_\eta(\phi^2) = c_d \int_{\Lambda_N} \dd x\,\phi^2(x)\, u_{\phi_\eta}(x), \qquad \phi \in H^1(\Lambda_N),
\end{equation*}
with
\begin{equation*}
\phi_\eta^2(x) = \int_{B_\eta(x)} \dd y\,\phi^2(y)\,\psi_\eta(y-x), \qquad x \in \Lambda_N.
\end{equation*}
Note that, by \eqref{whXidef}, $\Xi_\eta(\phi^2\dd x) = \Gamma_\eta(\phi^2)$.

\medskip\noindent
(f) The tenth equality uses the notation
\begin{equation*}
\Gamma(\phi^2) = c_d \int_{\Lambda_N} \dd x\,\phi^2(x)\, u_\phi(x), \qquad \phi \in H^1(\Lambda_N),
\end{equation*}
together with the following uniform approximation: for every $M<\infty$,
\begin{equation}
\label{Gammaunif}
\lim_{\eta\downarrow0}\,\sup\Big\{|\Gamma_\eta(\phi^2)-\Gamma(\phi^2)|\colon\,
\phi\in H^1(\Lambda_N),\,\|\phi\|_2=1,\,\|\nabla\phi\|_2^2\le M\Big\} = 0.
\end{equation}
Given \eqref{Gammaunif}, the limit $\eta\downarrow0$ can be interchanged with the supremum. Indeed, since $f\geq0$ and the supremum is at least $-\lambda_N$ (namely, take $\phi$ constant for reflecting boundary, for which $\lambda_N=0$, and take $\phi$ the principal Dirichlet eigenfunction for killing boundary), only $\phi$ with $\|\nabla\phi\|_2^2\le M = \|f\|_\infty+\lambda_N$ contribute. For these $\phi$ we have $|f(\Gamma_\eta(\phi^2))-f(\Gamma(\phi^2))|\le L_f\,|\Gamma_\eta(\phi^2)-\Gamma(\phi^2)|$.

\medskip\noindent
\emph{Proof of \eqref{Gammaunif}.} Fix $\phi$ as in \eqref{Gammaunif}, and put $V=\phi^2_\eta 1_{\Lambda_N}$, $W=\phi^21_{\Lambda_N}$ and $h=|V-W|$. Since $|\ee^{-a}-\ee^{-b}|\le 1\wedge|a-b|$ for $a,b\ge0$, \eqref{FKform} gives $|u_{\phi_\eta}-u_\phi|\le 1\wedge c_d(G\ast h)$. Hence, for every $A>0$,
\begin{equation*}
\begin{aligned}
|\Gamma_\eta(\phi^2)-\Gamma(\phi^2)|
&\le c_d\int_{\Lambda_N}\phi^2\,\big[1\wedge c_d(G\ast h)\big]
\le c_d\int_{\{\phi^2>A\}}\phi^2 + c_d^2A\int_{\Lambda_N}(G\ast h)\\
&\le c_dA^{-2/(d-2)}\int_{\Lambda_N}|\phi|^{\frac{2d}{d-2}} + c_d^2AC_N\|h\|_1,
\end{aligned}
\end{equation*}
with $C_N$ as in step (b). By the Sobolev inequality on the box $\Lambda_N$, we have $\|\phi\|^2_{L^{2d/(d-2)}(\Lambda_N)} \le S_{d,N}(\|\nabla\phi\|_2^2+\|\phi\|_2^2)\le S_{d,N}(M+1)$. To bound $\|h\|_1$, let $\tilde\phi$ be the even reflection of $\phi$ across the faces of $\Lambda_N$, restricted to $\Lambda_{3N}$. Then $\tilde\phi\in H^1(\Lambda_{3N})$, $\|\tilde\phi\|_2^2=3^d$ and $\|\nabla\tilde\phi\|_2^2=3^d\|\nabla\phi\|_2^2$. For $x\in\Lambda_N$ and $\eta\le1$ we have $\phi^2_\eta(x)\le(\tilde\phi^2\ast\psi_\eta)(x)$, with equality when ${\rm dist}(x,\partial\Lambda_N)\ge\eta$. Writing $\mathcal L_r=\{x\in\R^d\colon\,{\rm dist}(x,\partial\Lambda_N)<r\}$, we get
\begin{equation*}
\begin{aligned}
\|h\|_1 &\le \|\tilde\phi^2\ast\psi_\eta-\tilde\phi^2\|_{L^1(\Lambda_N)} + \int_{\mathcal L_{2\eta}}\tilde\phi^2
\le \eta\,\|\nabla(\tilde\phi^2)\|_{L^1(\Lambda_{N+2})}\\
&\qquad + 2^d\int_{\Lambda_N\cap\mathcal L_{2\eta}}\phi^2
\le 2\,3^d\eta\sqrt{M} + 2^d\,|\Lambda_N\cap\mathcal L_{2\eta}|^{2/d}\,S_{d,N}(M+1).
\end{aligned}
\end{equation*}
Here, we use $\nabla(\tilde\phi^2)=2\tilde\phi\nabla\tilde\phi$ and H\"older's inequality. Since $|\Lambda_N\cap\mathcal L_{2\eta}|\le 4dN^{d-1}\eta$, we get $\|h\|_1\le C_{d,N}(M+1)(\eta+\eta^{2/d})$ uniformly in $\phi$. Choosing $A=\eta^{-1/d}$, we see that both terms tend to zero as $\eta\downarrow0$, uniformly in $\phi$, which proves \eqref{Gammaunif}. The same bound shows that $\phi_\eta\to\phi$ in $L^2(\Lambda_N)$, because $\|\phi_\eta-\phi\|_2^2\le\|\phi_\eta^2-\phi^2\|_1$. \hfill\qed

%%%

\paragraph{$\blacktriangleright$ Upper bound for multiple reflections.}
We next show how the above argument for a single reflection can be extended to multiple reflections. Fix a finite set $A\subset\R^d$. For $a\in A$, let $\beta^a=\widehat\beta^a-a$, which is Brownian motion on $\Lambda_N$ with reflecting boundary starting from $F_a(0)-a$. Write $\cC^a_\tau=\widehat\cC^a_{N,\tau,r_\tau}$ (translated by $-a$) and $L^{(1),a}_{\tau,\eps}$ for the empirical distribution of the $\eps$-skeleton of $\beta^a$. Let
\begin{equation*}
L^{\mathbb T}_{\tau,\eps} = \frac{1}{\tau/\eps}\sum_{i=1}^{\tau/\eps}\delta_{\pi(\widehat\beta_{i\eps})} \in \cP(\mathbb{T}_{2N})
\end{equation*}
be the empirical distribution of the $\eps$-skeleton of the Brownian motion $\pi(\widehat\beta)$ on the torus $\mathbb{T}_{2N}$. Then $L^{(1),a}_{\tau,\eps} = (\bar f_a)_\#L^{\mathbb T}_{\tau,\eps}$ with $\bar f_a=f_a-a\colon\,\mathbb{T}_{2N}\to\Lambda_N$, which is continuous, and $(\bar f_a)_\#$ denoting the push-forward under $\bar f_a$.

\medskip\noindent
{\bf 1.} Fix $\delta>0$ and $M>0$. Apply Propositions~\ref{prop:bad} and \ref{prop:cut}--\ref{prop:skeletonLDP}, together with the estimate in step (b) above, to each of the processes $\beta^a$ (uniformly in the starting point), and combine them via the triangle inequality, with $\tfrac16\delta$ for each of the six differences in the first six lines of \eqref{Bryc1}. This shows that there exist $K$, $\zeta$ and, for every $\eta$ small enough, $\eps_0(\eta)>0$ such that
\begin{equation*}
\limsup_{\tau\to\infty}\frac{1}{\tau}\log\P\Big(\big|\cC^a_\tau-\Xi_\eta(L^{(1),a}_{\tau,\eps})\big|\geq\delta\Big)\le -M
\qquad \forall\,a\in A,\,\eps\in(0,\eps_0(\eta)].
\end{equation*}
(The order of the choices is dictated by the limits in Propositions~\ref{prop:bad}--\ref{prop:skeletonLDP}: $K\ge K_0(\delta)$, $\zeta$, $\eta$, $\eps$.) Since $A$ is finite,
\begin{equation}
\label{offred}
\P\Big(\max_{a\in A}\cC^a_\tau\le b\Big) \le \P\big(L^{\mathbb T}_{\tau,\eps}\in F_{\eta,\delta}\big)
+ \sum_{a\in A}\P\Big(\big|\cC^a_\tau-\Xi_\eta(L^{(1),a}_{\tau,\eps})\big|\geq\delta\Big)
\end{equation}
with
\begin{equation*}
F_{\eta,\delta} = \Big\{\nu\in\cP(\mathbb{T}_{2N})\colon\,\max_{a\in A}\Xi_\eta\big((\bar f_a)_\#\nu\big)\le b+\delta\Big\}.
\end{equation*}

\medskip\noindent
{\bf 2.}  By \cite{DV75I}, exactly as in Propositions~\ref{prop:LDPemp}--\ref{prop:LDPempcontr} (and even more simply because the torus has no boundary), $(L^{\mathbb T}_{\tau,\eps})_{\tau>0}$ satisfies the LDP on $\cP(\mathbb{T}_{2N})$ with rate $\tau$ and with rate function $\frac{1}{\eps}I^{\mathbb T}_\eps$, where $I^{\mathbb T}_\eps$ is defined as in \eqref{I1I2marg} with $\pi_\eps$ the transition kernel of Brownian motion on $\mathbb{T}_{2N}$. Moreover, $\eps\mapsto I^{\mathbb T}_\eps(\nu)$ is subadditive, and along the dyadic sequence $\eps_n=2^{-n}\eps_0$ we have $\frac{1}{\eps_n}I^{\mathbb T}_{\eps_n}(\nu)\uparrow\widehat I^{\mathbb T}(\nu)$, where $\widehat I^{\mathbb T}(\nu)=\|\nabla\phi\|^2_{L^2(\mathbb{T}_{2N})}$ if $\frac{\dd\nu}{\dd x}=\phi^2$ with $\phi\in H^1(\mathbb{T}_{2N})$, and $\widehat I^{\mathbb T}(\nu)=\infty$ otherwise. The set $F_{\eta,\delta}$ is closed in the weak topology, because $\nu\mapsto(\bar f_a)_\#\nu$ is weakly continuous and $\Xi_\eta$ is weakly continuous (see step (c) above). Hence
\begin{equation*}
\limsup_{\tau\to\infty}\frac{1}{\tau}\log\P\big(L^{\mathbb T}_{\tau,\eps_n}\in F_{\eta,\delta}\big)\le -\inf_{\nu\in F_{\eta,\delta}}\frac{1}{\eps_n}I^{\mathbb T}_{\eps_n}(\nu).
\end{equation*}

\medskip\noindent
{\bf 3.} We claim that $\lim_{n\to\infty}\inf_{F_{\eta,\delta}}\frac{1}{\eps_n}I^{\mathbb T}_{\eps_n}=\inf_{F_{\eta,\delta}}\widehat I^{\mathbb T}$. The sequence is non-decreasing and bounded above by the right-hand side. Suppose that its limit $c$ is strictly smaller. Then the sets $\{\nu\in F_{\eta,\delta}\colon\,\frac{1}{\eps_n}I^{\mathbb T}_{\eps_n}(\nu)\le c\}$, $n\in\N$, are non-empty, compact (the rate functions have compact level sets and $F_{\eta,\delta}$ is closed), and non-increasing in $n$. Hence they have a common element $\nu^*$, for which $\widehat I^{\mathbb T}(\nu^*)\le c$, which is a contradiction. Combining this with Steps 1--2 and \eqref{offred}, we get, for $\eta$ small enough,
\begin{equation*}
\limsup_{\tau\to\infty}\frac{1}{\tau}\log\P\Big(\max_{a\in A}\cC^a_\tau\le b\Big)\le\max\Big\{-M,\,-\inf_{\nu\in F_{\eta,\delta}}\widehat I^{\mathbb T}(\nu)\Big\}.
\end{equation*}

\medskip\noindent
{\bf 4.} Let $\nu=\phi^2\,\dd x\in F_{\eta,\delta}$ with $\|\nabla\phi\|^2_2\le M$. For $a\in A$, the folded function $\psi_a=(\sigma_a\phi)(\cdot+a)\in H^1(\Lambda_N)$ satisfies $\|\psi_a\|_2=1$ and $\|\nabla\psi_a\|_2^2\le M$, and $(\bar f_a)_\#\nu=\psi_a^2\,\dd x$. Hence, by step (e) above, $\Xi_\eta((\bar f_a)_\#\nu)=\Gamma_\eta(\psi_a^2)$, while $\Gamma(\psi_a^2)=\Gamma_a(\phi^2)$ by translation invariance. By \eqref{Gammaunif}, $\Gamma_a(\phi^2)\le b+\delta+\omega_M(\eta)$ for all $a\in A$, where $\omega_M(\eta)\to0$ as $\eta\downarrow0$. Therefore
\begin{equation*}
\inf_{\nu\in F_{\eta,\delta}}\widehat I^{\mathbb T}(\nu)\ge\min\big\{M,\,\widehat I^A_{d,N}(b+\delta+\omega_M(\eta))\big\}.
\end{equation*}
Choosing $\eta$ so small that $\omega_M(\eta)\le\delta$, we get
\begin{equation*}
\limsup_{\tau\to\infty}\frac{1}{\tau}\log\P\Big(\max_{a\in A}\cC^a_\tau\le b\Big)\le\max\big\{-M,\,-\widehat I^A_{d,N}(b+2\delta)\big\}.
\end{equation*}
Since $M$ and $\delta$ are arbitrary, this proves Proposition~\ref{propNub1}. \hfill\qed

%%%

\paragraph{$\blacktriangleright$ Lower bound.}

For the lower bound we use the killing boundary. The same argument works for the claim in Proposition~\ref{propNlb1}, except that we use $\widehat{I}(\nu)$ given by \eqref{Idefsrfalt} rather than \eqref{Idefsrf}. Again we can follow the steps in \eqref{Bryc1}, ending up with the killing boundary constraint on $\phi$ in the last two lines of \eqref{Bryc1}. \hfill\qed

\medskip
We already saw that Theorem~\ref{capscalgeq5} follows from Propositions~\ref{propNub1} and~\ref{propNlb1} with the help of Propositions~\ref{propNub2} and~\ref{propNlb2}. Sections~\ref{sec:badex}--\ref{sec:avexcLDP} are devoted to the proofs of Propositions~\ref{prop:bad} and \ref{prop:cut}--\ref{prop:skeletonLDP}.

\begin{remark}
\label{rem:coup}
{\rm For the reflecting boundary we realise the Brownian motion on $\Lambda_N$ as $\beta=F(\beta^{\rm free})$, with $F$ the folding map (see the discussion after \eqref{caprefl}), while for the killing boundary $\beta$ is free Brownian motion. With the sausages intersected with $\Lambda_N$, we then have $W_i = F(W_i^{\rm free})$, and hence $\cp(W_i)\le\cp(W_i^{\rm free})$ by the contraction property of capacity. The free sausages $W_i^{\rm free}$, $1\le i\le\tau/\eps$, are independent (up to the convention \eqref{convention}), and $\{i\notin J^K_{\tau,\eps}\}\subseteq\{i\notin J^{K/2}_{\tau,\eps}(\beta^{\rm free})\}$ (see step (b) in Section~\ref{ssec:proofLDP}). This is what is meant below by the phrase ``the capacity is smaller on $\Lambda_N$ with reflecting boundary than on $\R^d$'' and by ``independence''. To keep the notation light we do not distinguish between $K$ and $K/2$.}
\end{remark}

\begin{remark}
\label{rem:boundary}
{\rm At several places below the effect of $\partial\Lambda_N$ on the law of an excursion is ignored. This is justified as follows. Only excursions whose starting point lies in the layer $\mathcal{L}_\rho=\{x\in\Lambda_N\colon\,{\rm dist}(x,\partial\Lambda_N)<\rho\}$ with $\rho=2K\sqrt{\eps}$ can feel the boundary, and each excursion in $J^K_{\tau,\eps}$ contributes at most $C\eps/\tau$ to all the capacity functionals involved (by the estimates in Sections~\ref{sec:badex}--\ref{sec:conc}). The set $\{\nu\in\cP(\Lambda_N)\colon\,\nu({\rm cl}(\mathcal{L}_\rho))\geq\delta\}$ is weakly closed, and, for $\phi\in H^1(\Lambda_N)$ with $\|\phi\|_2=1$, H\"older's inequality and the Sobolev inequality on $\Lambda_N$ give $\int_{\mathcal{L}_\rho}\phi^2\leq|\mathcal{L}_\rho|^{2/d}\,S_{d,N}(\|\nabla\phi\|_2^2+1)$ with $|\mathcal{L}_\rho|\leq 2dN^{d-1}\rho$ (as in the proof of \eqref{Gammaunif}). Hence, by Proposition~\ref{prop:LDPempcontr} and the argument in Step f of the proof of Lemma~\ref{lem:global},
\begin{equation*}
\lim_{\eps\downarrow0}\limsup_{\tau\to\infty}\frac{1}{\tau}\log\P\big(L^{(1)}_{\tau,\eps}({\rm cl}(\mathcal{L}_{2K\sqrt{\eps}}))\geq\delta\big)=-\infty
\qquad\forall\,\delta>0,
\end{equation*}
i.e., the fraction of excursions that feel the boundary is negligible on the scale of interest.}
\end{remark}

%%%%%%%%% SECTION 3 %%%%%%%%%%%%%%%%%%%%%%%%%%%%%%

\section{Proof of Proposition~\protect\ref{prop:bad}: Trimming of the
spread-out excursions}

\label{sec:badex}

\begin{proof}
The proof borrows from \cite[Section 2.2]{vdBBdH01} and uses \eqref{expmomgeq5}.

\medskip\noindent
{\bf 1.}
Fix $K\in (0,\infty )$ and note that, by the subadditivity of capacity, $0 \leq \mathcal{C}_\tau-\mathcal{C}_{\tau,\varepsilon}^K \leq \chi_{\tau,\varepsilon}^K$ (recall \eqref{capKdef}) with
\[
\chi _{\tau,\varepsilon}^K = \sum_{i \notin J_{\tau,\varepsilon}^K} \cp(W_{i}).
\]
We will show that, for every $\delta>0$ and $K \geq K_0(\delta)$,
\begin{equation}
\label{sigmacontrol}
\lim_{\varepsilon \downarrow 0} \limsup_{\tau \to \infty} \frac{1}{\tau} \log \mathbb{P}(\chi_{\tau,\varepsilon}^K \geq \delta ) = -\infty.
\end{equation}
To that end, estimate
\begin{equation}
 \label{chiKest}
\begin{aligned}
\P\left(\chi_{\tau,\varepsilon}^K \geq \delta \right)
&\leq \mathrm{e}^{-\delta(\tau/2\varepsilon)} \E\left(\mathrm{e}^{(\tau/2\varepsilon )
\sum_{i \notin J_{\tau,\varepsilon}^K} \cp(W_{i})}\right)\\
&= \mathrm{e}^{-\delta(\tau/2\varepsilon)} \left\{\E\left(\mathrm{e}^{(\tau/2\varepsilon )\,
\cp(W_1)\,1_{\{1\notin J_{\tau,\varepsilon}^K\}}}\right)\right\}^{\tau/\varepsilon}\\
&= \mathrm{e}^{-\delta (\tau /2\varepsilon )}\left\{1+\E\left(1_{\{1 \notin J_{\tau,\varepsilon}^K\}}
\left(\mathrm{e}^{(\tau/2\varepsilon )\,\cp(W_{1})} -1\right)\right) \right\} ^{\tau/\varepsilon}\\
&\leq \mathrm{e}^{-\delta (\tau /2\varepsilon)}\left\{1+\sqrt{\delta_K A_{\tau,\varepsilon}}\right\}^{\tau/\varepsilon}
\end{aligned}
\end{equation}
with
\begin{equation}
\label{Adef}
\begin{aligned}
\delta _K
&= \P(1 \notin J_{\tau ,\varepsilon }^{K})
= \P\Big(\beta_{[0,\varepsilon]} \nsubseteq B_{K\sqrt{\varepsilon}\,} \left(\tfrac12(\beta_0+\beta_\varepsilon)\right) \text{ or }
\left\vert \beta_{\varepsilon}-\beta_0\right\vert > K\sqrt{\varepsilon }\Big),\\
A_{\tau ,\varepsilon }
&= \E\left(\mathrm{e}^{(\tau/\varepsilon)\,\cp(W_{\varepsilon,r_{\tau}})}\right),
\end{aligned}
\end{equation}
where $W_{\varepsilon,r_\tau}$ is the Wiener sausage of length $\varepsilon$ and radius $r_\tau$ on $\R^d$. Here, we use the
Markov inequality, the fact that $(\cp(W_i)1\{i \notin J_{\tau,\varepsilon}^K\})_{i=1}^{\tau/\varepsilon}$ are independent under the
law $\mathbb{P}$, the Cauchy-Schwarz inequality, the inequality $(\mathrm{e}^u-1)^2 \leq\mathrm{e}^{2u}$, $u\in [0,\infty)$, and the fact
that the capacity is smaller on $\Lambda _{N}$ with reflecting boundary than on $\R^d$ (recall \eqref{caprefl}).

\medskip\noindent
{\bf 2.}
By Brownian scaling, we have ($\doteq$ denotes equality in distribution)
\begin{equation}
\label{capscalT}
\frac{\tau}{\varepsilon}\,\cp(W_{\varepsilon, r_\tau})
= \frac{\tau}{\varepsilon }\,\cp\big(\cup _{s\in [0,\varepsilon]} B_{r_\tau}(\beta_s)\big)
\doteq \frac{\tau}{\varepsilon}\,r_\tau^{d-2}\,\cp\left(\cup_{s \in [0,\varepsilon r_\tau^{-2}]}
B_1(\beta_s)\right) = \frac{1}{T_{\tau,\varepsilon}}\,\cp(W_{T_{\tau,\varepsilon},1}),
\end{equation}
where $W_{T_{\tau,\varepsilon},1}$ is the Wiener sausage of length $T_{\tau,\varepsilon}$ and radius $1$ on $\R^d$, and
\begin{equation}
\label{Ttauepsdef}
T_{\tau,\varepsilon} = \varepsilon r_\tau^{-2} = \varepsilon \tau^{2/(d-4)}
\end{equation}
(recall \eqref{taudef} and use that $r_\tau^{d-4} =\tau^{-1}$). Hence
\begin{equation}
 \label{capbdtorus}
A_{\tau,\varepsilon} = \E\left(\mathrm{e}^{(1/T_{\tau,\varepsilon})\,\cp(W_{T_{\tau,\varepsilon},1})}\right).
\end{equation}
We can now use \eqref{expmomgeq5} to conclude that \eqref{capbdtorus} is bounded from above by some $C<\infty$ uniformly in $T_{\tau,\varepsilon} \geq 2$. Since $\log (1+u) \leq u$, $u\in [0,\infty)$, it therefore follows from \eqref{chiKest}--\eqref{Adef} that
\begin{equation}
\label{capbdfin}
\limsup_{\tau \to \infty} \frac{1}{\tau} \log \P(\chi_{\tau,\varepsilon }^K \geq \delta)
\leq -\frac{\delta }{2\varepsilon} + \frac{\sqrt{\delta _K C}}{\varepsilon}.
\end{equation}
Since
\[
\delta _K = \P\left(\beta _{[0,1]} \nsubseteq B_K\big(\tfrac12(\beta_0+\beta_1)\big) \text{ or }
\left\vert \beta_1-\beta_0\right\vert > K\right),
\]
we have $\lim_{K\to\infty} \delta_K = 0$, and so there exists a $K_0(\delta)\in (0,\infty)$ such that $\sqrt{\delta_K C} \leq \tfrac{1}{4}\delta$ for $K \geq K_{0}(\delta)$, for which the right-hand side of \eqref{capbdfin} is bounded from above by $-\frac{\delta}{4\varepsilon}$. Now let $\varepsilon \downarrow 0$ to obtain \eqref{sigmacontrol}.
\end{proof}

%%%%%%%%% SECTION 4 %%%%%%%%%%%%%%%%%%%%%

\section{Proof of Proposition~\ref{prop:cut}: Trimming of the Wiener sausage near the skeleton points}
\label{sec:cut}

\begin{proof}
The proof follows a similar line of argument as in Section~\ref{sec:badex}.

\medskip\noindent
{\bf 1.}
Fix $K \in (0,\infty)$, $\zeta \in (0,\tfrac12)$ and note that, by the subadditivity of capacity, $|C^K_{\tau,\eps} - C^{K,\zeta}_{\tau,\eps}| \leq \chi^{K,\zeta}_{\tau,\eps}$ (recall \eqref{capKdef}--\eqref{capKzetadef}) with
\begin{equation*}
\chi^{K,\zeta}_{\tau,\eps} = \sum_{i \in J^K_{\tau,\eps}} \cp\big(W_i \setminus W^\zeta_i),
\end{equation*}
where $W_i \setminus W^\zeta_i$ is the $i$-th excursion of length $\eps$ of which the parts of length $\zeta\eps$ at the beginning and at the end have been removed. We will show that for every $\delta>0$, $K>0$ and $\zeta \leq \zeta_0(\delta)$,
\begin{equation}
\label{cutcontrol}
\limsup_{\eps \da 0} \limsup_{\tau\to\infty} \frac{1}{\tau} \log \P(\chi^{K,\zeta}_{\tau,\eps} \geq \delta) = - \infty.
\end{equation}
To that end, estimate
\begin{equation}
\label{chiKetaest}
\begin{aligned}
\P(\chi^{K,\zeta}_{\tau,\eps} \geq \delta)
&\leq \ee^{-\delta(\tau/\eps)}\, \E\left(\ee^{(\tau/\eps)
\sum_{i \in J^K_{\tau,\eps}} \cp(W_i \setminus W^\zeta_i)}\right)\\
&\leq \ee^{-\delta(\tau/\eps)}\, \E\left(\ee^{(\tau/\eps)
\sum_{i=1}^{\tau/\eps} \cp(W_i \setminus W^\zeta_i)}\right)
\leq \ee^{-\delta(\tau/\eps)} (A^{\zeta}_{\tau,\eps})^{\tau/\eps}
\end{aligned}
\end{equation}
with
\begin{equation*}
A^{\zeta}_{\tau,\eps} = \E\left(\ee^{(\tau/\eps)\,\cp(W_{2\zeta\eps,r_\tau})}\right),
\end{equation*}
where we use the Markov inequality, the fact that $(\cp(W_i))_{i=1}^{\tau/\eps}$ are dominated by independent random variables under the law $\P$ (by the coupling in Remark~\ref{rem:coup}), the convention in \eqref{convention}, the observation that the pieces of the Wiener sausage trimmed at the end of an excursion and the beginning of the next excursion are Wiener sausages of length $2\zeta\eps$ and radius $r_\tau$, and the property that the capacity is smaller on $\Lambda_N$ with reflecting boundary than on $\R^d$.

\medskip\noindent
{\bf 2.} By Brownian scaling, we have
\begin{equation*}
\frac{\tau}{\eps}\,\cp\big(W_{2\zeta\eps,r_\tau}\big)
\doteq \frac{1}{T_{\tau,\eps}}\,\cp\big(W_{2\zeta T_{\tau,\eps},1}\big).
\end{equation*}
Hence
\begin{equation*}
A^{\zeta}_{\tau,\eps} = \E\left(\ee^{\frac{1}{T_{\tau,\eps}}\,\cp\big(W_{2\zeta T_{\tau,\eps},1}\big)}\right).
\end{equation*}
It is proved in Appendix \ref{appA} that (recall \eqref{expmomgeq5})
\begin{equation}
\label{capcutgeq5}
\lim_{\zeta \da 0} \sup_{t \geq 1} \E\left(\exp\left[\frac{2\zeta}{t}\,\cp(W_t)\right]\right) = 1.
\end{equation}
Hence, for every $\delta>0$ there exists a $\zeta_0(\delta)>0$ such that $A^{\zeta}_{\tau,\eps} \leq \ee^{\delta/2}$ for all $\zeta \leq \zeta_0(\delta)$, $\eps>0$ and $\tau$ large enough so that $2\zeta T_{\tau,\eps} \geq 1$. It therefore follows from \eqref{chiKetaest} that, for all $\eps>0$ and $\zeta \leq \zeta_0(\delta)$,
\begin{equation*}
\limsup_{\tau\to\infty} \frac{1}{\tau} \log \P(\chi^{K,\zeta}_{\tau,\eps} \geq \delta) \leq - \frac{\delta}{2\eps}.
\end{equation*}
Now let $\eps \da 0$ to obtain \eqref{cutcontrol}.
\end{proof}

%%%%%%%%% SECTION 5 %%%%%%%%%%%%%%%%%%%%%

\section{Proof of Proposition~\ref{prop:conc}: Concentration of the capacity}
\label{sec:conc}

\begin{proof}
The proof again borrows from \cite[Section 2.2]{vdBBdH01} and uses \eqref{expmomgeq5}.

\medskip\noindent
{\bf 1.}
Let $S$ be the set of closed subsets of $\Lambda_{N+1}$, endowed with the Borel sigma-field $\mathfrak{S}$ generated by the pseudo-metric $d(A,B) = \cp(A \Delta B)$, $A,B \in S$. Because $(W_i)_{i=1}^{\tau/\eps}$ are independent conditionally on $\X_{\tau,\eps}$, $\P_{\tau,\eps}$ induces a product measure on $(S,\mathfrak{S})^{\tau/\eps}$, which we denote by the same symbol. Fix $\tau,\eps,K$ and define
\begin{equation*}
C(\sigma) = \cp\left(\cup_{i\in J^K_{\tau,\eps}} \sigma_i\right),
\qquad \sigma = (\sigma_i)_{i=1}^{\tau/\eps}
\in S^{\tau/\eps}.
\end{equation*}

\begin{remark}
{\rm Since $J^K_{\tau,\eps}$ is random and not $\sigma(\X_{\tau,\eps})$-measurable, the union over $i\in J^K_{\tau,\eps}$ is to be understood as follows. The map $C$ is applied to the vector of \emph{starred} sets $W^{*\zeta}_i$ defined as $W^{*\zeta}_i=W^\zeta_i$ if $i\in J^K_{\tau,\eps}$ and $W^{*\zeta}_i=\emptyset$ otherwise. This gives $C(\sigma)=\cp(\cup_{i}\sigma_i)$. Because $\{i\in J^K_{\tau,\eps}\}$ depends only on the $i$-th excursion, the sets $W^{*\zeta}_i$ are independent under $\P_{\tau,\eps}$. In the computations below, sums over $i\in J^K_{\tau,\eps}$ may therefore be replaced by sums over all $i$.}
\end{remark}

The function $C\colon\,S^{\tau/\eps} \to [0,\infty)$ is 1-Lipschitz, in the sense that
\begin{equation}
\label{Lipschitz}
|C(\sigma)-C(\sigma')| \leq \sum_{i=1}^{\tau/\eps} d(\sigma_i,\sigma'_i).
\end{equation}
Indeed, since capacity is subadditive and non-decreasing \cite[Chapter 3, Proposition 1.12]{PS78}, for every $A,B \in \mathfrak{S}$ we have $\cp(A) = \cp((A\cap B) \cup (A \setminus B)) \leq \cp(A \cap B) + \cp(A \setminus B) \leq \cp(B) + \cp(A \Delta B)$, where we use that $A \cap B \subseteq B$ and $A \setminus B \subseteq A \Delta B$. Interchange $A$ and $B$ to get that $|\cp(A)-\cp(B)| \leq \cp(A \Delta B)$. Consequently,
\begin{equation*}
\begin{aligned}
|C(\sigma)-C(\sigma')|
&= \left| \cp\left(\cup_{i \in J^K_{\tau,\eps}} \sigma_i\right)
- \cp\left(\cup_{i \in J^K_{\tau,\eps}} \sigma'_i\right) \right|
\leq \cp\left(\left[\cup_{i \in J^K_{\tau,\eps}} \sigma_i\right]\Delta
\left[\cup_{i \in J^K_{\tau,\eps}} \sigma'_i\right]\right)\\
&\leq \cp\left(\cup_{i \in J^K_{\tau,\eps}} [\sigma_i \Delta \sigma'_i]\right)
\leq \sum_{i \in J^K_{\tau,\eps}} \cp(\sigma_i \Delta \sigma'_i)
= \sum_{i \in J^K_{\tau,\eps}} d(\sigma_i,\sigma'_i),
\end{aligned}
\end{equation*}
which proves \eqref{Lipschitz}.

\medskip\noindent
{\bf 2.}
Fix $\zeta \in (0,\tfrac12)$. Note that (recall \eqref{capKzetadef})
\begin{equation*}
\cC^{K,\zeta}_{\tau,\eps} = C\big((W^{*\zeta}_i)_{i=1}^{\tau/\eps}\big).
\end{equation*}
Let $m^{K,\zeta}_{\tau,\eps}$ denote the median of the distribution of $\cC^{K,\zeta}_{\tau,\eps}$ under the law $\P_{\tau,\eps}$. Define
\begin{equation}
\label{Mdef}
M = \{\sigma \in S^{\tau/\eps}\colon\,C(\sigma) \leq m^{K,\zeta}_{\tau,\eps}\}.
\end{equation}
By the definition of the median, $\P_{\tau,\eps}(M) \geq \tfrac12$, which is all that is needed below. Because $(W_i)_{i=1}^{\tau/\eps}$ are independent conditionally on $\X_{\tau,\eps}$ and $C$ is 1-Lipschitz, a standard concentration of measure inequality \cite[Theorem 2.4.1, Remark 2.1.3]{T95} gives
\begin{equation}
\label{Ebd1}
\E_{\tau,\eps}\Big(\exp\Big[\lambda f\big(M,(W^\zeta_i)_{i=1}^{\tau/\eps}\big)\Big]\Big)
\leq 2 \prod_{i=1}^{\tau/\eps} \E_{\tau,\eps}\Big(\cosh\big[\lambda\,\cp(W^{*\zeta}_i \Delta W^{*\prime\zeta}_i)\big]\Big),
\quad \lambda > 0,
\end{equation}
where $(W^{\prime\zeta}_i)_{i=1}^{\tau/\eps}$ is an independent copy of $(W^\zeta_i)_{i=1}^{\tau/\eps}$,
\begin{equation*}
W^{*\zeta}_i = \left\{\begin{array}{ll}
W^\zeta_i, &i \in J^K_{\tau,\eps},\\[0.1cm]
\emptyset, &i \notin J^K_{\tau,\eps},
\end{array}
\right.
\qquad
W^{*\prime\zeta}_i = \left\{\begin{array}{ll}
W^{\prime\zeta}_i, &i \in J^K_{\tau,\eps},\\[0.1cm]
\emptyset, &i \notin J^K_{\tau,\eps},
\end{array}
\right.
\end{equation*}
and
\begin{equation*}
f(M,\sigma) = \inf_{\sigma^\prime \in M} \sum_{i=1}^{\tau/\eps} \cp(\sigma^*_i \Delta \sigma^{*\prime}_i)
\end{equation*}
with $\sigma^*_i,\sigma^{*\prime}_i$ defined analogously. Via the Markov inequality, \eqref{Ebd1} gives
\begin{equation}
\label{thetatauepsdef}
\begin{aligned}
&\P_{\tau,\eps}\big(f(M,(W^\zeta_i)_{i=1}^{\tau/\eps}) \geq \delta\big)
\leq \Theta^{K,\zeta}_{\tau,\eps}(\delta), \quad \delta>0,\\
&\Theta^{K,\zeta}_{\tau,\eps}(\delta) = 2 \inf_{\lambda>0} \ee^{-\lambda\delta}
\prod_{i=1}^{\tau/\eps} \E_{\tau,\eps}\Big(\cosh\big[\lambda\,\cp(W^{*\zeta}_i \Delta W^{*\prime\zeta}_i)\big]\Big).
\end{aligned}
\end{equation}
A similar bound holds when we replace $M$ in \eqref{Mdef} by
\begin{equation*}
M^* = \{\sigma \in S^{\tau/\eps} \colon\,C(\sigma) \geq m^{K,\zeta}_{\tau,\eps}\}.
\end{equation*}
Hence
\begin{equation}
\label{Eest1}
\P_{\tau,\eps}\big(|\cC^{K,\zeta}_{\tau,\eps}-m^{K,\zeta}_{\tau,\eps}| \geq \delta\big)
\leq \P_{\tau,\eps}\big(f(M,(W^\zeta_i)_{i=1}^{\tau/\eps}) \geq \delta\big)
+ \P_{\tau,\eps}\big(f(M^*,(W^\zeta_i)_{i=1}^{\tau/\eps}) \geq \delta\big)
\leq 2 \Theta^{K,\zeta}_{\tau,\eps}(\delta), \quad \delta>0.
\end{equation}
Since $\cC^{K,\zeta}_{\tau,\eps} \leq c$ with $c=\cp(\Lambda_{N+1})$, we have
\begin{equation}
\label{Eest2}
|\E_{\tau,\eps}(\cC^{K,\zeta}_{\tau,\eps})-m^{K,\zeta}_{\tau,\eps}|
\leq \tfrac13\delta + c\,\P_{\tau,\eps}\big(|\cC^{K,\zeta}_{\tau,\eps}-m^{K,\zeta}_{\tau,\eps}| \geq \tfrac13\delta\big).
\end{equation}
It follows from \eqref{Eest1}--\eqref{Eest2} that
\begin{equation*}
\begin{aligned}
&\P_{\tau,\eps}\big(|\cC^{K,\zeta}_{\tau,\eps}-\E_{\tau,\eps}(\cC^{K,\zeta}_{\tau,\eps})| \geq \delta\big)
\leq \P_{\tau,\eps}\big(|\cC^{K,\zeta}_{\tau,\eps}-m^{K,\zeta}_{\tau,\eps}| \geq \tfrac13\delta\big)
+ 1_{\big\{|\E_{\tau,\eps}(\cC^{K,\zeta}_{\tau,\eps})-m^{K,\zeta}_{\tau,\eps}| \geq \tfrac23\delta\big\}}\\[0.2cm]
&\leq 2\Theta^{K,\zeta}_{\tau,\eps}(\tfrac13\delta)
+ 1_{\big\{\P_{\tau,\eps}\big(|\cC^{K,\zeta}_{\tau,\eps}-m^{K,\zeta}_{\tau,\eps}| \geq \tfrac13\delta\big)
\geq (\tfrac13\delta)/c\big\}}
\leq 2\Theta^{K,\zeta}_{\tau,\eps}(\tfrac13\delta) + 1_{\big\{2\Theta^{K,\zeta}_{\tau,\eps}(\tfrac13\delta)
\geq (\tfrac13\delta)/c\big\}}.
\end{aligned}
\end{equation*}
Averaging over $\X_{\tau,\eps}$, we get
\begin{equation*}
\P\big(|\cC^{K,\zeta}_{\tau,\eps}-\E_{\tau,\eps}(\cC^{K,\zeta}_{\tau,\eps})| \geq \delta\big)
\leq (1+c/(\tfrac13\delta))\,\E\big(2\Theta^{K,\zeta}_{\tau,\eps}(\tfrac13\delta)\big).
\end{equation*}
To get \eqref{conc}, it therefore suffices to show that
\begin{equation*}
\lim_{\eps \da 0} \limsup_{\tau\to\infty}
\frac{1}{\tau} \log \E\big(\Theta^{K,\zeta}_{\tau,\eps}(\delta)\big) = - \infty, \quad \delta>0, K>0.
\end{equation*}
We will prove a stronger statement, namely,
\begin{equation}
\label{thetaclaim}
\lim_{\eps \da 0} \limsup_{\tau\to\infty}
\frac{1}{\tau} \log \Theta^{K,\zeta}_{\tau,\eps}(\delta) = - \infty, \quad \delta>0, K>0,
\end{equation}
\emph{uniformly} in $\X_{\tau,\eps}$.

\medskip\noindent
{\bf 3.}
Note that $\cosh(ab) \leq 1 + a^2\ee^b$, $0< a \leq 1$, $b>0$. Choose $\lambda=a\tau/\eps$ in \eqref{thetatauepsdef} and estimate
\begin{equation}
\label{coshest1}
\begin{aligned}
&\E_{\tau,\eps}\Big(\cosh\big[a(\tau/\eps)\,\cp(W^{*\zeta}_i \Delta W^{*\prime\zeta}_i)\big]\Big)
\leq 1 + a^2\,\E_{\tau,\eps}\Big(\ee^{(\tau/\eps)\,\cp(W^{*\zeta}_i \Delta W^{*\prime\zeta}_i)}\Big)\\
&\leq 1 + a^2\,\E_{\tau,\eps}\Big(\ee^{(\tau/\eps)\,[\cp(W^{*\zeta}_i)+\cp(W^{*\prime\zeta}_i)]}\Big)
= 1 + a^2 \left\{\E_{\tau,\eps}\Big(\ee^{(\tau/\eps)\,\cp(W^{*\zeta}_i)}\Big)\right\}^2\\
&\leq 1 + a^2 \left\{\E_{Z_i\sqrt{\eps},\eps}\Big(\ee^{(\tau/\eps)\,
\cp(W_{\eps,r_\tau})}\Big)\right\}^2,
\end{aligned}
\end{equation}
where $Z_i = (\beta_{i\eps}-\beta_{(i-1)\eps})/\sqrt{\eps}$ (which satisfies $|Z_i| \leq K$ for $i \in J^K_{\tau,\eps}$), $\E_{z\sqrt{\eps},\eps}$ denotes expectation with respect to the Brownian bridge on $\R^d$ of length $\eps$ between $0$ and $z\sqrt{\eps}$, and $W_{\eps,r_\tau}$ is the Wiener sausage of radius $r_\tau$ around it. For the last inequality we use that
$\cp(W_i^{*\zeta}) \leq \cp(W_i)$, so that $\zeta$ drops out, and that the capacity is smaller on $\Lambda_N$ with reflecting boundary than on $\R^d$. (For the reflecting boundary, under $\P_{\tau,\eps}$ the $i$-th excursion is the image under $F$ of a free Brownian path from $x$ conditioned on $F(\beta_\eps)=y$, i.e., a mixture of free bridges from $x$ to the images $Ry$ of $y$ under the reflection group, with weights proportional to $p_\eps(Ry-x)$. Bridges to images with $|Ry-x|>2K\sqrt\eps$ carry a weight that is exponentially small in $K^2$, and need to be controlled separately in \eqref{expmomest3}. This boundary effect occurs in a layer of width $O(K\sqrt{\eps})$ around $\partial\Lambda_N$, which carries a negligible fraction of the excursions by Remark~\ref{rem:boundary}.) By Brownian scaling, we have
\begin{equation*}
\E_{Z_i\sqrt{\eps},\eps}\Big(\ee^{(\tau/\eps)\,\cp(W_{\eps,r_\tau})}\Big)
= \E_{Z_i\sqrt{T_{\tau,\eps}},T_{\tau,\eps}}\Big(\ee^{(1/T_{\tau,\eps})\,
\cp(W_{T_{\tau,\eps},1})}\Big)
\end{equation*}
with $T_{\tau,\eps}$ as in \eqref{Ttauepsdef} and $W_{T_{\tau,\eps},1}$ the Wiener sausage of length $T_{\tau,\eps}$ and radius $1$. Below we will show that for every $K\in (0,\infty)$ there exists a $C_K \in (0,\infty)$ such that
\begin{equation}
\label{expmomest3}
\sup_{T \geq 1} \sup_{|z| \leq K} \E_{z\sqrt{T},T}\Big(\ee^{(1/T)\,\cp(W_{T,1})}\Big)
\leq C_K < \infty.
\end{equation}
Combining \eqref{thetatauepsdef} and \eqref{coshest1}--\eqref{expmomest3}, we obtain
\begin{equation*}
\Theta^{K,\zeta}_{\tau,\eps}(\delta) \leq 2\,\ee^{-\delta\,(a\tau/\eps)} \prod_{i \in \bar J^K_{\tau,\eps}} (1+a^2 C_K^2)
\leq 2\,\ee^{(-a\delta+a^2C_K^2)(\tau/\eps)}.
\end{equation*}
Choose $a=\delta/2C_K^2$, to get
\begin{equation}
\label{ThetaKbd}
\Theta^{K,\zeta}_{\tau,\eps}(\delta) \leq 2\exp\left[-\frac{\delta^2}{4C_K^2}(\tau/\eps)\right].
\end{equation}
For every $K>0$ there exists a $\delta>0$ small enough such that $0 < a =\delta/2C_K^2 \leq 1$ needed in \eqref{coshest1}. Let $\tau\to\infty$ followed by $\eps \da 0$ in \eqref{ThetaKbd} to get \eqref{thetaclaim} for $\delta>0$ small enough. The claim trivially holds for all larger $\delta$ as well.

\medskip\noindent
{\bf 4.}
It remains to prove \eqref{expmomest3}. To do so we remove the bridge restriction, as follows. Let $p_t(x,y) = (4\pi t)^{-d/2}\exp[-|x-y|^2/4t]$ be the time-$t$ heat kernel on $\R^d$, and put $p_t(x)=p_t(0,x)$. Write $\E_{y,t;z,2t}$ to denote expectation with respect to Brownian motion starting at 0 and conditioned to be at $y$ at time $t$ and at $z$ at time $2t$. Then (for ease of notation put $W_t=W_{t,1}$)
\begin{equation}
\label{string}
\begin{aligned}
&\E_{z,2t}\Big(\ee^{(1/2t)\,\cp(W_{2t})}\Big)
= \int_{\R^d} \dd y\,\frac{p_t(y)p_t(z-y)}{p_{2t}(z)}\,
\E_{y,t;z,2t}\Big(\ee^{(1/2t)\,\cp(W_{2t})}\Big)\\
&\leq \frac{1}{p_{2t}(z)} \int_{\R^d} \dd y\,\left\{p_t(y)\,\E_{y,t}\Big(\ee^{(1/2t)\,\cp(W_{t})}\Big)\right\}
\left\{p_t(z-y)\,\E_{z-y,t}\Big(\ee^{(1/2t)\,\cp(W_{t})}\Big)\right\}\\
&\leq \frac{1}{p_{2t}(z)} \int_{\R^d} \dd y\,\left\{p_t(y)\,
\E_{y,t}\Big(\ee^{(1/2t)\,\cp(W_{t})}\Big)\right\}^2
\leq \frac{p_t(0)}{p_{2t}(z)} \int_{\R^d} \dd y\,p_t(y)\,\E_{y,t}\Big(\ee^{(1/t)\,\cp(W_{t})}\Big)\\
&= \frac{p_t(0)}{p_{2t}(z)}\,\E\Big(\ee^{(1/t)\,\cp(W_{t})}\Big).
\end{aligned}
\end{equation}
Here we use the subadditivity property of capacity, Cauchy-Schwarz, Jensen and the bound $p_t(y) \leq p_t(0)$. Replace $z$ by $z\sqrt{T}$ and $t$ by $T/2$ in \eqref{string}, use that $\sup_{|z| \leq K} p_{T/2}(0)/p_T(z\sqrt{T}) = 2^{d/2}\exp(K^2/4)$, and use \eqref{expmomgeq5} for $T\geq2$. For $1\le T<2$, use the same argument with $t=T/2\ge\tfrac12$ and the bound $\E(\ee^{c\,\cC_t/t})\le\E(\ee^{2c\,\cC_1})$ for $t\in[\tfrac12,1]$, which holds by monotonicity of capacity and $\cC_t\le\cC_1$, to get \eqref{expmomest3}.
\end{proof}

%%%%%%%%%%%% SECTION 6 %%%%%%%%%%%%%%%%%%%%%%%%%%

\section{Proof of Proposition~\ref{prop:removeclumps}: Removal of the dense clumps of excursions}
\label{sec:removeclumps}

\begin{proof}
The proof uses a smoothing argument. Throughout the proof $K,\zeta$ are fixed. Recall that $0<\alpha<\frac{4}{d-2}$. At several places we refer forward to the proof of a property that will be given later in Section~\ref{sec:avexcLDP}. This is needed in order to keep the argument self-contained.

\medskip\noindent
{\bf 1.}
By the subadditivity of capacity, $0 \leq \E_{\tau,\eps}(C^{K,\zeta}_{\tau,\eps}) - \E_{\tau,\eps}(C^{K,\zeta,\eta}_{\tau,\eps}) \leq \chi^{K,\zeta,\eta}_{\tau,\eps}$ (recall \eqref{capKdef}--\eqref{capKzetadef} and \eqref{capKzetaetadef}) with
\begin{equation*}
\chi^{K,\zeta,\eta}_{\tau,\eps}
= \E_{\tau,\eps}\bigg(\sum_{i \in J^{K}_{\tau,\eps} \setminus J^{K,\zeta,\eta}_{\tau,\eps}} \cp(W^\zeta_i)\bigg).
\end{equation*}
Since $\Upsilon^{K,\zeta,\eta}_{\tau,\eps,i} > \eta^\alpha$ when $i \in J^{K}_{\tau,\eps} \setminus J^{K,\zeta,\eta}_{\tau,\eps}$ (recall \eqref{chidef}), we have
\begin{equation*}
\chi^{K,\zeta,\eta}_{\tau,\eps} \geq \delta
\quad \Longrightarrow \quad \widetilde\chi^{K,\zeta,\eta}_{\tau,\eps} \geq \delta \eta^\alpha
\end{equation*}
with
\begin{equation*}
\widetilde\chi^{K,\zeta,\eta}_{\tau,\eps} = \E_{\tau,\eps}\bigg(\sum_{i \in J^{K}_{\tau,\eps}} \cp(W^\zeta_i) \Upsilon^{K,\zeta,\eta}_{\tau,\eps,i}\bigg).
\end{equation*}
It therefore suffices to show that, for fixed $K,\zeta$,
\begin{equation*}
\lim_{\eta \downarrow 0} \limsup_{\eps \downarrow 0} \limsup_{\tau\to\infty}
\frac{1}{\tau} \log \P\Big(\widetilde\chi^{K,\zeta,\eta}_{\tau,\eps} \geq \delta\eta^\alpha\Big)
= - \infty \qquad \forall\,\delta>0.
\end{equation*}
Since $\Upsilon^{K,\zeta,\eta}_{\tau,\eps,i}$ does \emph{not} depend on the $i$-th excursion except for its midpoint $\gamma_i$ defined in \eqref{gammaidef}, which is determined by the skeleton $\X_{\tau,\eps}$ (recall the remark made below \eqref{chidef}), we have
\begin{equation*}
\widetilde\chi^{K,\zeta,\eta}_{\tau,\eps} = \sum_{i=1}^{\tau/\eps} \P_{\tau,\eps}\big(i \in J^{K}_{\tau,\eps})\,
\E_{\tau,\eps}\big(\cp(W^\zeta_i) \mid i \in J^{K}_{\tau,\eps}\big)\,
\E_{\tau,\eps}\big(\Upsilon^{K,\zeta,\eta}_{\tau,\eps,i} \mid i \in J^{K}_{\tau,\eps}\big),
\end{equation*}
where $\E_{\tau,\eps}(\Upsilon^{K,\zeta,\eta}_{\tau,\eps,i} \mid i \in J^{K}_{\tau,\eps}) = \E_{\tau,\eps}(\Upsilon^{K,\zeta,\eta}_{\tau,\eps,i}) = \Upsilon^{K,\zeta,\eta}_{\tau,\eps,i}$. Since $\E_{\tau,\eps}(\cp(W^\zeta_i) \mid i \in J^{K}_{\tau,\eps}) = c_d(1-2\zeta)\frac{\eps}{\tau}[1+o_\tau(1)]$, $\tau \to\infty$, \emph{uniformly} in $\X_{\tau,\eps}$ (see Appendix~\ref{appB}), it therefore in turn suffices to show that, for fixed $K,\zeta$,
\begin{equation}
\label{target1}
\lim_{\eta \downarrow 0} \limsup_{\eps \downarrow 0} \limsup_{\tau\to\infty}
\frac{1}{\tau} \log \P\left(\frac{1}{\tau/\eps}\,\sum_{i=1}^{\tau/\eps}
\Upsilon^{K,\zeta,\eta}_{\tau,\eps,i} \geq \delta\eta^\alpha\right)
= - \infty \qquad \forall\,\delta>0.
\end{equation}
To do so we bound $\Upsilon^{K,\zeta,\eta}_{\tau,\eps,i}$ by the sum of two parts (recall \eqref{chidef}):
\begin{equation}
\label{Upsdefs}
\begin{aligned}
\Upsilon^{\mathrm{global},K,L,\zeta,\eta}_{\tau,\eps,i}
&= \sup_{z \in B_{K\sqrt{\eps}}(\gamma_i)}
\E_{\tau,\eps}\Big(\bar\P_z\big(\bar\tau_{W^{\mathrm{glob}}_i} < \bar\tau_{\partial B_\eta(\gamma_i)}\big)\Big),\\
\Upsilon^{\mathrm{local},K,L,\zeta,\eta}_{\tau,\eps,i}
&= \sup_{z \in B_{K\sqrt{\eps}}(\gamma_i)}
\E_{\tau,\eps}\Big(\bar\P_z\big(\bar\tau_{W^{\mathrm{loc}}_i} < \bar\tau_{\partial B_\eta(\gamma_i)}\big)\Big),
\end{aligned}
\end{equation}
and split the excursions according to their midpoints,
\begin{equation*}
W^{\mathrm{glob}}_i = \bigcup_{j\in J^K_{\tau,\eps},\,j\neq i,\,|\gamma_j-\gamma_i|> R\sqrt\eps} W^\zeta_j,
\qquad
W^{\mathrm{loc}}_i = \bigcup_{j\in J^K_{\tau,\eps},\,j\neq i,\,|\gamma_j-\gamma_i|\le R\sqrt\eps} W^\zeta_j,
\end{equation*}
where we pick $L \gg K$ and put $R=L+2K$. Since $W^{K,\zeta,[i]}_{\tau,\eps}=W^{\mathrm{glob}}_i\cup W^{\mathrm{loc}}_i$, we have $\Upsilon^{K,\zeta,\eta}_{\tau,\eps,i}\le\Upsilon^{\mathrm{global},K,L,\zeta,\eta}_{\tau,\eps,i}+\Upsilon^{\mathrm{local},K,L,\zeta,\eta}_{\tau,\eps,i}$. Since $W^\zeta_j\subseteq B_{2K\sqrt\eps}(\gamma_j)$ for $j\in J^K_{\tau,\eps}$ (once $r_\tau\le K\sqrt\eps$\,), the set $W^{\mathrm{glob}}_i$ lies outside $B_{L\sqrt\eps}(\gamma_i)$.

\medskip\noindent
{\bf 2.}
The first part in \eqref{Upsdefs} is handled as follows.

\begin{lemma}
\label{lem:global}
For $K,L,\zeta$ fixed with $L \gg K$,
\begin{equation*}
\lim_{\eta \downarrow 0} \limsup_{\eps \da 0} \limsup_{\tau\to\infty} \frac{1}{\tau} \log \P\left(\frac{1}{\tau/\eps}
\sum_{i=1}^{\tau/\eps} \Upsilon^{\mathrm{global},K,L,\zeta,\eta}_{\tau,\eps,i} \geq \delta \eta^\alpha\right)
= -\infty \qquad \forall\, \delta>0.
\end{equation*}
\end{lemma}

\begin{proof}
The proof proceeds via a sequence of estimates.

\medskip\noindent
{\bf a.}
Throughout, $L\ge6K$ and $K\sqrt\eps\le\eta\le\tfrac14$, and $\tau$ is so large that $r_\tau\le K\sqrt\eps$. Recall $R=L+2K$ and $W^{\mathrm{glob}}_i$ from \eqref{Upsdefs}. By the union bound,
\begin{equation*}
\Upsilon^{\mathrm{global},K,L,\zeta,\eta}_{\tau,\eps,i}
\leq 1 \wedge \sup_{z' \in B_{K\sqrt{\eps}}(\gamma_i)}
\E_{\tau,\eps}\left(\sum_{j=1}^{\tau/\eps} 1_{\{j \neq i\}}\,1_{\{j\in J^K_{\tau,\eps}\}}\,1_{\{|\gamma_j-\gamma_i|>R\sqrt\eps\}}\,\bar\P_{z'}\big(\bar\tau_{W_j^\zeta} < \bar\tau_{\partial B_\eta(\gamma_i)}\big)\right).
\end{equation*}
A path that hits $W^\zeta_j$ before leaving $B_\eta(\gamma_i)$ hits the compact set $W^\zeta_j\cap\bar B_\eta(\gamma_i)$. Hence, by \eqref{Phitrepr} applied to this set and by monotonicity of capacity,
\begin{equation*}
\bar\P_{z'}\big(\bar\tau_{W_j^\zeta} < \bar\tau_{\partial B_\eta(\gamma_i)}\big)
\le \cp(W^\zeta_j)\,\sup_{z\in W^\zeta_j\cap\bar B_\eta(\gamma_i)}G(z',z).
\end{equation*}
(Note that this estimate uses the free Green function and the free capacity. The identity via the last-exit decomposition would involve the Green function and the equilibrium measure relative to $B_\eta(\gamma_i)$.) For $z'\in B_{K\sqrt\eps}(\gamma_i)$, $z\in W^\zeta_j\subseteq B_{2K\sqrt\eps}(\gamma_j)$ and $|\gamma_j-\gamma_i|>R\sqrt\eps$, we have $|z'-z|\ge|\gamma_j-\gamma_i|(1-3K/L)$, and so $G(z',z)\le[1+O(K/L)]\,G(\gamma_i,\gamma_j)$. Moreover, $W^\zeta_j\cap\bar B_\eta(\gamma_i)\neq\emptyset$ forces $|\gamma_j-\gamma_i|\le\eta+2K\sqrt\eps\le2\eta$. Hence
\begin{equation}
\label{Upsilonbd}
\begin{aligned}
&\Upsilon^{\mathrm{global},K,L,\zeta,\eta}_{\tau,\eps,i}\\
&\leq 1 \wedge \Bigg([1+O(K/L)]\sum_{j=1}^{\tau/\eps} 1_{\{j\neq i\}}\,1_{\{|Z_j|\le K\}}\,
1_{\{L\sqrt\eps\le|\gamma_j-\gamma_i|\le2\eta\}}\,G(\gamma_i,\gamma_j)\,
\E_{\tau,\eps}\big(\cp(W^\zeta_j)\,1_{\{j\in J^K_{\tau,\eps}\}}\big)\Bigg),
\end{aligned}
\end{equation}
where $Z_j=(\beta_{j\eps}-\beta_{(j-1)\eps})/\sqrt\eps$, and where we use that the excursions are independent under $\P_{\tau,\eps}$.

\medskip\noindent
{\bf b.}
By \eqref{condexpresult} (and its extension in Appendix~\ref{appB}), $\E_{\tau,\eps}((\tau/\eps)\,\cp(W^\zeta_j)\,1_{\{j\in J^K_{\tau,\eps}\}})\le C$ for $\tau$ large, uniformly in $j$ with $|Z_j|\le K$ and in $\X_{\tau,\eps}$. Write $\bar L^{(1)}_{\tau,\eps}=\frac{1}{\tau/\eps}\sum_{j=1}^{\tau/\eps}\delta_{\gamma_j}$ for the empirical distribution of the midpoints. Since $1\wedge(Ca)\le C(1\wedge a)$ for $C\ge1$, averaging \eqref{Upsilonbd} over $i$ gives
\begin{equation}
\label{Upsilonbd2}
\frac{1}{\tau/\eps}\sum_{i=1}^{\tau/\eps}\Upsilon^{\mathrm{global},K,L,\zeta,\eta}_{\tau,\eps,i}
\le C\int_{\Lambda_N}\bar L^{(1)}_{\tau,\eps}(\dd x)\,\Big[1\wedge\int_{\Lambda_N}\bar L^{(1)}_{\tau,\eps}(\dd x')\,1_{\{L\sqrt\eps\le|x-x'|\le2\eta\}}\,G(x,x')\Big].
\end{equation}

\medskip\noindent
{\bf c.}
We replace the midpoints by the left endpoints $x_j=\beta_{(j-1)\eps}$. For $|Z_j|\le K'$ we have $|\gamma_j-x_j|\le\tfrac12K'\sqrt\eps$. Choose $L\ge4K'$. Then, on the event $\{|x-x'|\ge L\sqrt\eps\}$, shifting both points by at most $\tfrac12K'\sqrt\eps$ changes $G$ by at most a factor $2$ and keeps the distance in $[\tfrac12L\sqrt\eps,4\eta]$. The fraction of indices with $|Z_j|>K'$ exceeds $\theta$ with a probability that is superexponentially small for $K'=K'(\theta)$ large (as in Step f of the proof of Lemma~\ref{lem:local}). It therefore suffices to show that, with $\eta$ replaced by $4\eta$, $L$ by $\tfrac12L$ and $\delta$ by a constant multiple of $\delta$,
\begin{equation*}
\begin{aligned}
&\lim_{\eta \downarrow 0} \limsup_{\eps \downarrow 0} \limsup_{\tau\to\infty}
\frac{1}{\tau} \log \P\big(\chi^{K,L,\zeta,\eta}_{\tau,\eps} \geq \delta\eta^\alpha\big) = - \infty \qquad \forall\,\delta>0\\
&\text{with } \chi^{K,L,\zeta,\eta}_{\tau,\eps}
= \int_{\Lambda_N} L^{(1)}_{\tau,\eps}(\dd x)\,\big[1 \wedge F_{\eps,L^{(1)}_{\tau,\eps}}^{2,L,\eta}(x)\big],
\end{aligned}
\end{equation*}
where $F^{2,L,\eta}_{\eps,\nu}$ is as in \eqref{Fepsnudef} below. The final step (Lemma~\ref{lem1} below) is insensitive to such changes of constants.

\medskip\noindent
{\bf d.}
We can now use the standard LDPs in Propositions \ref{prop:LDPemp}--\ref{prop:LDPempcontr} to get that, for fixed $0 < \eps \ll \eta$,
\begin{equation*}
\limsup_{\tau\to\infty}
\frac{1}{\tau} \log \P\big(\chi^{K,L,\zeta,\eta}_{\tau,\eps} \geq \delta \eta^\alpha\big)
\leq - J^{2,L,\eta}_\eps(\delta),
\end{equation*}
where
\begin{equation*}
J^{2,L,\eta}_\eps(\delta) = \inf_{\nu \in \Phi_\eps^{2,L,\eta}(\delta)} \tfrac{1}{\eps} I^{(1)}_\eps(\nu)
\end{equation*}
with $I^{(1)}_\eps$ the rate function in \eqref{I1I2marg},
\begin{equation*}
\Phi_\eps^{2,L,\eta}(\delta) = \left\{\nu \in \cP(\Lambda_N)\colon\,\int_{\Lambda_N}
\nu(\dd x) \big[1 \wedge F_{\eps,\nu}^{2,L,\eta}(x)\big] \geq \delta\eta^\alpha\right\},
\end{equation*}
and
\begin{equation}
\label{Fepsnudef}
F_{\eps,\nu}^{2,L,\eta}(x) = \int_{\Lambda_N} 1_{\{L\sqrt\eps\le|x-x'|\le\eta\}}\,G(x,x')\,\nu(\dd x'),
\end{equation}
(with the annulus closed). Here, in order to apply the contraction principle, we note that the map
\begin{equation*}
\nu \mapsto \int_{\Lambda_N} \nu(\dd x) \big[1 \wedge F_{\eps,\nu}^{2,L,\eta}(x)\big]
\end{equation*}
is bounded and upper semicontinuous on $\cP(\Lambda_N)$ in the weak topology (the kernel is bounded and upper semicontinuous because the annulus is closed). This fact suffices, because the set $\{\nu\colon\,\int\nu(\dd x)[1\wedge F^{2,L,\eta}_{\eps,\nu}(x)]\ge\delta\eta^\alpha\}$ is then weakly closed.

Next, we let $\eps \downarrow 0$. Below we will use \eqref{Idefsrf}--\eqref{Idefsrfalt} to show that, for fixed $L$,
\begin{equation}
\label{Jlb}
\liminf_{\eps \downarrow 0} J^{2,L,\eta}_\eps(\delta) \geq  J^{2,2\eta}(2^{-1-\alpha}\delta),
\end{equation}
where
\begin{equation*}
J^{2,\eta}(\delta) = \inf_{\phi \in \Phi^{2,\eta}(\delta)} \int_{\Lambda_N} \dd x\,|\nabla\phi|^2(x)
\end{equation*}
with
\begin{equation*}
\Phi^{2,\eta}(\delta) = \left\{\phi \in H^1(\Lambda_N)\colon\, \int_{\Lambda_N} \dd x\,\phi^2(x) = 1,\,\,
\int_{\Lambda_N} \dd x\,\phi^2(x)\,\big[1 \wedge F^{2,\eta}_\phi(x)\big] \geq \delta\eta^\alpha\right\},
\end{equation*}
where
\begin{equation}
\label{Fdef}
F^{2,\eta}_\phi(x) = \int_{\Lambda_N} \dd y\,\phi^2(y)\,G_\eta(x,y)
\end{equation}
with $G_{\eta}(x,y) = (1/\kappa_d\,|x-y|^{(d-2)})\,1_{\{|x-y|<\eta\}}$ the truncated free Green kernel (recall \eqref{green}--\eqref{kappa}).

\medskip\noindent
{\bf e.}
The following lemma will be proved in Section~\ref{ssec:debts}. Since the sets of $\phi \in H^1(\Lambda_N)$ satisfying Neumann, respectively, Dirichlet boundary conditions on $\partial\Lambda_N$ are subspaces of $H^1(\Lambda_N)$, the claim applies to these sets as well.

\begin{lemma}
\label{lem1}
Fix $d \ge 4$ and $0 < \eta \leq 1$. There exists $c_{d,N}<\infty$ such that if $\phi\in H^1(\Lambda_N)$ with $\int_{\Lambda_N} \phi^2 =1$, then
\begin{equation*}
\int_{\Lambda_N} \phi^2\,\big[1\wedge F^{2,\eta}_\phi \big]
\leq \tfrac32\eta^2+c_{d,N}\|\nabla \phi\|_2^{\frac{2d}{d-2}}\eta^{\frac{4}{d-2}}.
\end{equation*}
\end{lemma}

\noindent
Lemma \ref{lem1} completes the proof of Lemma \ref{lem:global} subject to \eqref{Jlb}. Indeed, for every $0 < \alpha < \frac{4}{d-2}$ and $d \geq 4$, both $\delta\eta^\alpha \gg \eta^2$ and $\delta\eta^\alpha \gg \eta^{4/(d-2)}$ for any $\delta>0$ and $\eta$ small enough, and hence $\lim_{\eta \downarrow 0} J^{2,\eta}(\delta) = \infty$ for any $\delta>0$. The same holds for $J^{2,2\eta}(2^{-1-\alpha}\delta)$, after replacing $(\eta,\delta)$ by $(2\eta,2^{-1-\alpha}\delta)$.

\medskip\noindent
{\bf f.}
It remains to prove \eqref{Jlb}. To that end, note that $\eps \mapsto F^{2,L,\eta}_{\eps,\nu}$ is non-increasing, and therefore the sets $\Phi^{2,L,\eta}_{\eps_n}(\delta)$ increase with $n$ along the dyadic sequence $(\eps_n)_{n\in\N}$. Suppose that $\liminf_{n\to\infty} J^{2,L,\eta}_{\eps_n}(\delta) < M < \infty$. Then, along a subsequence in $\N$, there are $\nu_n \in \Phi^{2,L,\eta}_{\eps_n}(\delta)$ with $\frac{1}{\eps_n} I^{(1)}_{\eps_n}(\nu_n) \leq M$ and, by the compactness of $\cP(\Lambda_N)$, we may assume that $\nu_n \to \nu$ weakly along this subsequence. For $n \geq m$, the monotonicity of $\eps\mapsto\frac{1}{\eps}I^{(1)}_\eps$ along the dyadic sequence gives $\frac{1}{\eps_m} I^{(1)}_{\eps_m}(\nu_n) \leq \frac{1}{\eps_n} I^{(1)}_{\eps_n}(\nu_n) \leq M$ and so, by lower semicontinuity, $\frac{1}{\eps_m} I^{(1)}_{\eps_m}(\nu) \leq M$. Letting $m\to\infty$ and using that $\frac{1}{\eps_m} I^{(1)}_{\eps_m} \uparrow \widehat{I}$, we get $\widehat{I}(\nu) \leq M$. Hence, $\nu = \phi^2\,\dd x$ with $\phi$ as in \eqref{Idefsrf}--\eqref{Idefsrfalt} and $\|\nabla\phi\|_2^2 \leq M$. Below we show that
\begin{equation}
\label{phicontained}
\phi \in \Phi^{2,2\eta}(2^{-1-\alpha}\delta).
\end{equation}
Consequently, $J^{2,2\eta}(2^{-1-\alpha}\delta) \leq M$ and, since $M$ is arbitrary, \eqref{Jlb} follows.

\medskip\noindent
{\bf g.}
The proof of \eqref{phicontained} uses a mollification argument. Let $\varrho_\eps$ be the uniform probability density on $B_{\sqrt{\eps}}(0)$. Put $\Psi_\eta(f) = \int_{\R^d} \dd z\, f(z)\,[1 \wedge (G_\eta \ast f)(z)]$ for $f \in L^1(\R^d)$, $f \geq 0$, so that $\Psi_{2\eta}(\phi^2) = \int_{\Lambda_N} \phi^2\,[1 \wedge F^{2,2\eta}_\phi]$. Because the integrand in \eqref{Fepsnudef} vanishes for $|x-x'|<L\sqrt{\eps}$, shifting $x$ and $x'$ by at most $\sqrt{\eps}$ changes $G(x,x')$ by at most a factor $(1+\frac{2}{L-2})^{d-2} \leq 2$ for $L$ large enough, and keeps $|x-x'| < 2\eta$ when $2\sqrt{\eps} \leq \eta$. Integrating over the shift of $x'$ with density $\varrho_\eps$, we get
\begin{equation*}
1 \wedge F^{2,L,\eta}_{\eps,\nu}(x) \leq 2\,\big[1 \wedge (G_{2\eta} \ast \nu \ast \varrho_\eps)(x+u)\big]
\qquad \forall\,u \in B_{\sqrt{\eps}}(0).
\end{equation*}
Averaging over $u$ with density $\varrho_\eps$ and integrating over $\nu(\dd x)$, we obtain
\begin{equation*}
\int_{\Lambda_N} \nu(\dd x)\,\big[1 \wedge F^{2,L,\eta}_{\eps,\nu}(x)\big] \leq 2\,\Psi_{2\eta}(\nu \ast \varrho_\eps).
\end{equation*}
Since $G_{2\eta} \in L^1(\R^d)$, and $1 \wedge \cdot$ is bounded and $1$-Lipschitz, $\Psi_{2\eta}$ is continuous in the $L^1$-norm. (Indeed, $|\Psi_{2\eta}(f)-\Psi_{2\eta}(g)| \leq (1+A\|G_{2\eta}\|_1)\,\|f-g\|_1 + \int_{\{g>A\}} g$ for every $A>0$.) Moreover, $\nu_n \ast \varrho_{\eps_n} \to \phi^2$ in $L^1$ as $n\to\infty$. (Indeed, for dyadic $s \geq \eps_n$ we have $\|\nu_n - \nu_n \ast p_s\|_{\mathrm{tv}} \leq 8\sqrt{sM}$ with $p_s$ the heat kernel at time $s$ (as in Step d of the proof of Lemma~\ref{Le_rotations} below), while $\nu_n \ast \varrho_{\eps_n} \ast p_s \to \phi^2 \ast p_s$ in $L^1$ as $n\to\infty$ (by Scheff\'e's lemma), and $\phi^2 \ast p_s \to \phi^2$ in $L^1$ as $s \downarrow 0$.) Therefore
\begin{equation*}
\delta\eta^\alpha \leq \limsup_{n\to\infty} \int_{\Lambda_N} \nu_n(\dd x)\,\big[1 \wedge F^{2,L,\eta}_{\eps_n,\nu_n}(x)\big]
\leq 2\,\Psi_{2\eta}(\phi^2) = 2 \int_{\Lambda_N} \phi^2\,\big[1 \wedge F^{2,2\eta}_\phi\big],
\end{equation*}
i.e., $\int_{\Lambda_N}\phi^2[1\wedge F^{2,2\eta}_\phi]\ge\tfrac12\delta\eta^\alpha=2^{-1-\alpha}\delta(2\eta)^\alpha$, i.e., $\phi \in \Phi^{2,2\eta}(2^{-1-\alpha}\delta)$.
\end{proof}

\medskip\noindent
{\bf 3.}
The second part in \eqref{Upsdefs} is handled as follows.

\begin{lemma}
\label{lem:local}
For $K,L,\zeta,\eta$ fixed,
\begin{equation*}
\limsup_{\eps \da 0} \limsup_{\tau\to\infty} \frac{1}{\tau} \log \P\left(\frac{1}{\tau/\eps}
\sum_{i=1}^{\tau/\eps} \Upsilon^{\mathrm{local},K,L,\zeta,\eta}_{\tau,\eps,i}
\geq \delta \eta^\alpha\right) = -\infty \qquad \forall\, \delta>0.
\end{equation*}
\end{lemma}

\begin{proof}
Throughout the proof $K,L,\zeta,\eta$ are fixed. Constants below may depend on $d$, $N$, $K$, $L$, $\zeta$ and on the auxiliary parameter $K'$ introduced in Step c below, but not on $\tau,\eps,\eta$. Write
\begin{equation*}
x_i = \beta_{(i-1)\eps}, \qquad y_i = \beta_{i\eps}, \qquad \gamma_i = \tfrac12(x_i+y_i), \qquad
Z_i = (y_i-x_i)/\sqrt{\eps}, \qquad 1 \leq i \leq \tau/\eps,
\end{equation*}
(recall \eqref{gammaidef}), and, for a closed set $A \subseteq \R^d$ and $z \in \R^d$, put
\begin{equation*}
h(z,A) = \bar\P_z\big(\exists\,s \geq 0\colon\,\bar\beta_s \in A\big).
\end{equation*}
We will prove that, for every $\theta>0$,
\begin{equation}
\label{localstrong}
\lim_{\eps \da 0} \limsup_{\tau\to\infty} \frac{1}{\tau} \log \P\left(\frac{1}{\tau/\eps}
\sum_{i=1}^{\tau/\eps} \Upsilon^{\mathrm{local},K,L,\zeta,\eta}_{\tau,\eps,i} \geq \theta\right) = -\infty
\qquad \text{uniformly in } \eta \in (0,1).
\end{equation}
Applying \eqref{localstrong} with $\theta = \delta\eta^\alpha>0$, we get the claim. The proof again proceeds via a sequence of estimates.

\medskip\noindent
{\bf a.} We first show that a single trimmed excursion is hit by $\bar\beta$ with a probability of order $\tau^{-1}$, uniformly in its starting point. As in Step 4.I of the proof of Proposition~\ref{prop:condaverep1} below, for $x,y \in \Lambda_N$, $P^{\eps,\mathrm{br}}_{x,y}$ denotes the law of the Brownian bridge $\mathfrak{b}$ of time length $\eps$ from $x$ to $y$, $\mathfrak{b}^\zeta = (\mathfrak{b}_t)_{t \in [\zeta\eps,(1-\zeta)\eps]}$, and $W^\zeta = U_{r_\tau}(\mathfrak{b}^\zeta)$ is the closed $r_\tau$-neighbourhood of $\mathfrak{b}^\zeta$.

\begin{lemma}
\label{lem:singleexc}
There exists $C_1<\infty$ such that, for all $\eps \in (0,1]$, all $\tau>0$ and all $x,y$ with $|x-y| \leq K\sqrt{\eps}$,
\begin{equation*}
\sup_{z \in \R^d} E^{\eps,\mathrm{br}}_{x,y}\big[h(z,W^\zeta)\big] \leq C_1\,\eps^{-(d-4)/2}\,\tau^{-1}.
\end{equation*}
\end{lemma}

\begin{proof}
Abbreviate $a = \zeta\eps$ and $r = r_\tau$. As in Step 6.II of the proof of Proposition~\ref{prop:condaverep1}, Lemma~\ref{Le_BM_versus_bridge}(b) (whose bound is invariant under Brownian scaling, because it depends on $x,y$ only via $|y-x|/\sqrt{\eps} \leq K$) shows that the law of $\mathfrak{b}^\zeta$ has a density bounded by $C_{K,\zeta}$ with respect to the law of $(\beta_t)_{t \in [a,(1-\zeta)\eps]}$, where $\beta$ is Brownian motion with generator $\Delta$ starting at $x$ (as in Step 6.II and Appendix~\ref{app:clumpBM}, the effect of the boundary of $\Lambda_N$ on the law of the bridge is ignored). Since $A \mapsto h(z,A)$ is non-decreasing, it therefore suffices to show that
\begin{equation}
\label{singleBM}
\sup_{z\in\R^d} \E_x\Big[h\big(z,U_r(\beta[a,\infty))\big)\Big] \leq C\,r^{d-4}\,a^{-(d-4)/2}
\end{equation}
with $C$ depending on $d$ only. Indeed, since $r_\tau^{d-4} = \tau^{-1}$ by \eqref{taudef}, \eqref{singleBM} gives the claim with $C_1 = C_{K,\zeta}\,C\,\zeta^{-(d-4)/2}$.

To prove \eqref{singleBM}, fix $z$ and define the stopping times $\sigma_0 = a$, $\sigma_{k+1} = \inf\{t>\sigma_k\colon\,|\beta_t-\beta_{\sigma_k}| = r\}$, $k \in \N_0$. The increments $\sigma_{k+1}-\sigma_k$ are i.i.d., strictly positive, with mean $r^2/2d$ (the mean exit time from a ball of radius $r$ for Brownian motion with generator $\Delta$, recall \eqref{Greenint}), and so $\sigma_k \uparrow \infty$ a.s. By continuity, $\beta[\sigma_k,\sigma_{k+1}] \subseteq B_r(\beta_{\sigma_k})$, hence $U_r(\beta[a,\infty)) \subseteq \bigcup_{k\in\N_0} B_{2r}(\beta_{\sigma_k})$ and, by the union bound,
\begin{equation*}
h\big(z,U_r(\beta[a,\infty))\big) \leq \sum_{k\in\N_0} g(\beta_{\sigma_k}) \quad \text{ with } \quad
g(w) = h(z,B_{2r}(w)) = \min\left\{1,\Big(\frac{2r}{|z-w|}\Big)^{d-2}\right\}.
\end{equation*}
Put $g_4(w) = \min\{1,(4r/|z-w|)^{d-2}\}$. For $t \in [\sigma_k,\sigma_{k+1}]$ we have $|\beta_t-\beta_{\sigma_k}| \leq r$, so that either $|z-\beta_t| < 2r$, in which case $g_4(\beta_t) = 1 \geq g(\beta_{\sigma_k})$, or $|z-\beta_t| \geq 2r$, in which case $|z-\beta_{\sigma_k}| \geq |z-\beta_t| - r \geq \tfrac12 |z-\beta_t|$ and again $g(\beta_{\sigma_k}) \leq g_4(\beta_t)$. Hence $g(\beta_{\sigma_k})\,(\sigma_{k+1}-\sigma_k) \leq \int_{\sigma_k}^{\sigma_{k+1}} \dd t\,g_4(\beta_t)$. Since $g(\beta_{\sigma_k})$ is $\mathcal{F}_{\sigma_k}$-measurable and $\E_x(\sigma_{k+1}-\sigma_k \mid \mathcal{F}_{\sigma_k}) = r^2/2d$ by the strong Markov property, we get
\begin{equation*}
\E_x\Big(\sum_{k\in\N_0} g(\beta_{\sigma_k})\Big)
= \frac{2d}{r^2} \sum_{k\in\N_0} \E_x\big(g(\beta_{\sigma_k})\,(\sigma_{k+1}-\sigma_k)\big)
\leq \frac{2d}{r^2}\, \E_x\Big(\int_a^\infty \dd t\,g_4(\beta_t)\Big).
\end{equation*}
Let $p_t$ be the heat kernel at time $t$. Because $p_t(x,\cdot)$ is symmetric and decreasing around $x$ and $|z-\cdot|^{-(d-2)}$ is symmetric and decreasing around $z$, the Hardy-Littlewood rearrangement inequality \cite[Theorem 3.4]{LL97} gives
\begin{equation*}
\begin{aligned}
&\int_{\R^d} \dd w\,p_t(x,w)\,|z-w|^{-(d-2)} \leq \int_{\R^d} \dd u\,p_t(0,u)\,|u|^{-(d-2)} = c_d'\,t^{-(d-2)/2}\\
&\text{with } c_d' = \int_{\R^d} \dd v\,p_1(0,v)\,|v|^{-(d-2)} < \infty.
\end{aligned}
\end{equation*}
Therefore, since $d \geq 5$,
\begin{equation*}
\E_x\Big(\int_a^\infty \dd t\,g_4(\beta_t)\Big) \leq (4r)^{d-2}\,c_d' \int_a^\infty \dd t\,t^{-(d-2)/2}
= (4r)^{d-2}\,c_d'\,\frac{2}{d-4}\,a^{-(d-4)/2}.
\end{equation*}
Combining the last three displays, we get \eqref{singleBM} with $C = 2d\,4^{d-2}c_d'\,\frac{2}{d-4}$.
\end{proof}

\medskip\noindent
{\bf b.} Put $R = L+2K$, and let $\tau \geq \tau_0(\eps,K)$ be so large that $r_\tau \leq K\sqrt{\eps}$. Fix $1 \leq i \leq \tau/\eps$ and $z \in B_{K\sqrt{\eps}}(\gamma_i)$. The set $A_i = W^{\mathrm{loc}}_i$ is the union of the closed sets $A_{ij} = W^\zeta_j$, $j \in J^K_{\tau,\eps}$, $j \neq i$, $|\gamma_j-\gamma_i|\le R\sqrt\eps$. Every path that reaches $\partial A_i$ visits one of the $A_{ij}$. Hence, dropping the constraint of hitting $\partial A_i$ before exiting $B_\eta(\gamma_i)$, we get
\begin{equation*}
\bar\P_z\big(\bar\tau_{\partial A_i} < \bar\tau_{\partial B_\eta(\gamma_i)}\big)
\leq 1 \wedge \sum_{j \neq i} 1_{\{j \in J^K_{\tau,\eps}\}}\,1_{\{|\gamma_j-\gamma_i|\le R\sqrt\eps\}}\,h(z,W^\zeta_j).
\end{equation*}
Moreover, $1_{\{j\in J^K_{\tau,\eps}\}} \leq 1_{\{|Z_j| \leq K\}}$, and both $\{|Z_j| \leq K\}$ and $\{|\gamma_j-\gamma_i| \leq R\sqrt{\eps}\}$ are $\sigma(\X_{\tau,\eps})$-measurable. Under the law $\P_{\tau,\eps}$ the $j$-th excursion is a Brownian bridge from $x_j$ to $y_j$ of length $\eps$. Taking the expectation $\E_{\tau,\eps}$, using $\E_{\tau,\eps}(1 \wedge X) \leq 1 \wedge \E_{\tau,\eps}(X)$ and Lemma~\ref{lem:singleexc}, and taking the supremum over $z$, we arrive at
\begin{equation}
\label{Upslocbd}
\Upsilon^{\mathrm{local},K,L,\zeta,\eta}_{\tau,\eps,i}
\leq 1 \wedge \Big(C_1\,\eps^{-(d-4)/2}\,\tau^{-1}\,M_i\Big)
= 1 \wedge \Big(C_1\,\eps^{-(d-2)/2}\,\frac{M_i}{\tau/\eps}\Big)
\end{equation}
with $M_i = |\{j\colon\,|Z_j| \leq K,\,|\gamma_j-\gamma_i| \leq R\sqrt{\eps}\}|$, uniformly in $\eta \in (0,1)$, $i$ and $\X_{\tau,\eps}$. The right-hand side is a deterministic function of the skeleton.

\medskip\noindent
{\bf c.} Let $K' \geq 2$ be an auxiliary parameter, to be chosen below, and put $R' = L+3K+K'$. If $|Z_j| \leq K$ and $|Z_i| \leq K'$, then $|x_j-\gamma_j| \leq \tfrac12K\sqrt{\eps}$ and $|x_i-\gamma_i| \leq \tfrac12 K'\sqrt{\eps}$, so that $|\gamma_j-\gamma_i| \leq R\sqrt{\eps}$ implies $|x_j-x_i| \leq R'\sqrt{\eps}$. Hence, for $i$ with $|Z_i| \leq K'$,
\begin{equation*}
\frac{M_i}{\tau/\eps} \leq L^{(1)}_{\tau,\eps}\big(B_{R'\sqrt{\eps}}(x_i)\big) \leq \big(h_\eps \ast L^{(1)}_{\tau,\eps}\big)(x_i),
\qquad h_\eps(w) = \mathfrak{h}\big(|w|/R'\sqrt{\eps}\,\big),
\end{equation*}
where $\mathfrak{h}\colon\,[0,\infty) \to [0,1]$ is the continuous function that equals $1$ on $[0,1]$, $2-s$ on $[1,2]$ and $0$ on $[2,\infty)$. Bounding the summands in \eqref{Upslocbd} with $|Z_i|>K'$ by $1$, we obtain, for $\tau \geq \tau_0(\eps,K)$,
\begin{equation}
\label{Upslocbd2}
\frac{1}{\tau/\eps} \sum_{i=1}^{\tau/\eps} \Upsilon^{\mathrm{local},K,L,\zeta,\eta}_{\tau,\eps,i}
\leq \frac{1}{\tau/\eps}\,|\big\{1 \leq i \leq \tau/\eps\colon\,|Z_i|>K'\big\}| + \Phi_\eps\big(L^{(1)}_{\tau,\eps}\big),
\end{equation}
where, for $\nu \in \cP(\Lambda_N)$,
\begin{equation*}
\Phi_\eps(\nu) = \int_{\Lambda_N} \nu(\dd x)\,\Big[1 \wedge C_1\,\eps^{-(d-2)/2}\,(h_\eps \ast \nu)(x)\Big]
\quad \text{ with } \quad (h_\eps \ast \nu)(x) = \int_{\Lambda_N} \nu(\dd x')\,h_\eps(x-x').
\end{equation*}
For fixed $\eps$, the map $\nu \mapsto \Phi_\eps(\nu)$ is continuous on $\cP(\Lambda_N)$ in the weak topology. (Indeed, $\{h_\eps(x-\cdot)\colon\,x \in \Lambda_N\}$ is a uniformly bounded and equicontinuous family on the compact set $\Lambda_N$, so that $\nu_n \to \nu$ weakly as $n\to\infty$ implies that $h_\eps \ast \nu_n \to h_\eps \ast \nu$ uniformly on $\Lambda_N$ as $n\to\infty$, by Arzel\`a-Ascoli. Consequently, the integrands converge uniformly to a continuous limit, and so $\Phi_\eps(\nu_n) \to \Phi_\eps(\nu)$ as $n\to\infty$.)

\medskip\noindent
{\bf d.} As in Step g of the proof of Lemma~\ref{lem:global}, let $\varrho_\eps$ be the uniform probability density on $B_{\sqrt{\eps}}(0)$ and put $\Psi_{\eta'}(f) =  \int_{\R^d} \dd z\,f(z)\,[1 \wedge (G_{\eta'} \ast f)(z)]$ for $f \in L^1(\R^d)$, $f \geq 0$, where $G_{\eta'}(w)=G_{\eta'}(0,w)$ is the truncated Green kernel defined below \eqref{Fdef}. We claim that, with $c_1 = \max\{1,\,C_1\kappa_d\,(3R')^{d-2}\}$,
\begin{equation}
\label{PhiPsi}
\Phi_\eps(\nu) \leq c_1\,\Psi_{\eta'}(\nu \ast \varrho_\eps)
\qquad \forall\,\nu \in \cP(\Lambda_N),\,\eta' \in (0,1] \text{ with } 3R'\sqrt{\eps} < \eta'.
\end{equation}
To see why, note that $h_\eps(x-x') \leq 1_{\{|x-x'| \leq 2R'\sqrt{\eps}\}}$, and that for $u,u' \in B_{\sqrt{\eps}}(0)$ the point $w = (x+u)-(x'+u')$ satisfies $|w| \leq 2R'\sqrt{\eps}+2\sqrt{\eps} \leq 3R'\sqrt{\eps} < \eta'$ (because $R' \geq 2$) whenever $|x-x'| \leq 2R'\sqrt{\eps}$. On the latter event, $1 \leq (3R'\sqrt{\eps}\,)^{d-2}|w|^{-(d-2)} = \kappa_d\,(3R')^{d-2}\,\eps^{(d-2)/2}\,G_{\eta'}(w)$. Averaging over $u'$ with density $\varrho_\eps$, we get, for all $x \in \Lambda_N$ and $u \in B_{\sqrt{\eps}}(0)$,
\begin{equation*}
C_1\,\eps^{-(d-2)/2}\,(h_\eps \ast \nu)(x) \leq C_1\kappa_d\,(3R')^{d-2}\,\big(G_{\eta'} \ast \nu \ast \varrho_\eps\big)(x+u).
\end{equation*}
Since $1 \wedge (cb) \leq c\,(1 \wedge b)$ for $c \geq 1$ and $b \geq 0$, it follows that
\begin{equation*}
1 \wedge C_1\eps^{-(d-2)/2}(h_\eps \ast \nu)(x) \leq c_1\,\big[1 \wedge (G_{\eta'} \ast \nu \ast \varrho_\eps)(x+u)\big].
\end{equation*}
Averaging over $u$ with density $\varrho_\eps$, integrating over $\nu(\dd x)$, and using that $\int_{\Lambda_N} \nu(\dd x) \int_{\R^d} \dd u\,\varrho_\eps(u)\,F(x+u) = \int_{\R^d} \dd z\,(\nu \ast \varrho_\eps)(z)\,F(z)$, we obtain \eqref{PhiPsi}.

\medskip\noindent
{\bf e.} By Step c, the set $\{\nu \in \cP(\Lambda_N)\colon\,\Phi_\eps(\nu) \geq \theta\}$ is weakly closed. Hence the LDP upper bound in Proposition~\ref{prop:LDPempcontr} gives
\begin{equation}
\label{locLDP}
\limsup_{\tau\to\infty} \frac{1}{\tau} \log \P\big(\Phi_\eps(L^{(1)}_{\tau,\eps}) \geq \theta\big)
\leq - J^{\mathrm{loc}}_\eps(\theta)
\quad \text{ with } \quad J^{\mathrm{loc}}_\eps(\theta) = \inf\Big\{\tfrac{1}{\eps} I^{(1)}_\eps(\nu)\colon\,
\nu \in \cP(\Lambda_N),\,\Phi_\eps(\nu) \geq \theta\Big\}.
\end{equation}
We show that, for every $\theta>0$,
\begin{equation}
\label{Jlocinfty}
\lim_{\eps \da 0} J^{\mathrm{loc}}_\eps(\theta) = \infty,
\end{equation}
where, as always, $\eps \da 0$ along the dyadic sequence $\eps_n = 2^{-n}$. Suppose, to the contrary, that $\liminf_{n\to\infty} J^{\mathrm{loc}}_{\eps_n}(\theta) < M < \infty$. Then, exactly as in Step f of the proof of Lemma~\ref{lem:global}, along a subsequence there are $\nu_n \in \cP(\Lambda_N)$ with $\Phi_{\eps_n}(\nu_n) \geq \theta$ and $\frac{1}{\eps_n} I^{(1)}_{\eps_n}(\nu_n) \leq M$ that converge weakly to some $\nu$ with $\widehat{I}(\nu) \leq M$. Thus, $\nu = \phi^2\,\dd x$ with $\phi \in H^1(\Lambda_N)$ satisfying the boundary condition in \eqref{Idefsrf}, respectively, \eqref{Idefsrfalt}, $\int_{\Lambda_N} \phi^2 = 1$ and $\|\nabla\phi\|_2^2 \leq M$. Moreover, as shown in Step g of the proof of Lemma~\ref{lem:global}, $\nu_n \ast \varrho_{\eps_n} \to \phi^2$ in $L^1(\R^d)$ as $n\to\infty$ along this subsequence. Fix $\eta' \in (0,1]$. For $n$ large enough, $3R'\sqrt{\eps_n} < \eta'$, and so \eqref{PhiPsi} gives
\begin{equation*}
\theta \leq \Phi_{\eps_n}(\nu_n) \leq c_1\,\Psi_{\eta'}(\nu_n \ast \varrho_{\eps_n}).
\end{equation*}
The functional $\Psi_{\eta'}$ is continuous in $L^1$-norm at $\phi^2$. Indeed, for $f \geq 0$ and $A>0$, using $|1\wedge a - 1\wedge b| \leq 1 \wedge |a-b|$, we have
\begin{equation*}
|\Psi_{\eta'}(f)-\Psi_{\eta'}(\phi^2)|
\leq \|f-\phi^2\|_1 + \int_{\R^d} \phi^2\,\big[1 \wedge (G_{\eta'} \ast |f-\phi^2|)\big]
\leq \big(1+A\|G_{\eta'}\|_1\big)\,\|f-\phi^2\|_1 + \int_{\{\phi^2>A\}} \phi^2,
\end{equation*}
and the last term tends to zero as $A\to\infty$. Letting $n\to\infty$, we therefore get, with the help of Lemma~\ref{lem1} (recall that $\Psi_{\eta'}(\phi^2) = \int_{\Lambda_N} \phi^2\,[1 \wedge F^{2,\eta'}_\phi]$),
\begin{equation*}
\theta \leq c_1\,\Psi_{\eta'}(\phi^2) \leq c_1\Big[\tfrac32\eta'^2 + c_{d,N}\,M^{\frac{d}{d-2}}\,\eta'^{\frac{4}{d-2}}\Big].
\end{equation*}
Because $c_1$ and $M$ do not depend on $\eta'$, letting $\eta' \da 0$ we get $\theta \leq 0$, which is a contradiction. This proves \eqref{Jlocinfty}.

\medskip\noindent
{\bf f.} Fix $\theta>0$. The first term in the right-hand side of \eqref{Upslocbd2} is handled as in step (b) of Section~\ref{ssec:proofLDP}. Let $p_{K'} = \P_0(|\beta_1| > K')$. By the Markov property, $\P(|Z_i|>K' \mid \mathcal{F}_{(i-1)\eps}) \leq p_{K'}$ (for the reflecting boundary this uses that the folding map onto $\Lambda_N$ is $1$-Lipschitz and fixes the starting point, while for the killing boundary the increments before killing are those of free Brownian motion). Iterating the conditioning, we get
\begin{equation*}
\P\bigg(\frac{1}{\tau/\eps}\,|\{i\colon\,|Z_i|>K'\}| \geq \tfrac12\theta\bigg)
\leq \ee^{-\theta\tau/2\eps}\,\big[1+(\ee-1)\,p_{K'}\big]^{\tau/\eps}
\leq \exp\Big[-\frac{\tau}{\eps}\big(\tfrac12\theta-(\ee-1)p_{K'}\big)\Big]
\leq \ee^{-\theta\tau/4\eps},
\end{equation*}
provided $K' = K'(\theta)$ is chosen so large that $(\ee-1)p_{K'} \leq \frac14\theta$. With this choice of $K'$ (which fixes $R'$, $c_1$ and $\Phi_\eps$), \eqref{Upslocbd2}, \eqref{locLDP} and the last display give, for every $\eta \in (0,1)$,
\begin{equation*}
\limsup_{\tau\to\infty} \frac{1}{\tau} \log \P\left(\frac{1}{\tau/\eps}
\sum_{i=1}^{\tau/\eps} \Upsilon^{\mathrm{local},K,L,\zeta,\eta}_{\tau,\eps,i} \geq \theta\right)
\leq \max\Big\{-\frac{\theta}{4\eps},\,-J^{\mathrm{loc}}_\eps(\tfrac12\theta)\Big\}.
\end{equation*}
By \eqref{Jlocinfty}, the right-hand side tends to $-\infty$ as $\eps \da 0$, uniformly in $\eta$. This proves \eqref{localstrong}, and hence the lemma.
\end{proof}

Lemmas~\ref{lem:local}--\ref{lem:global} imply \eqref{target1}, and hence complete the proof of Proposition~\ref{prop:removeclumps}.
\end{proof}

%%%%%%%%%%%% SECTION 7 %%%%%%%%%%%%%%%%%%%%%%%%%%

\section{Proof of Proposition~\ref{prop:skeletonLDP}: LDP along the skeleton}
\label{sec:avexcLDP}

Note that $\E_{\tau,\eps}(\cC^{K,\zeta,\eta}_{\tau,\eps})$ is a functional of the empirical measure $L^{(2),K,\zeta,\eta}_{\tau,\eps}$ defined in \eqref{Lemptrunc}. In this section we prove Proposition~\ref{prop:skeletonLDP}, i.e., we show that, in the limit as $\tau\to\infty$, $\eps \downarrow 0$ (in this order) and $\eta,\zeta \downarrow 0$ (in any order), for $K\geq K_0(\delta)$, $\E_{\tau,\eps}(\cC^{K,\zeta,\eta}_{\tau,\eps})$ can be \emph{approximated} by a functional of $L^{(2),K,\zeta,\eta}_{\tau,\eps}$ that involves the solution of the Schr\"odinger equation in \eqref{PAM}. The approximation, which is long, technical and delicate, is based on two key steps:
\begin{itemize}
\item[(1)]
In Section~\ref{locesc}, called \emph{local escape probability}, Proposition~\ref{prop:condaverep1} approximates $\E_{\tau,\eps}(\cC^{K,\zeta,\eta}_{\tau,\eps})$ by the probability that $\bar\beta$ escapes from $W^{K,\zeta,\eta}_{\tau,\eps}$ when it starts from a distribution that is obtained by letting it start from the equilibrium distribution on $W^{K,\zeta,\eta}_{\tau,\eps}$ conditioned to avoid $W^{K,\zeta,\eta}_{\tau,\eps}$ at positive times and recording its position when it exits a slightly inflated version of $W^{K,\zeta,\eta}_{\tau,\eps}$ denoted by $\widehat{W}^{K,\zeta,\eta}_{\tau,\eps}$. Once it has reached the boundary of $\widehat{W}^{K,\zeta,\eta}_{\tau,\eps}$, it has managed to escape locally from $W^{K,\zeta,\eta}_{\tau,\eps}$.
\item[(2)]
In Section~\ref{globesc}, called \emph{global escape probability}, Proposition~\ref{prop:condaverep2} links the probability that $\bar\beta$ escapes from $W^{K,\zeta,\eta}_{\tau,\eps}$ when it starts from the boundary of $\widehat{W}^{K,\zeta,\eta}_{\tau,\eps}$ to the solution of \eqref{PAM} for a potential that is a functional of $L^{(1),K,\zeta,\eta}_{\tau,\eps}$. Here, we coarse-grain the auxiliary Brownian motion $\bar\beta$ by recording it each time it exits a ball of radius $\eta$ around its last location, and we show that in the limit as $\eta \da 0$ (after the limits $\tau\to\infty$ and $\eps \downarrow 0$ have been taken) the global escape probability is approximated by an integral that equals the Feynman-Kac representation of the solution to the Schr\"odinger equation.
\end{itemize}
We will see that Propositions~\ref{prop:condaverep1} and \ref{prop:condaverep2} combine to yield Proposition~\ref{prop:skeletonLDP}.

All estimates derived below either are \emph{uniform} in the skeleton $\X_{\tau,\eps}$ or are valid outside a set of skeletons whose $\P$-probability decays \emph{faster than exponential} in $\tau$ as $\tau\to\infty$ when $\eps\da 0$.

Recall that the Brownian motion $\beta$ lives on $\Lambda_N$, but that the auxiliary Brownian motion $\bar\beta$ introduced in \eqref{Phitrepr}--\eqref{caphitrel} to characterise capacity \emph{still lives on} $\R^d$. In all statements below, limits are to be taken in the order of appearance.

%%%

\subsection{Local escape probability}
\label{locesc}

The average capacity $\E_{\tau,\eps}(\cC^{K,\zeta,\eta}_{\tau,\eps})$ is the total mass of the equilibrium measure, i.e., the escape probability of $\bar\beta$ from $W_{\tau,\eps}^{K,\zeta,\eta}$ when it starts on $\partial W_{\tau,\eps}^{K,\zeta,\eta}$ integrated against the (unnormalised) equilibrium measure (recall \eqref{Ctdef} and \eqref{capKzetaetadef}). In this section we analyse the probability that $\bar\beta$ escapes \emph{locally} from $W_{\tau,\eps}^{K,\zeta,\eta}$, namely, a distance $\widehat{r}_\tau$ away from $W_{\tau,\eps}^{K,\zeta,\eta}$ (which itself has radius $r_\tau$) for some $\widehat{r}_\tau$ satisfying $\lim_{\tau\to\infty} \widehat{r}_\tau = 0$ and $\lim_{\tau\to\infty} \widehat{r}_\tau/r_\tau = \infty$. In what follows we pick (recall \eqref{taudef})
\begin{equation*}
r_\tau = \tau^{-1/(d-4)},\qquad \widehat{r}_\tau = r_{\tau} \tau^\delta \text{ for some }
0 < \delta < 1/(d-4) \text{ small enough}.
\end{equation*}
For $1 \leq i \leq \tau/\varepsilon$, define
\begin{itemize}
\item[$\bullet$]
$\Pi_i^{\zeta,\delta}$ is the distribution of $\bar\beta$, starting from the equilibrium measure on $\partial W_i^\zeta$ and conditioned to avoid $\partial W_i^\zeta$ at positive times, when it hits $\partial \widehat{W}_i^\zeta$, the inflated sausage of radius $\widehat{r}_\tau$ around the $i$-th excursion.
\end{itemize}
(See \eqref{Piidef} below for a precise definition.)

The proposition below is stated for $W_{\tau,\eps}^{K,\zeta}$ rather than $W_{\tau,\eps}^{K,\zeta,\eta}$. However, it carries over to $W_{\tau,\eps}^{K,\zeta,\eta}$ because the property of being $(K,\zeta,\eta)$-good is $\sigma(\X_{\tau,\eps})$-measurable. Hence the proof goes through verbatim with $J^K_{\tau,\eps}$ replaced by $J^{K,\zeta,\eta}_{\tau,\eps}$, and with $L^{(2),K,\zeta}_{\tau,\eps}$ replaced by $L^{(2),K,\zeta,\eta}_{\tau,\eps}$. We denote the resulting functional by $\Xi^{K,\zeta,\eta}(L^{(2),K,\zeta,\eta}_{\tau,\eps})$.

\begin{proposition}
\label{prop:condaverep1}
For every $\eps>0$, $K>0$, $\zeta \in (0,\tfrac14]$ and small enough $\delta>0$,
\begin{equation}
\label{decomposition}
\lim_{\tau \to \infty} \sup_{\X_{\tau,\eps}} \Big| \E_{\tau,\eps}\big(\cp(W_{\tau,\eps}^{K,\zeta})\big)
-  \Xi^{K,\zeta}(L_{\tau,\eps}^{(2),K,\zeta})\Big| = 0
\end{equation}
with
\begin{equation*}
\Xi^{K,\zeta}(L_{\tau,\eps}^{(2),K,\zeta})
= \frac{(1-2\zeta)\,c_d}{\tau/\eps} \sum_{i=1}^{\tau/\eps} \P_{\tau,\eps}(i\in J^K_{\tau,\eps})\,(\bar\P_{\Pi_i^{\zeta,\delta}} \otimes
\P_{\tau,\eps})\left(\bar{\beta}_{[0,\infty)} \cap W_{\tau,\eps}^{K,\zeta} = \emptyset \,\big|\, i\in J^K_{\tau,\eps}\right),
\end{equation*}
where $c_d$ is the constant in \eqref{capSLLNgeq5} and $\Pi^{\zeta,\delta}_i$ is defined conditionally on $\{i\in J^K_{\tau,\eps}\}$. Since $J^K_{\tau,\eps}$ is not $\sigma(\X_{\tau,\eps})$-measurable, sums $\sum_{i\in J^K_{\tau,\eps}}$ of conditional quantities in the proof below are to be read in this way.
\end{proposition}

\begin{proof}
The proof comes in 6 Steps, and uses a \emph{decomposition argument} by splitting according to which $\partial W^\zeta_i$, $1 \leq i \leq \tau/\eps$, is hit first by the auxiliary Brownian motion.

\medskip\noindent
{\bf 1.}
We begin with some notation. Let $A \neq \emptyset$ be a compact non-polar subset of $\R^{d}$, $d\geq 3$, satisfying
\begin{equation}
\label{Aconds}
A = \mathrm{cl}(\mathrm{int}(A)), \qquad \partial A = A \backslash \mathrm{int}(A).
\end{equation}
Without loss of generality we assume that the complement of $A$ has precisely one component. Let $\pi _A$ be the \emph{normalised equilibrium measure} on $\partial A$, i.e., the equilibrium measure $\nu_A$ normalised by the capacity. There are several ways to construct a Brownian motion $\widetilde{\beta}$ with starting distribution $\pi_A$ conditioned to avoid $A$ at positive times. The simplest way is via time reversal. Take any $x \notin A$ and let $\bar\P_x$ be the law of a Brownian motion $(\bar\beta_t) _{t\geq 0}$ starting at $x$. Let $\bar\tau_A$ be the first hitting time into $A$. Since $A$ has a non-void interior, $\bar\P_x(\bar\tau_A<\infty) > 0$, and so conditioning $\bar\P_x$ on $\{\bar\tau_A < \infty\}$ is elementary. Put
\begin{equation*}
\pi_{A,x}(B) = \bar\P_x(\bar\beta_{\bar\tau_A} \in B \mid \bar\tau_A<\infty), \qquad B \subset \partial A.
\end{equation*}

\begin{remark}
{\rm In what follows, $\beta$ always is the Brownian motion with reflecting boundary conditions on $\Lambda _N$ for which we investigate the capacity of the sausage, $\bar\beta$ always is an auxiliary Brownian motion on $\R^d$ that is independent of $\beta$, while $\widetilde\beta$ is used only for a Brownian motion conditioned to avoid a set, typically a random set depending on $\beta$. The law of $\widetilde\beta$ is obtained by time reversal of a Brownian motion $\bar\beta$ as explained below. Recall that our Brownian motions have generator $\Delta$ instead of $\tfrac12\Delta$.}
\end{remark}

\medskip\noindent
{\bf 2.} We continue with an easy lemma. Write $B_R$ for the centered closed ball of radius $R$, and put
\begin{equation*}
\sigma_R = \text{ normalised equilibrium measure on $\partial B_R$},
\end{equation*}
which is uniform.

\begin{lemma}
\label{lem:capfacts}
(a) For every $A$ satisfying \eqref{Aconds},
\begin{equation*}
\cp(A) = \lim_{|x| \to \infty} \kappa_d |x|^{d-2} \bar\P_x(\bar\tau_A<\infty)
\end{equation*}
with $\kappa_d =\cp(B_1)$.\\
(b) For every $A$ satisfying \eqref{Aconds},
\begin{equation*}
\lim_{|x| \to \infty} \| \pi_{A,x} - \pi_{A} \|_{\mathrm{tv}} = 0.
\end{equation*}
(c) If $A \subset B_R$, then
\begin{equation*}
\cp(A) = \kappa_d R^{d-2} \bar\P_{\sigma_R}(\bar\tau_A<\infty),
\end{equation*}
where $\bar\P_{\sigma_R} = \int_{\partial B_R} \sigma_R(\dd x)\, \bar\P_x$.\\
(d) If $A\subset B_R$, then, for any measurable set $D\subset A$,
\begin{equation*}
\pi_A(D) = \bar\P_{\sigma_R}\big(\bar\beta_{\bar\tau_A} \in D \mid \bar\tau_A<\infty\big).
\end{equation*}
\end{lemma}

\begin{proof}
(a) Recall \eqref{caphitrel}.\\
(b) The claim follows from \cite[last formula on p.\ 59]{PS78}.\\
(c) If $x \notin B_R$, then, by the strong Markov property,
\begin{equation*}
\begin{aligned}
\bar\P_x(\bar\tau_A<\infty)
&= \bar\E_x\left(\bar\P_{\bar\beta_{\bar\tau_{B_R}}}(\bar\tau_A<\infty),\,\bar\tau_{B_R}<\infty\right)\\
&= \bar\E_x\left(\bar\P_{\bar\beta_{\bar\tau_{B_R}}}(\bar\tau_A<\infty) ~\Big|~ \bar\tau_{B_R}<\infty\right)
\bar\P_x(\bar\tau_{B_R}<\infty).
\end{aligned}
\end{equation*}
By (b), because $\sigma_R$ is uniform, the law of $\bar\beta_{\bar\tau_{B_R}}$ conditioned on $\{\bar\tau_{B_R}<\infty\}$ converges to $\sigma_R$ as $|x| \to \infty$ (in total variation norm). Applying (a) to $A = B_R$, we get the claim.\\
(d) This claim follows in the same way.
\end{proof}

\medskip\noindent
{\bf 3.}
The following lemma provides a proper definition of Brownian motion starting from $\partial A$ conditioned never to visit $A$ for positive times. Consider the time reversal of $\bar{\beta}$,
\begin{equation*}
\widetilde\beta_t = \bar{\beta}_{\bar{\tau}_A-t}, \qquad 0\leq t \leq \bar\tau_A,
\end{equation*}
under the law $\bar\P_x(\cdot \mid \bar{\tau}_A<\infty)$.

\begin{lemma}
\label{lem_time_reversal}
For every $A$ satisfying \eqref{Aconds}, the weak limit $\widetilde\P$ of the law of $\widetilde\beta$ under $\bar\P_x(\cdot \mid \bar{\tau}_A<\infty)$ as $|x| \to \infty$ exists, and is the law of a Feller process on $A^c \cup \partial A$ with starting distribution $\pi_A$ on $\partial A$. The transition kernel on $A^c$ is given by
\begin{equation*}
\widetilde\P_x(\widetilde{\beta}_t \in B) = \bar\P_{x}(\bar{\beta}_t \in B \mid \bar\tau_A = \infty), \qquad x \notin A,
\end{equation*}
for a Brownian motion $(\bar{\beta}_t)_{t \geq 0}$ with generator $\Delta$.
\end{lemma}

\begin{proof}
The claim holds via time reversal from the last exit time (equivalently, from the first hitting time of $A$ for the process started at infinity), together with the triviality of the tail sigma field of Brownian motion. The general theory of time reversal of Markov processes at last exit times yields the description of $\widetilde\P$ as the $h$-transform of $\bar\P$ with $h(x)=\bar\P_x(\bar\tau_A=\infty)$.
\end{proof}

\medskip\noindent
{\bf 4.}
For later use we need two observations.

\medskip\noindent
{\bf I.}
We have a Brownian motion $(\beta_t)_{t \in [0,\tau]}$ in $\Lambda_N$ with reflecting boundary conditions and its $\eps$-skeleton $\X_{\tau,\eps} = \left\{\beta _{i\eps}\right\}_{i \in J_{\tau,\eps}}$ (recall \eqref{skeleton}) with $J_{\tau,\eps} = \{1,\ldots,\tau/\eps\}$. For notational convenience, we assume that $\tau/\eps \in \N$. As before, $\P_{\tau,\eps} = \P(\cdot \mid \X_{\tau,\eps})$. Under this law, the path measure splits into $\tau/\eps$ independent bridges $\mathfrak{b}_i(s) = (\beta_{(i-1)\eps +s})_{s \in [0,\eps]}$, $i \in J_{\tau,\eps}$. Given $\zeta \in (0,\tfrac14]$, let
\begin{equation*}
\mathfrak{b}_i^\zeta = \left\{\beta _{(i-1)\eps+s}\right\}_{s \in [\zeta\eps,(1-\zeta)\eps]}.
\end{equation*}
Both $\mathfrak{b}_i$ and $\mathfrak{b}_i^\zeta$ are random paths, but sometimes we consider them as random subsets of $\Lambda _N$
without changing notation. We write $P_{x,y}^{\eps,\mathrm{br}}$ for the law of a bridge of time length $\eps$, starting at $x$ and ending at $y$. When cutting the time by $\zeta\eps$ at the beginning and at the end of the time interval of length $\eps$ we write $P_{x,y}^{\eps,\zeta,\mathrm{br}}$. We also use the $K$-truncation introduced in \eqref{JtauepsKdef}, and write (recall \eqref{capKzetadef} and \eqref{chidef})
\begin{eqnarray*}
W_i
&=& U_{r_\tau}(\mathfrak{b}_i),\qquad W_i^{\zeta} = U_{r_\tau}(\mathfrak{b}_i^{\zeta}), \\[0.2cm]
W_{\tau,\eps}^{K,\zeta} &=& \bigcup_{i\in J_{\tau,\eps}^K} W_i^{\zeta}, \qquad W_{\tau,\eps}^{K,\zeta,[i]}
= \bigcup_{j \in J_{\tau,\eps}^K \colon\,j \neq i} W_j^{\zeta},\qquad \mathcal{C}_{\tau,\eps}^{K,\zeta} =\cp(W_{\tau,\eps}^{K,\zeta}),
\end{eqnarray*}
where $U_r(A)$ is the $r$-neighbourhood of $A$. The normalised equilibrium distribution on $W_i$ is denoted by $\pi_i$, and on $W_i^{\zeta}$ by $\pi_i^{\zeta}$.

\medskip\noindent
{\bf II.}
To obtain a \emph{deterministic} approximation of $\E_{\tau,\eps}(\cp(W_{\tau,\eps}^{K,\zeta}))$ that is \emph{uniform} in the skeleton $\X_{\tau,\eps}$, we take a radius $\widehat{r}_{\tau} = r_{\tau} \tau^{\delta}$ for some $\delta>0$ small to be specified later. Put
\begin{equation*}
\widehat{W}_i^{\zeta} = U_{\widehat{r}_{\tau}}(\mathfrak{b}_i^{\zeta}) \supset W_i^{\zeta}.
\end{equation*}
Consider the Brownian motion $\widetilde{\beta}$ starting from the normalised equilibrium measure $\pi _i^{\zeta}$ on $\partial W_i^{\zeta }$, conditioned to avoid $W_i^{\zeta }$ at positive times, as defined in Lemma \ref{lem_time_reversal}. Let $\widehat{\tau}$ be the first hitting time of $\partial \widehat{W}_i^{\zeta}$, and $\widehat{\pi}_i^{\zeta }$ be the distribution of $\widetilde{\beta}_{\widehat{\tau}}$. Remark that $\widehat{\pi}_i^{\zeta}$ is \emph{not} the equilibrium measure on $\widehat{W}_{i}^{\zeta }$. It is a random probability measure, and its conditional expectation given $\X_{\tau,\eps }$ is denoted by
\begin{equation}
\label{Piidef}
\Pi _i^{\zeta,\delta} = \E_{\tau,\eps}(\widehat{\pi}_i^{\zeta}).
\end{equation}
This quantity depends on the endpoints of $\mathfrak{b}_i$ only (and on $\zeta $). If $x,y \in \Lambda _N$ are these endpoints, then we write $\Pi_{x,y}^{\zeta,\delta}$.

\medskip\noindent
{\bf 5.}
We decompose the capacity according to \emph{ordered} excursions. Abbreviate
\begin{equation*}
W^{[i]} = \cup_{j\in J^K_{\tau,\eps},\,j\neq i} W^\zeta_j, \qquad
W^{[<i]} = \cup_{j\in J^K_{\tau,\eps},\,j<i} W^\zeta_j, \qquad
W = \cup_{j\in J^K_{\tau,\eps}} W^\zeta_j.
\end{equation*}
Choose $R$ so large that $B_R$ contains the $1$-neighbourhood of $\Lambda_N$. Then $\sigma_R$ is supported outside $W$, so $\bar\tau_W>0$ $\bar\P_{\sigma_R}$-a.s. On the event $\{\bar\tau_W<\infty\}$, the point $\bar\beta_{\bar\tau_W}$ lies in at least one $W^\zeta_i$, $i\in J^K_{\tau,\eps}$. Let $i^*$ be the \emph{smallest} such index. Then
\begin{equation*}
\{i^*=i\}= \widetilde{E}_i = \Big\{\bar\tau_i<\infty,\ \bar\beta_{[0,\bar\tau_i)}\cap W^{[i]} =\emptyset,\
\bar\beta_{\bar\tau_i}\notin W^{[<i]}\Big\}, \qquad i \in J^K_{\tau,\eps},
\end{equation*}
and the events $\widetilde{E}_i$ are pairwise disjoint with union $\{\bar\tau_W<\infty\}$. (This holds for every realisation, without any exceptional set.) Hence
\begin{equation}
\label{Capacity_split_exact}
\cp(W) = \sum_{i\in J^K_{\tau,\eps}} \cp(W^\zeta_i)\,\widetilde{q}_i,
\qquad
\widetilde{q}_i = \bar\P_{\sigma_R}\Big(\bar\beta_{[0,\bar\tau_i)}\cap W^{[i]} = \emptyset,\
\bar\beta_{\bar\tau_i} \notin W^{[<i]}~\Big|~\bar\tau_i<\infty\Big).
\end{equation}
Let $q_i = \bar\P_{\sigma_R}(\bar\beta_{[0,\bar\tau_i]} \cap W^{[i]} = \emptyset\mid\bar\tau_i<\infty)$. The event defining $q_i$ is contained in the event defining $\widetilde{q}_i$, and the difference is contained in $\{\bar\beta_{\bar\tau_i} \in W^{[i]}\}$. Therefore
\begin{equation}
\label{q_compare}
0 \leq \widetilde{q}_i-q_i \leq \bar\P_{\sigma_R}\big(\bar\beta_{\bar\tau_i} \in W^{[i]}\mid\bar\tau_i<\infty\big).
\end{equation}
Under the law $\P_{\tau,\eps}$, the set $W^{[i]}$ is independent of the $i$-th excursion and of $\bar\beta$, while $\bar\beta_{\bar\tau_i}$ and $\cp(W^\zeta_i)$ depend only on these. Taking expectations in \eqref{q_compare}, we get
\begin{equation*}
\E_{\tau,\eps}\big[\tfrac{\tau}{\eps}\cp(W^\zeta_i)\,(\widetilde q_i-q_i)\big]
\leq \E_{\tau,\eps}\big[\tfrac{\tau}{\eps}\cp(W^\zeta_i)\big]\,\sup_{z\in\R^d}\P_{\tau,\eps}\big(z\in W^{[i]}\big),
\end{equation*}
where $\{z\in W^{[i]}\} = \cup_{j\in J^K_{\tau,\eps},\,j\neq i}\{\bar B_{r_\tau}(z) \cap \mathfrak{b}^\zeta_j\neq\emptyset\}$. By \eqref{limcapextest} below, the first factor is bounded uniformly in $i \in J^K_{\tau,\eps}$ and $\X_{\tau,\eps}$. By the computation leading to \eqref{step_2b} below, the second factor tends to $0$ as $\tau\to\infty$ uniformly in $i$ and $\X_{\tau,\eps}$. Consequently,
\begin{equation*}
\lim_{\tau\to\infty} \sup_{\X_{\tau,\eps}} \E_{\tau,\eps}\bigg[\frac{1}{\tau/\eps}
\sum_{i \in J^K_{\tau,\eps}} \frac{\tau}{\eps}\cp(W^\zeta_i)\,\big|\widetilde q_i-q_i\big|\bigg] = 0,
\end{equation*}
so in Steps 6.I--III below we may replace the exact identity in \eqref{Capacity_split_exact} by
\begin{equation}
\label{Capacity_split}
\cp(W) = \sum_{i\in J^K_{\tau,\eps}} \cp(W^\zeta_i)\,q_i + \text{ negligible error}.
\end{equation}
The symmetric form in the right-hand side is convenient in Step 6. Note that $\bar\P_{\sigma_R}(\bar\tau_i<\infty) = \cp(W^\zeta_i)/(\kappa_dR^{d-2})$ by Lemma~\ref{lem:capfacts}(c), so that $\E_{\tau,\eps}[\cp(W^\zeta_i)\,q_i] = \E_{\tau,\eps}[\cp(W^\zeta_i)]\,(\bar\P_{\sigma_R}\otimes\P_{\tau,\eps})(\bar\beta_{[0,\bar\tau_i]} \cap W^{[i]} = \emptyset\mid\bar\tau_i<\infty)$ exactly. This is the form in which \eqref{Capacity_split} is used in \eqref{step_1}.

\medskip\noindent
{\bf 6.}
We are now ready to give the proof of Proposition \ref{prop:condaverep1}. The proof comes in 3 further steps, labelled I--III. Our starting point is \eqref{Capacity_split}.

\medskip\noindent
{\bf I.}
By the scaling properties of the capacity and the concentration estimates in Appendix \ref{appB}, we have
\begin{equation}
\label{limcapextest}
\lim_{\tau \to \infty} \E_{\tau,\eps} \left[\Big| \frac{\tau}{\eps}\,\cp(W_i^{\zeta})-(1-2\zeta) c_d \Big| \right] = 0
\end{equation}
for any $\eps >0$, \emph{uniformly} in $i \in J_{\tau,\eps}^K$ and in $\X_{\tau,\eps}$. By \eqref{Capacity_split}, it therefore suffices to prove that, for any $\eps>0$ and any $K>0$,
\begin{equation}
\label{step_1}
\begin{aligned}
\lim_{\tau \to \infty} \sup_{\X_{\tau ,\eps }} \frac{1}{\tau/\eps} \sum_{i \in J_{\tau,\eps}^K}
\bigg | (\bar\P_{\sigma_R} \otimes \P_{\tau,\eps})\left(\bar{\beta}_{[0,\bar{\tau}_i]}
\cap W_{\tau,\eps}^{K,\zeta,[i]} = \emptyset ~\Big|~ \bar{\tau}_i<\infty \right)\\
- (\bar\P_{\Pi _i^{\zeta}} \otimes \P_{\tau,\eps})\left(\bar{\beta}_{[0,\infty )}
\cap W_{\tau,\eps}^{K,\zeta} = \emptyset \right)
\bigg | =0.
\end{aligned}
\end{equation}
We prove the latter in II and III below. In II, we show that, inside the inflated $i$-th sausage $\widehat{W}_i^{\zeta}$, with high probability there is no intersection of $\bar{\beta}_{[0,\bar{\tau}_i]}$, conditioned on $\{\bar{\tau}_i<\infty\} $, with the other excursions. In III, we prove that outside $\widehat{W}_i^{\zeta}$ we can drop the condition $\{\bar{\tau}_i<\infty\}$.

\medskip\noindent
{\bf II.}
We prove that
\begin{equation}
\label{step_2_o}
\lim_{\tau \to \infty} \sup_{\X_{\tau ,\eps}} \,\,(\bar\P_{\sigma_R} \otimes
\P_{\tau,\eps})\left(\bar{\beta}_{[\widehat{\theta}_{i},\bar{\tau}_{i}]}
\cap W_{\tau,\eps}^{K,\zeta,[i]} = \emptyset ~\Big|~ \bar{\tau}_i<\infty \right) =1
\end{equation}
uniformly in $i \in J_{\tau,\eps}^K$ and $\X_{\tau,\eps}$, where $\widehat{\theta}_i$ is the last exit time of $\bar{\beta}$ from $\partial \widehat{W}_i^{\zeta}$ before $\bar{\tau}_i$. In Proposition \ref{Prop_small_intersection} it is proved that, for any $\delta^{\ast}>0$,
\begin{equation*}
\lim_{\tau \to \infty} (\bar\P_{\sigma_{R}} \otimes \P_{\tau,\eps})\left(\bar{\beta}_{[\widehat{\theta}_i,\bar{\tau}_i]}
\subset B_{r_{\tau} \tau^{\delta^{\ast}}}\left(\bar{\beta}_{\bar{\tau}_i}\right) ~\Big|~ \bar{\tau}_{i}<\infty\right) = 1
\end{equation*}
\emph{uniformly} in $\X_{\tau,\eps}$, provided $\widehat{r}_{\tau} = r_{\tau}\tau^{\delta}$ with $0<\delta<\delta^{\ast}$ small enough. (\emph{Note}: The $\delta,\delta^{\ast}$ in Appendix~\ref{app:clumpBM} are slightly different from the ones used here. In fact, the crucial time parameter $T$ in Appendix~\ref{app:clumpBM} equals $\eps \tau^{2/(d-4)}$. Therefore, $\delta^{\mathrm{Appendix}} = \delta(d-4)/2$. Since $\eps$ is fixed it plays no role in the argument and, since we care for small enough $\delta$ only, the difference is irrelevant.) Therefore \eqref{step_2_o} follows from
\begin{equation*}
\lim_{\tau \to \infty} \sup_{\X_{\tau,\eps}}\,\, (\bar\P_{\sigma_R} \otimes \P_{\tau,\eps})\left(B_{r_{\tau}
\tau^{\delta^{\ast}}}(\bar{\beta}_{\bar{\tau}_i}) \cap W_{\tau,\eps}^{K,\zeta,[i]}
= \emptyset ~\Big|~ \bar{\tau}_i<\infty \right) =1.
\end{equation*}
Note that $B_{r_{\tau}\tau^{\delta^{\ast }}}(\bar{\beta}_{\bar{\tau}_i})$ depends on the $i$-th excursion and on $\bar{\beta}$, whereas $W_{\tau,\eps}^{K,\zeta,[i]}$ depends on the excursions different from the $i$-th excursion. Therefore \eqref{step_2_o} follows from the stronger statement
\begin{equation}
\label{step_2b}
\lim_{\tau \to \infty} \sup_{z \in \Lambda _{N}} \sup_{\X_{\tau ,\eps}}\,\,
\P_{\tau,\eps}\left(B_{r_{\tau} \tau^{\delta^{\ast}}}(z) \cap W_{\tau,\eps }^{K,\zeta,[i]} \neq \emptyset \right) = 0.
\end{equation}
The probabilities in \eqref{step_2b} depend only on $\mathfrak{b}_j^{\zeta}$, $j \neq i$. Fix $j$ and the endpoints $x,y$ of the $j$-th excursion. As we sum over $j \in J_{\tau,\eps}^K$ only, we have $|x-y| \leq K\sqrt{\eps}$. We can therefore estimate
\begin{equation*}
\P_{x,y}\left(B_{r_{\tau} \tau^{\delta^{\ast}}}(z) \cap W_j^{\zeta} \neq \emptyset \right)
\leq \P_{x,y}\left(B_{2r_{\tau} \tau^{\delta^{\ast }}}(z) \cap \mathfrak{b}_j^{\zeta} \neq \emptyset \right).
\end{equation*}
The law of $\mathfrak{b}_{j}^{\zeta }$ is bounded by a factor $C_{K,\zeta}$ times the law of a Brownian motion $(\beta_s)_{s \in [\zeta\eps,\eps-\zeta\eps]}$ with $\beta_0 = x$, which follows from Lemma \ref{Le_BM_versus_bridge}(b) and a rescaling. For the Brownian motion, $\beta_{\zeta\eps}$ has covariance matrix $2\zeta\eps I_d$ with $I_d$ the identity matrix. Therefore we get, with $\varphi(\cdot\,;\sigma^2 I_d)$ denoting the density of the centered Gaussian with covariance matrix $2\sigma^2 I_d$,
\begin{equation*}
\begin{aligned}
\P_{x,y}\left(B_{2r_{\tau} \tau^{\delta^{\ast }}}(z) \cap\mathfrak{b}_{j}^{\zeta} \neq \emptyset\right)
&\leq C_{K,\zeta}\, \P_{x}\left(B_{2r_{\tau} \tau^{\delta^{\ast}}}(z) \cap \beta _{[\zeta\eps,(1-\zeta)\eps]}
\neq \emptyset \right) \\
&\leq C_{K,\zeta}\, \P_{x}\left(B_{2r_{\tau} \tau^{\delta^{\ast}}}(z) \cap \beta_{\lbrack \zeta \eps,\infty)}
\neq \emptyset \right) \\
&= C_{K,\zeta} \int_{\Lambda_N} \dd x^{\prime}\, \varphi(x^{\prime }-x;\zeta\eps I_{d})\,
\P_{x^{\prime}}\left(B_{2r_{\tau} \tau^{\delta^{\ast}}}(z) \cap \beta_{\lbrack 0,\infty)} \neq \emptyset \right).
\end{aligned}
\end{equation*}
Since
\begin{equation*}
\P_{x^{\prime}}\left(B_{2r_{\tau} \tau^{\delta^{\ast}}}(z) \cap \beta_{\lbrack 0,\infty)} \neq \emptyset \right)
= \min \left[1,\left(\frac{2r_{\tau} \tau^{\delta^{\ast}}}{| x^{\prime}-z|}\right)^{d-2}\right],
\end{equation*}
we get
\begin{equation*}
\P_{x,y}\left(B_{2r_{\tau} \tau^{\delta^{\ast}}}(z) \cap \mathfrak{b}_{j}^{\zeta} \neq \emptyset \right)
\leq C_{K,\zeta } \tau^{-\frac{d-2}{d-4}+(d-2)\delta^{\ast }} \int_{\Lambda_N} \dd x^{\prime}\,
\varphi(x^{\prime}-x;\zeta\eps I_d)\, |x^{\prime}-z|^{-(d-2)}.
\end{equation*}
Because
\begin{equation*}
\int_{\Lambda_N} \dd x^{\prime}\, \varphi(x^{\prime}-x;\zeta\eps I_d)\,
|x^{\prime }-z|^{-(d-2)} \leq C_{\zeta\eps}^{\prime} \quad \text{uniformly in $x,z$},
\end{equation*}
we get
\begin{equation*}
\P_{x,y}\left(B_{2r_{\tau} \tau^{\delta^{\ast}}}(z) \cap \mathfrak{b}_{j}^{\zeta} \neq \emptyset \right)
\leq C_{K,\zeta}\, C_{\zeta\eps}^{\prime}\, \tau^{-\frac{d-2}{d-4}+(d-2)\delta^{\ast }}.
\end{equation*}
Choosing $\delta^{\ast }$ such that $(d-4)(d-2) \delta^{\ast }<2$, we see that the exponent of $\tau$ is smaller than $-1$. Since there are at most $\tau/\eps$ excursions $j$, the union bound gives \eqref{step_2b}, which implies \eqref{step_2_o}.

\medskip\noindent
{\bf III.}
We take the time reversal $\widetilde{\beta}$ of $\bar{\beta}$, as explained in Lemma \ref{lem_time_reversal}. Then $\widehat{\theta}_i$ corresponds to the first hitting time $\widehat{\tau}_i$ of $\partial \widehat{W}_i^{\zeta}$ by $\widetilde{\beta}$, the latter starting from equilibrium measure $\pi _i^{\zeta}$. This gives
\begin{equation*}
(\bar\P_{\sigma_R} \otimes \P_{\tau ,\eps})\left(\bar{\beta}_{[0,\bar{\tau}_i]}
\cap W_{\tau,\eps}^{K,\zeta,[i]} = \emptyset ~\Big|~ \bar{\tau}_i<\infty \right)
= (\widetilde\P_{\pi _i^{\zeta}} \otimes \P_{\tau,\eps})\left(\widetilde{\beta}_{[0,\infty)}
\cap W_{\tau,\eps}^{K,\zeta,[i]} = \emptyset \right),
\end{equation*}
and \eqref{step_2_o} means that for the claimed relation in \eqref{step_1} we can replace the right-hand side by
\begin{equation*}
(\widetilde\P_{\pi_i^{\zeta}}\otimes \P_{\tau,\eps})\left(\widetilde{\beta}_{[\widehat{\tau}_i,\infty)}
\cap W_{\tau,\eps}^{K,\zeta,[i]} =\emptyset \right).
\end{equation*}
We write $\P_{\tau,\eps} = \P_{\tau,\eps}^{[i]} \otimes \P_{\tau,\eps}^i$, where $\P_{\tau,\eps}^{i}$ refers to the $i$-th excursion, and $\P_{\tau,\eps}^{[i]}$ to the excursions different from the $i$-th excursion. This gives
\begin{equation}
\label{step_3b}
\begin{aligned}
&(\widetilde\P_{\pi_i^{\zeta}} \otimes \P_{\tau ,\eps})\left(\widetilde{\beta}_{[\widehat{\tau}_i,\infty)}
\cap W_{\tau,\eps}^{K,\zeta,[i]} =\emptyset \right)\\
&= \E_{\tau,\eps}^{[i]}\left((\P_{\tau,\eps }^{i} \otimes \bar\P_{\widehat{\pi}_i^{\zeta}})\left(\bar{\beta}_{[0,\infty)}
\cap W_{\tau,\eps }^{K,\zeta,[i]} = \emptyset \mid \bar{\beta}_{[0,\infty)} \cap W_i^{\zeta} = \emptyset \right) \right).
\end{aligned}
\end{equation}
In Proposition \ref{Prop_escape_from_inflated} we show that
\begin{equation*}
\lim_{\tau \to \infty} \E_{\tau,\eps}^{i} \left[\sup_{x\in\partial\widehat{W}_{i}^{\zeta }}
\bar\P_x\left(\bar{\beta}_{[0,\infty)} \cap W_{i}^{\zeta} \neq \emptyset \right) \right] = 0
\end{equation*}
\emph{uniformly} in $i \in J_{\tau,\eps}^K$ and $\X_{\tau,\eps}$ (recall that $\beta_{[(i-1)\eps,i\eps]} \subset B_{K\sqrt{\eps}}(\gamma_i)$ for $i \in J_{\tau,\eps}^K$). We can therefore drop the conditioning in the right-hand side of \eqref{step_3b}, and $\P_{\tau,\eps }^{i}$ is taken into account after replacing $\bar\P_{\widehat{\pi}_{i}^{\zeta }}$ by $\bar\P_{\Pi_{i}^{\zeta}}$. Hence we get
\begin{equation*}
\begin{aligned}
&\lim_{\tau \to \infty} \frac{\eps}{\tau} \sum_{i \in J_{\tau,\eps}^K} \bigg\vert
(\bar\P_{\sigma_R} \otimes \P_{\tau,\eps})\left(\bar{\beta}_{[0,\bar{\tau}_{i}]}
\cap W_{\tau,\eps}^{K,\zeta,[i]} = \emptyset ~\Big|~ \bar{\tau}_i<\infty \right) \\
&\qquad\qquad\qquad\qquad - (\bar\P_{\Pi_{i}^{\zeta}} \otimes \P_{\tau,\eps}^{[i]})\left(\bar{\beta}_{[0,\infty)}
\cap W_{\tau,\eps }^{K,\zeta,[i]} = \emptyset \right) \bigg \vert = 0
\end{aligned}
\end{equation*}
\emph{uniformly} in $i \in J_{\tau,\eps}^K$ and $\X_{\tau,\eps }$. As the Brownian motion $\bar{\beta}$ starting from $\Pi_{i}^{\zeta}$ does not hit $W_{i}^{\zeta}$ with a probability tending to $1$ as $\tau \to \infty$, we can restore the $i$-th excursion and leave out the marking $[i]$ in the second line. This settles \eqref{step_1} and thereby completes the proof of Proposition \ref{prop:condaverep1}.
\end{proof}

%%%

\subsection{Global escape probability}
\label{globesc}

We next analyse the probability that $\bar\beta$ escapes \emph{globally} from $W_{\tau,\eps}^{K,\zeta,\eta}$ when it starts away from $W_{\tau,\eps}^{K,\zeta,\eta}$, i.e., from the boundary of the inflation of $W_{\tau,\eps}^{K,\zeta,\eta}$. Recall that $L^{(1),K,\zeta,\eta}_{\tau,\eps}$ is the left-marginal of $L^{(2),K,\zeta,\eta}_{\tau,\eps}$. Also recall the approximation by $\Xi^{K,\zeta,\eta}(L_{\tau,\eps}^{(2),K,\zeta,\eta})$ given in \eqref{decomposition} in Proposition~\ref{prop:condaverep1} and the remark preceding it.

\begin{proposition}
\label{prop:condaverep2}
For every $\delta>0$ and $K \geq K_0(\delta)$,
\begin{equation}
\label{approxcaptrunalt}
\lim_{\eta,\zeta \da 0}\,\limsup_{\eps \da 0}\, \limsup_{\tau\to\infty}
\frac{1}{\tau} \log
\P\Big(|\Xi^{K,\zeta,\eta}(L_{\tau,\eps}^{(2),K,\zeta,\eta}) - \Xi_\eta(L_{\tau,\eps}^{(1),K,\zeta,\eta})| \geq \delta\Big) = -\infty,
\end{equation}
where
\begin{equation}
\label{Xirepr}
\Xi_\eta(L_{\tau,\eps}^{(1),K,\zeta,\eta})
= c_d \int_{\Lambda_N } L_{\tau,\eps}^{(1),K,\zeta,\eta}(\dd z)
\,u_{\phi_\eta[L_{\tau,\eps}^{(1),K,\zeta,\eta}]}(z)
\end{equation}
with $u_{\phi_\eta[L_{\tau,\eps}^{(1),K,\zeta,\eta}]}$ as in Proposition~\ref{prop:skeletonLDP}, i.e., the unique solution of \eqref{PAM} with the potential in \eqref{potchoice}.
\end{proposition}

\begin{proof}
We begin by providing the \emph{heuristics}, ignoring the parameters $K,\zeta,\eta$. \emph{Informally}, conditional on the event
\begin{equation*}
L^{(1)}_{\tau,\eps}(\dd x) \approx \phi^2(x)\,\dd x,
\end{equation*}
the Brownian motion spends time $\tau\phi^2(x)\,\dd x$ inside the volume element $\dd x$, while the capacity of the Wiener sausage in that volume element scales like (recall \eqref{capscalT})
\begin{equation*}
\begin{aligned}
\cp(W_\tau \cap \dd x) &= \cp\big(\big[\cup_{s \in [0,\tau]} B_{r_\tau}(\beta_s)\big] \cap \dd x\big)
\doteq \cp\big(\cup_{s \in [0,\tau\phi^2(x)\,\dd x]} B_{r_\tau}(\beta_s)\big)\\
&\doteq r_\tau^{d-2}\,\cp\big(\cup_{s \in [0, [\tau\phi^2(x)\,\dd x]\,r_\tau^{-2}]} B_1(\beta_s)\big)\\
&\approx r_\tau^{d-2} c_d\,[\tau\phi^2(x)\,\dd x]\,r_\tau^{-2} = c_d\,\phi^2(x)\,\dd x,
\qquad \tau \to \infty,\,\,\P\text{-a.s.},
\end{aligned}
\end{equation*}
where the last line uses the strong law of large numbers in \eqref{capSLLNgeq5}, and the fact that $r_\tau^{d-4}=\tau^{-1}$ by \eqref{taudef}. We will see that the probability for $\bar\beta$ to hit $W_\tau \cap \dd x$ in the time interval $\dd s$ when it is inside $\dd x$ scales like
\begin{equation*}
\cp(W_\tau \cap \dd x)\,\dd s, \qquad \tau\to\infty,\,\,\P\text{-a.s.}
\end{equation*}
Consequently, $c_d\,\phi^2(x)$ is the rate per unit of time at which $\bar\beta$ hits $W_\tau$ when it is inside $\dd x$. Hence, conditional on the event $L^{(1)}_{\tau,\eps}(\dd x) \approx \phi^2(x)\,\dd x$, we have $\bar\E_{\tau,\eps}(\bar\P_z(\bar\tau_{W_{\tau,\eps}}=\infty)) \approx u_\phi(z)$, with
\begin{equation}
\label{Srep}
u_\phi(z) = \bar\E_z\left(\exp\left[-c_d \int_0^\infty \dd s\,\phi^2(\bar\beta_s)\right]\right),
\end{equation}
which is the solution of the Schr\"odinger equation in \eqref{PAM} (recall \eqref{FKform}). This heuristically explains \eqref{approxcaptrunalt}, because for $\eta \downarrow 0$ the expression in \eqref{Xirepr} approximates the exponent in \eqref{Srep}.

The \emph{formal} proof of \eqref{approxcaptrunalt} is long and comes in 13 Steps:
\begin{itemize}
\item
In Steps 1--2 we build a skeleton for $\bar\beta$ on scale $\eta$, and introduce the Green kernel and the Poisson kernel on the ball of radius $\eta$.
\item
In Steps 3--4 we approximate the escape probability of $\bar\beta$ from the Wiener sausage in this ball in terms of an integral over this ball  involving $L^{(2),K,\zeta,\eta}_{\tau,\eps}$, the Green kernel and the Poisson kernel.
\item
In Steps 5--8 we approximate the escape probability of $\bar\beta$ from the full Wiener sausage by piecing together the successive escape probabilities in the skeleton for $\bar\beta$ on scale $\eta$ in terms of an integral over $\Lambda_N$ involving $L^{(1),K,\zeta,\eta}_{\tau,\eps}$, the Green kernel and the Poisson kernel.
\item
In Steps 9--11 we approximate the latter integral by averaging out over the Green kernel and the Poisson kernel, which leads to a simpler integral involving only $L^{(1),K,\zeta,\eta}_{\tau,\eps}$.
\item
In Steps 12--13 we collect the various approximations and prove the claim.
\end{itemize}

\medskip\noindent
{\bf 1.}
We begin by building a \emph{skeleton} for $\bar\beta$. Fix $\eta \in (0,1)$, and consider the successive times at which $\bar\beta$ exits a ball of radius $\eta$:
\begin{equation*}
\sigma^\eta_0=0, \qquad \sigma^\eta_{k+1} = \inf\big\{s>\sigma^\eta_k\colon\,\bar\beta_s
\notin B_\eta\big(\bar\beta_{\sigma^\eta_k}\big)\big\}, \quad k \in \N_0.
\end{equation*}
For $\bar\beta_0 = z \notin W_{\tau,\eps}^{K,\zeta,\eta}$,
\begin{equation}
\label{esc1}
\begin{aligned}
&\bar\P_z(\bar\tau_{W_{\tau,\eps}^{K,\zeta,\eta}} = \infty) = \bar\P_z(\bar\beta \cap W_{\tau,\eps}^{K,\zeta,\eta} = \emptyset)
= \bar\P_z\left(\,\bigcap_{k\in\N_0} \Big\{\bar\beta_s \notin W_{\tau,\eps}^{K,\zeta,\eta}
\,\,\forall\, s \in [\sigma^\eta_k,\sigma^\eta_{k+1})\Big\} \right)\\
&= \bar{\E}_z\left(\,\prod_{k\in\N_0} \Big[1-p^{K,\zeta,\eta}_{\tau,\eps}\big(\bar\beta_{\sigma^\eta_k},
\bar\beta_{\sigma^\eta_{k+1}}\big)\Big]\right),
\end{aligned}
\end{equation}
where for the last equality we use that, conditional on $(\bar\beta_{\sigma^\eta_k})_{k\in\N_0}$ and $(\sigma^\eta_k)_{k \in \N_0}$,
the escape probabilities from $W_{\tau,\eps}^{K,\zeta,\eta}$ in the successive balls are independent. We estimate these escape probabilities separately. To that end, we abbreviate
\begin{equation}
\label{esc2}
p^{K,\zeta,\eta}_{\tau,\eps}(x,y) = \bar\P_x\Big(\bar\beta_s \cap W_{\tau,\eps}^{K,\zeta,\eta}
\neq \emptyset \text{ for some } s \in [0,\sigma^\eta) ~\Big|~ \bar\beta_{\sigma^\eta} = y\Big),
\qquad x \in \R^d,\,y \in \partial B_\eta(x),
\end{equation}
with $\sigma^\eta = \inf\{s \geq 0\colon\,\bar\beta_s \notin B_\eta(x)\}$, and we compute the expectation
\begin{equation}
\label{pintave}
\E_{\tau,\eps}\big(p^{K,\zeta,\eta}_{\tau,\eps}(x,y)\big).
\end{equation}
We will see later why this expectation plays a dominant role in the analysis of \eqref{esc1}.

\medskip\noindent
{\bf 2.}
The Green kernel of Brownian motion on $B_\eta(x)$ killed upon exiting $B_\eta(x)$ is (see \cite[Chapter 2]{E98})
\begin{equation}
\label{Greenkilled}
G^{B_\eta(x)}(u,v) = \frac{1}{\kappa_d}\,\left[\frac{1}{|v-u|^{d-2}} - \left(\frac{1}{\eta}\,
\frac{|v^*-x|}{|v^*-u|}\right)^{d-2} \right], \qquad u,v \in B_\eta(x),
\end{equation}
and represents the \emph{local time density} at $v$ for Brownian motion on $B_\eta(x)$ starting from $u$ and killed upon exiting $B_\eta(x)$.
Here, $v^*$ is the \emph{inversion} of $v$ with respect to $B_\eta(x)$ given by
\begin{equation*}
v^*-x = \left(\frac{\eta}{|v-x|}\right)^2\,(v-x)
\end{equation*}
($v^*$ is in the exterior of $B_\eta(x)$ when $v$ is in the interior of $B_\eta(x)$). The Poisson kernel on $B_\eta(x)$ is (see \cite[Section 2.2.4]{E98})
\begin{equation}
\label{Poissondef}
\Pi^{B_\eta(x)}(v,y) = \frac{\eta^2-|v-x|^2}{\eta\,d\omega_d\,|v-y|^d}, \qquad v \in B_\eta(x),
\quad x \in \R^d,\,y \in \partial B_\eta(x),
\end{equation}
with $\omega_d$ as in \eqref{omega}, and represents the \emph{exit density} at $y$ w.r.t.\ the surface measure on $\partial B_\eta(x)$ for Brownian motion on $B_\eta(x)$ starting from $v$ and killed upon exiting $B_\eta(x)$. Note that the Green kernel in \eqref{Greenkilled} starting from the center of $B_\eta(x)$ takes the simpler form
\begin{equation}
\label{Greendef}
G^{B_\eta(x)}(x,z) = \frac{1}{\kappa_d} \left[\frac{1}{|z-x|^{d-2}} - \frac{1}{\eta^{d-2}}\right],
\qquad z \in B_\eta(x),\,x\in\R^d.
\end{equation}
We will see that both kernels come into play in the analysis of \eqref{pintave}.

\medskip\noindent
{\bf 3.}
We proceed by analysing \eqref{pintave}. We need only look at those $i \in J^{K,\zeta,\eta}_{\tau,\eps}$ for which $W_i^\zeta \cap B_\eta(x) \neq \emptyset$, otherwise the auxiliary Brownian motion cannot hit the Wiener sausage before exiting $B_\eta(x)$. We split the excursions according to the position of their midpoint $\gamma_i$ (recall \eqref{gammaidef}) relative to the region
\begin{equation*}
\mathcal{R}^{L}_\eps(x) = B_{L\sqrt{\eps}}(x) \cup \big\{z\in\R^d\colon\,\big||z-x|-\eta\big|<L\sqrt{\eps}\big\},
\end{equation*}
which contains the singularity of $G^{B_\eta(x)}(x,\cdot)$ at $x$, the boundary of $B_\eta(x)$, and hence also $B_{L\sqrt\eps}(y)$ for every $y \in \partial B_\eta(x)$, where $\Pi^{B_\eta(x)}(\cdot,y)$ is singular. Note that $\mathcal{R}^L_\eps(x)$ does not depend on $y$, and that $\{\gamma_i \in \mathcal{R}^L_\eps(x)\}$ is $\sigma(\X_{\tau,\eps})$-measurable. Lemma~\ref{lem:equi1} below gives a \emph{sharp} approximation for the excursions with $\gamma_i \notin \mathcal{R}^L_\eps(x)$, uniformly in $x$, $y$ and $\X_{\tau,\eps}$. Lemma~\ref{lem:equi2} below shows that the excursions with $\gamma_i \in \mathcal{R}^L_\eps(x)$ are negligible, but \emph{only after integration over $x$}.

Throughout Steps 3--4, the parameters satisfy
\begin{equation}
\label{paramcond}
\zeta\in(0,\tfrac12), \qquad 4K \leq L, \qquad 4(L+2K)\sqrt{\eps}\leq \eta, \qquad r_\tau \leq K\sqrt{\eps},
\end{equation}
with the last condition holding for $\tau \geq \tau_0(\eps,K)$. In particular, $W^\zeta_i \subseteq B_{2K\sqrt{\eps}}(\gamma_i)$ for $i \in J^K_{\tau,\eps}$. We use the convention $G^{B_\eta(x)}(x,z)=0$ for $z \notin B_\eta(x)$, write $\sigma(\dd y)$ for the (unnormalised) surface measure on $\partial B_\eta(x)$, and define the sub-probability measure
\begin{equation}
\label{tildeLdef}
\widetilde{L}^{(1),K,\zeta,\eta}_{\tau,\eps} = \frac{1}{\tau/\eps} \sum_{i=1}^{\tau/\eps}
\P_{\tau,\eps}\big(i\in J^{K,\zeta,\eta}_{\tau,\eps}\big)\,\delta_{\gamma_i},
\end{equation}
i.e., the conditional expectation given $\X_{\tau,\eps}$ of the empirical distribution of the midpoints of the excursions in $J^{K,\zeta,\eta}_{\tau,\eps}$. Error terms $O(K/L)$ are bounded by $C_d K/L$ with $C_d$ depending on $d$ only, and error terms $o_\tau(1)$ tend to zero as $\tau\to\infty$ for fixed $\eps,K,L,\zeta,\eta$, uniformly in $x \in \R^d$, $y\in\partial B_\eta(x)$ and $\X_{\tau,\eps}$.

\begin{lemma}
\label{lem:equi1}
Subject to \eqref{paramcond}, for $x\in\R^d$ and $y\in\partial B_\eta(x)$, as $\tau\to\infty$,
\begin{equation*}
\begin{aligned}
&\sum_{i=1}^{\tau/\eps} \E_{\tau,\eps}\Big(1_{\{i \in J^{K,\zeta,\eta}_{\tau,\eps}\}}\,
\bar{\P}_x\Big(\bar\tau_{\partial W^\zeta_i} < \bar\tau_{\partial B_\eta(x)},
\bar\beta_{\bar\tau_{\partial B_\eta(x)}} \in \dd y\Big)\Big)\,
1_{\{\gamma_i \notin \mathcal{R}^L_\eps(x)\}}\\
&= \big[1 + O(K/L)+o_\tau(1)\big]\, (1-2\zeta)\,c_d
\int_{\R^d} \widetilde{L}^{(1),K,\zeta,\eta}_{\tau,\eps}(\dd z)\,1_{\{z\notin\mathcal{R}^L_\eps(x)\}}\,\\
&\qquad \times G^{B_\eta(x)}(x,z)\,\Pi^{B_\eta(x)}(z,y)\,\sigma(\dd y) + o_\tau(1)\,\sigma(\dd y).
\end{aligned}
\end{equation*}
\end{lemma}

\begin{proof}
Fix $i \in J^K_{\tau,\eps}$ with $\gamma_i\notin\mathcal{R}^L_\eps(x)$, and abbreviate
\begin{equation*}
W=W^\zeta_i, \qquad D=B_\eta(x).
\end{equation*}
If $|\gamma_i-x| \geq \eta+L\sqrt{\eps}$, then $W\cap D=\emptyset$ and both sides vanish. Otherwise $\gamma_i \in D$ with $|\gamma_i - x| \geq L\sqrt\eps$ and $\eta-|\gamma_i-x| \geq L\sqrt\eps$, so that every point of $W\subseteq B_{2K\sqrt\eps}(\gamma_i)$ has distance at least $\tfrac12 L\sqrt\eps$ from $x$, from $\partial D$ and from $y$.

\medskip\noindent
{\bf a.} By the strong Markov property at the hitting time of $W$, and using that the exit density from $D$ starting at $w\in D$ is $\Pi^{D}(w,\cdot)$ with respect to $\sigma$, we have
\begin{equation*}
\bar\P_x\big(\bar\tau_{\partial W}<\bar\tau_{\partial D},\,\bar\beta_{\bar\tau_{\partial D}}\in\dd y\big)
= \bar\E_x\Big(1_{\{\bar\tau_{\partial W}<\bar\tau_{\partial D}\}}\,\Pi^D\big(\bar\beta_{\bar\tau_{\partial W}},y\big)\Big)\,\sigma(\dd y).
\end{equation*}
Moreover, by the last-exit decomposition, $\bar\P_x(\bar\tau_{\partial W}<\bar\tau_{\partial D}) = \int \nu^D_{\partial W}(\dd u)\,G^D(x,u)$, where $\nu^D_{\partial W}$ is the equilibrium measure of $W$ relative to $D$, whose total mass is the relative capacity $\cp_D(W)$.

\medskip\noindent
{\bf b.} From \eqref{Poissondef} and \eqref{Greendef} we get, for all $u,w \in B_{2K\sqrt\eps}(\gamma_i)$,
\begin{equation}
\label{GPiest}
\frac{G^{D}(x,u)}{G^{D}(x,\gamma_i)} = 1 + O(K/L), \qquad
\frac{\Pi^{D}(w,y)}{\Pi^{D}(\gamma_i,y)} = 1 + O(K/L),
\end{equation}
uniformly in $\eps$. Indeed, $r\mapsto r^{2-d}-\eta^{2-d}$ has logarithmic derivative bounded by $C_d/\min\{r,\eta-r\}$ on $(0,\eta)$, while $\min\{r,\eta-r\} \geq \tfrac12 L\sqrt\eps$ and $|u-\gamma_i| \leq 2K\sqrt\eps$. Likewise, $\eta^2-|w-x|^2 = (\eta-|w-x|)(\eta+|w-x|)$ and $|w-y|$ change by a factor $1+O(K/L)$ when $w$ moves by at most $2K\sqrt\eps$, because $\eta-|\gamma_i-x|\geq L\sqrt\eps$ and $|\gamma_i-y| \geq L\sqrt\eps$. By a.\ and \eqref{GPiest},
\begin{equation}
\label{GPiestextra}
\bar\P_x\big(\bar\tau_{\partial W}<\bar\tau_{\partial D},\,\bar\beta_{\bar\tau_{\partial D}}\in\dd y\big)
= \big[1+O(K/L)\big]\,\cp_D(W)\,G^D(x,\gamma_i)\,\Pi^D(\gamma_i,y)\,\sigma(\dd y).
\end{equation}

\medskip\noindent
{\bf c.} We replace $\cp_D(W)$ by $\cp(W)$. Since $G^D \leq G$, we have $\cp_D(W)\geq\cp(W)$. Conversely, $G-G^D \leq M = \kappa_d^{-1}(\tfrac12 L\sqrt\eps)^{-(d-2)}$ on $W\times W$, so that \eqref{capvf} gives $\cp_D(W)^{-1} \geq \cp(W)^{-1}-M$, i.e., $\cp_D(W) \leq \cp(W)\,[1+2M\cp(W)]$ when $M\cp(W)\leq\tfrac12$. When $M\cp(W)>\tfrac12$, we use that the left-hand side of \eqref{GPiestextra} is at most $\cp(W)\,M\,\sup_{w\in W}\Pi^D(w,y)\,\sigma(\dd y) \leq 2M^2\cp(W)^2\,C(\eps,L,\eta)\,\sigma(\dd y)$, and similarly for $\cp(W)\,G^D(x,\gamma_i)\,\Pi^D(\gamma_i,y)$. Hence, in all cases,
\begin{equation*}
\begin{aligned}
&\Big|\bar\P_x\big(\bar\tau_{\partial W}<\bar\tau_{\partial D},\,\bar\beta_{\bar\tau_{\partial D}}\in\dd y\big)
- \big[1+O(K/L)\big]\,\cp(W)\,G^D(x,\gamma_i)\,\Pi^D(\gamma_i,y)\,\sigma(\dd y)\Big|\\
&\qquad \leq C(\eps,L,\eta)\,\cp(W)^2\,\sigma(\dd y).
\end{aligned}
\end{equation*}
By Brownian scaling and \eqref{expmomest3}, $\E_{\tau,\eps}(\cp(W^\zeta_i)^2\mid i\in J^K_{\tau,\eps}) \leq C_{K}\,(\eps/\tau)^2$ uniformly in $i$ and $\X_{\tau,\eps}$, so after summation over the $\tau/\eps$ excursions the right-hand side contributes $o_\tau(1)\,\sigma(\dd y)$.

\medskip\noindent
{\bf d.} Finally, whether excursion $i$ is $(K,\zeta,\eta)$-good is determined by $\X_{\tau,\eps}$ (recall \eqref{chidef}), so that, by \eqref{limcapextest}, uniformly in $i$ and $\X_{\tau,\eps}$,
\begin{equation*}
\begin{aligned}
\E_{\tau,\eps}\big(1_{\{i\in J^{K,\zeta,\eta}_{\tau,\eps}\}}\,\cp(W_i^\zeta)\big)
&= \P_{\tau,\eps}\big(i\in J^{K,\zeta,\eta}_{\tau,\eps}\big)\,
\E_{\tau,\eps}\big(\cp(W_i^\zeta) \mid i \in J^{K}_{\tau,\eps} \big)\\
&= \P_{\tau,\eps}\big(i\in J^{K,\zeta,\eta}_{\tau,\eps}\big)\,[1+o_\tau(1)]\,(1-2\zeta)\,c_d\,\frac{\eps}{\tau}.
\end{aligned}
\end{equation*}
Sum over $i$ and recall \eqref{tildeLdef}. The term $o_\tau(1)$ multiplying the main term can be moved into the additive error, because $G^D(x,z)\,\Pi^D(z,y) \leq C(\eps,L,\eta)$ for $z\notin\mathcal{R}^L_\eps(x)$ and $\widetilde{L}^{(1),K,\zeta,\eta}_{\tau,\eps}$ has total mass at most $1$.
\end{proof}

\begin{lemma}
\label{lem:equi2}
For $x\in\R^d$ and $y\in\partial B_\eta(x)$, put $e_{\tau,\eps}(x,y) = e^{(1)}_{\tau,\eps}(x,y) + e^{(2)}_{\tau,\eps}(x,y)$ with
\begin{equation*}
\begin{aligned}
e^{(1)}_{\tau,\eps}(x,y)\,\sigma(\dd y)
&= \sum_{i=1}^{\tau/\eps}\E_{\tau,\eps}\Big(1_{\{i\in J^{K,\zeta,\eta}_{\tau,\eps}\}}\,
\bar\P_x\big(\bar\tau_{\partial W^\zeta_i}<\bar\tau_{\partial B_\eta(x)},\,\bar\beta_{\bar\tau_{\partial B_\eta(x)}}\in\dd y\big)\Big)\,
1_{\{\gamma_i\in\mathcal{R}^L_\eps(x)\}},\\
e^{(2)}_{\tau,\eps}(x,y)
&= (1-2\zeta)\,c_d\int_{\R^d} \widetilde{L}^{(1),K,\zeta,\eta}_{\tau,\eps}(\dd z)\,
1_{\{z\in\mathcal{R}^L_\eps(x)\}}\,G^{B_\eta(x)}(x,z)\,\Pi^{B_\eta(x)}(z,y).
\end{aligned}
\end{equation*}
Subject to \eqref{paramcond}, there is a $C_d<\infty$ such that, for $\tau \geq \tau_0(\eps,K,\zeta)$,
\begin{equation}
\label{equiavg}
\sup_{\X_{\tau,\eps}}\int_{\R^d}\dd x\int_{\partial B_\eta(x)}\sigma(\dd y)\,e_{\tau,\eps}(x,y)
\leq C_d\,c_d\,\eta\,L\sqrt{\eps}.
\end{equation}
\end{lemma}

\begin{proof}
Put $\rho=L\sqrt\eps$. By definition, $\gamma_i \in \mathcal{R}^L_\eps(x)$ if and only if $x\in X_i$, where
\begin{equation*}
X_i = B_\rho(\gamma_i)\cup\big\{x\in\R^d\colon\,\big||x-\gamma_i|-\eta\big|<\rho\big\}.
\end{equation*}
For $u\in B_{2K\sqrt\eps}(\gamma_i)$, split $\int_{X_i}\dd x\,G(x,u)$ into two parts:
\begin{itemize}
\item[(i)]
On $B_\rho(\gamma_i)$, symmetric decreasing rearrangement gives at most $\int_{B_\rho(u)}\dd x\,G(x,u)=c_d'\rho^2$.
\item[(ii)]
On the annulus, $|x-u|\geq\eta-\rho-2K\sqrt\eps\geq\tfrac12\eta$ by \eqref{paramcond}, so $G(x,u)\leq\kappa_d^{-1}(\eta/2)^{-(d-2)}$, while the annulus has volume at most $c_d''\eta^{d-1}\rho$.
\end{itemize}
Hence, since $\rho\leq\eta$,
\begin{equation}
\label{Xiint}
\sup_{u\in B_{2K\sqrt\eps}(\gamma_i)} \int_{X_i}\dd x\,G(x,u)\leq C_d\,\eta\,\rho.
\end{equation}
\underline{Contribution from $e^{(1)}$}: Integration over $y$ removes the exit constraint. Bounding the killed hitting probability by the free one and using \eqref{Phitrepr}, we get
\begin{equation*}
\int_{\partial B_\eta(x)} \sigma(\dd y)\,e^{(1)}_{\tau,\eps}(x,y)\leq\sum_{i=1}^{\tau/\eps}\E_{\tau,\eps}\Big(1_{\{i\in J^K_{\tau,\eps}\}}
\int_{\partial W^\zeta_i}\nu_{\partial W^\zeta_i}(\dd u)\,G(x,u)\Big)\,1_{X_i}(x).
\end{equation*}
Integrate over $x$ (Tonelli) and use \eqref{Xiint}. This bounds the left-hand side of \eqref{equiavg}, restricted to $e^{(1)}$, by $C_d\,\eta\rho\sum_{i}\E_{\tau,\eps}(1_{\{i\in J^K_{\tau,\eps}\}}\cp(W^\zeta_i))$. By \eqref{limcapextest}, this is at most $C_d\,\eta\rho\,(1-2\zeta)c_d\,[1+o_\tau(1)]$, uniformly in $\X_{\tau,\eps}$.

\medskip\noindent
\underline{Contribution from $e^{(2)}$}: Use $\int_{\partial B_\eta(x)}\sigma(\dd y)\,\Pi^{B_\eta(x)}(z,y)=1$ for $z \in B_\eta(x)$, $G^{B_\eta(x)}\leq G$, \eqref{Xiint} with $u=\gamma_i$, and the fact that $\widetilde{L}^{(1),K,\zeta,\eta}_{\tau,\eps}$ has total mass at most $1$.
\end{proof}

\medskip\noindent
{\bf 4.}
Combining Lemmas~\ref{lem:equi1}--\ref{lem:equi2}, we arrive at the following estimate.

\begin{lemma}
\label{lem:equi}
For $x\in\R^d$ and $y\in\partial B_\eta(x)$, put
\begin{equation*}
\mathcal{F}^{K,\zeta,\eta}_{\tau,\eps}(x,y) = \int_{\R^d} \widetilde{L}^{(1),K,\zeta,\eta}_{\tau,\eps}(\dd z)\,
G^{B_\eta(x)}(x,z)\,\Pi^{B_\eta(x)}(z,y) \in [0,\infty].
\end{equation*}
Subject to \eqref{paramcond}, as $\tau\to\infty$,
\begin{equation*}
\begin{aligned}
&\sum_{i=1}^{\tau/\eps}\E_{\tau,\eps}\Big(1_{\{i \in J^{K,\zeta,\eta}_{\tau,\eps}\}}\,
\bar{\P}_x\Big(\bar\tau_{\partial W^\zeta_i} < \bar\tau_{\partial B_\eta(x)},
\bar\beta_{\bar\tau_{\partial B_\eta(x)}} \in \dd y\Big)\Big)\\
&\leq \Big(\big[1+O(K/L)+o_\tau(1)\big]\,(1-2\zeta)\,c_d\,\mathcal{F}^{K,\zeta,\eta}_{\tau,\eps}(x,y)
+ e^{(1)}_{\tau,\eps}(x,y) + o_\tau(1)\Big)\,\sigma(\dd y),\\
&\geq \Big(\big[1-O(K/L)-o_\tau(1)\big]\,(1-2\zeta)\,c_d\,\mathcal{F}^{K,\zeta,\eta}_{\tau,\eps}(x,y)
- e^{(2)}_{\tau,\eps}(x,y) - o_\tau(1)\Big)\,\sigma(\dd y),
\end{aligned}
\end{equation*}
with $e^{(1)}_{\tau,\eps},e^{(2)}_{\tau,\eps} \geq 0$ as in Lemma~\ref{lem:equi2}, whose average over $x$ satisfies \eqref{equiavg}.
\end{lemma}

\begin{proof}
Split the sum according to whether $\gamma_i \notin \mathcal{R}^L_\eps(x)$ or $\gamma_i \in \mathcal{R}^L_\eps(x)$. The first part is given by Lemma~\ref{lem:equi1}, the second part equals $e^{(1)}_{\tau,\eps}(x,y)\,\sigma(\dd y)$. The integral in Lemma~\ref{lem:equi1} differs from $\mathcal{F}^{K,\zeta,\eta}_{\tau,\eps}(x,y)$ by $e^{(2)}_{\tau,\eps}(x,y)/[(1-2\zeta)c_d]$.
\end{proof}

\begin{remark}
{\rm Note that no smallness of $e_{\tau,\eps}(x,y)$ is claimed pointwise in $x$. How the error terms in Lemma~\ref{lem:equi} are disposed of, via \eqref{equiavg} and Corollary~\ref{cor:Lxvsx}, is explained in Step 8. Note also that the parameter $L$ appears only in the multiplicative error $O(K/L)$ and in the bound \eqref{equiavg}, which tends to zero as $\eps\downarrow0$ for fixed $L$. We may therefore let $L\to\infty$ at the very end, after all the other limits have been taken.}
\end{remark}

\begin{remark}
{\rm Note that $\int_{\partial B_\eta(x)} \Pi^{B_\eta(x)}(z,y)\,\sigma(\dd y) = 1$ for all $z \in B_\eta(x)$. An easy computation gives
\begin{equation}
\label{Greenint}
\int_{B_\eta(x)} \dd z\,\,G^{B_\eta(x)}(x,z)
= \frac{d-2}{2}\,\frac{\omega_d}{\kappa_d}\,\eta^2 = \frac{1}{2d}\,\eta^2, \qquad x \in \Lambda_N,
\end{equation}
where we use that $(d-2)\omega_d/2\kappa_d = 1/2d$ by \eqref{kappa} and \eqref{omega}. In other words, the average escape time of $\bar\beta$ from a ball of radius $\eta$ equals $\frac{1}{2d}\,\eta^2$.}
\end{remark}

\medskip\noindent
{\bf 5.}
With Lemma~\ref{lem:equi} in hand, we return to the formula for the escape probability $\bar\P_z(\bar\tau_{W_{\tau,\eps}^{K,\zeta,\eta}} = \infty)$ given in \eqref{esc1}, which is the key quantity we want to analyse (recall Step 1). By \eqref{esc2}, we have
\begin{equation*}
p^{K,\zeta,\eta}_{\tau,\eps}(x,y)
= \bar{\P}_x\Big(\exists\,i \in J^{K,\zeta,\eta}_{\tau,\eps}\colon\,\bar\tau_{\partial W^\zeta_i}
< \bar\tau_{\partial B_\eta(x)} ~\Big|~ \bar{\beta}_{\bar{\tau}_{\partial B_\eta(x)}} = y\Big).
\end{equation*}
We need to compute this quantity for
\begin{equation*}
(x,y) = (\bar\beta_{\sigma^\eta_k},\bar\beta_{\sigma^\eta_{k+1}}), \qquad k \in \N_0.
\end{equation*}
Lemma~\ref{lem:equi} gives us information about $\E_{\tau,\eps}(\hat{p}^{K,\zeta,\eta}_{\tau,\eps}(x,y))$ with
\[
\hat{p}^{K,\zeta,\eta}_{\tau,\eps}(x,y) = \sum_{i \in J^{K,\zeta,\eta}_{\tau,\eps}}
\bar{\P}_x\Big(\bar\tau_{\partial W^\zeta_i} < \bar\tau_{\partial B_\eta(x)} ~\Big|~
\bar{\beta}_{\bar{\tau}_{\partial B_\eta(x)}} = y\Big).
\]
Via the union bound we have $p^{K,\zeta,\eta}_{\tau,\eps}(x,y) \leq \hat{p}^{K,\zeta,\eta}_{\tau,\eps}(x,y)$.

We next show that the difference of the two expectations is small after integration over $x$ (see Lemma~\ref{lem:doublehit} below), which allows us to use Lemma~\ref{lem:equi} to get information about $\E_{\tau,\eps}(p^{K,\zeta,\eta}_{\tau,\eps}(x,y))$ as well. To that end, estimate
\begin{equation*}
\begin{aligned}
\hat{p}^{K,\zeta,\eta}_{\tau,\eps}(x,y) - p^{K,\zeta,\eta}_{\tau,\eps}(x,y)
&= \bar\E_{x,y}\bigg( \left| \big\{i \in J^{K,\zeta,\eta}_{\tau,\eps}\colon\,\bar\tau_{W^\zeta_i} < \bar\tau_{\partial B_\eta(x)} \big\} \right|
- 1_{\big\{\bar\tau_{\big[\bigcup_{j \in J^{K,\zeta,\eta}_{\tau,\eps}} W^\zeta_{j}\big]} < \bar\tau_{\partial B_\eta(x)}\big\}}\bigg)\\
&\leq \bar\E_{x,y}\bigg(\sum_{i \in J^{K,\zeta,\eta}_{\tau,\eps}}
1_{\big\{\bar\tau_{W^\zeta_i} < \bar\tau_{\partial B_\eta(x)},\ \bar\beta \text{ hits } \bigcup_{j \neq i} W^\zeta_j \text{ during } (\bar\tau_{W^\zeta_i},\bar\tau_{\partial B_\eta(x)})\big\}} \bigg),
\end{aligned}
\end{equation*}
where $\bar\E_{x,y}$ denotes expectation over the $\bar\beta$-bridge in $B_\eta(x)$ starting at $x$ and ending at $y$. (The inequality holds because, if $k \ge 1$ sets are hit, then each of them except the last one hit is followed by a hit of another set.) The average of the right-hand side with respect to $\E_{\tau,\eps}$ is estimated in Lemma~\ref{lem:doublehit} below.

Fix $\xi\in(0,\frac14]$, which will tend to zero at the very end, together with $L\to\infty$. In addition to \eqref{paramcond} assume that $L\geq 6K$ and $2K\sqrt\eps\leq\frac12\xi\eta$, and put $R=L+2K\,(\geq 8K)$ and $n=\tau/\eps$. Put $V_i=W^\zeta_i$ if $i\in J^{K,\zeta,\eta}_{\tau,\eps}$ and $V_i=\emptyset$ otherwise, write $D=B_\eta(x)$, and let $\sigma_{\rm n}$ denote the \emph{normalised} surface measure on $\partial B_\eta(x)$. Let
\begin{equation*}
m_i = \E_{\tau,\eps}\big(1_{\{i\in J^{K,\zeta,\eta}_{\tau,\eps}\}}\,\nu_{\partial W^\zeta_i}\big), \qquad m=\sum_{i=1}^n m_i,
\end{equation*}
be the mean equilibrium measures. The measure $m_i$ is supported in $B_{2K\sqrt\eps}(\gamma_i)$ and, by \eqref{limcapextest}, $m_i(\R^d)\leq 2c_d/n$ for $\tau\geq\tau_0(\eps,K,\zeta)$. With $C_1$ from Lemma~\ref{lem:singleexc}, $M_i=|\{j\colon\,|Z_j|\leq K,\,|\gamma_j-\gamma_i|\leq R\sqrt\eps\}|$ as in \eqref{Upslocbd}, and $\bar L^{(1)}_{\tau,\eps}=\frac1n\sum_{j=1}^n\delta_{\gamma_j}$ as in \eqref{Upsilonbd2}, define the $\sigma(\X_{\tau,\eps})$-measurable quantities
\begin{equation}
\label{varthetadef}
\vartheta_i = 1\wedge\Big(C_1\,\eps^{-(d-2)/2}\,\frac{M_i+1}{n}\Big)
+ 1\wedge\Big(\int_{\Lambda_N}\bar L^{(1)}_{\tau,\eps}(\dd x')\,1_{\{R\sqrt\eps<|\gamma_i-x'|\leq 5\eta\}}\,G(\gamma_i,x')\Big),
\qquad 1\leq i\leq n.
\end{equation}

The following estimates serve as preparation.

\begin{lemma}
\label{lem:doublehit}
Subject to the above conditions, for $x\in\R^d$ and $y\in\partial B_\eta(x)$ there are $e^{(3)}_{\tau,\eps}(x,y)\geq0$ such that:\\[0.2cm]
{\rm (a)} $\E_{\tau,\eps}(\hat p^{K,\zeta,\eta}_{\tau,\eps}(x,y))-\E_{\tau,\eps}(p^{K,\zeta,\eta}_{\tau,\eps}(x,y))\leq e^{(3)}_{\tau,\eps}(x,y)$.\\
{\rm (b)} $\displaystyle\int_{\R^d}\dd x\int_{\partial B_\eta(x)}\sigma_{\rm n}(\dd y)\,e^{(3)}_{\tau,\eps}(x,y)
\leq C_d\,c_d\,\Big(\xi+\frac{K\sqrt\eps}{\eta}\Big)\,\eta^2 + C_{d,\xi}\,\eta^2\,\frac1n\sum_{i=1}^n\vartheta_i$.\\
{\rm (c)} $\displaystyle\int_{\R^d}\dd x\int_{\partial B_\eta(x)}\sigma_{\rm n}(\dd y)\,\big[\E_{\tau,\eps}(p^{K,\zeta,\eta}_{\tau,\eps}(x,y))\big]^2
\leq C_d\,c_d\,\Big(\xi+\frac{K\sqrt\eps}{\eta}\Big)\,\eta^2 + C_{d,\xi}\,\eta^2\,\frac1n\sum_{i=1}^n\vartheta_i$.\\
{\rm (d)} For every $\delta>0$,
\begin{equation*}
\lim_{\eta\downarrow0}\limsup_{\eps\downarrow0}\limsup_{\tau\to\infty}
\frac1\tau\log\P\Big(\frac1n\sum_{i=1}^n\vartheta_i\geq\delta\Big) = -\infty.
\end{equation*}
Here, $C_d$ depends on $d$ only, and $C_{d,\xi}$ on $d$ and $\xi$ only.
\end{lemma}

\begin{proof}
(a) Let $h(w)=\Pi^D(w,y)$, $w\in D$. The $\bar\beta$-bridge from $w$ to $y$ is the Doob transform of $\bar\beta$ killed upon exiting $D$ with the positive harmonic function $h$. Hence, for every closed set $A$ and $w\in D\setminus A$,
\begin{equation}
\label{hratio}
\bar\P_{w,y}(\bar\tau_A<\bar\tau_{\partial D}) = \frac{\bar\E_w\big(1_{\{\bar\tau_A<\bar\tau_{\partial D}\}}\,h(\bar\beta_{\bar\tau_A})\big)}{h(w)}.
\end{equation}
By \eqref{Poissondef}, for $w,w'\in B_{(1-\xi/2)\eta}(x)$ we have $h(w')\leq\eta\,[d\omega_d(\frac12\xi\eta)^d]^{-1}$, $h(w)\geq\frac12\xi\eta\,[d\omega_d(2\eta)^d]^{-1}$ and $h(x)=[d\omega_d\eta^{d-1}]^{-1}$, so that
\begin{equation}
\label{hratio2}
\frac{h(w')}{h(w)}\leq C_\xi=2^{2d+1}\xi^{-d-1}, \qquad \frac{h(w')}{h(x)}\leq C_\xi.
\end{equation}
Call $i$ \emph{interior} if $|\gamma_i-x|<(1-\xi)\eta$, and \emph{boundary} otherwise. Interior sets satisfy $V_i\subseteq B_{(1-\xi/2)\eta}(x)$. Let $N'$ and $N''$ be the numbers of interior, respectively, boundary sets $V_i$ hit by the bridge before $\bar\tau_{\partial D}$. Then $\hat p^{K,\zeta,\eta}_{\tau,\eps}=\bar\E_{x,y}(N'+N'')$ and $p^{K,\zeta,\eta}_{\tau,\eps}=\bar\P_{x,y}(N'+N''\geq1)$, so that $\hat p^{K,\zeta,\eta}_{\tau,\eps}-p^{K,\zeta,\eta}_{\tau,\eps}=\bar\E_{x,y}((N'+N''-1)^+)\leq\bar\E_{x,y}(N'')+\bar\E_{x,y}((N'-1)^+)$. Put
\begin{equation*}
e^{(3)}_{\tau,\eps}(x,y)=e''(x,y)+e'(x,y), \qquad e''=\E_{\tau,\eps}\big(\bar\E_{x,y}(N'')\big), \quad e'=\E_{\tau,\eps}\big(\bar\E_{x,y}((N'-1)^+)\big),
\end{equation*}
which proves (a).

We will repeatedly use that, since $\bar\beta_{\bar\tau_{\partial D}}$ is uniform on $\partial D$ under $\bar\P_x$, $\int_{\partial B_\eta(x)}\sigma_{\rm n}(\dd y)\,\bar\P_{x,y}(\cdot)=\bar\P_x(\cdot)$, and that $\bar\P_x(\bar\tau_{V_i}<\bar\tau_{\partial D}) \leq \int_{\R^d} \nu_{\partial V_i}(\dd u)\,G(x,u)\,1_{\{|x-u|\leq2\eta\}}$, because $V_i\cap D\neq\emptyset$ forces $|x-u|\leq\eta+4K\sqrt\eps\leq2\eta$ for all $u\in V_i$. Consequently, with $G_{2\eta}(w)=G(0,w)1_{\{|w|\leq 2\eta\}}$,
\begin{equation}
\label{freehit}
\E_{\tau,\eps}\big(\bar\P_x(\bar\tau_{V_i}<\bar\tau_{\partial D})\big)\leq(G_{2\eta}\ast m_i)(x),
\qquad \int_{\R^d}\dd x\,(G_{2\eta}\ast m_i)(x)=\frac{2\eta^2}{d-2}\,m_i(\R^d)\leq\frac{4c_d\,\eta^2}{(d-2)\,n}.
\end{equation}

\medskip\noindent
(b) By the above, $\int_{\partial B_\eta(x)} \sigma_{\rm n}(\dd y)\,e''(x,y)\leq\sum_i\int_{\R^d} m_i(\dd u)\,G(x,u)\,1_{\{(1-\xi)\eta\leq|x-\gamma_i|\leq\eta+2K\sqrt\eps\}}$. For $u\in B_{2K\sqrt\eps}(\gamma_i)$ and $x$ in this annulus, $|x-u|\geq\frac12\eta$, while the annulus has volume at most $d\omega_d(2\eta)^{d-1}(\xi\eta+2K\sqrt\eps)$. Integrating over $x$ and using $m(\R^d)\leq 2c_d$, we get $\int_{\R^d}\dd x\int_{\partial B_\eta(x)}\sigma_{\rm n}(\dd y)\,e''(x,y)\leq C_d\,c_d\,(\xi+K\sqrt\eps/\eta)\,\eta^2$. If $k\geq1$ interior sets are hit, then each of them except the last one hit is followed by a hit of another interior set. Hence $(N'-1)^+\leq\sum_{i\text{ interior}}1_{\{\bar\tau_{V_i}<\bar\tau_{\partial D}\}}\,1_{\{U_i\text{ is hit during }(\bar\tau_{V_i},\bar\tau_{\partial D})\}}$ with $U_i=\bigcup_{j\text{ interior},\,j\neq i}V_j\subseteq B_{(1-\xi/2)\eta}(x)$. By the strong Markov property of the bridge at $\bar\tau_{V_i}$, \eqref{hratio} and \eqref{hratio2}, the conditional probability of the last event given the bridge up to $\bar\tau_{V_i}$ is at most $1\wedge C_\xi\,\bar\P_w(\bar\tau_{U_i}<\bar\tau_{\partial D})$ with $w=\bar\beta_{\bar\tau_{V_i}}\in B_{2K\sqrt\eps}(\gamma_i)$. Given $\X_{\tau,\eps}$, $V_i$ is independent of $(V_j)_{j\neq i}$. Averaging over the latter, we get, uniformly in $w\in B_{2K\sqrt\eps}(\gamma_i)$,
\begin{equation*}
\E_{\tau,\eps}\big(1\wedge C_\xi\,\bar\P_w(\bar\tau_{U_i}<\bar\tau_{\partial D})\big)
\leq C_\xi\Big[1\wedge\sum_{j\neq i,\,|\gamma_j-\gamma_i|\leq3\eta}(G\ast m_j)(w)\Big].
\end{equation*}
For $j\neq i$ with $|\gamma_j-\gamma_i|\leq R\sqrt\eps$ (at most $M_i$ indices), $(G\ast m_j)(w)\leq\sup_{z\in\R^d}E^{\eps,\mathrm{br}}_{x_j,y_j}[h(z,W^\zeta)]\,1_{\{|Z_j|\leq K\}}\leq C_1\eps^{-(d-4)/2}\tau^{-1}$ by Lemma~\ref{lem:singleexc}. For $j$ with $|\gamma_j-\gamma_i|>R\sqrt\eps$ and $u'\in B_{2K\sqrt\eps}(\gamma_j)$ we have $|w-u'|\geq|\gamma_i-\gamma_j|-4K\sqrt\eps\geq\frac12|\gamma_i-\gamma_j|$, so that $(G\ast m_j)(w)\leq 2^{d-2}\,\frac{2c_d}{n}\,G(\gamma_i,\gamma_j)$. Hence the right-hand side is at most $C_\xi C_d'\vartheta_i$ with $C_d'=\max\{1,2^{d-1}c_d\}$. Using once more \eqref{hratio}--\eqref{hratio2} (now with $w'\in V_i$ and $h(x)$ in the denominator) and \eqref{freehit}, we obtain, uniformly in $y$,
\begin{equation*}
e'(x,y)\leq C_\xi C_d'\sum_{i\text{ interior}}\vartheta_i\,\E_{\tau,\eps}\big(\bar\P_{x,y}(\bar\tau_{V_i}<\bar\tau_{\partial D})\big)
\leq C_\xi^2C_d'\sum_{i=1}^n\vartheta_i\,(G_{2\eta}\ast m_i)(x).
\end{equation*}
Integration over $x$ with the help of \eqref{freehit} completes the proof of (b).

\medskip\noindent
(c) Abbreviate $q(x,y)=\E_{\tau,\eps}(p^{K,\zeta,\eta}_{\tau,\eps}(x,y))\in[0,1]$, and let $q'(x,y)$ be the same quantity with only the interior sets taken into account. Then $q\leq q'+e''$, and so $q^2\leq 2(1\wedge q')^2+2e''$. By \eqref{hratio}--\eqref{hratio2} and \eqref{freehit}, $1\wedge q'(x,y)\leq C_\xi\,[1\wedge(G_{2\eta}\ast m)(x)]$, uniformly in $y$. Put $c_\eta=\int G_{2\eta}=\frac{2\eta^2}{d-2}$. By Jensen's inequality applied to the concave function $a\mapsto1\wedge a$ and the probability density $c_\eta^{-1}G_{2\eta}(\cdot-u)$,
\begin{equation*}
\begin{aligned}
\int_{\R^d}\dd x\,\big[1\wedge(G_{2\eta}\ast m)(x)\big]^2
&\leq\int_{\R^d} m(\dd u)\int_{\R^d} \dd x\,G_{2\eta}(x-u)\,\big[1\wedge(G_{2\eta}\ast m)(x)\big]\\
&\leq c_\eta\int_{\R^d} m(\dd u)\,\big[1\wedge c_\eta^{-1}(G_{2\eta}\ast G_{2\eta}\ast m)(u)\big].
\end{aligned}
\end{equation*}
Since $(G\ast G)(w)=C_d''|w|^{4-d}$ for $d\geq5$, we have $c_\eta^{-1}(G_{2\eta}\ast G_{2\eta})(w)\leq C_d'''\,G(0,w)\,1_{\{|w|\leq4\eta\}}$. For $u\in B_{2K\sqrt\eps}(\gamma_i)$ (the support of $m_i$) we split $m=\sum_jm_j$ as in Step c. The terms with $j=i$ or $|\gamma_j-\gamma_i|\leq R\sqrt\eps$ contribute at most $C_1\eps^{-(d-4)/2}\tau^{-1}(M_i+1)$ by Lemma~\ref{lem:singleexc}, the others at most $2^{d-2}\frac{2c_d}{n}G(\gamma_i,\gamma_j)\,1_{\{|\gamma_i-\gamma_j|\leq5\eta\}}$. Hence the last bracket is at most $C_d''''\,\vartheta_i$ for $u$ in the support of $m_i$, and so $\int_{\R^d}\dd x\,[1\wedge(G_{2\eta}\ast m)(x)]^2\leq C_d\,\eta^2\,\frac1n\sum_i\vartheta_i$. Together with Step b this proves (c).

\medskip\noindent
(d) Use $1\wedge(a+b)\leq(1\wedge a)+(1\wedge b)$. The contribution of the summand $+1$ in $M_i+1$ is at most $C_1\eps^{-(d-2)/2}/n$, which tends to zero as $\tau\to\infty$. The remaining part of the first term in \eqref{varthetadef} is the right-hand side of \eqref{Upslocbd}, whose average over $i$ was shown in Steps c--f of the proof of Lemma~\ref{lem:local} to exceed $\theta$ only with a probability that is negligible, uniformly in $\eta\in(0,1)$. The average over $i$ of the second term in \eqref{varthetadef} is the right-hand side of \eqref{Upsilonbd2} (without the constant $C$), with $2\eta$ replaced by $5\eta$ and $L\sqrt\eps$ by $R\sqrt\eps$. Steps c--g of the proof of Lemma~\ref{lem:global} are insensitive to such changes of constants, and show that this average exceeds $\delta\eta^\alpha$, and hence a fortiori $\theta$ for $\eta$ small enough, only with negligible probability.
\end{proof}

\medskip\noindent
{\bf 6.}
In the next steps we estimate the expectation in \eqref{esc1}, which we abbreviate by $\cE_1(z,\X_{\tau,\eps})$ and write in terms of \eqref{esc2} as
\begin{equation*}
\cE_1(z,\X_{\tau,\eps}) = \bar{\E}_z\left(\E_{\tau,\eps}\left(\prod_{k\in\N_0} (1-p_k)\right)\right),
\end{equation*}
where we abbreviate
\begin{equation}
\label{E1repr2}
p_k = p^{K,\zeta,\eta}_{\tau,\eps}\big(\bar\beta_{\sigma^\eta_k},\bar\beta_{\sigma^\eta_{k+1}}\big).
\end{equation}
Abbreviate $\Delta_k = p_k - \E_{\tau,\eps}(p_k)$, put
\begin{equation*}
A = A(\bar\beta,\X_{\tau,\eps}) = \sum_{k\in\N_0} \E_{\tau,\eps}(p_k),
\qquad B = B(\bar\beta,\X_{\tau,\eps}) = \exp\Big(-\sum_{k\in\N_0}  \Delta_k \Big),
\end{equation*}
and define
\begin{equation}
\label{keyexpec}
\cE_2(z,\X_{\tau,\eps}) = \bar{\E}_z\big(\ee^{-A}\big), \qquad
\cE_3(z,\X_{\tau,\eps}) = \bar{\E}_z\big(\E_{\tau,\eps}(\ee^{-A}B)\big).
\end{equation}
Below we show that
\begin{equation}
\label{appr1}
\cE_3(z,\X_{\tau,\eps}) - 6\big[e^{K,\zeta,\eta}(z,\X_{\tau,\eps})\big]^2
\leq \cE_1(z,\X_{\tau,\eps}) \leq \cE_2(z,\X_{\tau,\eps}) + e^{K,\zeta,\eta}(z,\X_{\tau,\eps})
\end{equation}
with $e^{K,\zeta,\eta}(z,\X_{\tau,\eps})$ an error that tends to $0$ as $\tau\to\infty$, $\eps \downarrow 0$, $\eta \downarrow 0$ for $K,\zeta$ fixed, uniformly in $z \in \Lambda_N$ and also \emph{uniformly} in $\X_{\tau,\eps}$ except for a set of $\X_{\tau,\eps}$ that has a \emph{negligible} probability under $\P$, i.e., a probability that decays faster than exponential in $\tau$ in the limit as $\tau\to\infty$, $\eps \da 0$ and $\eta \da 0$ (in this order).

\medskip\noindent
$\bullet$ \emph{Upper bound:} Since $1-p_k \leq \ee^{-p_k}$, we can estimate
\begin{equation}
\label{bd1}
\cE_1(z,\X_{\tau,\eps}) \leq \cE_3(z,\X_{\tau,\eps}).
\end{equation}
Since $\log B \leq A$, we have
\begin{equation*}
|B-1| \leq |\ee^{\log B}-\ee^0| \leq \ee^{A}|\log B|,
\end{equation*}
and so we can estimate
\begin{equation*}
\begin{aligned}
|\cE_3(z,\X_{\tau,\eps}) - \cE_2(z,\X_{\tau,\eps})|^2
&\leq \left[\bar{\E}_z\Big(\E_{\tau,\eps}(\ee^{-A}|B-1|)\Big)\right]^2
\leq \left[\bar{\E}_z\Big(\E_{\tau,\eps}(|\log B|)\Big)\right]^2
\leq \bar{\E}_z\Big(\E_{\tau,\eps}\big([\log B\big]^2)\Big)\\
&= \bar{\E}_z\Big(\E_{\tau,\eps}\Big(\Big[\sum_{k\in\N_0} \Delta_k\Big]^2\Big)\Big)
= \bar{\E}_z\left(\sum_{k,l\in\N_0}  \Cov_{\tau,\eps}(p_k,p_l)\right).
\end{aligned}
\end{equation*}
Define
\begin{equation*}
N_k = N_k(\bar\beta)
= \big\{l \neq k\colon\, |\bar\beta_{\sigma^\eta_l}-\bar\beta_{\sigma^\eta_k}| \leq 2\eta + 2K\sqrt{\eps}+2r_\tau\,\big\},
\qquad k \in \N_0.
\end{equation*}
Because excursions are confined to a ball of radius $K\sqrt{\eps}+r_\tau$, we have $\Cov_{\tau,\eps}(p_k,p_l) = 0$ when $l \notin N_k$. Hence, using that $|\Cov_{\tau,\eps}(p_k,p_l)| \leq \tfrac12(\Var_{\tau,\eps}(p_k)+\Var_{\tau,\eps}(p_l))$ and the symmetry of the relation $l\in N_k$, and abbreviating
\begin{equation*}
\chi_k = \chi_k(\bar\beta,\X_{\tau,\eps}) = \Var_{\tau,\eps}(p_k),
\end{equation*}
we get
\begin{equation*}
|\cE_3(z,\X_{\tau,\eps}) - \cE_2(z,\X_{\tau,\eps})|^2 \leq \Theta^{K,\zeta,\eta}(z,\X_{\tau,\eps})
\end{equation*}
with
\begin{equation*}
\Theta^{K,\zeta,\eta}(z,\X_{\tau,\eps}) = \sum_{k\in\N_0} \bar{\E}_z\big([1+2|N_k|]\,\chi_k\big)
+ \sum_{k\in\N_0}\bar\E_z\big(\E_{\tau,\eps}(p_k)^2\big).
\end{equation*}
(The second sum is needed for the lower bound below, because $\E_{\tau,\eps}(p_k^2)=\Var_{\tau,\eps}(p_k)+\E_{\tau,\eps}(p_k)^2$. By the symmetry of the transition kernel of the $\eta$-skeleton with respect to Lebesgue measure and $\sup_w\bar\E_w(|\{k\colon\,\bar\beta_{\sigma^\eta_k}\in\Lambda_{N+2}\}|)\leq C_N\eta^{-2}$, its integral over $z\in\Lambda_N$ is at most
\begin{equation*}
C_N\eta^{-2}\int\dd x\int\sigma_{\rm n}(\dd y)\,[\E_{\tau,\eps}(p^{K,\zeta,\eta}_{\tau,\eps}(x,y))]^2,
\end{equation*}
which is controlled by Lemma~\ref{lem:doublehit}(c)--(d).

\medskip\noindent
$\bullet$ \emph{Lower bound:} Since $\log (1-p) \geq - p - 2p^2$ when $p \leq \tfrac12$, we can estimate
\begin{equation*}
\prod_{k\in\N_0} (1-p_k) \geq \ee^{-\sum_{k\in\N_0} p_k - 2 \sum_{k\in\N_0} p_k^2}
\quad \text{ on the event } \big\{\max_{k\in\N_0} p_k \leq \tfrac12\big\}.
\end{equation*}
Since $(\bar\P_z\otimes\P_{\tau,\eps})(\max_{k\in\N_0} p_k > \tfrac12) \leq 4 \sum_{k\in\N_0} \bar\E_z(\E_{\tau,\eps}(p_k^2))$, it follows that
\begin{equation}
\label{bd4}
\cE_1(z,\X_{\tau,\eps}) - \cE_3(z,\X_{\tau,\eps}) \geq -6 \sum_{k\in\N_0} \bar{\E}_z\big(\E_{\tau,\eps}(p_k^2)\big)
\geq -6\,\Theta^{K,\zeta,\eta}(z,\X_{\tau,\eps}).
\end{equation}

\noindent
$\bullet$ Combining \eqref{bd1}--\eqref{bd4}, we get the sandwich
\begin{equation}
\label{sandwich}
\cE_3(z,\X_{\tau,\eps}) - 6\,\Theta^{K,\zeta,\eta}(z,\X_{\tau,\eps})
\leq \cE_1(z,\X_{\tau,\eps})
\leq \cE_2(z,\X_{\tau,\eps}) + \sqrt{\Theta^{K,\zeta,\eta}(z,\X_{\tau,\eps})
},
\end{equation}
which settles \eqref{appr1} with the error term equal to $\sqrt{\Theta^{K,\zeta,\eta}(z,\X_{\tau,\eps})}$. We proceed by showing that $\Theta^{K,\zeta,\eta}(z,\X_{\tau,\eps})$ tends to zero as $\tau\to\infty$, $\eps\downarrow 0$, $\eta \downarrow 0$ (in this order) for fixed $K,\zeta$ \emph{uniformly} in $z \in \Lambda_N$ and $\X_{\tau,\eps}$, except for a set of $\X_{\tau,\eps}$ that has a negligible probability under $\P$.

\medskip\noindent
{\bf 7.}
Define the event
\begin{equation*}
\cD_k = \cD_k(\bar\beta) = \{\bar\beta_{\sigma^\eta_k} \in \Lambda_{N+2(\eta+K\sqrt{\eps})}\}.
\end{equation*}
Since $\chi_k=0$ on $[\cD_k]^c$, we have
\begin{equation*}
\Theta^{K,\zeta,\eta}(z,\X_{\tau,\eps}) \leq \sum_{k\in\N_0} \bar{\E}_z\Big([1+2|N_k|]\,\chi_k\,1_{\cD_k}\Big).
\end{equation*}
(Recall that $\bar\beta$ lives on $\R^d$ and, by transience, eventually leaves $\Lambda_N$ forever.) Write $x_l=\bar\beta_{\sigma^\eta_l}$, and note that $\chi_k=\chi(x_k,x_{k+1})$ with $\chi(x,y)=\Var_{\tau,\eps}(p^{K,\zeta,\eta}_{\tau,\eps}(x,y))$. Assume $2K\sqrt\eps+2r_\tau\leq\eta$, so that $l\in N_k$ implies $|x_l-x_k|\leq3\eta$. Split $|N_k|\le 1+|N_{k+1}^{\to}|+|N_k^{\leftarrow}|$, where $N^{\to}_{k+1}$ counts the indices $l>k+1$ with $|x_l-x_{k+1}|\le4\eta$ and $N^{\leftarrow}_k$ counts the indices $l<k$ with $|x_l-x_k|\leq3\eta$. By the strong Markov property at $\sigma^\eta_{k+1}$, $\bar\E_z(|N^{\to}_{k+1}|\mid\mathcal{F}_{\sigma^\eta_{k+1}})\leq C_0$, with $C_0<\infty$ as in Lemma~\ref{lem_first} below. The backward count $N^{\leftarrow}_k$ is controlled only after integration over $z$. Indeed, the transition kernel of $(x_l)_{l\in\N_0}$ (the uniform distribution on $\partial B_\eta(\cdot)$) is symmetric with respect to Lebesgue measure, and $\sup_w\bar\E_w(|\{l\in\N_0\colon\,x_l\in\Lambda_{N+2}\}|)\leq C_N\eta^{-2}$. Hence, for every non-negative $g$ vanishing unless its first argument lies in $\Lambda_{N+2}$, conditioning on $x_l$ and using the symmetry twice,
\begin{equation*}
\int_{\Lambda_N}\dd z\sum_{k\in\N_0}\sum_{l<k}\bar\E_z\big(1_{\{|x_l-x_k|\leq3\eta\}}\,g(x_k,x_{k+1})\big)
\leq C_N\eta^{-2}\,C_0\int_{\R^d}\dd u\int_{\partial B_\eta(u)}\sigma_{\rm n}(\dd y)\,g(u,y),
\end{equation*}
and likewise $\int_{\Lambda_N}\dd z\sum_{k\in\N_0}\bar\E_z(g(x_k,x_{k+1}))\leq C_N\eta^{-2}\int_{\R^d}\dd u\int_{\partial B_\eta(u)}\sigma_{\rm n}(\dd y)\,g(u,y)$. Applying this estimate with $g=\chi\,1_{\Lambda_{N+2}}$ and with $g=q^2\,1_{\Lambda_{N+2}}$, where $q(x,y)=\E_{\tau,\eps}(p^{K,\zeta,\eta}_{\tau,\eps}(x,y))$, we get
\begin{equation}
\label{Thetaint}
\int_{\Lambda_N}\dd z\,\Theta^{K,\zeta,\eta}(z,\X_{\tau,\eps})
\leq C\,C_N\eta^{-2}\int_{\Lambda_{N+2}}\dd x\int_{\partial B_\eta(x)}\sigma_{\rm n}(\dd y)\,\big[\chi(x,y)+q(x,y)^2\big],
\end{equation}
with $C$ depending on $d$ only. As explained at the end of this step, this integrated form is all that is needed.

Fix $k \in \N_0$, and write $x=\bar\beta_{\sigma^\eta_k}$, $y=\bar\beta_{\sigma^\eta_{k+1}}$, and $\bar\P_{x,y}$ for the law of the $\bar\beta$-bridge in $B_\eta(x)$ from $x$ to $y$. Put $V_i = W^\zeta_i$ if $i\in J^{K,\zeta,\eta}_{\tau,\eps}$ and $V_i=\emptyset$ otherwise. Let
\begin{equation*}
h_{k,i} = \bar\P_{x,y}\big(\bar\beta\text{ hits } V_i \text{ before }\sigma^\eta_{k+1}\big),
\qquad
\widehat p_k = \sum_{i=1}^{\tau/\eps} h_{k,i}\geq p_k.
\end{equation*}

\medskip\noindent
{\bf I.}
We first derive a bound on $\sum_{k\in\N_0} \bar{\E}_z\big(1_{\cD_k}\,\E_{\tau,\eps}(p_k)\big)$. Let $H_k$ be the event that $\bar\beta$ hits $W^{K,\zeta,\eta}_{\tau,\eps}$ during the time interval $[\sigma^\eta_k,\sigma^\eta_{k+1})$. Given the $\eta$-skeleton of $\bar\beta$, the pieces of $\bar\beta$ between successive skeleton points are independent bridges, so $p_k=\bar\P(H_k\mid(\bar\beta_{\sigma^\eta_l})_{l\in\N_0})$ (recall \eqref{esc2}). Consequently,
\begin{equation}
\label{count_identity}
\sum_{k\in\N_0}\bar\E_z\big(1_{\cD_k}\,\E_{\tau,\eps}(p_k)\big)
=\E_{\tau,\eps}\big(\bar\E_z(|\{k\colon\,H_k\text{ occurs}\}|)\big),
\end{equation}
which is an expectation over $\bar\beta$. Note that $H_k\subseteq\cD_k$.

\begin{lemma}
\label{lem_first}
If $2K\sqrt\eps+2r_\tau \leq \eta$, then, for all $z\in\R^d$ and $\X_{\tau,\eps}$,
\begin{equation*}
\sum_{k\in\N_0} \bar\E_z\big(1_{\cD_k}\,\E_{\tau,\eps}(p_k)\big)\leq(1+C_0)\,\Psi(z),
\qquad
\Psi(z) = \E_{\tau,\eps}\Big(\sum_{i=1}^{\tau/\eps} \bar\P_z\big(\bar\beta\text{ hits }V_i\big)\Big),
\end{equation*}
with
\begin{equation*}
C_0 = \bar\E_0(|\{l\in\N_0\colon\,|\bar\beta_{\sigma^1_l}| \leq 4\}|)
= \bar\E_0(|\{l\in\N_0\colon\,|\bar\beta_{\sigma^\eta_l}| \leq 4\eta\}|) < \infty.
\end{equation*}
\end{lemma}

\begin{proof}
Clearly, $|\{k\in\N_0\colon\, H_k\}| \leq \sum_{i=1}^{\tau/\eps} |\{k\in\N_0\colon\,\bar\beta\text{ hits } V_i \text{ during step }k\}|$. Fix $i$ and suppose that $\bar\beta$ hits $V_i$. Let $T_i$ be the first hitting time and $k_0$ the step containing it. If $\bar\beta$ at later step $l>k_0$ hits $V_i$, then $|\bar\beta_{\sigma^\eta_l}-\bar\beta_{T_i}|\leq\eta+\mathrm{diam}(V_i) \leq 2\eta$, because $\mathrm{diam}(V_i)\leq2K\sqrt\eps+2r_\tau\leq\eta$. Moreover, $|\bar\beta_{\sigma^\eta_{k_0+1}}-\bar\beta_{T_i}|\leq2\eta$. Hence every such $l$ satisfies $|\bar\beta_{\sigma^\eta_l}-\bar\beta_{\sigma^\eta_{k_0+1}}| \leq 4\eta$. The time $\sigma^\eta_{k_0+1}$ is a stopping time, so by the strong Markov property
\begin{equation*}
\bar\E_z\big(|\{k\in\N_0\colon\,\bar\beta\text{ hits }V_i\text{ during step }k\}|\big)
\leq (1+C_0)\,\bar\P_z(\bar\beta\text{ hits }V_i).
\end{equation*}
Sum over $i$, take $\E_{\tau,\eps}$, and use \eqref{count_identity}. Finally, $C_0<\infty$ by Lemma~\ref{Le_exp_moment}.
\end{proof}

\medskip\noindent
{\bf II.}
We next derive a bound on $\sum_{k\in\N_0} \bar{\E}_z\big(1_{\cD_k}\,\chi_k\big)$.

\begin{lemma}
\label{lem_variance}
For all $\X_{\tau,\eps}$, $\bar\beta$ and $k$,
\begin{equation}
\label{var_bound}
\Var_{\tau,\eps}(p_k)\leq e^{(3)}_{\tau,\eps}(\bar\beta_{\sigma^\eta_k},\bar\beta_{\sigma^\eta_{k+1}})
+ \sum_{i=1}^{\tau/\eps}\E_{\tau,\eps}\big(h_{k,i}^2\big).
\end{equation}
\end{lemma}

\begin{proof}
Let $p_k^{(-i)}$ be defined as $p_k$ with $V_i$ removed. Then $p_k^{(-i)} \leq p_k \leq p_k^{(-i)} + h_{k,i}$. Under the law $\P_{\tau,\eps}$, the sets $V_i$ are independent (because $\{i\in J^K_{\tau,\eps}\}$ depends on the $i$-th excursion only). Hence, $p_k^{(-i)}$ and $h_{k,i}$ are independent, and
\begin{equation*}
\E_{\tau,\eps}(p_kh_{k,i}) \leq \E_{\tau,\eps}(p^{(-i)}_k)\,\E_{\tau,\eps}(h_{k,i}) + \E_{\tau,\eps}(h_{k,i}^2)
\leq \E_{\tau,\eps}(p_k)\,\E_{\tau,\eps}(h_{k,i})+\E_{\tau,\eps}(h_{k,i}^2).
\end{equation*}
Since $p_k^2 \leq p_k \widehat p_k$, summation over $i$ gives
\begin{equation*}
\E_{\tau,\eps}(p_k^2) \leq \E_{\tau,\eps}(p_k)\,\E_{\tau,\eps}(\widehat p_k) + \sum_{i=1}^{\tau/\eps} \E_{\tau,\eps}(h_{k,i}^2).
\end{equation*}
Subtract $\E_{\tau,\eps}(p_k)^2$, and use Lemma~\ref{lem:doublehit}(a) and $\E_{\tau,\eps}(p_k)\leq1$ to bound $\E_{\tau,\eps}(p_k)\,[\E_{\tau,\eps}(\widehat p_k)-\E_{\tau,\eps}(p_k)]$ by $e^{(3)}_{\tau,\eps}(\bar\beta_{\sigma^\eta_k},\bar\beta_{\sigma^\eta_{k+1}})$.
\end{proof}

The last term in \eqref{var_bound} is a single-excursion term that concerns two independent $\bar\beta$-bridges hitting the \emph{same} sausage $W^\zeta_i$. By \eqref{Thetaint}, it suffices to show that, uniformly in $\X_{\tau,\eps}$,
\begin{equation}
\label{diag}
s_\tau = \int_{\R^d}\dd x\int_{\partial B_\eta(x)}\sigma_{\rm n}(\dd y)\sum_{i=1}^{\tau/\eps}\E_{\tau,\eps}\big(h_i(x,y)^2\big)
\leq C\,c_d\Big(\xi+\frac{K\sqrt\eps}{\eta}\Big)\eta^2 + C_{K,\zeta,\eps,\eta,\xi}\,\vartheta_\tau\,\tau^{\kappa'},
\end{equation}
where $h_i(x,y)=h_{k,i}$ for $(x,y)=(\bar\beta_{\sigma^\eta_k},\bar\beta_{\sigma^\eta_{k+1}})$, $\kappa'>0$ is arbitrarily small, $\vartheta_\tau = \tau^{-1}$ for $d=5$, $\vartheta_\tau = \tau^{-1}\log\tau$ for $d=6$, and $\vartheta_\tau = \tau^{-2/(d-4)}$ for $d \geq 7$. To see this, split the indices into interior and boundary ones as in the proof of Lemma~\ref{lem:doublehit}. For boundary indices use $h_i^2\leq h_i$; their contribution is the integral of $e''$, which was bounded in Lemma~\ref{lem:doublehit}(b) by the first term in \eqref{diag}. For interior indices, \eqref{hratio}--\eqref{hratio2} give $h_i(x,y)\leq C_\xi\,q_i(x)$ with $q_i(x)=\bar\P_x(\bar\tau_{V_i}<\infty)=\int\nu_{V_i}(\dd u)\,G(x,u)$, so that, since $G\ast G=C_d''|\cdot|^{4-d}$ for $d\geq5$,
\begin{equation*}
\int_{\R^d}\dd x\,q_i(x)^2 = C_d''\int_{\R^d}\nu_{V_i}(\dd u)\int_{\R^d}\nu_{V_i}(\dd v)\,|u-v|^{4-d}
= C_d''(d-4)\int_{\R^d}\nu_{V_i}(\dd u)\int_0^\infty\dd\rho\,\rho^{3-d}\,\nu_{V_i}(B_\rho(u)).
\end{equation*}
Since the potential of $\nu_{V_i}$ restricted to $B_\rho(u)$ is at most $1$ on $V_i\cap\bar B_\rho(u)$, we have $\nu_{V_i}(B_\rho(u))\leq\cp(V_i\cap\bar B_\rho(u))\leq\min\{\cp(V_i),\,\kappa_d\rho^{d-2},\,\kappa_d(2r_\tau)^{d-2}M_\rho(u)\}$, where $M_\rho(u)$ is the number of points of the $r_\tau$-skeleton of $\mathfrak{b}^\zeta_i$ (as in Appendix~\ref{app:clumpBM}, after scaling) in $B_{\rho+2r_\tau}(u)$. By Corollary~\ref{Cor_N_est_bridge}, outside an event of probability at most $C_{K,\zeta}T\ee^{-cT^\kappa}$, with $T=\eps\tau^{2/(d-4)}$, we have $M_\rho(u)\leq C(\rho/r_\tau)^2T^\kappa$ for all $u\in V_i$ and $\rho\geq r_\tau$; on the exceptional event we only use $\nu_{V_i}(B_\rho(u))\leq\min\{\cp(V_i),\kappa_d\rho^{d-2}\}$ with $\cp(V_i)\leq\cp(\Lambda_{N+1})$, while $\E_{\tau,\eps}(\cp(V_i)^2)\leq C_K(\eps/\tau)^2$ (see Step c of the proof of Lemma~\ref{lem:equi1}). Inserting these bounds, integrating over $\rho$ (the integral is dominated by $\rho\asymp r_\tau$ for $d\geq7$, is logarithmic for $d=6$, and is dominated by $\rho\asymp\sqrt\eps$ for $d=5$), and summing over the at most $\tau/\eps$ indices, we obtain the second term in \eqref{diag}. The latter tends to zero as $\tau\to\infty$ for fixed $K,\zeta,\eps,\eta,\xi$ when $\kappa'$ (i.e., $\kappa$) is chosen small enough.

Consequently, by \eqref{Thetaint}, Lemma~\ref{lem_variance} and \eqref{diag},
\begin{equation*}
\int_{\Lambda_N}\dd z\,\Theta^{K,\zeta,\eta}(z,\X_{\tau,\eps})
\leq C\,C_N\eta^{-2}\Big[\int_{\R^d}\dd x\int_{\partial B_\eta(x)} \sigma_{\rm n}(\dd y)\,\big(e^{(3)}_{\tau,\eps}(x,y)+q(x,y)^2\big)+s_\tau\Big].
\end{equation*}
By Lemma~\ref{lem:doublehit}(b)--(d) and \eqref{diag}, the right-hand side is at most $C\,C_N[C_dc_d(\xi+K\sqrt\eps/\eta)+C_{d,\xi}\theta]+o_\tau(1)$ outside a set of $\X_{\tau,\eps}$ of negligible probability, for every $\theta>0$.

\medskip\noindent
The bounds obtained in I--II settle the observation made below \eqref{appr1}, with one modification: the error bound holds in integrated form, $\int_{\Lambda_N}\dd z\,\Theta^{K,\zeta,\eta}(z,\X_{\tau,\eps})\to0$ as $\tau\to\infty$, $\eps\downarrow0$, $\eta\downarrow0$, followed by $\xi\downarrow0$, outside a set of $\X_{\tau,\eps}$ of negligible probability, which is all that is needed when the result is transferred to integrals against $\widehat L^{(1),K,\zeta,\eta}_{\tau,\eps}(\dd z)$ via Corollary~\ref{cor:Lxvsx}, as in Step~8. (Since $\xi$ only enters the error terms, it can be chosen depending on $\delta$ at the start.)

\medskip\noindent
{\bf 8.}
We next compute the expectations defined in \eqref{keyexpec}, which are the same except for an error term in the exponent. Write $\widehat{L}_{\tau,\eps}^{(1),K,\zeta,\eta}$ for the trimmed version of the empirical measure $\widehat{L}_{\tau,\eps}^{(1)}$ defined by (see \eqref{hatLtauepsdef} in Appendix~\ref{appstabmol})
\begin{equation*}
\widehat{L}_{\tau,\eps}^{(1)}(\dd z) = \frac{1}{\tau/\varepsilon} \sum_{i=1}^{\tau/\varepsilon}
\Pi_{\beta _{(i-1)\varepsilon},\beta_{i\varepsilon}}^{\tau,\varepsilon}(\dd z)
= \int_{\Lambda_N \times \Lambda_N}  L_{\tau,\varepsilon}^{(2)}(\dd x,\dd y)\,\Pi_{x,y}^{\tau,\varepsilon}(\dd z),
\end{equation*}
where $\Pi_{x,y}^{\tau,\varepsilon}$ is the law of the auxiliary Brownian motion that has \emph{locally escaped} from the Brownian bridge of length $\eps$ starting at $x$ and ending at $y$. Note that
\begin{equation*}
\frac{1}{\tau/\eps} \sum_{i=1}^{\tau/\eps} (\bar\P_{\Pi_i^{\zeta,\delta}} \otimes
\P_{\tau,\eps})\left(\bar{\beta}_{[0,\infty)} \cap W_{\tau,\eps}^{K,\zeta} = \emptyset \right)
= \int_{\Lambda_N} \widehat{L}_{\tau,\eps}^{(1),K,\zeta,\eta}(\dd z)\,
\E_{\tau,\eps}\big(\bar\P_z(\bar\tau_{W_{\tau,\eps}^{K,\zeta,\eta}} = \infty)\big),
\end{equation*}
(with $W^{K,\zeta}_{\tau,\eps}$ replaced by $W^{K,\zeta,\eta}_{\tau,\eps}$ and $J^K_{\tau,\eps}$ by $J^{K,\zeta,\eta}_{\tau,\eps}$ in the left-hand side, and with $\widehat L^{(1),K,\zeta,\eta}_{\tau,\eps}$ defined as in \eqref{hatLtauepsdef} with the sum restricted to $i\in J^{K,\zeta,\eta}_{\tau,\eps}$), the left-hand side being the quantity that appears in Proposition~\ref{prop:condaverep1}.

We first explain how to dispose of the error terms in Lemma~\ref{lem:equi}. Write $x_k=\bar\beta_{\sigma^\eta_k}$, $k\in\N_0$. Since $\Pi^{B_\eta(x)}(x,y)=|\partial B_\eta(x)|^{-1}$, the conditional expectation $\E_{\tau,\eps}(\hat p^{K,\zeta,\eta}_{\tau,\eps}(x,y))$ equals $|\partial B_\eta(x)|$ times the density, with respect to $\sigma(\dd y)$, of the left-hand side in Lemma~\ref{lem:equi}. Let $A$ be as in Step 6, and put
\begin{equation*}
A^{\mathrm{main}} = (1-2\zeta)\,c_d \sum_{k\in\N_0} |\partial B_\eta(x_k)|\,\mathcal{F}^{K,\zeta,\eta}_{\tau,\eps}(x_k,x_{k+1}).
\end{equation*}
By Lemma~\ref{lem:doublehit}(a) and Lemma~\ref{lem:equi},
\begin{equation*}
\begin{aligned}
&\big(\underline{c}\,A^{\mathrm{main}} - E_-\big)^+ \leq A \leq \bar{c}\,A^{\mathrm{main}} + E_+,\\
&E_\pm = \sum_{k\in\N_0} |\partial B_\eta(x_k)|\,\Big(e^{(1),(2)}_{\tau,\eps}(x_k,x_{k+1}) + o_\tau(1)\,1_{\{x_k\in\Lambda_{N+2}\}}\Big)
+ 1_{\{-\}}\sum_{k\in\N_0}e^{(3)}_{\tau,\eps}(x_k,x_{k+1}),
\end{aligned}
\end{equation*}
where $\underline{c},\bar{c} = 1+O(K/L)+o_\tau(1)$, $E_+$ carries $e^{(1)}$ and $E_-$ carries $e^{(2)}$ and $e^{(3)}$. (All terms vanish unless $x_k\in\Lambda_{N+2}$, because the excursions live in $\Lambda_N$.) Since $a\mapsto\ee^{-a}$ is $1$-Lipschitz and decreasing on $[0,\infty)$, it follows that
\begin{equation*}
\bar\E_z\big(\ee^{-\bar c A^{\mathrm{main}}}\big) - \bar\E_z(E_+)
\leq \bar\E_z\big(\ee^{-A}\big)
\leq \bar\E_z\big(\ee^{-\underline{c} A^{\mathrm{main}}}\big) + \bar\E_z(E_-).
\end{equation*}
Given $(\bar\beta_s)_{s\leq\sigma^\eta_k}$, the point $x_{k+1}$ has law $\Pi^{B_\eta(x_k)}(x_k,y)\,\sigma(\dd y) = |\partial B_\eta(x_k)|^{-1}\sigma(\dd y)$. Hence $\bar\E_z(E_\pm) \leq \bar\E_z\big(\sum_{k\in\N_0} \bar e_{\tau,\eps}(x_k)\big) + o_\tau(1)\,\bar\E_z\big(|\{k\in\N_0\colon\,x_k\in\Lambda_{N+2}\}|\big)$ with $\bar e_{\tau,\eps}(x)=\int_{\partial B_\eta(x)} \sigma(\dd y)\,e_{\tau,\eps}(x,y)$. The transition kernel of $(x_k)_{k\in\N_0}$ (the uniform distribution on $\partial B_\eta(\cdot)$) is symmetric with respect to Lebesgue measure, and $\sup_{x\in\Lambda_N} \bar\E_x(|\{k\in\N_0\colon\,x_k\in\Lambda_{N+2}\}|)\leq C_N\eta^{-2}$. Therefore, by \eqref{equiavg},
\begin{equation*}
\begin{aligned}
\int_{\Lambda_N}\dd z\,\bar\E_z(E_\pm)
&\leq \int_{\R^d} \dd x\,\bar e_{\tau,\eps}(x)\,\bar\E_x\big(|\{k\in\N_0\colon\,x_k\in\Lambda_{N+2}\}|\big)
+ o_\tau(1)\,|\Lambda_N|\,C_N\eta^{-2}\\
&\leq C_{d,N}\,c_d\,L\,\eta^{-1}\sqrt{\eps} + o_\tau(1),
\end{aligned}
\end{equation*}
uniformly in $\X_{\tau,\eps}$. This tends to zero as $\tau\to\infty$ followed by $\eps\downarrow0$, for fixed $K,L,\zeta,\eta$. The additional term $\sum_k e^{(3)}_{\tau,\eps}(x_k,x_{k+1})$ in $E_-$ is handled in the same way: by the symmetry of the transition kernel of $(x_k)_{k\in\N_0}$ and Lemma~\ref{lem:doublehit}(b),(d), its expectation integrated over $z\in\Lambda_N$ is at most $C_N[C_dc_d(\xi+K\sqrt\eps/\eta)+C_{d,\xi}\theta]$ outside a negligible set of $\X_{\tau,\eps}$, which tends to zero as $\tau\to\infty$, $\eps\downarrow0$, $\eta\downarrow0$ and then $\xi\downarrow0$. Corollary~\ref{cor:Lxvsx}, applied with $H^{(1)}_z=\bar\E_z(\ee^{-A})$ and $H^{(2)}_z$ the corresponding upper or lower bound $\bar\E_z(\ee^{-\underline{c}A^{\mathrm{main}}})$ or $\bar\E_z(\ee^{-\bar cA^{\mathrm{main}}})$ (all with values in $[0,1]$), transfers this to the integral against $\widehat{L}^{(1),K,\zeta,\eta}_{\tau,\eps}(\dd z)$. (Here $H^{(1)},H^{(2)}$ depend on $\eps$, and \eqref{assH} is to be read with $\lim_{\eta\downarrow0}\limsup_{\eps\downarrow0}\limsup_{\tau\to\infty}$; the proof of Corollary~\ref{cor:Lxvsx} is unchanged.) Recalling \eqref{esc1}, \eqref{E1repr2} and \eqref{sandwich}, we have therefore shown the following lemma.

\begin{lemma}
\label{lem:interrepr}
Fix $K,\zeta>0$. Then, for every $\delta>0$,
\begin{equation*}
\begin{aligned}
&\lim_{\eta \downarrow 0} \limsup_{\eps \downarrow 0} \limsup_{\tau \to \infty}
\frac{1}{\tau} \log \P\bigg(\bigg|\int_{\Lambda_N} \widehat{L}_{\tau,\eps}^{(1),K,\zeta,\eta}(\dd z)\,
\E_{\tau,\eps}\big(\bar\P_z(\bar\tau_{W_{\tau,\eps}^{K,\zeta,\eta}} = \infty)\big)\\
&\quad - \int_{\Lambda_N} \widehat{L}_{\tau,\eps}^{(1),K,\zeta,\eta}(\dd z)\,
\bar{\E}_z\Big(\exp\Big(-[1+O(K/L)]\,(1-2\zeta)\,c_d \sum_{k=0}^{\mathfrak{K}_\eta}
F^{K,\zeta,\eta}_{\tau,\eps}\big(\bar\beta_{\sigma^\eta_k},\bar\beta_{\sigma^\eta_{k+1}}\big)\Big)\Big)\bigg|
\geq \delta\bigg)\\
&= -\infty,
\end{aligned}
\end{equation*}
for every $L\geq 4K$, with
\begin{equation}
\label{Frepr}
F^{K,\zeta,\eta}_{\tau,\eps}(x,y) = |\partial B_\eta(x)| \int_{B_\eta(x)} \widetilde L^{(1),K,\zeta,\eta}_{\tau,\eps}(\dd z')\,
G^{B_\eta(x)}(x,z')\,\Pi^{B_\eta(x)}(z',y).
\end{equation}
\end{lemma}

\noindent
Note that, in accordance with Lemma~\ref{lem:equi}, the integral in \eqref{Frepr} is over the measure $\widetilde{L}^{(1),K,\zeta,\eta}_{\tau,\eps}$ defined in \eqref{tildeLdef}, which puts weight $\P_{\tau,\eps}(i\in J^{K,\zeta,\eta}_{\tau,\eps})$ on the midpoint $\gamma_i$, while the final expression must be in terms of $L^{(1),K,\zeta,\eta}_{\tau,\eps}$, which puts weight $1_{\{i\in J^{K,\zeta,\eta}_{\tau,\eps}\}}$ on the skeleton point $\beta_{(i-1)\eps}$. The two measures are close in the bounded Lipschitz metric $d_{\rm BL}$ (defined as in Appendix~\ref{appstabmol}, for sub-probability measures on $\Lambda_N$):
\begin{equation}
\label{tildeLvsL}
\lim_{\eps\downarrow0}\limsup_{\tau\to\infty}\frac1\tau\log\P\Big(d_{\rm BL}\big(\widetilde L^{(1),K,\zeta,\eta}_{\tau,\eps},L^{(1),K,\zeta,\eta}_{\tau,\eps}\big)\geq\delta\Big)=-\infty
\qquad\forall\,\delta>0.
\end{equation}
Indeed, let $\breve L=\frac{1}{\tau/\eps}\sum_i 1_{\{i\in J^{K,\zeta,\eta}_{\tau,\eps}\}}\delta_{\gamma_i}$. Since $|\gamma_i-\beta_{(i-1)\eps}|\leq\frac12K\sqrt\eps$ for $i\in J^K_{\tau,\eps}$, we have the bound $d_{\rm BL}(\breve L,L^{(1),K,\zeta,\eta}_{\tau,\eps})\leq\frac12K\sqrt\eps$. Moreover, the goodness of excursion $i$ is determined by $\X_{\tau,\eps}$ (recall \eqref{chidef}), and, given $\X_{\tau,\eps}$, the events $\{i\in J^K_{\tau,\eps}\}$ are independent (recall Remark~\ref{rem:Jprob}). Hence, for every $f$ with $\|f\|_\infty\leq1$, $\int f\,\dd(\breve L-\widetilde L^{(1),K,\zeta,\eta}_{\tau,\eps})$ is an average of $\tau/\eps$ conditionally independent centred random variables with values in $[-1,1]$, so that by Hoeffding's inequality it exceeds $\delta$ in absolute value with probability at most $2\exp[-\delta^2(\tau/\eps)/2]$. Since the unit ball of bounded Lipschitz functions on $\Lambda_N$ is compact in the supremum norm (Arzel\`a-Ascoli), a finite $\frac14\delta$-net reduces $d_{\rm BL}$ to finitely many such $f$, and \eqref{tildeLvsL} follows.

Because the kernel $G^{B_\eta(x)}(x,z)\,\Pi^{B_\eta(x)}(z,y)$ in \eqref{Frepr} is singular at $z=x$ and as $z\to y$, \eqref{tildeLvsL} does not control $F^{K,\zeta,\eta}_{\tau,\eps}$ directly. Therefore the replacement of $\widetilde L^{(1),K,\zeta,\eta}_{\tau,\eps}$ by $L^{(1),K,\zeta,\eta}_{\tau,\eps}$ is carried out in the proof of Lemma~\ref{Lem_Rotations} below, after the $\rho$-truncation of Step~9, where the kernel is bounded and Lipschitz in $z$ for fixed $\eta,\rho$.

In order to analyse \eqref{Frepr}, we go through a number of \emph{simplifications} of the integral that become sharp in the limit as $\tau\to\infty$, $\eps \downarrow 0$, $\eta \downarrow 0$ (in this order). These simplifications are stated in Lemmas~\ref{Le_rotations}--\ref{lem:finalrepr} below. In Steps 9--11 below, the parameters $K,\zeta,\eta$ are suppressed from the notation by writing $\widehat{L}_{\tau,\eps}^{(1)},L^{(1)}_{\tau,\eps}$ instead of $\widehat{L}_{\tau,\eps}^{(1),K,\zeta,\eta},L^{(1),K,\zeta,\eta}_{\tau,\eps}$.

\medskip\noindent
{\bf 9.}
Our goal in Steps 9--11 is to simplify the expression in Lemma~\ref{lem:interrepr} by integrating out the Poisson kernel and the Green kernel. For $x\in\Lambda_N,\ y\in\partial B_{\eta}(x)$ and a \emph{probability measure} $\mu$ on $\Lambda_N$, define
\begin{equation}
\label{Fetadef}
F^{\eta}(x,y,\mu) = \eta^{-2} \int_{\Lambda_N} \mu(\dd z)\,1_{B_{\eta}(x)}(z)\,G^{B_{\eta}(0)}(z-x)\,
\Pi^{B_\eta(x)}(z,y)
\end{equation}
with $\Pi^{B_\eta(x)}(z,y) = \bar\P_{z}(\bar{\beta}(\sigma_{B_{\eta}(x)}) \in \dd y)/\sigma_{\eta}$, where $\sigma_{B_{\eta}(x)}$ is the first exit time from $B_{\eta}(x)$ and $\sigma_{\eta}$ is the \emph{unnormalised} surface measure on $\partial B_{\eta}(x)$. Also define the truncation
\begin{equation*}
F^{\eta,\rho}(x,y,\mu) = \eta^{-2} \int_{\Lambda_N} \mu(\dd z) \,\gamma^{\eta,\rho}(z-x)\,\Pi^{B_\eta(x)}(z,y),
\end{equation*}
where
\begin{equation}
\label{gamdef}
\gamma^{\eta,\rho}(x) =\left\{
\begin{array}{ll}
G^{B_{\eta}(0)}(x),  &\vert x\vert \geq \rho\eta,\\
G^{B_{\eta}(0)}(\rho\eta\,e),  &\vert x\vert < \rho\eta,
\end{array}
\right.
\end{equation}
and $e$ is an arbitrary unit vector (note that $G^{B_{\eta}(0)}$ is rotationally invariant). For fixed $\rho$, $\gamma^{\eta,\rho}$ is a Lipschitz-continuous function. We need a rescaling of $\Pi^{B_\eta(x)}$, namely, for $x \in \Lambda_N$ and $y\in S^{d-1}$, put
\begin{equation*}
\widehat{\Pi}^{B_\eta(x)}(z,y) = | S^{d-1}| \eta^{d-1}\Pi^{B_\eta(x)}(z,x+\eta y) = \widehat{\Pi}^{\eta}(z-x,y),
\end{equation*}
where $\widehat{\Pi}^{\eta} = \widehat{\Pi}^{B_\eta(0)}$ and, for a \emph{probability measure} $\mu$ on $\Lambda_N$,
\begin{equation*}
\widehat{F}^{\eta,\rho}(x,y,\mu) = \eta^{-2} \int_{\Lambda_N} \mu(\dd z)\,\gamma^{\eta,\rho}(z-x)\,\widehat{\Pi}^{B_\eta(x)}(z,y).
\end{equation*}
Note that, for $z\in B_{\eta}(x)$, $\widehat{\Pi}^{B_\eta(x)}(z,y)$ is a probability density on $S^{d-1}$ with respect to the
\emph{normalised} surface measure $\sigma$ on $S^{d-1}$. For any $\mu$,
\begin{equation}
\label{rho_truncation}
\begin{aligned}
\|\widehat{F}^{\eta,0}(\cdot,\cdot,\mu) - \widehat{F}^{\eta,\rho}(\cdot,\cdot,\mu) \|_{1}
&= \eta^{-2} \int_{\Lambda_N} \dd x \int_{\Lambda_N} \mu(\dd z)\,[\gamma^{\eta,0} - \gamma^{\eta,\rho}](z-x)\\
&\leq c_{1} \eta^{-2} \int_{\Lambda_N} \dd x \int_{\Lambda_N} \mu(\dd z)\,
1_{\vert x-z\vert \leq \rho\eta} \vert x-z\vert^{-(d-2)}
\leq c_{1}\rho^{2},
\end{aligned}
\end{equation}
where $\Vert\cdot\Vert_{1}$ is the $L^1$-norm with respect to $\dd x \otimes\sigma$. The following lemma compares $\widehat{F}^{\eta,0}(\cdot,\cdot,\mu)$ with
\begin{equation*}
\Phi^{\eta,\rho}(x,\mu)  =\int_{S^{d-1}} \sigma(\dd y)\,\widehat{F}^{\eta,\rho}(x,y,\mu)
= \eta^{-2} \int_{\Lambda_N} \mu(\dd z)\,\gamma^{\eta,\rho}(z-x).
\end{equation*}
Abbreviate $\widehat{F}^{\eta} = \widehat{F}^{\eta,0}$ and $\Phi^{\eta} =\Phi^{\eta,0}$.

\begin{lemma}
\label{Le_rotations}
For any $\delta>0$,
\begin{equation*}
\lim_{\eta \downarrow 0} \limsup_{\eps \downarrow 0} \limsup_{\tau\to\infty}
\frac{1}{\tau} \log\P\left(\|\widehat{F}^{\eta}
(\cdot,\cdot,L_{\tau,\eps}^{(1)}) - \Phi^{\eta}(\cdot,L_{\tau,\eps}^{(1)})
\|_{1}\geq\delta\right) = - \infty.
\end{equation*}
\end{lemma}

\begin{proof}
Note that $\int_{\Lambda_N} L_{\tau,\eps}^{(1)}(\dd x) \leq 1$ because of the truncation enforced by the parameters $K,\zeta,\eta$. For the required estimate, however, it suffices to pretend that $L_{\tau,\eps}^{(1)}$ is normalised. (For more details, see part b of the proof of Lemma~\ref{lem:cglim} below.)

Given $\delta>0$, we choose $\rho$ such that $c_{1}\rho^{2}\leq \tfrac13\delta$ with $c_{1}$ from \eqref{rho_truncation}. It suffices to prove that
\begin{equation*}
\lim_{\eta \downarrow 0} \limsup_{\eps \downarrow 0} \limsup_{\tau\to\infty}
\frac{1}{\tau} \log\P\left(\|\widehat{F}^{\eta,\rho}(L_{\tau,\eps}^{(1)})
-\Phi^{\eta,\rho}(L_{\tau,\eps}^{(1)})\|_{1} \geq \tfrac13\delta\right)  = -\infty.
\end{equation*}
To do so it will be convenient to normalise $\gamma$ to a probability density. To that end, put
\begin{equation*}
\widehat{\gamma}^{\eta,\rho}(u) = C_{\eta,\rho}\eta^{-2}\gamma^{\eta,\rho}(u),
\end{equation*}
where $C_{\eta,\rho}>0$ is chosen such that $\widehat{\gamma}^{\eta,\rho}$ is a probability density with respect to the Lebesgue measure. Note that $C_{\eta,\rho}$ is bounded away from $0$ and $\infty$ for $\eta$ small and $0 < \rho \leq \tfrac12$. We replace $\tfrac13\delta$ above by $\delta$ for notational reasons. The proof comes in 6 Steps, labelled a--f.

\medskip\noindent
{\bf a.} Compute
\begin{equation*}
\begin{aligned}
&\|\widehat{F}^{\eta,\rho}(\cdot,\cdot,L_{\tau,\eps}^{(1)})
- \Phi^{\eta,\rho}(\cdot,L_{\tau,\eps}^{(1)})\|_{1}\\
&= \sup_{\| g\|_{\infty}\leq1}
\int_{\Lambda_N} \dd x \int_{S^{d-1}} \sigma(\dd y)\,g(x,y)\left[\widehat{F}^{\eta,\rho}(x,y,L_{\tau,\eps}^{(1)})
-\int_{S^{d-1}} \sigma(\dd z)\,\widehat{F}^{\eta,\rho}(x,z,L_{\tau,\eps}^{(1)})\right]\\
&= C_{\eta,\rho}^{-1} \sup_{\Vert g\Vert_{\infty} \leq 1} \
\int_{\Lambda_N} \widehat{g}_{\eta,\rho}(z)\,L_{\tau,\eps}^{(1)}(\dd z),
\end{aligned}
\end{equation*}
where
\begin{equation*}
\widehat{g}_{\eta,\rho}(z) = \int_{\Lambda_N} \dd x \int_{S^{d-1}} \sigma(\dd y)\, g(x,y)\,
\widehat{\gamma}^{\eta,\rho}(z-x)\, \widehat{\Pi}^{\eta}(z-x,y)
- \int_{\Lambda_N} \dd x \int_{S^{d-1}} \sigma(\dd y)\, g(x,y)\,\widehat{\gamma}^{\eta,\rho}(z-x).
\end{equation*}
We can disregard $C_{\eta,\rho}$ in what follows and pretend that $C_{\eta,\rho}=1$. We can also write
\begin{equation*}
\int_{\Lambda_N} \widehat{g}_{\eta,\rho}(z)\,L_{\tau,\eps}^{(1)}(\dd z)
= \int_{\Lambda_N} \dd x \int_{S^{d-1}} \sigma(\dd y)\,g(x,y)\,\left[\ell_{\eta,\rho}^{(1)}(x,y,L_{\tau,\eps}^{(1)})
- \ell_{\eta,\rho}^{(2)}(x,L_{\tau,\eps}^{(1)})\right],
\end{equation*}
where, for a probability measure $\mu$ on $\Lambda_N$,
\begin{equation*}
\begin{array}{llll}
&\ell_{\eta,\rho}^{(2)}(x,\mu)
=\left(\mu\ast\widehat{\gamma}^{\eta,\rho}\right)(x), &x\in\Lambda_N,\\[0.2cm]
&\ell_{\eta,\rho}^{(1)}(x,y,\mu)
= \int_{\Lambda_N} \mu(\dd z)\,\widehat{\gamma}^{\eta,\rho}(z-x)\,\widehat{\Pi}^{\eta}(z-x,y),
&(x,y) \in \Lambda_N \times S^{d-1}.
\end{array}
\end{equation*}
Evidently,
\begin{equation}
\|\ell_{\eta,\rho}^{(i)}(\mu) - \ell_{\eta,\rho}^{(i)}(\mu^{\prime})
\|_{1} \leq \| \mu-\mu^{\prime}\|_{\operatorname*{tv}},\qquad i=1,2.
\label{bound_ll}
\end{equation}

\medskip\noindent
{\bf b.}
For $g$ with $\Vert g\Vert_{\infty}\leq1$, we easily see that
\begin{equation}
\| \widehat{g}_{\eta,\rho}\|_{\infty} \leq c_{2}(\rho,\eta) < \infty.
\label{g_hat_bound}
\end{equation}
We also need
\begin{equation}
\| \nabla\widehat{g}_{\eta,\rho}\|_{\infty} \leq c_{3}(\rho,\eta)  < \infty,
\label{grad_g_hat_bound}
\end{equation}
for which it suffices to prove the following:
\begin{align}
\|\nabla\widehat{\gamma}^{\eta,\rho}\|_{\infty}
&<\infty, \label{der1}\\
\sup_{z,x} \int_{S^{d-1}} \sigma(\dd y)\,\widehat{\Pi}^{\eta}(z-x,y)
&<\infty, \label{der2}\\
\sup_{z,x}\widehat{\gamma}^{\eta,\rho}(z-x) \int_{S^{d-1}} \sigma(\dd y)\,|\nabla_{z}\widehat{\Pi}^{\eta}(z-x,y)|
&<\infty. \label{der3}
\end{align}
Since we do not have to care about how $c_{3}$ depends on $\eta$ and $\rho$, we may assume that $\eta=1$ and not care for any other constants. We can also take $x=0$. By \eqref{Greendef}, $\widehat{\gamma}^{1,\rho}$ is differentiable with bounded derivative and therefore \eqref{der1} is evident. By \eqref{Poissondef}, for \eqref{der2} we have to check (ignoring constants) that
\begin{equation*}
(1-\vert z\vert^{2}) \int_{S^{d-1}} \sigma(\dd y)\, \frac{1}{\vert z-y\vert^{d}}
= (1- \vert z\vert^{2})\, O((1-\vert z\vert)^{-1}),
\end{equation*}
which is bounded on $z\in B_{1}$. For \eqref{der3} we use
\begin{align*}
\nabla_{z} \left(\frac{1-\vert z\vert^{2}}{\vert z-y\vert^{d}}\right)
&= - 2\,\frac{z}{\vert z-y\vert^{d}} - d\,\frac{1-\vert z\vert^{2}}{\vert z-y\vert^{d+2}}(z-y),\\
\int_{S^{d-1}} \sigma(\dd y)\,\left| \nabla_{z}\left(\frac{1-\vert z\vert^{2}}{\vert z-y\vert^{d}}\right)\right|
&\leq C\left(1-\vert z\vert\right)^{-1},
\end{align*}
and, since $\widehat{\gamma}^{1,\rho}(z) = O(1-\vert z\vert)$ for $\vert z\vert <1$, the claim follows.

\medskip\noindent
{\bf c.}
Using \eqref{g_hat_bound} and \eqref{grad_g_hat_bound}, we see that, for fixed $\rho,\eta$, $g \mapsto \widehat{g}_{\eta,\rho}$ is a compact mapping from the space of bounded measurable functions on $\Lambda_N \times S^{d-1}$ to the space of bounded measurable functions on $\Lambda_N$. Therefore there exists a finite collection of functions $\widehat{g}_{i,\eta,\rho}$ in the image with $\Vert \widehat{g}_{i,\eta,\rho}\Vert_{\infty} \leq c_2(\rho,\eta)$, $1 \leq i \leq \mathcal{N}$, such that
\begin{equation*}
\sup_{\Vert g\Vert_{\infty} \leq 1}
\min_{1 \leq i \leq \mathcal{N}} \|\widehat{g}_{\eta,\rho}-\widehat{g}_{i,\eta,\rho}\| _{\infty} \leq \tfrac13\delta,
\end{equation*}
where $\mathcal{N}=\mathcal{N}(\rho,\eta,\delta)$. We have
\begin{align*}
\P\left(\|\widehat{F}^{\eta,\rho}(L_{\tau,\eps}^{(1)})
- \Phi^{\eta,\rho}(L_{\tau,\eps}^{(1)})\|_{1} \geq \delta\right)
&\leq \P\left(\max_{1 \leq i \leq \mathcal{N}} \int_{\Lambda_N} \widehat{g}_{i,\eta,\rho}(z)\,L_{\tau,\eps}^{(1)}(\dd z)
\geq \tfrac13 \delta\right) \\
&\leq \mathcal{N} \max_{1 \leq i \leq \mathcal{N}} \P\left(\int_{\Lambda_N} \widehat{g}_{i,\eta,\rho}(z)\,
L_{\tau,\eps}^{(1)}(\dd z) \geq \tfrac13\delta\right),
\end{align*}
and therefore
\begin{equation*}
\begin{aligned}
&\limsup_{\tau\to\infty} \frac{1}{\tau} \log\P\left(\|\widehat{F}^{\eta,\rho}(L_{\tau,\eps}^{(1)})
-\Phi^{\eta,\rho}(L_{\tau,\eps}^{(1)})\|_{1} \geq \delta\right)\\
&\qquad \leq \limsup_{\tau\to\infty} \max_{1 \leq i \leq \mathcal{N}} \frac{1}{\tau}
\log\P\left(\int_{\Lambda_N} \widehat{g}_{i,\eta,\rho}(z)\,L_{\tau,\eps}^{(1)}(\dd z) \geq \tfrac13\delta\right)\\
&\qquad \leq\sup_{\Vert g\Vert_{\infty} \leq 1} \limsup_{\tau\to\infty} \frac{1}{\tau}
\log\P\left(\int_{\Lambda_N} \widehat{g}_{\eta,\rho}(z)\,L_{\tau,\eps}^{(1)}(\dd z) \geq \tfrac13\delta\right).
\end{aligned}
\end{equation*}
We next prove that for any $M>0$ we can find $\eps_{0}(M,\delta)$ and $\eta_{0}(M,\delta)$ such that, for any
$\Vert g\Vert_{\infty} \leq 1$, $0<\eps\leq\eps_{0}$ and $0<\eta\leq\eta_{0}$,
\begin{equation*}
\limsup_{\tau\to\infty} \frac{1}{\tau} \log\P\left(\int_{\Lambda_N} \widehat {g}_{\eta,\rho}(z)\,
L_{\tau,\eps}^{(1)}(\dd z) \geq \tfrac13\delta\right) \leq -M.
\end{equation*}
Indeed, for any $\zeta>0$,
\begin{equation}
\frac{1}{\tau} \log\P\left(\int_{\Lambda_N} \widehat{g}_{\eta,\rho}(z)\,
L_{\tau,\eps}^{(1)}(\dd z) \geq \tfrac13\delta\right)
\leq\frac{1}{\tau} \log\E\left(\exp\left[\zeta\tau\int_{\Lambda_N} \widehat{g}_{\eta,\rho}(z)\,
L_{\tau,\eps}^{(1)}(\dd z)\right]\right)  -\zeta\tfrac13\delta.
\label{rot_2}
\end{equation}
We choose $\zeta$ so large that $\zeta\tfrac13\delta \geq 2M$, to get
\begin{equation}
\label{rot_3}
\begin{aligned}
&\limsup_{\tau\to\infty} \frac{1}{\tau} \log\E\left(\exp\left[\zeta\tau\int_{\Lambda_N}
\widehat{g}_{\eta,\rho}(z)\,L_{\tau,\eps}^{(1)}(\dd z)\right]\right)\\
&\leq \sup\left[\zeta\int_{\Lambda_N} \widehat{g}_{\eta,\rho}(z)\,\mu(\dd z)-\widetilde{I}_{\eps}(\mu)\right]
\leq \Big[\sup_{\widetilde{I}_{\eps}(\mu) \leq 2\zeta} \zeta \int_{\Lambda_N} \widehat{g}_{\eta,\rho}(z)\,\mu(\dd z)\Big] \vee 0
\end{aligned}
\end{equation}
with
\begin{equation*}
\widetilde{I}_{\eps} = \eps^{-1}I_{\eps}^{(1)},
\end{equation*}
where $I_{\eps}^{(1)}$ is the rate function in \eqref{I1I2marg}, i.e., that of a random walk with jump distribution $\phi_{\eps}=p_\eps$, the Gaussian transition density at time $\eps$ (see \cite[Lemma 2.2] {DV75II}). The last inequality holds because
\begin{equation*}
\begin{aligned}
\int_{\Lambda_N} \widehat{g}_{\eta,\rho}(z)\,\mu(\dd z)
&= \int_{\Lambda_N} \dd x \int_{S^{d-1}} \sigma(\dd y)\,g(x,y)\,\left[\ell_{\eta,\rho}^{(1)}(\mu,x,y)
- \ell_{\eta,\rho}^{(2)}(\mu,x)\right]\\
&\leq 2 \int_{\Lambda_N} \dd x \int_{\Lambda_N} \mu(\dd z)\, \widehat{\gamma}^{\eta,\rho}(\vert z-x\vert) \leq 2.
\end{aligned}
\end{equation*}

\medskip\noindent
{\bf d.}
Next observe that, for $\widetilde{I}_{\eps}(\mu) \leq 2\zeta$, using subadditivity of the function $s \mapsto I_{s}(\mu)$ (see \cite[Eq.~(2.85)]{vdBBdH01}) and \eqref{bound_ll} with $s=2^{k}\eps$, we get
\begin{equation*}
\| \ell_{\eta,\rho}^{(i)}(\mu)
-\ell_{\eta,\rho}^{(i)}(\mu\ast\phi_{s})\| _{1}
\leq \| \mu-\mu\ast\phi_{s}\|_{\operatorname*{tv}} \leq 8\sqrt{s\widetilde{I}_{s}(\mu)}
\leq 8\sqrt{s\widetilde{I}_{\eps}(\mu)}
\leq 8\sqrt{2s\zeta},\qquad i=1,2,
\end{equation*}
where the last inequality follows from \cite[Lemmas 3.1 and 4.1]{DV75II}. (Near $\partial\Lambda_N$, the reflected kernel must be used instead of the unreflected kernel, but this perturbation is harmless and will be ignored.) We now choose
\begin{equation*}
\eps_{0}(\delta,M) = \frac{1}{256\,\zeta^{3}}.
\end{equation*}
For any $0<\eps\leq\eps_{0}$, we choose $k$ to be the largest natural number such that
\begin{equation*}
8\sqrt{2^{k+1}\eps\zeta}\leq\zeta^{-1},
\end{equation*}
so that
\begin{equation}
\sup_{\widetilde{I}_{\eps}(\mu) \leq 2\zeta} \|\ell_{\eta,\rho}^{(i)}(\mu)
- \ell_{\eta,\rho}^{(i)}(\mu\ast\phi_{s})\|_{1}
\leq \|\mu-\mu\ast\phi_{s}\|_{\operatorname*{tv}}
\leq \frac{1}{\zeta}.
\label{rot_5}
\end{equation}
In particular, if we choose $s = 2^{k}\eps$, then
\begin{equation*}
\|\ell_{\eta,\rho}^{(i)}(\mu) - \ell_{\eta,\rho}^{(i)}(\mu\ast\phi_{s})\|_{1}
\leq \zeta^{-1},\qquad i=1,2.
\end{equation*}
Note that $s$ depends only marginally on $\eps$, but does depend on $\zeta$. In fact,
\begin{equation*}
\frac{1}{256\,\zeta^{3}} \leq s \leq \frac{1}{128\,\zeta^{3}}.
\end{equation*}

\medskip\noindent
{\bf e.}
We next show that, for any $\zeta$ and $s$ satisfying the latter relation, there exists an $\eta_{0}(\zeta) =\eta_{0}(M,\delta)$ such that
\begin{equation*}
\|\ell_{\eta,\rho}^{(1)}(\mu\ast\phi_{s}) - \ell_{\eta,\rho}^{(2)}(\mu\ast\phi_{s})\|_{1}
\leq \frac{1}{\zeta}, \qquad \eta\leq\eta_{0},
\end{equation*}
(for $\rho \leq \tfrac12$ fixed) uniformly in the probability measure $\mu$. By convexity of $\Vert\cdot\Vert_{1}$, it suffices to prove this for $\mu$ a one-point measure and so, in fact, it suffices to show that, for any $s>0$,
\begin{equation}
\|\ell_{\eta,\rho}^{(1)}(\phi_{s}) - \ell_{\eta,\rho}^{(2)}(\phi_{s})\|_{1}
\leq \frac{1}{\zeta}
\label{rot_4}
\end{equation}
for small enough $\eta$, which we do below. Note that \eqref{rot_5}--\eqref{rot_4} imply that, for $\eps\leq\eps_{0}$ and $\eta\leq\eta_{0}$,
\begin{equation*}
\sup_{\widetilde{I}_{\eps}(\mu) \leq 2\zeta}
\zeta \int_{\Lambda_N} \widehat{g}_{\eta,\rho}(z)\,\mu(\dd z) \leq 3.
\end{equation*}
Since we may assume that $M \geq3$, we obtain from \eqref{rot_2}--\eqref{rot_3} and $\zeta\tfrac13\delta \geq 2M$ that
\begin{equation*}
\limsup_{\tau\to\infty} \frac{1}{\tau} \log\P\left(\int_{\Lambda_N} \widehat{g}_{\eta,\rho}(z)\,
L_{\tau,\eps}^{(1)}(\dd z) \geq \tfrac13\delta\right)  \leq -M,
\end{equation*}
which completes the proof of Lemma~\ref{Le_rotations}.

\medskip\noindent
{\bf f.} We close by giving the proof of \eqref{rot_4}. Define
\begin{equation*}
\bar{\chi}_{s,\eta,\rho}(x)
= \max_{y\in B_{\eta}(x)}\frac{\phi_{s}(y)}{\phi_{s}(x)},
\qquad
\underline{\chi}_{s,\eta,\rho}(x)
= \min_{y\in B_{\eta}(x)}\frac{\phi_{s}(y)}{\phi_{s}(x)}.
\end{equation*}
With $\bar{\gamma}^{\eta,\rho}(r) = \widehat\gamma^{\eta,\rho}(re)$, we have
\begin{align*}
\ell_{\eta,\rho}^{(1)}(\phi_{s},x,y)
&= \int_{\Lambda_N} \dd z\,\widehat{\gamma}^{\eta,\rho}(z-x)\, \widehat{\Pi}^{\eta}(z-x,y)\, \phi_{s}(z)\\
&= |S^{d-1}| \int_{0}^{\eta} \dd r\,r^{d-1}\,\bar{\gamma}^{\eta,\rho}(r)
\int_{S^{d-1}} \sigma(\dd \theta)\,\widehat{\Pi}^{\eta}(r\cdot\theta,y)\, \phi_{s}(x+r\theta) \\
&\leq |S^{d-1}|\, \bar{\chi}_{s,\eta,\rho}(x)\,\phi_{s}(x)
\int_{0}^{\eta} \dd r\, r^{d-1}\,\bar{\gamma}^{\eta,\rho}(r) \int_{S^{d-1}} \sigma(\dd \theta)\,\widehat{\Pi}^{\eta}(r\theta,y) \\
&= | S^{d-1}|\, \bar{\chi}_{s,\eta,\rho}(x)\, \phi_{s}(x) \int_{0}^{\eta} \dd r\,r^{d-1}\,
\bar{\gamma}^{\eta,\rho}(r) \\
&= \bar{\chi}_{s,\eta,\rho}(x)\,\phi_{s}(x).
\end{align*}
The second to last equality holds because $\int_{S^{d-1}} \sigma(\dd\theta)\,\widehat{\Pi}^{\eta}(r\cdot\theta,y)$ evidently does not depend on $y\in S^{d-1}$, and $\int_{S^{d-1}} \sigma(\dd y)\,\widehat{\Pi}^{\eta}(r\cdot\theta,y) =1$ for all $r,\theta$. On the other hand,
\begin{align*}
\ell_{\eta,\rho}^{(2)}(\phi_{s},x)
&= \int_{\Lambda_N} \dd y\,\widehat{\gamma}^{\eta,\rho}(x-y)\,\phi_{s}(y)
\geq \underline{\chi}_{s,\eta,\rho}(x)\,\phi_{s}(x), \\
\ell_{\eta,\rho}^{(2)}(\phi_{s},x)
&\leq\bar{\chi}_{s,\eta,\rho}(x)\, \phi_{s}(x).
\end{align*}
Therefore
\begin{equation*}
\ell_{\eta,\rho}^{(1)}(\phi_{s},x,y) - \ell_{\eta,\rho}^{(2) }(\phi_{s},x)
\leq \big(\bar{\chi}_{s,\eta,\rho}(x) - \underline{\chi}_{s,\eta,\rho}(x)\big)\, \phi_{s}(x),
\end{equation*}
and similarly
\begin{equation*}
\ell_{\eta,\rho}^{(1)}(\phi_{s},x,y) - \ell_{\eta,\rho}^{(2)}(\phi_{s},x)
\geq \big(\underline{\chi}_{s,\eta,\rho}(x) - \bar{\chi}_{s,\eta,\rho}(x)\big)\, \phi_{s}(x).
\end{equation*}
It is easily checked that
\begin{align*}
\lim_{\eta \downarrow 0} \int_{\Lambda_N} \dd x\,| \bar{\chi}_{s,\eta,\rho}(x) -1 |\, \phi_{s}(x)
&= 0,\\
\lim_{\eta \downarrow 0} \int_{\Lambda_N} \dd x\,| \underline{\chi}_{s,\eta,\rho}(x) -1 |\, \phi_{s}(x)
& = 0,
\end{align*}
and so the claim in \eqref{rot_4} follows.
\end{proof}

\medskip\noindent
{\bf 10.}
The following lemma shows how Lemma \ref{Le_rotations} can be used to approximate the expression in Lemma~\ref{lem:interrepr}. Recall from Step 8 that $\widehat L^{(1)}_{\tau,\eps}$ is the empirical distribution of the positions of the auxiliary Brownian motion $\bar\beta$, starting from the normalised equilibrium measure on the boundary of the sausage with radius $r_\tau$ and conditioned not to return to the sausage at positive times, when it first exits the sausage with radius $\widehat{r}_\tau$ (see \eqref{hatLtauepsdef}). The factor $\eta^2$ in the exponent comes from the scaling in \eqref{Fetadef}. Define
\begin{equation}
\label{Ketadef}
\mathfrak{K}_\eta = \sup\{k\in\N_0\colon\,\bar{\beta}_{\sigma_{k}^{\eta}} \in \Lambda_{N+1}\}.
\end{equation}

\begin{lemma}
\label{Lem_Rotations}
For any $\delta >0$,
\begin{equation*}
\begin{aligned}
&\lim_{\eta \downarrow 0} \limsup_{\eps \downarrow 0} \limsup_{\tau \to \infty} \frac{1}{\tau} \log\P\Bigg(\int_{\Lambda_N} \widehat{L}^{(1)}_{\tau,\eps}(\dd x)
\Bigg\vert\, \bar{\E}_x\left(\exp\left[-c_{d}\eta^{2}
\sum_{k=0}^{\mathfrak{K}_\eta} \widehat F^{\eta}\big(\bar{\beta}_{\sigma_{k}^{\eta}},
\bar{\beta}_{\sigma_{k+1}^{\eta }},\widetilde L^{(1)}_{\tau,\eps}\big)\right]\right)\\
&\qquad\qquad\qquad\qquad  -\bar{\E}_x\left(\exp\left[-c_{d}\eta^{2}
\sum_{k=0}^{\mathfrak{K}_\eta} \Phi^{\eta}(\bar{\beta}_{\sigma_{k}^{\eta}},
L^{(1)}_{\tau,\eps}\big)\right]\right) \Bigg\vert \geq \delta \Bigg)
= -\infty.
\end{aligned}
\end{equation*}
Here, $\widehat F^\eta(x,y',\mu)$ is evaluated at $y'=\bar\beta_{\sigma^\eta_{k+1}}$, identified with the point $(y'-x)/\eta\in S^{d-1}$. Note that $c_d\,\eta^2\,\widehat F^\eta(x,y',\widetilde L^{(1)}_{\tau,\eps})=c_d\,F^{K,\zeta,\eta}_{\tau,\eps}(x,y')$ with $F$ as in \eqref{Frepr}.
\end{lemma}

\begin{proof}
Note that $\int_{\Lambda_N} \widehat{L}_{\tau,\eps}^{(1)}(\dd x) \leq 1$ because of the truncation enforced by the parameters $K,\zeta,\eta$. For the required estimate, however, it suffices to pretend that $\widehat{L}_{\tau,\eps}^{(1)}$ is normalised. (For more details, see part b of the proof of Lemma~\ref{lem:cglim} below.)

By Corollary \ref{cor:Lxvsx}, it suffices to prove the claim with $\int_{\Lambda_N} \widehat{L}^{(1)}_{\tau,\eps}(\dd x)$ replaced by $\int_{\Lambda_N} \dd x$. Since $|\ee^{-a}-\ee^{-b}| \leq |a-b|$ for all $a,b \geq 0$, it therefore suffices to show that, for every $\delta>0$,
\begin{equation*}
\begin{aligned}
&\lim_{\eta \downarrow 0} \limsup_{\eps \downarrow 0} \limsup_{\tau \to \infty} \frac{1}{\tau} \log\P\Bigg(c_d \eta^{2} \int_{\Lambda_N} \dd x\,\,
\bar{\E}_x\left(\sum_{k=0}^{\mathfrak{K}_\eta}
\left| \widehat F^{\eta}(\bar{\beta}_{\sigma_{k}^{\eta }},\bar{\beta}_{\sigma_{k+1}^{\eta}})
- \Phi^{\eta}(\bar{\beta}_{\sigma_{k}^{\eta }}) \right| \right)> \delta\Bigg) = -\infty.
\end{aligned}
\end{equation*}
Put $g(w)=\int_{S^{d-1}}\sigma(\dd\theta)\,|\widehat F^\eta(w,\theta)-\Phi^\eta(w)|$. Since $\widehat F^\eta(w,\cdot)$ and $\Phi^\eta(w)$ vanish unless $w$ lies in the $\eta$-neighbourhood of $\Lambda_N$, and since, given $\bar\beta_{\sigma^\eta_k}=w$, the point $(\bar\beta_{\sigma^\eta_{k+1}}-w)/\eta$ is uniformly distributed on $S^{d-1}$, we have
\begin{equation*}
\begin{aligned}
&\int_{\Lambda_N} \dd x\,\,\bar{\E}_x\left(\sum_{k=0}^{\mathfrak{K}_\eta}
|\widehat F^{\eta}(\bar{\beta}_{\sigma_{k}^{\eta }},\bar{\beta}_{\sigma_{k+1}^{\eta}})
- \Phi^{\eta}(\bar{\beta}_{\sigma_{k}^{\eta}}) | \right)\\
&\leq \int_{\Lambda_N} \dd x\,\,\bar\E_x\Big(\sum_{k\in\N_0} g(\bar\beta_{\sigma^\eta_k})\Big)
= \int_{\R^d}\dd w\,g(w)\,\bar\E_w\big(|\{k\in\N_0\colon\,\bar\beta_{\sigma^\eta_k}\in\Lambda_N\}|\big),
\end{aligned}
\end{equation*}
where the last equality uses that the transition kernel of the $\eta$-skeleton is symmetric with respect to Lebesgue measure. Since $\sup_w\bar\E_w(|\{k\colon\,\bar\beta_{\sigma^\eta_k}\in\Lambda_N\}|)\le C_N\eta^{-2}$ and $\|g\|_1=\|\widehat F^\eta-\Phi^\eta\|_1$, the claim follows once we show that, for every $\delta>0$,
\begin{equation*}
\lim_{\eta\downarrow0}\limsup_{\eps\downarrow0}\limsup_{\tau\to\infty}\frac1\tau\log\P\Big(\big\|\widehat F^\eta(\cdot,\cdot,\widetilde L^{(1)}_{\tau,\eps})-\Phi^\eta(\cdot,L^{(1)}_{\tau,\eps})\big\|_1\geq\delta\Big)=-\infty.
\end{equation*}
Choose $\rho$ with $c_1\rho^2\leq\frac14\delta$, and estimate
\begin{equation*}
\begin{aligned}
\big\|\widehat F^\eta(\widetilde L^{(1)}_{\tau,\eps})-\Phi^\eta(L^{(1)}_{\tau,\eps})\big\|_1
&\leq\big\|\widehat F^\eta(\widetilde L^{(1)}_{\tau,\eps})-\widehat F^{\eta,\rho}(\widetilde L^{(1)}_{\tau,\eps})\big\|_1
+\big\|\widehat F^{\eta,\rho}(\widetilde L^{(1)}_{\tau,\eps})-\widehat F^{\eta,\rho}(L^{(1)}_{\tau,\eps})\big\|_1\\
&\quad+\big\|\widehat F^{\eta,\rho}(L^{(1)}_{\tau,\eps})-\Phi^{\eta,\rho}(L^{(1)}_{\tau,\eps})\big\|_1
+\big\|\Phi^{\eta,\rho}(L^{(1)}_{\tau,\eps})-\Phi^{\eta}(L^{(1)}_{\tau,\eps})\big\|_1.
\end{aligned}
\end{equation*}
The first and the last term are at most $c_1\rho^2\leq\frac14\delta$ by \eqref{rho_truncation}, which holds for every sub-probability measure (for the last term integrate \eqref{rho_truncation} over $y$). The third term is handled in the proof of Lemma~\ref{Le_rotations}. For the second term, duality gives
\begin{equation*}
\begin{aligned}
&\big\|\widehat F^{\eta,\rho}(\mu)-\widehat F^{\eta,\rho}(\mu')\big\|_1
=C_{\eta,\rho}^{-1}\sup_{\|g\|_\infty\leq1}\int_{\Lambda_N}g^{(1)}_{\eta,\rho}\,\dd(\mu-\mu'),\\
&g^{(1)}_{\eta,\rho}(z)=\int\dd x\int_{S^{d-1}}\sigma(\dd y)\,g(x,y)\,\widehat\gamma^{\eta,\rho}(z-x)\,\widehat\Pi^\eta(z-x,y).
\end{aligned}
\end{equation*}
By Step b of the proof of Lemma~\ref{Le_rotations} (i.e., \eqref{der1}--\eqref{der3}), $\|g^{(1)}_{\eta,\rho}\|_\infty\leq1$ and $\|\nabla g^{(1)}_{\eta,\rho}\|_\infty\leq c_3(\rho,\eta)$, uniformly in $\|g\|_\infty\leq1$. Hence the second term is at most $C_{\eta,\rho}^{-1}\max\{1,c_3(\rho,\eta)\}\,d_{\rm BL}(\widetilde L^{(1)}_{\tau,\eps},L^{(1)}_{\tau,\eps})$, which by \eqref{tildeLvsL} exceeds $\frac14\delta$ only with negligible probability as $\tau\to\infty$ followed by $\eps\downarrow0$, for fixed $\eta,\rho$.
\end{proof}

\medskip\noindent
{\bf 11.}
The next step is to replace $\Phi^{\eta }$ by an expression that removes singularities. Let $\psi\colon\,B_1(0) \to \R_+$ be a smooth and rotationally symmetric function satisfying
\begin{equation}
\label{psicali}
\int_{B_1(0)} \dd x\,\psi(x) = \int_{B_1(0)} \dd x\,G^{B_1(0)}(0,x) = \frac{1}{2d},
\end{equation}
and define, for a probability measure $\mu$ on $\Lambda_N$,
\begin{equation}
\label{Psietadef}
\Psi^{\eta}(x,\mu) = \int_{B_\eta(x)} \mu(\dd z) \,\eta^{-d} \psi(\eta^{-1}(z-x)).
\end{equation}

\begin{lemma}
\label{lem:finalrepr}
For any $\delta >0$,
\begin{equation*}
\begin{aligned}
&\lim_{\eta \downarrow 0} \limsup_{\eps \downarrow 0} \limsup_{\tau \to \infty} \frac{1}{\tau}
\log \P\Bigg(\int_{\Lambda_N} \widehat L^{(1)}_{\tau,\eps}(\dd x)
\Bigg\vert\,\bar{\E}_x\left(\exp\left[-c_{d}\eta^{2} \sum_{k=0}^{\mathfrak{K}_\eta}
\Phi^{\eta}(\bar{\beta}_{\sigma_{k}^{\eta }},L^{(1)}_{\tau,\eps})\right]\right) \\
&\qquad\qquad\qquad\qquad - \bar{\E}_x\left(\exp\left[-c_{d}\eta^{2} \sum_{k=0}^{\mathfrak{K}_\eta}
\Psi^{\eta }(\bar{\beta}_{\sigma_{k}^{\eta }},L^{(1)}_{\tau,\eps})\right]\right)
\Bigg \vert\geq \delta \Bigg) = -\infty.
\end{aligned}
\end{equation*}
\end{lemma}

\begin{proof}
By Corollary~\ref{cor:Lxvsx}, $|\ee^{-a}-\ee^{-b}|\le|a-b|$ and the duality argument in the proof of Lemma~\ref{Lem_Rotations}, it suffices to show that $\lim_{\eta\downarrow0}\limsup_{\eps\downarrow0}\limsup_{\tau\to\infty}\frac1\tau\log\P(\|\Phi^\eta(\cdot,L^{(1)}_{\tau,\eps})-\Psi^\eta(\cdot,L^{(1)}_{\tau,\eps})\|_1\ge\delta)=-\infty$ for every $\delta>0$. Write $\Phi^\eta(\cdot,\mu)-\Psi^\eta(\cdot,\mu)=\mu\ast k_\eta$ with $k_\eta(w)=\eta^{-2}G^{B_\eta(0)}(0,w)-\eta^{-d}\psi(\eta^{-1}w)$. This kernel is radial, supported in $B_\eta(0)$, satisfies $\|k_\eta\|_1\le\frac1d$, and has total mass zero by \eqref{Greenint} and \eqref{psicali}. Hence, for any $s>0$,
\begin{equation*}
\begin{aligned}
&\|\mu\ast k_\eta\|_1\le\|k_\eta\|_1\,\|\mu-\mu\ast\phi_s\|_{\rm tv}+\|\phi_s\ast k_\eta\|_1,\\
&\|\phi_s\ast k_\eta\|_1=\Big\|\int k_\eta(w)\,[\phi_s(\cdot-w)-\phi_s]\,\dd w\Big\|_1\le\eta\,\|k_\eta\|_1\,\|\nabla\phi_s\|_1.
\end{aligned}
\end{equation*}
The first term is handled exactly as in Steps c--e of the proof of Lemma~\ref{Le_rotations}: on $\{\widetilde I_\eps(\mu)\le2\zeta\}$ we have $\|\mu-\mu\ast\phi_s\|_{\rm tv}\le\zeta^{-1}$ for a suitable dyadic $s\asymp\zeta^{-3}$. The second term tends to zero as $\eta\downarrow0$ for this fixed $s$. The map $\mu\mapsto\|\mu\ast k_\eta\|_1$ is not weakly continuous, so, as in Step c of that proof, one first approximates $L^1$-norms by finitely many test functions $g$ with $\|g\|_\infty\le1$, for which $\mu\mapsto\int(g\ast\check k_\eta)\,\dd\mu$ is weakly continuous.
\end{proof}

\medskip\noindent
{\bf 12.}
From here on we again exhibit the dependence of the empirical measures on the parameters $K,\zeta,\eta$ that was suppressed in Steps 9--11. With Lemmas~\ref{lem:interrepr}--\ref{lem:finalrepr} we have achieved that the escape probability is approximated as
\begin{equation}
\label{reprA}
\begin{aligned}
&\int_{\Lambda_N} \widehat{L}^{(1),K,\zeta,\eta}_{\tau,\eps}(\dd x)\,
\E_{\tau,\eps}\big(\bar\P_x(\bar\tau_{W_{\tau,\eps}^{K,\zeta,\eta}} = \infty)\big)\\
&\qquad = \int_{\Lambda_N} \widehat L^{(1),K,\zeta,\eta}_{\tau,\eps}(\dd x)\,
\bar{\E}_x\left(\exp\left[-[1+O(K/L)]\,(1-2\zeta)\,c_{d}\eta^2 \sum_{k=0}^{\mathfrak{K}_\eta}
\Psi^{\eta }\big(\bar{\beta}_{\sigma_{k}^{\eta }},L^{(1),K,\zeta,\eta}_{\tau,\eps}\big)\right]\right).
\end{aligned}
\end{equation}
The error term $[1+O(K/L)]\,(1-2\zeta)$ just amounts to a change of constant, which we may ignore because in the statement of Proposition \ref{prop:condaverep2} we let $\eta,\zeta \da 0$ (in any order) after we let $\tau\to\infty,\eps \da 0$ (in this order), while the auxiliary parameter $L$ (recall Step 3) and the auxiliary parameter $\xi$ (recall Step 5) do not appear in that statement and can be sent to infinity, respectively, to zero, at the very end. The function $\psi\colon\,B_1(0) \to \R_+$ in \eqref{Psietadef} is flexible, but must be smooth, rotationally symmetric, and normalised such that $\int_{B_1(0)} \dd x\,\psi(x) = \int_{B_1(0)} \dd x\,G^{B_1(0)}(0,x) = \frac{1}{2d}$ (recall \eqref{Greenint}, \eqref{gamdef} and \eqref{psicali}--\eqref{Psietadef}). Define $\psi_\eta(z) = 2d\, \eta^{-d}\psi(\eta^{-1}z)$, $z \in B_\eta(0)$, which is a smooth and rotationally symmetric probability density on $B_\eta(0)$. Then
\begin{equation*}
\Psi^{\eta}(\bar{\beta}_{\sigma_{k}^{\eta}},\mu) = \frac{1}{2d}\, \phi^2_\eta[\mu](\bar{\beta}_{\sigma_{k}^{\eta}}),
\qquad \phi^2_\eta[\mu](z^*) = \int_{B_\eta(z^*)} \psi_\eta(z-z^*)\,\mu(\dd z),
\end{equation*}
and hence
\begin{equation*}
\eta^{2} \sum_{k=0}^{\mathfrak{K}_\eta} \Psi^{\eta}(\bar{\beta}_{\sigma_{k}^{\eta}},\mu)
= \frac{\eta^{2}}{2d} \sum_{k=0}^{\mathfrak{K}_\eta} \phi^2_\eta[\mu](\bar{\beta}_{\sigma_{k}^{\eta}}).
\end{equation*}
Since $\frac{\eta^2}{2d}$ is the average time needed by $\bar\beta$ to exit a ball of radius $\eta$, one expects that
\begin{equation*}
\frac{\eta^2}{2d}\sum_{k=0}^{\mathfrak{K}_\eta}\phi^2_\eta[L^{(1),K,\zeta,\eta}_{\tau,\eps}](\bar\beta_{\sigma_k^\eta})
\end{equation*}
is close to $\int_0^{\mathfrak{K}}\dd t\,\phi^2_\eta[L^{(1),K,\zeta,\eta}_{\tau,\eps}](\bar\beta_t)$, with $\mathfrak{K} = \sup\{t \geq 0\colon\,\bar\beta_t \in \Lambda_{N+1}\}$ (recall \eqref{Ketadef}). For fixed $\X_{\tau,\eps}$ this is not immediate, because the potential $\phi^2_\eta[\,\cdot\,]$ varies on the same scale $\eta$ as the skeleton of $\bar\beta$. What is needed is the following averaged statement, which allows us to interchange the limits $\eta \da 0$ and $\tau \to \infty, \eps\da 0$.

\begin{lemma}
\label{lem:cglim}
For every $\delta>0$,
\begin{equation*}
\begin{aligned}
\lim_{\eta \da 0} \limsup_{\eps \da 0} \limsup_{\tau \to \infty} \frac{1}{\tau} \log
\P\Bigg(&\int_{\Lambda_N} \widehat{L}^{(1),K,\zeta,\eta}_{\tau,\eps}(\dd x)
~\Bigg|~ \bar\E_x\left(\exp\left[-c_d \frac{\eta^2}{2d} \sum_{k=0}^{\mathfrak{K}_\eta}
\phi^2_\eta[L^{(1),K,\zeta,\eta}_{\tau,\eps}](\bar\beta_{\sigma_k^\eta})\right]\right)\\
&- \bar\E_x\left(\exp\left[-c_d\int_0^{\mathfrak{K}} \dd t\, \phi^2_\eta[L^{(1),K,\zeta,\eta}_{\tau,\eps}]
(\bar\beta_t)\right]\right)\Bigg| \geq \delta\Bigg) = -\infty.
\end{aligned}
\end{equation*}
\end{lemma}

\begin{proof}
As before, by Corollary~\ref{cor:Lxvsx}, it suffices to prove the claim with $\int_{\Lambda_N} \widehat{L}^{(1),K,\zeta,\eta}_{\tau,\eps}(\dd x)$ replaced by $\int_{\Lambda_N} \dd x$. Abbreviate $f=\phi^2_\eta[L^{(1),K,\zeta,\eta}_{\tau,\eps}]$, which vanishes outside the $\eta$-neighbourhood of $\Lambda_N$ and satisfies $\|f\|_1\leq1$, and write $x_k=\bar\beta_{\sigma^\eta_k}$ and $\Delta_k=\sigma^\eta_{k+1}-\sigma^\eta_k$. Since $f(x_k)=0$ for $k>\mathfrak{K}_\eta$ and $f(\bar\beta_t)=0$ for $t>\mathfrak{K}$, the two exponents are $c_d\,a$ and $c_d\,b$ with $a=\frac{\eta^2}{2d}\sum_{k\in\N_0}f(x_k)$ and $b=\int_0^\infty\dd t\,f(\bar\beta_t)$. Since $|\ee^{-c_da}-\ee^{-c_db}|\leq c_d|a-b|$, it suffices to show that, for every $\delta>0$,
\begin{equation}
\label{cgsuff}
\lim_{\eta \da 0} \limsup_{\eps \da 0} \limsup_{\tau \to \infty} \frac{1}{\tau} \log
\P\Big(\int_{\Lambda_N} \dd x\,\bar\E_x(|a-b|)\geq\delta\Big) = -\infty.
\end{equation}
(Note that the absolute value must be \emph{inside} the expectation.)

\medskip\noindent
{\bf a.} Write $a-b=M+R$ with
\begin{equation*}
M=\sum_{k\in\N_0}\Big(\frac{\eta^2}{2d}-\Delta_k\Big)f(x_k),
\qquad
R=\sum_{k\in\N_0}\int_{\sigma^\eta_k}^{\sigma^\eta_{k+1}}\dd t\,\big[f(x_k)-f(\bar\beta_t)\big].
\end{equation*}
Since $\bar\beta_t\in B_\eta(x_k)$ and $B_\eta(x_k)\subseteq B_{2\eta}(\bar\beta_t)$ for $t\in[\sigma^\eta_k,\sigma^\eta_{k+1}]$, we have pathwise $|R|\leq S_\eta[L^{(1),K,\zeta,\eta}_{\tau,\eps}]$ with
\begin{equation*}
S_\eta[L^{(1),K,\zeta,\eta}_{\tau,\eps}]
= \eta \int_0^\infty \dd t \,\,\sup_{z \in B_{2\eta}(\bar\beta_t)}
\left|\nabla\phi^2_\eta[L^{(1),K,\zeta,\eta}_{\tau,\eps}](z)\right|.
\end{equation*}
To handle $M$, fix $A>0$ and split $f=f\wedge A+(f-A)^+$, $M=M_A+M^A$. By the strong Markov property at $\sigma^\eta_k$, $\xi_k=\frac{\eta^2}{2d}-\Delta_k$ is independent of $\mathcal{F}_{\sigma^\eta_k}$, has mean zero (recall \eqref{Greenint}) and variance $v_d\eta^4$, with $v_d$ the variance of the exit time of $\bar\beta$ from $B_1(0)$. Hence $M_A$ is a sum of orthogonal martingale increments, and
\begin{equation*}
\bar\E_x(M_A^2)=v_d\,\eta^4\,\bar\E_x\Big(\sum_{k\in\N_0}(f\wedge A)^2(x_k)\Big)\leq v_d\,\eta^4A\,\bar\E_x\Big(\sum_{k\in\N_0}f(x_k)\Big).
\end{equation*}
Further, $|M^A|\leq\sum_k(\frac{\eta^2}{2d}+\Delta_k)(f-A)^+(x_k)$ and $\bar\E(\Delta_k\mid\mathcal{F}_{\sigma^\eta_k})=\frac{\eta^2}{2d}$, so that $\bar\E_x(|M^A|)\leq\frac{\eta^2}{d}\,\bar\E_x(\sum_k(f-A)^+(x_k))$. Since the transition kernel of $(x_k)_{k\in\N_0}$ is symmetric with respect to Lebesgue measure and $\sup_w\bar\E_w(|\{k\colon\,x_k\in\Lambda_{N+1}\}|)\leq C_N\eta^{-2}$, we get, for every non-negative $g$ vanishing outside $\Lambda_{N+1}$, $\int_{\Lambda_N}\dd x\,\bar\E_x(\sum_kg(x_k))\leq C_N\eta^{-2}\|g\|_1$. Therefore, by the Cauchy-Schwarz inequality,
\begin{equation*}
\int_{\Lambda_N}\dd x\,\bar\E_x(|a-b|)
\leq \int_{\Lambda_N}\dd x\,\bar\E_x\big(S_\eta[L^{(1),K,\zeta,\eta}_{\tau,\eps}]\big)
+\big(|\Lambda_N|\,v_dC_N\,A\big)^{1/2}\,\eta
+\frac{C_N}{d}\,\big\|(f-A)^+\big\|_1.
\end{equation*}
The second term is at most $\frac13\delta$ for $\eta\leq\eta_0(A,\delta)$. The third term is treated in Step e below. For the first term it suffices to show that, for every $\delta>0$,
\begin{equation*}
\lim_{\eta \da 0} \limsup_{\eps \da 0} \limsup_{\tau \to \infty} \frac{1}{\tau} \log
\P\left(\int_{\Lambda_N} \dd x\,\,\bar\E_x\left(S_\eta[L^{(1),K,\zeta,\eta}_{\tau,\eps}]\right)
\geq \delta\right) = - \infty.
\end{equation*}

\medskip\noindent
{\bf b.} Since
\begin{equation*}
\int_{\Lambda_N} \dd x\,\,\bar\E_x\left(S_\eta[L^{(1),K,\zeta,\eta}_{\tau,\eps}]\right)
\le \eta \int_{\Lambda_N} \dd x \int_{\R^d} \dd y\,\,G(x,y)\,\sup_{z \in B_{2\eta}(y)}
\left|\nabla\phi^2_\eta[L^{(1),K,\zeta,\eta}_{\tau,\eps}](z)\right|,
\end{equation*}
and $\int_{\Lambda_N} \dd x\,G(x,y) \leq \sup_{y'\in\R^d}\int_{\Lambda_N} \dd x\,G(x,y') = G_N < \infty$ (a constant depending on $d$ and $N$), and the integrand vanishes unless $y$ lies in the $3\eta$-neighbourhood of $\Lambda_N$, the right-hand side is bounded from above by
\begin{equation*}
G_N \eta \int_{\Lambda_{N+1}} \dd y\,\,\sup_{z \in B_{2\eta}(y)}
\left|\nabla\phi^2_\eta[L^{(1),K,\zeta,\eta}_{\tau,\eps}](z)\right|.
\end{equation*}
Since $L^{(1),K,\zeta,\eta}_{\tau,\eps} \leq L^{(1)}_{\tau,\eps}$, the measure $R_{\tau,\eps} = L^{(1)}_{\tau,\eps} - L^{(1),K,\zeta,\eta}_{\tau,\eps}$ is non-negative with $R_{\tau,\eps}(\Lambda_N) = \tfrac{\eps}{\tau}|\{i\notin J^{K,\zeta,\eta}_{\tau,\eps}\}|$. Because $|\nabla\psi_\eta| \leq \eta^{-d-1} \|\nabla\psi_1\|_\infty 1_{B_\eta(0)}$ and $|B_{2\eta}(0)|=2^d\omega_d\eta^d$, we can estimate
\begin{equation*}
G_N\eta \int_{\Lambda_N} \dd y\,\sup_{z \in B_\eta(y)}\big|\nabla(R_{\tau,\eps}*\psi_\eta)(z)\big|
\le G_N C\,R_{\tau,\eps}(\Lambda_N)
\end{equation*}
with $C$ as in Lemma~\ref{lemsup} below, uniformly in $\eta$. The probability that $R_{\tau,\eps}(\Lambda_N) \geq \delta/(2G_NC)$ is negligible for $K\ge K_0(\delta)$ by the argument in step (b) of Section~\ref{ssec:proofLDP}. It therefore suffices to prove the claim with the subprobability measure $L^{(1),K,\zeta,\eta}_{\tau,\eps}$ replaced by the probability measure $L^{(1)}_{\tau,\eps}$ and with $\delta$ replaced by $\tfrac12\delta$.

\medskip\noindent
{\bf c.}
By the standard LDP in Proposition \ref{prop:LDPempcontr}, we have
\begin{equation*}
\lim_{\tau \to \infty} \frac{1}{\tau} \log
\P\left(G_N \eta \int_{\Lambda_N} \dd y\,\,\sup_{z \in B_\eta(y)}
\left|\nabla\phi^2_\eta[L^{(1)}_{\tau,\eps}](z)\right| \geq \delta\right) \leq - J_\eps^{\eta}(\delta),
\end{equation*}
where
\begin{equation*}
J_\eps^\eta(\delta) = \inf_{\nu \in \Phi_\eps^\eta(\delta)} \tfrac{1}{\eps}\,I^{(1)}_\eps(\nu),
\end{equation*}
with $I^{(1)}_\eps$ the rate function in \eqref{I1I2marg}, and
\begin{equation*}
\Phi_\eps^\eta(\delta) = \left\{\nu \in \cP(\Lambda_N)\colon\,G_N\eta \int_{\Lambda_N}
\dd y\,\,\sup_{z \in B_\eta(y)} \left|\nabla \left(\int_{B_\eta(z)} \nu(\dd x)\,\psi_\eta(x-z)\right)\right| \geq \delta\right\}.
\end{equation*}
Letting $\eps \da 0$ and recalling \eqref{Idefsrf}--\eqref{Idefsrfalt}, we get (by the argument in Step f of the proof of Lemma~\ref{lem:global}, which gives $\liminf_{\eps\downarrow0}J^\eta_\eps(\delta)\ge J^\eta(\delta)$)
\begin{equation*}
\lim_{\eps \da 0} \lim_{\tau \to \infty} \frac{1}{\tau} \log \P\left(G_N \eta \int_{\Lambda_N} \dd y\,\,\sup_{z \in B_\eta(y)}
\left|\nabla\phi^2_\eta[L^{(1)}_{\tau,\eps}](z)\right| \geq \delta\right)
\leq - J^\eta(\delta),
\end{equation*}
where
\begin{equation*}
J^\eta(\delta) = \inf_{f \in \Phi^\eta(\delta)} \int_{\Lambda_N} |\nabla f|^2,
\end{equation*}
with
\begin{equation*}
\Phi^\eta(\delta)
= \left\{f \in H^1(\Lambda_N)\colon\,\int_{\Lambda_N} f^2 = 1,\,
G_N\eta \int_{\Lambda_N} \dd y\,\,\sup_{z \in B_\eta(y)}
\left|\nabla\left(\int_{B_\eta(z)} \dd x\,f^2(x)\,\psi_\eta(x-z)\right)\right| \geq \delta\right\}.
\end{equation*}
Since $|\nabla f^2| = 2f |\nabla f| \leq f^2 + |\nabla f|^2$, we have $\Phi^\eta(\delta) \subseteq \bar\Phi^\eta(\delta)$ with
\begin{equation*}
\begin{aligned}
&\bar\Phi^\eta(\delta)\\
&= \left\{f \in H^1(\Lambda_N)\colon\,\int_{\Lambda_N} f^2 = 1,\,G_N\eta \int_{\Lambda_N}
\dd y\,\,\sup_{z \in B_\eta(y)} \int_{B_\eta(z)} \dd x\,\,(f^2 + |\nabla f|^2)(x)\,\psi_\eta(x-z) \geq \delta\right\}.
\end{aligned}
\end{equation*}
Consequently, $J^\eta(\delta) \geq \bar J^\eta(\delta)$ with
\begin{equation*}
\bar J^\eta(\delta) = \inf_{f \in \bar \Phi^\eta(\delta)} \int_{\Lambda_N} |\nabla f|^2.
\end{equation*}

\medskip\noindent
{\bf d.} We want to show that, in the limit as $\eta \da 0$, the supremum over $z \in B_\eta(y)$ in the definition of $\bar \Phi^\eta(\delta)$ can be ignored. For that we use the following lemma, which is proved in Section~\ref{ssec:debts}.

\begin{lemma}
\label{lemsup}
For every $f \in H^1(\Lambda_N)$, the function $g = f^2 + |\nabla f|^2$ satisfies $g \in L^1(\Lambda_N)$ and $g \geq 0$. Moreover,
\[
\int_{\Lambda_N} \dd y \sup_{z\in B_\eta(y)} (g \ast \psi_\eta)(z) \leq (1+C)\,\int_{\Lambda_N} \dd y\,g(y)
\]
with $C=2^d\omega_d\|\nabla\psi_1\|_{L^{\infty}(B_1(0))}$.
\end{lemma}

\noindent
Applying this lemma to the above bounds, we obtain $\bar J^\eta(\delta) \geq \tilde J^\eta(\delta)$ with
\begin{equation*}
\tilde J^\eta(\delta) = \inf_{f \in \tilde \Phi^\eta(\delta)} \int_{\Lambda_N} |\nabla f|^2,
\end{equation*}
where
\begin{equation*}
\tilde \Phi^\eta(\delta) = \left\{f \in H^1(\Lambda_N)\colon\,\int_{\Lambda_N} f^2 = 1,\,
\int_{\Lambda_N} |\nabla f|^2 \geq \frac{\delta}{G_N\eta(1+C)}-1\right\}.
\end{equation*}
Clearly, $\tilde J^\eta(\delta) \geq \tfrac{\delta}{G_N\eta(1+C)}-1$, and so we get $\lim_{\eta \da 0} \tilde J^\eta(\delta) = \infty$, which implies that $\lim_{\eta \da 0} J^\eta(\delta) = \infty$ and settles the claim.

\medskip\noindent
{\bf e.} It remains to show that for every $M,\delta>0$ there is an $A_0(M,\delta)<\infty$ such that, for all $A\geq A_0(M,\delta)$ and all $\eta\in(0,1]$,
\begin{equation*}
\limsup_{\eps\downarrow0}\limsup_{\tau\to\infty}\frac1\tau\log\P\Big(\big\|(\phi^2_\eta[L^{(1),K,\zeta,\eta}_{\tau,\eps}]-A)^+\big\|_1\geq\tfrac13\delta\Big)\leq-M.
\end{equation*}
Given this, we first choose $A\geq A_0(M,\delta)$ and then $\eta\leq\eta_0(A,\delta)$, which together with Steps a--d proves \eqref{cgsuff}, because $M$ is arbitrary. Since $L^{(1),K,\zeta,\eta}_{\tau,\eps}\leq L^{(1)}_{\tau,\eps}$, we may replace the former by the latter. For fixed $\eta$ and $A$, the map $\nu\mapsto\|(\phi^2_\eta[\nu]-A)^+\|_1$ is continuous on $\cP(\Lambda_N)$ in the weak topology (because $\nu_n\to\nu$ weakly implies $\phi^2_\eta[\nu_n]\to\phi^2_\eta[\nu]$ uniformly). Hence, by Proposition~\ref{prop:LDPempcontr} and the argument in Step f of the proof of Lemma~\ref{lem:global}, the left-hand side is at most $-\inf\{\|\nabla\phi\|_2^2\colon\,\phi\in H^1(\Lambda_N),\,\|\phi\|_2=1,\,\|(\phi^2_\eta-A)^+\|_1\geq\frac13\delta\}$, with $\phi^2_\eta=\phi^2_\eta[\phi^2\dd x]$. By Jensen's inequality for the convex function $s\mapsto(s-A)^+$ and the probability density $\psi_\eta$, $\|(\phi^2_\eta-A)^+\|_1\leq\|(\phi^2-A)^+\|_1\leq A^{-2/(d-2)}\int_{\Lambda_N}|\phi|^{2d/(d-2)}\leq A^{-2/(d-2)}\,[S_{d,N}(\|\nabla\phi\|_2^2+1)]^{d/(d-2)}$ by the Sobolev inequality on $\Lambda_N$ used in the proof of \eqref{Gammaunif}. Hence, if $\|\nabla\phi\|_2^2\leq M$ and $A^{2/(d-2)}>3\delta^{-1}[S_{d,N}(M+1)]^{d/(d-2)}$, then $\|(\phi^2_\eta-A)^+\|_1<\frac13\delta$, uniformly in $\eta$. Thus the infimum is at least $M$.
\end{proof}

\medskip\noindent
{\bf 13.}
We have
\begin{equation*}
\bar{\E}_x\left(\exp\left[-c_d \int_0^\mathfrak{K} \dd t\, \phi^2_\eta[L^{(1),K,\zeta,\eta}_{\tau,\eps}](\bar\beta_t)\right]\right)
= u_{\phi_\eta[L^{(1),K,\zeta,\eta}_{\tau,\eps}]}(x),
\end{equation*}
where we first replace $\mathfrak{K}$ by $\infty$ (because $\phi^2_\eta[L^{(1),K,\zeta,\eta}_{\tau,\eps}]$ vanishes outside the $\eta$-neighbourhood of $\Lambda_N$, which is contained in $\Lambda_{N+1}$) and afterwards use \eqref{FKform}. Therefore Lemma~\ref{lem:cglim} in combination with \eqref{reprA} gives that, for every $\delta>0$, \begin{equation*}
\begin{aligned}
&\lim_{\eta,\zeta \da 0} \limsup_{\eps \da 0} \limsup_{\tau \to \infty} \frac{1}{\tau} \log
\P\Bigg(\Bigg|\int_{\Lambda_N} \widehat{L}^{(1),K,\zeta,\eta}_{\tau,\eps}(\dd x)\,
\E_{\tau,\eps}\big(\bar\P_x(\bar\tau_{W_{\tau,\eps}^{K,\zeta,\eta}} = \infty)\big)\\
&\qquad\qquad\qquad\qquad\qquad\qquad\qquad
- \int_{\Lambda_N } \widehat{L}^{(1),K,\zeta,\eta}_{\tau,\eps}(\dd x)\,
u_{\phi_\eta[L_{\tau,\eps}^{(1),K,\zeta,\eta}]}(x)\Bigg| \geq \delta\Bigg) = - \infty.
\end{aligned}
\end{equation*}
Here, note that $c_d$ in the definition of $u_\phi$ in \eqref{FKform} must be replaced by $[1+O(K/L)]\,(1-2\zeta)c_d$ (recall the remark made at the beginning of Step 12). However, this is harmless in the limit as $\eta,\zeta \da 0$ (in any order) and $L\to\infty$, because $u_\phi$ is uniformly continuous as a function of the parameter $c_d$. To complete the proof of Proposition~\ref{prop:condaverep2} it suffices to show the following.

\begin{lemma}
For $K,\zeta,\eta$ fixed,
\begin{equation*}
\lim_{\eps \downarrow 0} \limsup_{\tau \to \infty} \frac{1}{\tau}
\log \P\big(d_{\mathrm{Pr}}(\widehat{L}^{(1),K,\zeta,\eta}_{\tau,\eps},L^{(1),K,\zeta,\eta}_{\tau,\eps}) \geq \delta\big)
= - \infty \qquad \forall\,\delta > 0
\end{equation*}
with $d_{\mathrm{Pr}}$ the Prohorov distance metrising the weak topology.
\end{lemma}

\begin{proof}
This is an immediate consequence of Lemma~\ref{Le_decoupl} and of the superexponential estimate on $d_{\rm BL}(\check L^{(1)}_{\tau,\eps},L^{(1)}_{\tau,\eps})$ in the proof of Lemma~\ref{Le_weak}, where $\check L^{(1)}_{\tau,\eps}$ is the measure defined in Appendix~\ref{ss:prep} (not to be confused with the measure $\widetilde L^{(1),K,\zeta,\eta}_{\tau,\eps}$ in \eqref{tildeLdef}) (applied to the trimmed measures, which are obtained by restricting the sums to $i\in J^{K,\zeta,\eta}_{\tau,\eps}$).
\end{proof}

\noindent
Steps 1--13 complete the proof of Proposition~\ref{prop:condaverep2}.
\end{proof}

Propositions~\ref{prop:condaverep1} and \ref{prop:condaverep2} combine to yield Proposition~\ref{prop:skeletonLDP}.

%%%%%%%%%%%%%  SECTION 8 %%%%%%%%%%%%%%%%%

\section{Proof of Theorems~\ref{thm:standard}--\ref{thm:scal}: Analysis of the rate functions}
\label{sec:vp}

This section is the analytic part of the paper. Section~\ref{ssec:Sobolev} recalls some basic inequalities that are needed along the way. Section~\ref{ssec:standard} proves Theorem~\ref{thm:standard}, and identifies the space of the solution of the Schr\"odinger equation that appears in the variational formula. Section~\ref{ssec:scal} proves Theorem~\ref{thm:scal}. Section~\ref{ssec:debts} proves Lemmas~\ref{lem1} and \ref{lemsup}.

%%%

\subsection{Basic functional inequalities}
\label{ssec:Sobolev}

We will repeatedly make use of the following scaling relations. For $p,q>0$, define
\begin{equation}
\label{e7}
\phi(x)=q\psi(px).
\end{equation}
Then
\begin{equation}
\label{e8*alt}
\begin{array}{lll}
&\Vert\phi\Vert_2^2 = q^2p^{-d}\,\Vert\psi\Vert_2^2, &\phi \in L^2(\R^d),\\[0.2cm]
&\Vert\nabla\phi\Vert_2^2 = q^2p^{-(d-2)}\,\Vert\nabla\psi\Vert_2^2, &\phi \in H^1(\R^d),
\end{array}
\end{equation}
where $H^1(\R^d) = \{\psi\colon\,\R^d \to \R\colon\,\|\nabla\psi\|_2<\infty,\psi\in L^2(\R^d)\}$, and
\begin{equation*}
\Vert\phi\Vert_{\infty}=q\Vert\psi\Vert_{\infty}, \quad \phi\in L^{\infty}(\R^d).
\end{equation*}
We will make use of the following inequalities:

\medskip\noindent
{\bf The Sobolev inequality} (see \cite[pp.~202]{LL97}):
\begin{equation}
\label{e11}
S_d\|f\|_{2d/(d-2)}^2 \leq \|\nabla f\|_2^2, \qquad d \geq 3,\, f\in D^1(\R^d),
\end{equation}
where $S_d$ is given by
\begin{equation}\label{e11a}
S_d=d(d-2)\,2^{-2(d-1)/d}\pi^{(d+1)/d}\,\Gamma(\tfrac{d+1}{2})^{-2/d}.
\end{equation}
It is elementary to verify that, using the duplication formula for the $\Gamma$-function \cite[8.335.1]{GR}, \eqref{e11a} implies \eqref{e12}.

\medskip\noindent
{\bf The Hardy-Littlewood-Sobolev inequality} (see \cite[pp.~106]{LL97}): For $p>1,\,0<\alpha<d$ with $p=\frac{2d}{d+\alpha}$,
\begin{equation}
\label{e14}
\bigg|\int_{\R^d} \dd x \int_{\R^d} \dd y\,\,f(x)\,|x-y|^{-(d-\alpha)}\,h(y)\bigg|
\leq C(d,d-\alpha)\Vert f\Vert_p\Vert h\Vert_p, \qquad
f\in L^{p}(\R^d),\,h\in L^p(\R^d),
\end{equation}
where $C(d,d-\alpha)$ is given by \cite[Theorem 4.3]{LL97}
\begin{equation}
\label{e15}
C(d,d-\alpha):=\pi^{(d-\alpha)/2}\frac{\Gamma(\tfrac{\alpha}{2})}{\Gamma(\tfrac{d+\alpha}{2})}
\bigg(\frac{\Gamma(\tfrac{d}{2})}{\Gamma(d)}\bigg)^{-\alpha/d}.
\end{equation}

\medskip\noindent
{\bf The H\"older interpolation inequality}: For $\gamma \in [0,1]$, $0<p_0<p_1<\infty$ with
\begin{equation}
\label{e15a}
\frac{1}{p_{\gamma}}=\frac{\gamma}{p_0}+\frac{1-\gamma}{p_1},
\end{equation}
the following holds:
\begin{equation}
\label{e15b}
\Vert f\Vert_{p_{\gamma}}\le \Vert f\Vert_{p_{0}}^{\gamma}\Vert f\Vert_{p_{1}}^{1-\gamma},
\qquad f\in L^{p_0}(\R^d) \cap L^{p_1}(\R^d).
\end{equation}

%%%

\subsection{Proof of Theorem~\ref{thm:standard}: Standardisation and basic properties}
\label{ssec:standard}

In this section we first analyse the Schr\"odinger equation that appears in the variational formula for the standard form of the rate function. After that we standardise the rate function and prove that it is uniformly continuous.

%%%

\paragraph{Schr\"odinger equation.}

The following lemma is needed so that the Sobolev inequality for gradients can be applied to the solution of the Schr\"odinger equation. The square integrability of $v_{\psi}$ for $d=5$ will be used in the proof of Theorem
\ref{thm:scal}(i) for $d=5$. The cases $d=6,7,8$ are of independent interest.

\begin{lemma}
\label{lem:SE}
If $\psi\in H^1(\R^d)$ with $\|\psi\|_2^2=1$ and $v_\psi$ satisfies the equation
\begin{equation}
\label{a1alt}
v(x) = \int_{\R^d} \dd y\,G(x,y)\,(1-v(y))\,\psi(y)^2,
\end{equation}
then $v_{\psi}$ is the solution of the Schr\"odinger equation
\begin{equation}
\label{a2alt}
-\Delta v=(1-v)\psi^2,\qquad v\in D^1(\R^d),\,d \geq 5.
\end{equation}
If $ 5 \leq d \leq 8$, then $v_{\psi}\in H^1(\R^d)$.
\end{lemma}

\begin{proof}
It is standard to verify that $v$ defined in \eqref{a1alt} satisfies $-\Delta v=(1-v)\psi^2$ (see, for example, \cite[Theorem 6.21]{LL97}), and so it remains to verify that $v_{\psi}\in D^1(\R^d),\, d \geq 5$, and $v_{\psi}\in L^2(\R^d)$, $5 \leq d \leq 8$.

Since $u_{\psi}$ is the expectation of a random variable with values in $[0,1]$ (see \eqref{upsirel} below), also $v_{\psi}=1-u_{\psi}$ takes values in $[0,1]$. Hence $v\in L_\textup{loc}^1(\R^d)$, and
\begin{equation}
\label{a3alt}
v_{\psi}(x) \leq \int_{\R^d} \dd y\,\frac{1}{\kappa_d|x-y|^{d-2}}\,\psi(y)^2.
\end{equation}
For $f\colon\,\R^d \to \R_+$ we denote the level sets of $f$ by $\{f>\epsilon\}$, $\eps>0$. We have to show that $v$ given by \eqref{a1alt} satisfies $|\{v>\eps\}|<\infty$ for all $\eps>0$. To that end, let
\begin{equation*}
A_{\eps,\bar\eps} = {\{v>\eps\}} \cap {\{|x|<1/\bar\eps\}},\qquad \eps\in(0,1],\, \bar\eps>0.
\end{equation*}
This set is measurable and has finite Lebesgue measure, because
\begin{equation*}
|A_{\eps,\bar\eps}| = \int_{\R^d} \dd x\,{\bf 1}_{\{v_{\psi}>\eps\}}{\bf 1}_{\{|x|<1/\bar\eps\}}
\leq \int_{\R^d} \dd x\,{\bf 1}_{\{|x|<1/\bar\eps\}} =\omega_d/\bar\eps^d.
\end{equation*}
Integrating both sides of \eqref{a3alt} over the set $A_{\eps,\bar\eps}$, we get
\begin{equation*}
\int_{A_{\eps,\bar\eps}} v_{\psi} \leq \int_{\R^d} \dd y\,\int_{A_{\eps,\bar\eps}} \dd x\,
\frac{1}{\kappa_d|x-y|^{d-2}}\,\psi(y)^2.
\end{equation*}
The symmetric decreasing rearrangement around $0$ of both the set $A_{\eps,\bar\eps}$ and the function $\psi$ yields the estimate
\begin{equation}
\label{a7alt}
\int_{A_{\eps,\bar\eps}} v_{\psi}
\leq \frac{d\omega_d}{\kappa_d} \int_{\R^d} \dd y\,\widehat{\psi}(y)^2\,\int_{[0,\rho_{\eps,\bar\eps}]} \dd\rho\,\rho
= \frac{d\omega_d}{2\kappa_d}\, \rho^2_{\eps,\bar\eps} \int_{\R^d} \dd y\,\widehat{\psi}(y)^2
= \frac{d\omega_d}{2\kappa_d}\, \rho^2_{\eps,\bar\eps},
\end{equation}
where $\rho_{\eps,\bar\eps}$ is defined by
\begin{equation}
\label{a8alt}
\omega_d\rho^d_{\eps,\bar\eps} = |A_{\eps,\bar\eps}|,
\end{equation}
and $\widehat{\psi}$ is the symmetric decreasing rearrangement of $\psi$ around $0$, which preserves the $L^2(\R^d)$-norm.
From \eqref{a7alt}--\eqref{a8alt} we obtain
\begin{equation}
\label{a9alt}
\int_{A_{\eps,\bar\eps}} v_{\psi} \leq \frac{d\omega_d^{(d-2)/d}}{2\kappa_d}\, |A_{\eps,\bar\eps}|^{2/d}.
\end{equation}
Moreover,
\begin{equation}
\label{a10alt}
\int_{A_{\eps,\bar\eps} }v_{\psi} \geq \eps |A_{\eps,\bar\eps}|.
\end{equation}
For $\eps$ and $\bar\eps$ sufficiently small, $|A_{\eps,\bar\eps}|$ is strictly positive. Hence, by \eqref{a9alt} and \eqref{a10alt},
\begin{equation*}
|A_{\eps,\bar\eps}| \leq \omega_d\Big(\frac{d}{2\kappa_d}\Big)^{d/(d-2)}\epsilon^{-d/(d-2)}.
\end{equation*}
Therefore, since $A_{\eps,\bar\eps}$ increases to $\{v_\psi>\eps\}$ as $\bar\eps\downarrow 0$, the monotone convergence theorem gives
\begin{equation*}
 |\{v_{\psi}>\epsilon\}| = \lim_{\bar\eps \da 0} |A_{\eps,\bar\eps}|
\leq \omega_d\Big(\frac{d}{2\kappa_d}\Big)^{d/(d-2)} \eps^{-d/(d-2)}, \qquad\eps\in (0,1].
\end{equation*}
Finally, multiplying \eqref{a2alt} by $v_{\psi}$, integrating by parts over $\R^d$, and using the fact that $v$ vanishes at $\infty$ in the sense of $D^1(\R^d)$, we obtain
\begin{equation*}
\|\nabla v_{\psi}\|_2^2 \leq \int_{\R^d} v_{\psi}(1-v_{\psi})\,\psi^2 \leq \tfrac14 \int_{\R^d} \psi^2 = \tfrac14.
\end{equation*}
We conclude that $v_{\psi}\in D^1(\R^d)$.

\medskip\noindent
Next we show that if $5 \leq d \leq 8$, then $v_{\psi}\in L^2(\R^d)$, and thus $v_\psi \in H^1(\R^d)$. Recall that
\begin{equation}
\label{a14}
G(x,y) = \int_0^\infty \dd s\,p_s(x,y),
\end{equation}
with $p_s(x,y)=(4\pi s)^{-d/2}\exp[-|x-y|^2/4s]$ the heat kernel at time $s$. Hence, by \eqref{a1alt}, \eqref{a14}, Tonelli's theorem and the semigroup property of the heat kernel,
\begin{equation}
\label{a15alt}
\begin{aligned}
\|v_{\psi}\|_2^2 &\leq \int_{\R^d} \dd x \int_{\R^d} \dd y_1\, \psi(y_1)^2 \int_{\R^d} \dd y_2\, \psi(y_2)^2\,G(x,y_1)\,G(x,y_2)\\
&= \int_{\R^d} \dd y_1\, \psi(y_1)^2 \int_{\R^d} \dd y_2\, \psi(y_2)^2 \int_{\R^d} \dd x
\int_0^\infty \dd s_1 \int_0^\infty \dd s_2\,p_{s_1}(x,y_1)\,p_{s_2}(x,y_2)\\
&= \int_{\R^d} \dd y_1\, \psi(y_1)^2 \int_{\R^d} \dd y_2\, \psi(y_2)^2
\int_0^\infty \dd s_1 \int_0^\infty \dd s_2\,p_{s_1+s_2}(y_1,y_2)\\
&= \int_{\R^d} \dd y_1\, \psi(y_1)^2 \int_{\R^d} \dd y_2\, \psi(y_2)^2 \int_0^\infty \dd s\,s\,p_s(y_1,y_2)\\
&= \tfrac{\Gamma((d-4)/2)}{16\pi^{d/2}} \int_{\R^d} \dd y_1 \int_{\R^d} \dd y_2\, \psi(y_1)^2 |y_1-y_2|^{4-d} \psi(y_2)^2.
\end{aligned}
\end{equation}
Now use \eqref{e14}--\eqref{e15} with $\alpha=4$, i.e., $p=2d/(d+4)$, to obtain
\begin{align}
\label{15al}
\|v_{\psi}\|_2^2
&\leq \tfrac{\Gamma((d-4)/2)}{16\pi^{d/2}}\, C(d,d-4)\,\|\psi^2\|^2_{2d/(d+4)}\nonumber\\
&= \tfrac{\Gamma((d-4)/2)}{16\pi^{d/2}}\,C(d,d-4)\,\|\psi\|^4_{4d/(d+4)}.
\end{align}
By \eqref{e15a}--\eqref{e15b} with $p_{\gamma}=4d/(d+4)$, $p_0=2$, $p_1=2d/(d-2)$, for $5 \leq d \leq 8$ it follows from \eqref{15al} that

\begin{align}
\label{15a2}
\|v_{\psi}\|_2^2
&\leq \tfrac{\Gamma((d-4)/2)}{16\pi^{d/2}}\,C(d,d-4)\Vert\psi\Vert_{2d/(d-2)}^{d-4}\nonumber\\&
\le \tfrac{\Gamma((d-4)/2)}{16\pi^{d/2}}\,C(d,d-4)S_d^{-(d-4)/2}\Vert \nabla\psi\Vert_2^{d-4},
\end{align}
where we use \eqref{e11}. The right-hand side of \eqref{15a2} is finite because $\psi\in H^1(\R^d)$.
\end{proof}

%%%

\paragraph{Standardisation and basic properties.}

We are now ready prove Theorem~\ref{thm:standard}.
\smallskip

\begin{proof}
(i) To bring the variational formula to a standard form, substitute $u(x)=w(px)$ together with \eqref{e7} into \eqref{PAM}, to get
\begin{equation*}
p^2(\Delta w)(px) = c_d\,q^2\,\psi^2(px)\,w(px), \qquad w(\infty) \equiv 1.
\end{equation*}
Choose
\begin{equation}
\label{e17}
p^2=c_d\,q^2,
\end{equation}
to obtain that
\begin{equation}
\label{e18}
\Delta w=\psi^2 w.
\end{equation}
The unique solution of \eqref{e18} with $w(\infty)\equiv1$ is given by
\begin{equation*}
w_\psi(x)=\bar\E_x\left(\ee^{-\int_0^{\infty} \dd s\,\psi^2(\bar\beta_s)}\right),
\end{equation*}
where $\bar\beta = (\bar\beta_s)_{s \geq 0}$ is an auxiliary Brownian motion on $\R^d$ with generator $\Delta$, so that $w_\psi = u_\psi$ with $u_\psi$ as in Theorem~\ref{thm:standard}(i). Choose $p^d=q^2$, so that $\Vert\psi\Vert_2^2=1$ by \eqref{e7} and \eqref{e8*alt}. This gives, together with \eqref{e17},
\begin{equation*}
p = c_d^{-1/(d-2)}, \qquad q=c_d^{-d/(2(d-2))},
\end{equation*}
which allows us to rewrite \eqref{Idb}--\eqref{PAM} as
\begin{equation*}
I_d(b)=c_d^{-2/(d-2)}\,\chi_d\left(\frac{b}{c_d}\right),
\end{equation*}
with $\chi_d$ given by \eqref{chiddef}.

\medskip\noindent
(ii) It is obvious that $\theta \mapsto \chi_d(\theta)$ is non-increasing on $(0,1]$ and zero on $[1,\infty)$. Given a measurable function $\psi\colon\,\R^d\to\R$,
let $I_{\psi^2}$ be the non-negative random variable defined by
\begin{equation*}
I_{\psi^2} = \int_0^\infty \dd s\,\psi^2(\bar\beta_s).
\end{equation*}
Recall that
\begin{equation}
\label{upsirel}
u_\psi(x) = \bar\E_x\left(\ee^{-I_{\psi^2}}\right).
\end{equation}
The proof that $\theta \mapsto \chi_d(\theta)$ is uniformly continuous on compact subsets of $(0,1)$ relies on the following estimate.

\begin{lemma}
\label{Le1}
Let $\eps \in (0,1)$ and $\theta \in [\eps,1-\eps]$. Suppose that $\psi$ satisfies
\begin{equation}
\Vert\psi\Vert_{2}=1, \quad \int_{\R^d} \psi^2 u_\psi = \theta,
\quad \Vert\nabla\psi\Vert_2^2 \leq 2\chi_d(\theta).
\label{e2alt}
\end{equation}
Then
\begin{equation}
\int_{\R^d} \dd x\, \psi^2(x)\,\bar\E_x\left(I_{\psi^2}\,\ee^{-rI_{\psi^2}}\right)
\geq C_d r^{-2} \eps^{\max\{3,d/2\}}, \qquad r \geq 1,
\label{e3alt}
\end{equation}
where $C_d>0$ is some constant that depends on $d$ only.
\end{lemma}

\begin{proof}
The proof uses the Sobolev inequality and the H\"older interpolation inequality, which can be used both for $\psi$ and $v_\psi$ because of Lemma~\ref{lem:SE}.

\medskip\noindent
{\bf 1.} Let $v_r$ be defined by
\begin{equation*}
v_r(x) = 1-\bar\E_x\left(\ee^{-rI_{\psi^2}}\right).
\end{equation*}
Then $v_r$ satisfies
\begin{equation}
-\Delta v_r = r\psi^2(1-v_r),
\label{e4alt}
\end{equation}
and
\begin{equation*}
\int_{\R^d} \dd x\,\psi^2(x)\,\bar\E_x\left(I_{\psi^2} \ee^{-rI_{\psi^2}}\right)
= \int_{\R^d} \dd x\,\psi^2(x) v_r^{\prime}(x),
\end{equation*}
where
\begin{equation*}
v_r^\prime(x) = \frac{\partial}{\partial r} v_r(x).
\end{equation*}
Differentiating \eqref{e4alt} with respect to $r$, we get
\begin{equation}
-\Delta v_r^\prime = \psi^2(1-v_r)-r\psi^2v_r^\prime.
\label{e8alt}
\end{equation}
Multiplying \eqref{e8alt} by $v_r$ and integrating over $\R^d$, we get
\begin{equation}
-\int_{\R^d} v_r^\prime \Delta v_r
= - \int_{\R^d} v_r \Delta v_r^\prime
= \int_{\R^d} \psi^2 v_r(1-v_r) -r \int_{\R^d} \psi^2 v_r v_r^\prime.
\label{e9alt}
\end{equation}
Substituting \eqref{e4alt} into the left-hand side of \eqref{e9alt}, we obtain
\begin{equation*}
r \int_{\R^d} \psi^2 v_r^\prime (1-v_r) = \int_{\R^d} \psi^2 v_r(1-v_r)
- r \int_{\R^d} \psi^2 v_r v_r^\prime.
\end{equation*}
Cancelling two terms and using once more \eqref{e4alt}, we arrive at
\begin{equation}
\label{strel}
r \int_{\R^d} \psi^2 v_r^\prime
= \int_{\R^d} \psi^2 v_r(1-v_r)
= -\frac{1}{r} \int_{\R^d} v_r \Delta v_r
= \frac{1}{r} \int_{\R^d} |\nabla v_r|^2
\geq \frac{1}{r} S_d\left(\int_{\R^d} v_r^{2d/(d-2)}\right)^{(d-2)/d},
\end{equation}
where the inequality uses \eqref{e11}. We will use this bound to complete the proof.

\medskip\noindent
{\bf 2.} First consider the case $d \geq 6$. Because $r \geq 1$ we have, by \eqref{upsirel}--\eqref{e2alt}
and H\"{o}lder's inequality,
\begin{equation}
1-\theta = \int_{\R^d} \psi^2 (1-u_\psi) \leq \int_{\R^d} \psi^2 v_r \leq \left(\int_{\R^d}
v_r^{\alpha/(\alpha-1)}\right)^{(\alpha-1)/\alpha}
\left(\int_{\R^d} \psi^{2\alpha}\right)^{1/\alpha}.
\label{e13alt}
\end{equation}
The choice $\alpha=\frac{d}{d-2}$ in \eqref{e13alt} gives
\begin{equation*}
\begin{aligned}
1-\theta &\leq \left(\int_{\R^d} \psi^{2d/(d-2)}\right)^{(d-2)/d} \left(\int_{\R^d} v_r^{d/2}\right)^{2/d}
\leq S_{d}^{-1} \Vert\nabla\psi\Vert_2^2 \left(\int_{\R^d} v_r^{d/2}\right)^{2/d}\\
&\leq S_d^{-1} 2 \chi_d(\theta)\left(\int_{\R^d} v_r^{d/2}\right)^{2/d}
\leq S_d^{-1} 2 \chi_d(\theta)\left(\int_{\R^d} v_r^{2d/(d-2)}\right)^{2/d}\\
&\leq S_d^{-1} 2 \chi_d(\theta)\left(S_d^{-1} r^2 \int_{\R^d} \psi^2 v_r^{\prime}\right)^{2/(d-2)},
\end{aligned}
\end{equation*}
where the second inequality uses \eqref{e11}, the third uses \eqref{e2alt}, the fourth uses that $0 \leq v_r \leq1$ and $d/2 \geq 2d/(d-2)$ for $d\geq6$, and the fifth uses \eqref{strel}. Hence
\begin{equation}
\int_{\R^d} \psi^2 v_r^{\prime}
\geq S_d r^{-2} \left[(1-\theta) S_d \left(2\chi_d(\theta)\right)^{-1}\right]^{(d-2)/2}.
\label{e15alt}
\end{equation}
By the second inequality in \eqref{e9} (which will be proved below), we have
\begin{equation}
\chi_d(\theta)^{-1} \geq \kappa_d^{-2/(d-2)}\lambda_{d}^{-1}\theta^{2/(d-2)}.
\label{e16alt}
\end{equation}
Combining \eqref{e15alt}--\eqref{e16alt}, we arrive at
\begin{equation*}
\int_{\R^d} \psi^2 v_r^{\prime} \geq 2^{-(d-2)/2} S_d^{d/2} r^{-2} \kappa_d^{-1} \lambda_d^{-(d-2)/2}
\theta(1-\theta)^{(d-2)/2}.
\end{equation*}
Since $\theta(1-\theta)^{(d-2)/2} \geq \eps^{d/2}$, this proves \eqref{e3alt} for $d \geq 6$.

\medskip\noindent
{\bf 3.} Next consider the case $d=5$. The choice $\alpha=\frac{2d}{d+2}$ in \eqref{e13alt} gives
\begin{equation}
\begin{aligned}
1-\theta
&\leq \left(\int_{\R^d}\psi^{4d/(d+2)}\right)^{(d+2)/2d} \left(\int_{\R^d} v_r^{2d/(d-2)}\right)^{(d-2)/2d}\\
&\leq\left(r^2 S_d^{-1} \int_{\R^d} \psi^2 v_r^\prime\right)^{1/2}
\left(\int_{\R^d} \psi^{4d/(d+2)}\right)^{(d+2)/2d}\\
&= r S_d^{-1/2} \left(\int_{\R^d} \psi^2 v_r^\prime\right)^{1/2}
\left(\int_{\R^d} \psi^{4d/(d+2)}\right)^{(d+2)/2d},
\label{e18alt}
\end{aligned}
\end{equation}
where the second inequality uses \eqref{strel}. By \eqref{e15a}--\eqref{e15b} with $p_{0}=2$, $p_1=2d/(d-2)$, and $p_\gamma=4d/(d+2)$, together with \eqref{e11}, we have
\begin{equation}
\left(\int_{\R^d} \psi^{4d/(d+2)}\right)^{(d+2)/d}
\leq\Vert\psi\Vert_{2d/(d-2)}^{d-2}
\leq S_d^{-(d-2)/2}\Vert\nabla\psi\Vert_2^{d-2}
\leq S_d^{-(d-2)/2} \left(2\chi_d(\theta)\right)^{(d-2)/2},
\label{e19alt}
\end{equation}
where the last inequality uses \eqref{e2alt}. Combining \eqref{e18alt}--\eqref{e19alt}, we get
\begin{equation*}
\int_{\R^d} \psi^2 v_r^{\prime}
\geq r^{-2} S_d^{d/2}(1-\theta)^2\left(2\chi_d(\theta)\right)^{-(d-2)/2}.
\end{equation*}
Via the second inequality in \eqref{e9}, we get
\begin{equation*}
\int_{\R^d} \psi^2 v_r^{\prime} \geq 2^{-(d-2)/2} S_d^{d/2} r^{-2} \kappa_d^{-1}\lambda_d^{-(d-2)/2}
\theta(1-\theta)^2.
\end{equation*}
Since $\theta(1-\theta)^{2}\geq\eps^{3}$, this proves \eqref{e3alt} for $d=5$.
\end{proof}

With Lemma~\ref{Le1} in hand we can prove the uniform continuity of $\chi_d$ on compact subsets of $(0,1)$. Since $\chi_d$ is non-increasing, it suffices to prove that for any $\eps,\eps^\prime>0$ there exists a $\delta\in(0,\tfrac12\eps]$ such that, for all $\theta\in[\eps,1-\eps]$ and $\theta^\prime \in \left[\theta-\delta,\theta\right]$,
\begin{equation}
\chi_d(\theta^\prime) \leq \chi_d(\theta)+\eps^\prime,
\label{rc1}
\end{equation}
where we may assume that
\begin{equation}
0 < \eps,\eps^\prime \leq \eps_d
\label{rc1a}
\end{equation}
with $\eps_d>0$ depending on $d$ only.

\medskip\noindent
{\bf (a)} Choose a sequence $(\psi_n)_{n\in\N}$ satisfying
\begin{equation*}
\|\psi_n\|_{2}=1, \quad \int_{\R^d} \psi_n^2 u_{\psi_n} = \theta, \qquad n \in\N,
\end{equation*}
and
\begin{equation*}
\lim_{n\to\infty} \|\nabla\psi_n\| _2^2 = \chi_d(\theta).
\end{equation*}
Such a sequence exists. Indeed, take any sequence $(\psi_n)_{n\in\N}$ that is admissible in \eqref{chiddef} and satisfies $\lim_{n\to\infty}\|\nabla\psi_n\|_2^2 = \chi_d(\theta)$. If $\theta_n = \int_{\R^d} \psi_n^2 u_{\psi_n}<\theta$, then replace $\psi_n$ by $q_n^{d/2}\psi_n(q_n\cdot)$, with $q_n\in(0,1)$ chosen such that equality holds. This is possible because, by the computation below, $q \mapsto \int_{\R^d} \dd x\,\psi_n^2(x)\,\bar\E_x(\exp[-q^{d-2}I_{\psi_n^2}])$ is continuous and non-increasing on $(0,1]$, equals $\theta_n$ at $q=1$, and tends to $1$ as $q\downarrow 0$ (by dominated convergence, because $\bar\E_x(I_{\psi_n^2}) = \int_{\R^d}\dd y\,G(x,y)\psi_n^2(y)<\infty$ for Lebesgue-a.e.\ $x$, since $\psi_n^2\in L^1(\R^d)$ and $G(0,\cdot)\in L^1(\R^d)+L^\infty(\R^d)$). The replacement does not increase the Dirichlet norm, because it multiplies it by $q_n^2<1$.
For all $n$ sufficiently large we have $\|\nabla\psi_n\|_2^2 \leq 2\chi_d(\theta)$, and therefore Lemma~\ref{Le1} is applicable. For $q \geq 1$, define
\begin{equation*}
\psi_{n,q}(x) = q^{d/2} \psi_n(qx),
\end{equation*}
so that
\begin{equation*}
\|\psi_{n,q}\|_2 = 1, \quad \| \nabla\psi_{n,q}\| _2^2
= q^2\|\nabla\psi_n\| _2^2, \qquad n \in \N.
\end{equation*}
Then
\begin{equation*}
\begin{aligned}
u_{\psi_{n,q}}(x)
&= \bar\E_x\left(\exp\left[-q^d \int_0^\infty \dd s\, \psi_n^2(q\bar\beta_s)\right]\right)\\
&= \bar\E_{qx}\left(\exp\left[-q^d \int_0^\infty \dd s\,\psi_n^2(\bar\beta_{sq^2})\right]\right)
= \bar\E_{qx}\left(\exp\left[-q^{d-2} I_{\psi_n^2}\right]\right),
\end{aligned}
\end{equation*}
and hence
\begin{equation*}
\begin{aligned}
\int_{\R^d} \psi_{n,q}^2 u_{\psi_{n,q}}
&= q^d \int_{\R^d} \dd x\, \psi_n^2(qx)\, \bar\E_{qx}\left(\exp\left[-q^{d-2}I_{\psi_n^2}\right]\right)\\
&= \int_{\R^d} \dd x\,\psi_n^2(x)\, \bar\E_x\left(\exp\left[-q^{d-2}I_{\psi_n^2}\right]\right).
\end{aligned}
\end{equation*}
Choose $r=q^{d-2}$
to obtain,
\begin{equation*}
\frac{\dd}{\dd r} \int_{\R^d} \psi_{n,q}^2 u _{\psi_{n,q}}
= - \int_{\R^d} \dd x\, \psi_n^2(x)\,\bar\E_x\left(I_{\psi_n^2} \mathrm{e}^{-rI_{\psi_n^2}}\right).
\end{equation*}
Using Lemma \ref{Le1}, we see that for $q \geq 1$ and $n$ large enough,
\begin{equation*}
\frac{\dd}{\dd r} \int_{\R^d} \psi_{n,q}^2 u_{\psi_{n,q}} \leq - C_d r^{-2} \eps^{\max\{3,d/2\}}.
\end{equation*}
Integrating over $r\in[1,q^{d-2}]$ and using that $r^{-2} \geq 2^{-2(d-2)}$ for $1 \leq r \leq 2^{d-2}$, we find that, for $1\leq q \leq2$,
\begin{equation}
\int_{\R^d} \psi_{n,q}^2 u_{\psi_{n,q}}
\leq \int_{\R^d} \psi_n^2 u_{\psi_n}
- C'_d \eps^{\max\{3,d/2\}} \left(q^{d-2}-1\right)
= \theta - C'_d \eps^{\max\{3,d/2\}}\left(q^{d-2}-1\right).
\label{rc2}
\end{equation}

\medskip\noindent
{\bf (b)} Given $\theta^\prime<\theta$, we choose
\begin{equation*}
q = \left[1+\frac{\theta-\theta^\prime}{C'_d \eps^{\max\{3,d/2\}}}\right]^{1/(d-2)},
\end{equation*}
with $C'_d = 2^{-2(d-2)}C_d$ the constant in \eqref{rc2}. Below we check that $1\leq q\leq 2$ when $\eps_d$ in \eqref{rc1a} is small enough. Hence from \eqref{rc2} we get that, for $n$ large enough, $\theta_{n,q} \leq \theta^\prime$ with
\begin{equation*}
\theta_{n,q} = \int_{\R^d} \psi_{n,q}^2 u_{\psi_{n,q}}.
\end{equation*}
Therefore
\begin{equation*}
\chi_d(\theta_{n,q}) \leq \| \nabla\psi_{n,q}\| _2^2
= q^2 \|\nabla\psi_n\|_2^2,
\end{equation*}
and so from the monotonicity of $\chi_d$ we obtain that
\begin{equation*}
\chi_d(\theta^\prime) \leq q^2\|\nabla\psi_n\|_2^2.
\end{equation*}
Taking the limit $n\to\infty$, we get
\begin{equation*}
\begin{aligned}
\chi_d(\theta^\prime) \leq q^2 \chi_d(\theta)
&= \left[1+\frac{\theta-\theta^\prime}{C'_d\eps^{\max\{3,d/2\}}}\right]^{2/(d-2)}\,\chi_d(\theta)\\
&\leq \chi_d(\theta) + \frac{2}{d-2}\frac{\theta-\theta'}{C'_d \eps^{\max\{3,d/2\}}}\,\chi_d(\theta)\\
&\leq \chi_d(\theta) + \frac{2}{d-2}\frac{\delta}{C'_d \eps^{\max\{3,d/2\}}}\,\chi_d(\eps)
\leq \chi_d(\theta) + \eps^\prime,
\end{aligned}
\end{equation*}
where we use that $(1+x)^{2/(d-2)} \leq 1+\frac{2}{d-2}x$ for $x \geq 0$ and $d \geq 4$, that $\chi_d(\theta)\leq\chi_d(\eps)$, and we choose
\begin{equation*}
\delta = \min\Big\{\tfrac12\eps,\,\frac{d-2}{2}\frac{C'_d\eps^{\max\{3,d/2\}}}{\chi_d(\eps)}\,\eps^\prime\Big\}.
\end{equation*}
Note that, since $\theta-\theta^\prime \leq \delta$, we have $(\theta-\theta^\prime)/C'_d \eps^{\max\{3,d/2\}} \leq (d-2)\eps^\prime/2\chi_d(\eps)$, which can be made small by picking $\eps_d$ in \eqref{rc1a} small enough. Hence $1 \leq q \leq 2$ for $\eps_d$ small enough. This completes the proof of \eqref{rc1}.

\medskip\noindent
{\bf (c)} Since $\chi_d$ is non-increasing and vanishes on $[1,\infty)$, continuity of $\chi_d$ at $\theta=1$ amounts to the statement $\lim_{\theta\uparrow1}\chi_d(\theta) = 0$. Fix a smooth $\psi$ with compact support and $\|\psi\|_2=1$, and put $\psi_q(x) = q^{d/2}\psi(qx)$, $q>0$. By the computation in (a),
\begin{equation*}
f(q) = \int_{\R^d} \psi_q^2\,u_{\psi_q} = \int_{\R^d} \dd x\,\psi^2(x)\,\bar\E_x\left(\exp\left[-q^{d-2}I_{\psi^2}\right]\right),
\end{equation*}
which is continuous and non-increasing in $q$, satisfies $f(q)<1$ for every $q>0$ (because $\bar\E_x(I_{\psi^2}) = \int_{\R^d}\dd y\,G(x,y)\psi^2(y) > 0$ for all $x$), and satisfies $\lim_{q \downarrow 0} f(q)=1$ (by dominated convergence, because $\bar\E_x(I_{\psi^2}) = \int_{\R^d}\dd y\,G(x,y)\psi^2(y)<\infty$ for all $x$, since $\psi$ is bounded with compact support). Fix $q_0>0$. For $\theta\in[f(q_0),1)$, let $q(\theta)=\inf\{q\in(0,q_0]\colon\,f(q)\leq\theta\}$. Then $f(q(\theta)) \leq \theta$ by continuity, and $q(\theta) \downarrow 0$ as $\theta\uparrow 1$, because $f<1$ on $(0,q_0]$. Since $\|\psi_{q(\theta)}\|_2=1$ and $\|\nabla\psi_{q(\theta)}\|_2^2 = q(\theta)^2\|\nabla\psi\|_2^2$, we conclude that $\chi_d(\theta) \leq q(\theta)^2\|\nabla\psi\|_2^2 \to 0$ as $\theta \uparrow 1$.
\end{proof}

%%%

\subsection{Proof of Theorem~\ref{thm:scal}: Asymptotic scaling properties}
\label{ssec:scal}

\medskip\noindent
{\bf Proof of \eqref{e4}.}
Let $\psi\in H^1(\R^d)$ with $\|\psi\|_2=1$, and write $u=u_\psi$. Since $x \mapsto 1-\ee^{-x}$ is concave on $\R$, Jensen's inequality gives
\begin{align}
\label{e22}
1-u(x)
&\le 1-\exp\left[-\bar\E_x\left(\int_0^\infty \dd s\,\psi^2(\bar\beta_s)\right)\right]\nonumber \\[0.2cm]
& =1-\exp\left[-\int_0^\infty \dd s\,\int_{\R^d} \dd y\,p_s(x,y)\,\psi^2(y)\right]\nonumber \\[0.2cm]
&=1-\exp\left[-\int_{\R^d} \dd y\,G(x,y)\,\psi^2(y) \right].
\end{align}
It follows from \eqref{chiddef} and \eqref{e22} that, for $0 < \theta < 1$,
\begin{equation}
\label{e24}
\chi_d(\theta)\ge \inf\left\{\Vert\nabla\psi\Vert_2^2\colon\,\psi\in H^1(\R^d),\,\Vert\psi\Vert_2^2=1,\,
\int_{\R^d}\dd x\,\psi^2(x)\,\exp\left[-\int_{\R^d} \dd y\,G(x,y)\,\psi^2(y)\right] \leq \theta\right\}.
\end{equation}
Applying Jensen's inequality once more for the probability measure $\psi^2(x)\,\dd x$, we get from \eqref{e24} that
\begin{align*}
\chi_d(\theta)
&\geq \inf\left\{\Vert\nabla\psi\Vert_2^2\colon\,\psi\in H^1(\R^d),\,
\Vert\psi\Vert_2^2=1,\,\ee^{-G_\psi} \leq \theta\right\}\nonumber \\
&=\inf\left\{\Vert\nabla\psi\Vert_2^2\colon\,\psi\in H^1(\R^d),\,\Vert\psi\Vert_2^2=1,\,
G_\psi \geq \log(1/\theta)\right\}\nonumber\\&
\ge\inf\left\{\Vert\nabla\psi\Vert_2^2\colon\,\psi\in H^1(\R^d),\,\Vert\psi\Vert_2^2=1,\,
G_\psi \geq 1-\theta\right\}.
\end{align*}
By \eqref{e7} and \eqref{e6}, we have for $p>0$ that if $\psi(x)=p^{d/2}\widetilde{\psi}(px)$, then
\begin{equation}\label{e25a}
G_{\psi}=p^{d-2}G_{\widetilde{\psi}}.
\end{equation}
The choice $p=(1-\theta)^{1/(d-2)}$ yields
\begin{equation*}
\chi_d(\theta)\ge(1-\theta)^{2/(d-2)}\inf\left\{\Vert\nabla\widetilde{\psi}\Vert_2^2\colon\,\widetilde{\psi}\in H^1(\R^d),\,\Vert\widetilde{\psi}\Vert_2^2=1,\,
G_{\widetilde{\psi}} \geq 1\right\},
\end{equation*}
where we have used the scaling identities in \eqref{e7}--\eqref{e8*alt}.
This proves that
\begin{equation}
\label{liminf}
\liminf_{\theta\uparrow 1}\chi_d(\theta)(1-\theta)^{-2/(d-2)}\ge \mathfrak{C}_d,
\end{equation}
where $\mathfrak{C}_d$ is given by \eqref{e5}.

Next we show that
\begin{equation}
\label{limsup}
\limsup_{\theta\uparrow 1}\chi_d(\theta)(1-\theta)^{-2/(d-2)}\le \mathfrak{C}_d.
\end{equation}
Let $d=5,6$, and let $\textup{RSNI}$ be the collection of radially symmetric non-increasing functions on $\R^d$. For $\psi\in H^1(\R^d)$ with $\|\psi\|_2=1$, write $v_\psi = 1-u_\psi$, which solves \eqref{a1alt}--\eqref{a2alt} by Lemma~\ref{lem:SE}. Multiplying both sides of \eqref{a1alt} by $\psi^2(x)$ and integrating over $\R^d$, we get
\begin{equation}
\label{e56}
\int_{\R^d}v_{\psi}\psi^2 = G_\psi - H_\psi,
\end{equation}
where
\begin{equation}
\label{e56alt}
H_{\psi}=\int_{\R^d}\dd x\,\int_{\R^d}\dd y\,v_{\psi}(y)\,G(x,y)\,\psi^2(x)\psi^2(y).
\end{equation}
Unlike $G_{\psi}$, $H_{\psi}$ does not satisfy a scaling relation like \eqref{e25a}. We will obtain a pointwise estimate for $v_{\psi}$, and then apply Lebesgue's dominated convergence theorem.

\medskip\noindent
{\bf A. Pointwise bound.} Let $\psi\in H^1(\R^d)\cap\textup{RSNI}$ with $\|\psi\|_2=1$. Then $v_\psi$ is radially symmetric by \eqref{a1alt}, and non-increasing in $|x|$ by \eqref{upsirel}, so that $v_{\psi}\in \textup{RSNI}$. If, moreover,
\begin{equation}
\label{e61a}
\int_{\R^d} v_{\psi}\psi^2 \leq 1-\theta,
\end{equation}
then, since $v_{\psi}\in D^1(\R^d)$, \eqref{a2alt} and \eqref{e11} give, for any $R>0$,
\begin{align*}
1-\theta\ge \int_{\R^d} v_{\psi}\psi^2& \ge \int_{\R^d} v_{\psi}\psi^2(1-v_{\psi})=-\int_{\R^d}v_{\psi}\Delta v_{\psi}=\|\nabla v_{\psi}\|_2^2\ge S_d \|v_{\psi}\|^2_{2d/(d-2)}\nonumber\\&
\ge S_d\Big(d\omega_d\int_{(0,R)}\dd r\, r^{d-1} v_{\psi}(r)^{2d/(d-2)}\Big)^{(d-2)/d}
\ge K\,v_{\psi}(R)^2R^{d-2},
\end{align*}
with $K=S_d\,\omega_d^{(d-2)/d}$, where we use that $v_\psi$ is non-increasing. Since also $v_\psi\leq1$, we get
\begin{equation}
\label{e61e}
v_{\psi}(y)\le m_\theta(y) = \min\big\{1,K^{-1/2}(1-\theta)^{1/2}|y|^{-(d-2)/2} \big\}, \qquad y \in \R^d.
\end{equation}

\medskip\noindent
{\bf B. Sufficient condition for admissibility.} For $\psi\in H^1(\R^d)$, put
\begin{equation}
\label{e61f}
R_{\psi}(\theta) = \kappa_d^{-1}\int_{\R^d}\dd x\,\int_{\R^d}\dd y\,m_\theta(y)\,\frac{\psi^2(x)\psi^2(y)}{|x-y|^{d-2}}.
\end{equation}
We claim that if $\psi\in H^1(\R^d)\cap\textup{RSNI}$ with $\|\psi\|_2=1$ satisfies
\begin{equation}
\label{e61g}
G_\psi \geq 1-\theta+R_\psi(\theta),
\end{equation}
then $\int_{\R^d}\psi^2u_\psi\leq\theta$, i.e., $\psi$ is admissible in \eqref{chiddef}. Indeed, suppose that $\int_{\R^d}\psi^2u_\psi>\theta$, i.e., $\int_{\R^d} v_\psi\psi^2 < 1-\theta$. Then \eqref{e61a} holds, so that \eqref{e61e} and \eqref{e56alt} give $H_\psi\leq R_\psi(\theta)$. By \eqref{e56} and \eqref{e61g}, this yields $\int_{\R^d}v_\psi\psi^2 \geq G_\psi-R_\psi(\theta) \geq 1-\theta$, which is a contradiction. Consequently,
\begin{equation}
\label{e61i}
\chi_d(\theta) \le \inf\Big\{\|\nabla\psi\|_2^2\colon\,\psi \in H^1(\R^d)\cap \textup{RSNI},\,
\|\psi\|^2_2 = 1,\,G_\psi \geq 1-\theta+R_\psi(\theta)\Big\}.
\end{equation}

\medskip\noindent
{\bf C. Integrability.} By the Hardy-Littlewood-Sobolev inequality \eqref{e14}--\eqref{e15} with $f=h=\psi^2$, $\alpha=2$ and $p=2d/(d+2)$, we have
\begin{equation}
\label{e61h}
\kappa_d^{-1}\int_{\R^d}\dd x\,\int_{\R^d}\dd y\,\frac{\psi^2(x)\psi^2(y)}{|x-y|^{d-2}}
\le \kappa_d^{-1}C(d,d-2)\|\psi^2\|_{2d/(d+2)}^2
= \kappa_d^{-1}C(d,d-2)\|\psi\|_{4d/(d+2)}^4.
\end{equation}
By H\"older's interpolation inequality \eqref{e15a}--\eqref{e15b} with $p_\gamma=4d/(d+2)$, $p_0=2$ and $p_1=2d/(d-2)$, we find that $\gamma=(6-d)/4$, which lies in $[0,1]$ for $d=5,6$. Hence, with $\|\psi\|_2^2=1$ and \eqref{e11},
\begin{equation}
\label{e61hh}
\|\psi\|_{4d/(d+2)}^4\le \|\psi\|_{2d/(d-2)}^{d-2} \le \Big(\frac{\|\nabla\psi\|_2^2}{S_d}\Big)^{(d-2)/2}.
\end{equation}
In particular, the integrand in \eqref{e61h} is integrable for every $\psi\in H^1(\R^d)$, and so is the integrand in \eqref{e61f}.

\medskip\noindent
{\bf D. Scaling.} Fix $\phi\in H^1(\R^d)\cap\textup{RSNI}$ with $\|\phi\|_2=1$ and $G_\phi\geq1$, and put
\begin{equation*}
\bar\rho_\phi(\theta) = \kappa_d^{-1}\int_{\R^d}\dd x\,\int_{\R^d}\dd y\,
\min\big\{1,\sqrt2\,K^{-1/2}(1-\theta)|y|^{-(d-2)/2}\big\}\,\frac{\phi^2(x)\phi^2(y)}{|x-y|^{d-2}}.
\end{equation*}
By Step C and Lebesgue's dominated convergence theorem,
\begin{equation}
\label{e61j}
\lim_{\theta\uparrow1}\bar\rho_\phi(\theta) = 0.
\end{equation}
Let $\theta$ be so close to $1$ that $\bar\rho_\phi(\theta)\leq\frac12$, put $s_\theta = 2\bar\rho_\phi(\theta) \in [0,1]$, and let $\psi_p(x)=p^{d/2}\phi(px)$ with $p^{d-2}=(1-\theta)(1+s_\theta)$. Then $\psi_p\in H^1(\R^d)\cap\textup{RSNI}$, $\|\psi_p\|_2=1$, $\|\nabla\psi_p\|_2^2 = p^2\|\nabla\phi\|_2^2$ by \eqref{e8*alt}, and $G_{\psi_p}=p^{d-2}G_\phi\geq p^{d-2}$ by \eqref{e25a}. Moreover, the change of variables $(x,y) \to (x/p,y/p)$ in \eqref{e61f} gives
\begin{equation*}
R_{\psi_p}(\theta) = p^{d-2}\,\kappa_d^{-1}\int_{\R^d}\dd x\,\int_{\R^d}\dd y\,
\min\big\{1,K^{-1/2}(1-\theta)(1+s_\theta)^{1/2}|y|^{-(d-2)/2}\big\}\,\frac{\phi^2(x)\phi^2(y)}{|x-y|^{d-2}}
\leq p^{d-2}\,\bar\rho_\phi(\theta),
\end{equation*}
where we use that $(1-\theta)^{1/2}p^{(d-2)/2} = (1-\theta)(1+s_\theta)^{1/2}$ and $s_\theta\leq1$. Hence
\begin{equation*}
G_{\psi_p} - R_{\psi_p}(\theta) \geq p^{d-2}\big(1-\bar\rho_\phi(\theta)\big)
= (1-\theta)\big(1+2\bar\rho_\phi(\theta)\big)\big(1-\bar\rho_\phi(\theta)\big) \geq 1-\theta,
\end{equation*}
because $(1+2x)(1-x)=1+x(1-2x)\geq 1$ for $x\in[0,\frac12]$. Thus, $\psi_p$ satisfies \eqref{e61g}, and \eqref{e61i} yields
\begin{equation*}
\chi_d(\theta)\le \|\nabla\psi_p\|_2^2 = (1-\theta)^{2/(d-2)}\big(1+2\bar\rho_\phi(\theta)\big)^{2/(d-2)}\,\|\nabla\phi\|_2^2.
\end{equation*}
By \eqref{e61j}, it follows that
\begin{equation*}
\limsup_{\theta\uparrow 1}\chi_d(\theta)(1-\theta)^{-2/(d-2)}\le \|\nabla\phi\|_2^2.
\end{equation*}

\medskip\noindent
{\bf E. Rearrangement.} It remains to show that the infimum in \eqref{e5} does not change when $\psi$ is restricted to $\textup{RSNI}$. Let $\psi^*$ denote the symmetric decreasing rearrangement of $|\psi|$. Then $\|\psi^*\|_2=\|\psi\|_2$, $\|\nabla\psi^*\|_2\leq\|\nabla\psi\|_2$ by \cite[Lemma 7.17]{LL97}, and $G_{\psi^*} \geq G_\psi$ by the Riesz rearrangement inequality \cite[Theorem 3.7]{LL97}, because $G(x,y)$ is a symmetric decreasing function of $x-y$. Hence
\begin{equation*}
\mathfrak{C}_d = \inf\big\{\Vert\nabla\phi\Vert_2^2\colon\,
\phi\in H^1(\R^d)\cap\textup{RSNI},\,\Vert\phi\Vert_2^2=1,\, G_\phi \geq 1\big\},
\end{equation*}
and taking the infimum over $\phi$ in Step D we obtain \eqref{limsup}. Together with \eqref{liminf}, this completes the proof of \eqref{e4}.

\medskip\noindent
{\bf Proof of the first inequality in \eqref{e6a}.} By \eqref{e6} and \eqref{e61h}--\eqref{e61hh},
\begin{equation*}
G_\psi^{2/(d-2)} \le \Big(\kappa_d^{-1}C(d,d-2)\Big)^{2/(d-2)}S_d^{-1}\Vert \nabla \psi\Vert_{2}^{2}.
\end{equation*}
By \eqref{e12}, \eqref{e15} and \eqref{kappa}, a short computation shows that $\kappa_d/C(d,d-2)=S_d$, which is the well-known duality between the sharp Sobolev inequality and the sharp Hardy-Littlewood-Sobolev inequality \cite{L83}. Hence
\begin{equation*}
G_\psi^{2/(d-2)} \le S_d^{-d/(d-2)}\Vert \nabla \psi\Vert_{2}^{2}.
\end{equation*}
Since $G_{\psi}\ge 1$ for every $\psi$ that is admissible in \eqref{e5}, this proves the lower bound in \eqref{e6a}.

\medskip\noindent
{\bf Proof of the second inequality in \eqref{e6a}.} Let $p>0$, and choose as a test function a scaled maximiser of the Hardy-Littlewood-Sobolev inequality (see \cite[Theorem 3.1]{L83}):
\begin{equation*}
{\psi_p^*}^2(x) = A\big(1+p^2|x|^2\big)^{-(d+2)/2}.
\end{equation*}
Since $\int_{\R^d}\dd x\,(1+|x|^2)^{-s} = \pi^{d/2}\Gamma(s-\frac{d}{2})/\Gamma(s)$ for $s>\frac{d}{2}$ (see \cite[3.251.2]{GR} and \cite[8.384.1]{GR}), the requirement $\|\psi^*_p\|_2^2=1$ gives, with the help of \eqref{omega},
\begin{equation}
\label{es1}
\frac{A\omega_d}{p^d}=1.
\end{equation}
Next, a direct computation gives $-\Delta(1+|x|^2)^{-(d-2)/2} = d(d-2)(1+|x|^2)^{-(d+2)/2}$, so that we have $\int_{\R^d}\dd y\,G(x,y)\,(1+|y|^2)^{-(d+2)/2} = [d(d-2)]^{-1}(1+|x|^2)^{-(d-2)/2}$. Hence, by scaling,
\begin{equation*}
G_{\psi_p^*} = b_d\,\frac{A^2}{p^{d+2}}, \qquad
b_d = \frac{1}{d(d-2)}\int_{\R^d}\dd x\,(1+|x|^2)^{-d} = \frac{I_d}{d(d-2)},
\qquad I_d = \frac{\pi^{d/2}\,\Gamma(\frac{d}{2})}{\Gamma(d)}.
\end{equation*}
The requirement $G_{\psi^*_p}=1$ gives, with \eqref{es1},
\begin{equation}
\label{es2}
p^{d-2}=\frac{\omega_d^2}{b_d}.
\end{equation}
A straightforward calculation with the same integrals gives $\|\nabla\psi_1^*\|_2^2 = A\,\omega_d\,\frac{d(d+2)}{2(d+4)}$, and hence, by \eqref{e8*alt} and \eqref{es1}--\eqref{es2},
\begin{equation*}
\|\nabla\psi_p^*\|_2^2=\frac{d(d+2)}{2(d+4)}\,p^2 = \frac{d(d+2)}{2(d+4)}\Big(\frac{\omega_d^2}{b_d}\Big)^{2/(d-2)}.
\end{equation*}
Finally, since $\kappa_d/C(d,d-2)=S_d$ and ${\psi_1^*}^2$ is an optimiser of the Hardy-Littlewood-Sobolev inequality, we have $b_d = S_d^{-1}I_d^{(d+2)/d}$, i.e., $b_dS_d = I_d^{(d+2)/d}$. Numerically, $I_5^{7/5} \approx 0.957 \geq 4^{-3/2}$ and $I_6^{4/3} \approx 0.415 \geq 4^{-2}$, i.e., $b_d^{-1}\leq 4^{(d-2)/2}S_d$ for $d=5,6$. Therefore
\begin{equation*}
\mathfrak{C}_d \leq \frac{d(d+2)}{2(d+4)}\Big(\frac{\omega_d^2}{b_d}\Big)^{2/(d-2)}
\leq \frac{2d(d+2)}{d+4}\big(S_d\omega_d^2\big)^{2/(d-2)},
\end{equation*}
which is the upper bound in \eqref{e6a}.

\medskip\noindent
{\bf Proof of Theorem \ref{thm:scal}(ii), \eqref{e7**}.} For $\psi\in D^1(\R^d)$, let $v_{\psi}$ be the solution of
\begin{equation}
\label{a6}
-\Delta v=(1-v)\psi^2, \qquad v \in D^1(\R^d)
\end{equation}
(recall \eqref{a2alt}).
Note that $\{\psi\in H^1(\R^d),\|\psi\|_2^2=1\}=\{\psi\in D^1(\R^d),\|\psi\|_2^2=1\}.$ By \eqref{chiddef}, for $0 < \theta < 1$,
\begin{equation}
\label{a1}
\chi_d(\theta) \ge \inf\Big\{\Vert\nabla\psi\Vert_2^2\colon\,\psi \in D^1(\R^d),\,
\,\int_{\R^d} \psi^2 v_{\psi} \geq 1-\theta\Big\}.
\end{equation}
Substituting $v_{\psi}(x)=\widetilde{v}_{\psi}(qx)$ and $\psi(x)=q\widetilde{\psi}(qx)$ into the right-hand side of \eqref{a1}, we get, after removing tildes,
\begin{equation*}
\chi_d(\theta) \ge q^{4-d}\inf\Big\{\Vert\nabla\psi\Vert_2^2\colon\,\psi \in D^1(\R^d),\,
\,q^{-(d-2)}\int_{\R^d} \psi^2 v_{\psi} \geq 1-\theta\Big\}.
\end{equation*}
The choice $q=(1-\theta)^{-1/(d-2)}$ gives
\begin{equation}\label{a1a}
\chi_d(\theta)\ge (1-\theta)^{(d-4)/(d-2)}\mathfrak{D}_d
\end{equation}
with $\mathfrak{D}_d$ defined in \eqref{e8}.

Rewriting \eqref{chiddef}, we have
\begin{equation}
\label{a21}
\chi_d(\theta)=(1-\theta)^{(d-4)/(d-2)} \inf\Big\{\Vert\nabla\psi\Vert_2^2\colon\,
\psi \in D^1(\R^d),\,\Vert\psi\Vert_2^2=\frac{1}{1-\theta},\,
\,\int_{\R^d} \psi^2 v_{\psi} \geq 1\Big\}.
\end{equation}
Let $\psi_d$ be a minimiser of \eqref{e8} and suppose that \eqref{e8a} holds. Put
\begin{equation*}
\psi_{n,\theta}^2=\psi_{d}^2+\Big(\frac{1}{1-\theta}-\Vert\psi_{d}\Vert_2^2\Big)p_n,
\end{equation*}
where $p_n$ is as in \cite[Section 5.8]{vdBBdH01}, namely,
\begin{equation*}
p_n(x)=\frac{1}{\pi^{d/2}n^d}\ee^{-|x|^2/n^2},\,n\in \N.
\end{equation*}
Let $\theta$ be such that $\frac{1}{1-\theta}-\Vert\psi_{d}\Vert_2^2\geq0$, i.e., $\theta$ satisfies the constraint in \eqref{e7**}.  Then $\psi_{n,\theta}\in H^1(\R^d)$ and $\Vert\psi_{n,\theta}\Vert_2^2=(1-\theta)^{-1}$.  Since $\psi\mapsto v_{\psi}$ is increasing, we have $\int_{\R^d}\psi^2_{n,\theta}v_{\psi_{n,\theta}}\ge 1$, $\psi_{n,\theta}\in H^1(\R^d)$, and so $\psi_{n,\theta}$ satisfies the last constraint in the right-hand side of \eqref{a21}. Hence $\psi_{n,\theta}$ satisfies all the constraints in \eqref{a21}. Finally, by the convexity inequality for gradients, and the calculation in \cite[Section 5.8]{vdBBdH01}, we obtain that
\begin{equation*}
\Vert\nabla\psi_{n,\theta}\Vert_2^2\le \|\nabla \psi_d\|_2^2
+(1-\theta)^{-1}\frac{2d}{n^2}.
\end{equation*}
We minimise the right-hand side by letting $n\to\infty$. This gives that
\begin{equation}\label{a1b}
\chi_d(\theta)\le (1-\theta)^{(d-4)/(d-2)}\mathfrak{D}_d.
\end{equation}
The assertion under \eqref{e7**} follows from \eqref{a1a} and \eqref{a1b}.

We note that the lower bound in \eqref{a1a} holds without the hypothesis of the existence of a minimiser in \eqref{e8}.

\medskip\noindent
{\bf Proof of $\psi_d\in\textup{RSNI}$.} We first prove that we may restrict the $\psi$ in variational problem \eqref{e8} to $\{\psi \in \textup{RSNI}, \|\nabla\psi\|_2^2<\infty\}$. Let $f^*$ denote the symmetric decreasing rearrangement of a non-negative function $f$ on $\R^d$ vanishing at infinity. Then $\|\nabla f^*\|_2^2\le\|\nabla f\|_2^2$.
For $\psi\in D^1(\R^d)$ we let
\begin{equation*}
J(\psi)=\sup\Big\{\int_{\R^d}(2v-v^2)\psi^{2}-\int_{\R^d}|\nabla v|^2:v\in D^1(\R^d),0<v<1\Big\}.
\end{equation*}
The supremum equals $\int_{\R^d}v_{\psi}\psi^2$, where $v_{\psi}$ is the solution of \eqref{a2alt}. Let $v$ be admissible in the supremum. First note that $\|\nabla v^*\|_2^2\le\|\nabla v\|_2^2$. By the Hardy-Littlewood rearrangement inequality, $\int_{\R^d}(2v-v^2)\psi^{2}\le\int_{\R^d}(2v-v^{2})^*\psi^{*2}$. Finally, since $v\mapsto 2v-v^2$ is non-decreasing on $[0,1]$, we have that $(2v-v^{2})^*=2v^*-v^{*2}$. Putting this together, and noting that $v^*$ is admissible in the supremum defining $J(\psi^*)$, we get
\begin{equation*}
\int_{\R^d}(2v-v^2)\psi^{2}-\int_{\R^d}|\nabla v|^2
\le\int_{\R^d}(2v^*-v^{*2})\psi^{*2}-\int_{\R^d}|\nabla v^*|^2 \leq J(\psi^*).
\end{equation*}
Taking the supremum over $v$, we obtain
\begin{equation}
\label{a1cc}
J(\psi)\le J(\psi^*).
\end{equation}

We obtain by \eqref{a1cc} that
\begin{align}
\label{a1d}
\mathfrak{D}_d&=\inf\{\|\nabla\psi\|_2^2:\psi\in D^1(\R^d),\,J(\psi)\ge 1\}\nonumber\\&\ge \inf\{\|\nabla\psi\|_2^2:\psi\in D^1(\R^d),\,J(\psi^*)\ge 1\}\nonumber\\&
\ge \inf\{\|\nabla\psi^*\|_2^2:\psi^* \in D^1(\R^d),\,J(\psi^*)\ge 1\}.
\end{align}
By restricting the class of admissible functions in $D^1(\R^d)$ in the first line of \eqref{a1d} to $v\in \textup{RSNI},\, \psi\in \textup{RSNI}$ and $J(\psi^*)=1$ we obtain an upper bound, which combined with \eqref{a1d} yields
\begin{equation*}
\mathfrak{D}_d= \inf\{\|\nabla\psi\|^2_2:\psi\in D^1(\R^d),\,\psi \in \textup{RSNI},\,J(\psi)= 1\},
\end{equation*}
where we have removed the $*$'s.

\medskip\noindent{\bf Proof of \eqref{e8a}.} Since $v_{\psi_d}\in D^1(\R^d)$ and $0 \leq v_{\psi_d} \leq 1$, $v_{\psi_d}$ is strictly less than $1$ on a set of positive measure where $\psi_d \neq 0$, and so $\|\psi_d\|_2^2 > \int_{\R^d}v_{\psi_d}\psi_d^2\ge 1$. This proves the lower bound in \eqref{e8a}.

To prove the upper bound in \eqref{e8a} we first derive the Euler Lagrange equation for the solution of the variational problem \eqref{a1d}.
Substituting $v_{\psi}(x)={v}_{\widetilde{\psi}}(qx)$ and $\psi(x)=q\widetilde{\psi}(qx)$ gives $\|\nabla\psi\|_2^2=q^{4-d}\|\nabla\widetilde{\psi}\|_2^2$, and $\int_{\R^d}v_{\psi}\psi^2=q^{2-d}\int_{\R^d}v_{\widetilde{\psi}}\widetilde{\psi}^2$ respectively.
Hence the functional in the variational problem
\begin{equation}\label{a1f}
\inf\Big\{\frac{\|\nabla\psi\|_2^2}{J(\psi)^{(d-4)/(d-2)}}:\psi\in D^1(\R^d),\,\psi\in \textup{RSNI},\,J(\psi)>0\Big\}
\end{equation}
is scaling invariant, and the infimum equals $\mathfrak{D}_d$. Any minimiser of \eqref{e8} is a minimiser of \eqref{a1f}. Conversely, any minimiser of \eqref{a1f} with $J(\psi)=1$ is a minimiser of \eqref{e8}. Calculating the first variations of $\|\nabla\psi\|_2^2$ and of $J(\psi)$ at $\psi$, we get $-2\Delta \psi$ and $2(2v_{\psi}-v^2_{\psi})\psi$, respectively. Hence, setting the first variation of the functional in \eqref{a1f} equal to $0$ and using that $J(\psi)=1$ for a minimiser $\psi_d$, we obtain
\begin{equation}
\label{a1g}
-\Delta \psi_d=\frac{d-4}{d-2} \|\nabla\psi_d\|_2^2(2v_{\psi_d}-v^2_{\psi_d})\psi_d.
\end{equation}
Inverting \eqref{a1g} and dropping the subscripts $d$ from $\psi$, we get
\begin{equation*}
\psi(x)=\frac{d-4}{d-2} \|\nabla\psi\|_2^2
\int_{\R^d}\frac{\dd y}{\kappa_d |x-y|^{d-2}}(2v_{\psi}(y)-v^2_{\psi}(y))\psi(y).
\end{equation*}
This gives
\begin{align}
\label{a1i}
\psi^2(x) &=\Pi_{j=1}^{j=2}\frac{d-4}{d-2} \|\nabla\psi\|_2^2
\int_{\R^d}\frac{\dd y_j}{\kappa_d |x-y_j|^{d-2}}(2v_{\psi}(y_j)-v^2_{\psi}(y_j))\psi(y_j)\nonumber\\
&\le 4\Big(\frac{d-4}{d-2}\Big)^2 \|\nabla\psi\|_2^4\Pi_{j=1,2}
\int_{\R^d}\frac{\dd y_j}{\kappa_d |x-y_j|^{d-2}}v_{\psi}(y_j)\psi(y_j).
\end{align}
Integrating \eqref{a1i} with respect to $x$ over $\R^d$ and using Tonelli's theorem with the semigroup property  of the heat kernel (see \eqref{a15alt}), we get
\begin{equation}\label{a1j}
\|\psi\|_2^2\le\frac{(d-4)^2\Gamma((d-4)/2)}{4(d-2)^2\pi^{d/2}}\|\nabla\psi\|_2^4\int_{\R^d}\dd y_1\int_{\R^d}\dd y_2{|y_1-y_2|^{4-d}}v_{\psi}(y_1)\psi(y_1)v_{\psi}(y_2)\psi(y_2).
\end{equation}
We now use the Hardy-Littlewood-Sobolev inequality with $f=h=v_{\psi}\psi$ and $\alpha=4$. This gives, by \eqref{a1j},
\begin{equation*}
\|\psi\|_2^2\le\frac{(d-4)^2\Gamma((d-4)/2)}{4(d-2)^2\pi^{d/2}} C(d,d-4)\|\nabla\psi\|_2^4\|v_{\psi}\psi \|^2_{2d/(d+4)}.
\end{equation*}
By H\"older's inequality applied to $\|v_{\psi}\psi \|_{2d/(d+4)}$ with conjugate exponents $(d+4)/6$ and $(d+4)/(d-2)$, respectively, we arrive at
\begin{equation*}
\|\psi\|_2^2\le\frac{(d-4)^2\Gamma((d-4)/2)}{4(d-2)^2\pi^{d/2}} C(d,d-4)
\|\nabla\psi\|_2^4 \|v_{\psi}\|^2_{d/3}\|\psi\|^2_{2d/(d-2)}.
\end{equation*}
By the Sobolev inequality,
\begin{equation}
\label{a1m}
\|\psi\|_2^2\le\frac{(d-4)^2\Gamma((d-4)/2)}{4(d-2)^2\pi^{d/2}}
C(d,d-4)S_d^{-1}\|\nabla\psi\|_2^6 \|v_{\psi}\|^2_{d/3}.
\end{equation}
Since $0\le v_{\psi}\le 1$ and $\frac{d}{3}\ge \frac{d}{d-4}$ for $d\ge 7$, we have that
\begin{equation*}
\int_{\R^d} v_{\psi}^{d/3}\le \int_{\R^d} v_{\psi}^{d/(d-4)}.
\end{equation*}
Hence
\begin{equation*}
\|v_{\psi}\|_{d/3}\le \|v_{\psi}\|^{3/(d-4)}_{d/(d-4)},
\end{equation*}
and, by \eqref{a1m},
\begin{equation}
\label{a1n}
\|\psi\|_2^2\le\frac{(d-4)^2\Gamma((d-4)/2)}{4(d-2)^2\pi^{d/2}}
C(d,d-4)S_d^{-1}\|\nabla\psi\|_2^6 \|v_{\psi}\|^{6/(d-4)}_{d/(d-4)}.
\end{equation}

It remains to bound $\|v_{\psi}\|_{d/(d-4)}$ in terms of $\|\nabla\psi\|_2^2$. We have the following.

\begin{lemma}
\label{lems}
Let $q>d/(d-2),\,d\ge 3,\,p=dq/(d+2q)$, and let $f\ge 0$ be in $L^p$, and not the zero function. Let $w$ be the solution of $-\Delta w=f$.
Then
\begin{equation*}
\| w\|_q\le S_d^{-1}\frac{q^2(d-2)^2}{4d(d(q-1)-2q)}\|f\|_p.
\end{equation*}
\end{lemma}

\begin{proof}
Let $s=(d-2)q/d$. Then $s>1$ by the hypothesis on $q$. We have that $-w^{s-1}\Delta w=w^{s-1}f$. An integration by parts yields
\begin{equation*}
\int_{\R^d}|\nabla w^{s/2}|^2=\frac{s^2}{4(s-1)}\int_{\R^d}fw^{s-1}.
\end{equation*}
Applying the Sobolev inequality \eqref{e11} to the function $w^{s/2}$ gives that
\begin{equation}
\label{a1o}
S_d\|w\|^s_q\le \frac{s^2}{4(s-1)}\int_{\R^d}fw^{s-1}.
\end{equation}
H\"older's inequality applied to the functions $f$ and $w^{s-1}$ with exponents $q/(q-s+1)=p$ and $q/(s-1)$, respectively, yields
\begin{equation}
\label{a1p}
\int_{\R^d} fw^{s-1}\le \|w\|_q^{s-1}\|f\|_{p}.
\end{equation}
Since $f$ is not identically the zero function, $\|w\|_q>0$, and the claim follows from \eqref{a1o} and \eqref{a1p}.
\end{proof}

\smallskip
We apply Lemma \ref{lems} with $f=\psi^2$, $w=G\ast\psi^2 = \int_{\R^d}\dd y\,G(\cdot,y)\psi^2(y)$ and $p=\frac{d}{d-2}$. This gives $q=\frac{d}{d-4}$. Since $0\leq v_\psi\leq w$ by \eqref{a1alt}, we get
\begin{equation}
\label{a1palt}
\|v_{\psi}\|_{d/(d-4)} \leq \|w\|_{d/(d-4)} \le S_d^{-1}\frac{(d-2)^2}{8(d-4)}\|\psi^2\|_{d/(d-2)}
\le S_d^{-2}\frac{(d-2)^2}{8(d-4)}\|\nabla\psi\|_2^2,
\end{equation}
where we use the Sobolev inequality in the final inequality. Then \eqref{a1n} and \eqref{a1palt} give the bound
\begin{align*}
\|\psi\|_2^2&\le \frac{4d(d-4)}{d^2-4}\Big(\frac{(d-2)^2}{8(d-4)}\Big)^{6/(d-4)}S_d^{-3d/(d-4)}\|\nabla\psi\|_2^{6(d-2)/(d-4)},
\end{align*}
where we use \eqref{e15} and \eqref{e12} to write $\frac{(d-4)^2\Gamma((d-4)/2)}{4(d-2)^2\pi^{d/2}}\,C(d,d-4) = \frac{4d(d-4)}{d^2-4}\,S_d^{-2}$. Recall that $\|\nabla\psi\|_2^2=\mathfrak{D}_d$. This completes the proof of \eqref{e8a}.

\medskip\noindent{\bf Proof of \eqref{e8b}.}
Since $0<v_{\psi}<1$, we have
\begin{align}
\label{a4}
\int_{\R^d} \psi^2 v_{\psi}
&\leq \bigg(\int_{\R^d}v_{\psi}^{d/2}\bigg)^{2/d}\bigg(\int_{\R^d}\psi^{2d/(d-2)}\bigg)^{(d-2)/d}
\leq \bigg(\int_{\R^d}v_{\psi}^{d/2}\bigg)^{2/d}\,S_d^{-1}\Vert\nabla\psi\Vert_2^2\nonumber \\
&\leq \bigg(\int_{\R^d}v_{\psi}^{2d/(d-2)}\bigg)^{2/d}\,S_d^{-1}\Vert\nabla\psi\Vert_2^2
\leq S_d^{-2/(d-2)}\|\nabla v_{\psi}\|_2^{4/(d-2)}\,S_d^{-1}\Vert\nabla\psi\Vert_2^2,
\end{align}
where we use H\"older's inequality with exponents $d/2$ and $d/(d-2)$, the Sobolev inequality in \eqref{e11}, the fact that $d/2 \geq 2d/(d-2)$ when $d \geq 6$, and again the Sobolev inequality in \eqref{e11}. Multiplying both sides of \eqref{a6} for $v=v_{\psi}$ by $v_{\psi}$, and integrating by parts, we get
\begin{equation}
\label{a5}
\Vert \nabla v_{\psi}\Vert_2^2 = \int_{\R^d}v_{\psi}(1-v_{\psi})\psi^2\le \int_{\R^d}v_{\psi}\psi^2.
\end{equation}
Combining \eqref{a4}--\eqref{a5}, we conclude that
\begin{equation*}
\bigg(\int_{\R^d} \psi^2 v_{\psi}\bigg)^{(d-4)/(d-2)}\le S_d^{-d/(d-2)}\|\nabla\psi\|_2^2.
\end{equation*}
Using the constraint $\int_{\R^d} \psi^2 v_{\psi}\ge 1$, and taking the infimum over all $\psi$ satisfying this constraint, we obtain \eqref{e8b}.

\medskip\noindent
{\bf Proof of Theorem \ref{thm:scal}(iii).} Let $\psi$ be the principal Dirichlet eigenfunction of $-\Delta$ acting on $L^2(B_R(0))$ with $\int_{B_R(0)} \psi^2 =1$. It follows from the Feynman-Kac formula that the solution $u_\psi$ of
\begin{equation}
\label{Seq}
\Delta u = \psi^2u
\end{equation}
is radially symmetric with $\Delta u_\psi \equiv 0$ on $B_R(0)^c$. Hence
\begin{equation}
\label{upsiharm}
u_\psi(x) = 1 - C_\psi |x|^{-(d-2)}, \qquad |x| > R,
\end{equation}
for some $C_\psi \in (0,R^{d-2})$. With $|x|=r$ and $u_\psi(x)=u_\psi(r)$, \eqref{Seq} becomes
\begin{equation}
\label{upol}
r^{-(d-1)}[r^{d-1}u'_\psi(r)]' = \psi(r)^2 u_\psi(r), \qquad r>0.
\end{equation}
The boundary condition follows from \eqref{upsiharm}, namely,
\begin{equation}
\label{upsiR}
u'_\psi(R) = (d-2) C_\psi R^{-(d-1)}, \qquad u_\psi(R) = 1 - C_\psi R^{-(d-2)}.
\end{equation}
The value of $R$ is determined by the constraint
\begin{equation*}
\theta = \int_{B_R(0)} \psi^2 u_\psi.
\end{equation*}
Using \eqref{upol}, we find
\begin{equation}
\label{thetarel}
\theta = d\omega_d \int_0^R \dd r\,r^{d-1}\psi(r)^2 u_\psi(r)
= d\omega_d\Big[R^{d-1} u'_\psi(R) - \lim_{r \downarrow 0} r^{d-1} u'_\psi(r)\Big]
=  d\omega_dR^{d-1} u'_\psi(R),
\end{equation}
where we use that $u_\psi$ is twice differentiable. Eliminating $C_\psi$ from \eqref{upsiR}, we get
\begin{equation}
\label{uuprime}
u'_\psi(R) = (d-2)R^{-1}(1-u_\psi(R)).
\end{equation}
Combining \eqref{thetarel}--\eqref{uuprime}, we obtain
\begin{equation*}
\theta = (d-2)d\omega_dR^{d-2}(1-u_\psi(R)) \leq (d-2) d \omega_d R^{d-2},
\end{equation*}
and hence
\begin{equation}
\label{Rbd}
R \geq \left(\frac{\theta}{(d-2)d\omega_d}\right)^{1/(d-2)}.
\end{equation}
By scaling, \eqref{kappa} and \eqref{Rbd},
\begin{equation*}
\|\nabla\psi\|_2^2 = R^{-2}\lambda_d
\leq ((d-2)d\omega_d)^{2/(d-2)} \lambda_d \theta^{-2/(d-2)}
= \kappa_d^{2/(d-2)}\lambda_d\theta^{-2/(d-2)},
\end{equation*}
which implies the upper bound in \eqref{e9}.

\medskip\noindent
{\bf Proof of the lower bound in \eqref{e9}.} Let $\psi$ satisfy the constraints in \eqref{chiddef}, and let $v_{\psi}$ be the solution of $-\Delta v=\psi^2(1-v)$, $v\in D^1(\R^d)$. By the last constraint in \eqref{chiddef}, we have that
\begin{align}
\label{e40}
1-\theta \leq \int_{\R^d} \psi^2v_{\psi}
&\leq \bigg(\int_{\R^d}v_{\psi}^{d}\bigg)^{1/d}\bigg(\int_{\R^d}\psi^{2d/(d-1)}\bigg)^{(d-1)/d}\nonumber\\&
\le  \bigg(\int_{\R^d}v_{\psi}^{2d/(d-2)}\bigg)^{1/d}\bigg(\int_{\R^d}\psi^{2d/(d-1)}\bigg)^{(d-1)/d}\nonumber\\&
=\Vert v_{\psi}\Vert_{2d/(d-2)}^{2/(d-2)}\bigg(\int_{\R^d}\psi^{2d/(d-1)}\bigg)^{(d-1)/d}\nonumber\\&
\le S_d^{-1/(d-2)}\Vert\nabla v_{\psi}\Vert_2^{2/(d-2)}\bigg(\int_{\R^d}\psi^{2d/(d-1)}\bigg)^{(d-1)/d},
\end{align}
where we use H\"older's inequality with exponents $d$ and $d/(d-1)$, and the fact that $d\ge 2d/(d-2)$ for $d\ge 5$. By H\"older's interpolation inequality \eqref{e15a}--\eqref{e15b} with $p_{\gamma}=2d/(d-1)$, $p_0=2$, $p_1=2d/(d-2)$, solving for $\gamma$ with $\Vert\psi\Vert_2^2=1$, we get
\begin{equation}
\label{e401}
\Vert \psi\Vert_{2d/(d-1)}\le \Vert\psi\Vert_{2d/(d-2)}^{1/2}.
\end{equation}
By  \eqref{e11} and \eqref{e40}--\eqref{e401},
\begin{equation}
\label{e402}
(1-\theta)^2\le S_d^{-d/(d-2)}\Vert\nabla v_{\psi}\Vert_2^{4/(d-2)}\Vert\nabla\psi\Vert_2^2.
\end{equation}
Using once more the last constraint in \eqref{chiddef}, we have
\begin{align}
\label{e403}
\theta \geq \int_{\R^d}\psi^2(1-v_{\psi}) \geq \int_{\R^d}\psi^2v_{\psi}(1-v_{\psi})
=-\int_{\R^d}v_{\psi}\Delta v_{\psi}=\Vert \nabla v_{\psi}\Vert_2^2.
\end{align}
By \eqref{e402}--\eqref{e403},
\begin{equation*}
\Vert \nabla \psi\Vert_2^2\ge S_d^{d/(d-2)}(1-\theta)^2\theta^{-2/(d-2)},
\end{equation*}
which implies the lower bound in \eqref{e9}. This completes the proof of Theorem~\ref{thm:scal}(iii).

%%%

\subsection{Proof of two technical lemmas}
\label{ssec:debts}

In this section we prove Lemmas~\ref{lem1} and \ref{lemsup}.

\begin{proof}[Lemma~\ref{lem1}]
Let $\phi\in H^1(\Lambda_N)$ with $\int_{\Lambda_N} \phi^2 = 1$. Denote its average by
\begin{equation*}
\bar{\phi} = \frac{1}{|\Lambda_N|} \int_{\Lambda_N} \phi.
\end{equation*}
By Cauchy-Schwarz,
\begin{equation*}
|\bar{\phi}| \leq \frac{1}{\sqrt{|\Lambda_N|}}=N^{-d/2}\leq 1, \quad \int_{\Lambda_N}\bar{\phi}^2 \le 1, \quad \int_{\Lambda_N}\hat{\phi}^2 \le 1.
\end{equation*}
Moreover,
\begin{equation*}
\phi^2 = (\bar{\phi}+\phi-\bar{\phi})^2 \leq 2\bar{\phi}^2+2(\phi-\bar{\phi})^2.
\end{equation*}

\medskip\noindent
{\bf a.}
First, we rewrite the functional in the left-hand side in terms of $\hat\phi = \phi-\bar\phi$. A simple calculation shows that
\begin{equation}
\label{e9*}
\int_{\Lambda_N} \dd x\, G_{\eta}(x,y) \leq \int_{\R^d}\dd x\, G_{\eta}(x,y)
= \frac{d\omega_d\eta^2}{2\kappa_d} \leq \frac14\eta^2,
\end{equation}
where we use that $d \ge 4$. By \eqref{Fdef} and \eqref{e9*},
\begin{align}
\label{e10*}
\int_{\Lambda_N} \dd x\,\phi^2(x)\,
&\big[1 \wedge F^{2,\eta}_\phi(x)\big]
\leq \int_{\Lambda_N} \dd x\,2(\bar{\phi}^2+\hat{\phi}^2(x))\,
\Big[1 \wedge \int_{\Lambda_N}\dd y\,\phi^2(y)\,G_\eta(x,y)\Big]\nonumber\\
&\leq \tfrac12 \eta^2 + 2\int_{\Lambda_N} \dd x\,\hat{\phi}(x)^2\,
\Big[1 \wedge \int_{\Lambda_N}\dd y\,\phi^2(y)\,G_\eta(x,y)\Big]\nonumber\\
&\leq \tfrac12 \eta^2 + 2\int_{\Lambda_N} \dd x\,\hat{\phi}(x)^2\,
\Big[1 \wedge \int_{\Lambda_N} \dd y\,\big(2\bar{\phi}^2+2\hat{\phi}^2(y)\big)\,G_\eta(x,y)\Big]\nonumber\\
&\leq \tfrac12\eta^2 + 2\int_{\Lambda_N}\dd x\,\hat{\phi}(x)^2\,
\Big[1\wedge\Big(\tfrac12\eta^2+2\int_{\Lambda_N} \dd y\,\hat{\phi}^2(y)\,G_\eta(x,y)\Big)\Big].
\end{align}
It is elementary to verify that if $a \geq 0$ and $b\geq 0$, then $1\wedge (a+b) \leq a+1 \wedge b$, and $1\wedge(2b)\leq 2(1\wedge b)$. This gives, by \eqref{e10*}, that
\begin{align*}
\int_{\Lambda_N} \dd x\,\phi^2(x)\,\big[1 \wedge F^{2,\eta}_\phi(x)\big]
&\leq \tfrac32\eta^2 + 2\int_{\Lambda_N} \dd x\,\hat{\phi}(x)^2\, \Big[1\wedge 2\int_{\Lambda_N} \dd y\,
\hat{\phi}^2(y)\,G_\eta(x,y)\Big]\nonumber\\
& \leq \tfrac32\eta^2 + 4 \int_{\Lambda_N} \dd x\,\hat{\phi}(x)^2\,
\Big[1\wedge \int_{\Lambda_N} \dd y\,\hat{\phi}^2(y)\,G_\eta(x,y)\Big]\nonumber\\
&= \tfrac32\eta^2 + 4 \int_{\Lambda_N}\, \hat{\phi}^2\,\Big[1\wedge (\hat{\phi}^2\ast g_{\eta})\Big],
\end{align*}
where
\[
g_{\eta}(x) = (1/\kappa_d |x|^{d-2})1_{\{|x|<\eta\}}.
\]

\medskip\noindent
{\bf b.}
Next, we recall Young's inequality with parameter $\epsilon$ (see \cite[pp.\ 622]{E98}), which reads as follows. If $a \geq 0$, $b \geq 0$, $\epsilon>0$, $1<p<\infty$, $1<q<\infty$ and $\frac{1}{p}+\frac{1}{q}=1$, then
\begin{equation}
\label{e13*}
ab \leq \epsilon a^p + C(\epsilon)b^q
\end{equation}
with
\[
C(\epsilon) = (\epsilon p)^{-\frac{q}{p}}q^{-1}.
\]
We choose
\begin{equation}
\label{e15*}
a = \hat{\phi}^2, \quad b = \Big[1\wedge (\hat{\phi}^2 \ast g_{\eta})\Big],
\quad p=\frac{d}{d-2}, \quad q=\frac{d}{2},\quad \epsilon=\eta^{\gamma},
\end{equation}
where $\gamma$ will be chosen later. Then
\[
C(\epsilon) = \epsilon^{-\frac{d-2}{2}} \frac{2}{d}\Big(\frac{d-2}{d}\Big)^{\frac{d-2}{2}}
\leq \frac{2}{d}\,\epsilon^{-\frac{d-2}{2}}.
\]
With the choice in \eqref{e15*}, the bound in \eqref{e13*} gives that
\begin{align}
\label{e17*}
4\int_{\Lambda_N}\hat{\phi}^2\,\Big[1\wedge (\hat{\phi}^2\ast g_{\eta})\Big]
&\leq 4\eta^{\gamma}\int_{\Lambda_N}|\hat{\phi}|^{2d/(d-2)}
+2\eta^{-\gamma\frac{d-2}{2}} \int_{\Lambda_N}
\Big[1\wedge (\hat{\phi}^2 \ast g_{\eta})\Big]^{\frac{d}{2}}\nonumber\\
&\leq 4\eta^{\gamma}\int_{\Lambda_N}|\hat{\phi}|^{2d/(d-2)} +
2\eta^{-\gamma\frac{d-2}{2}} \int_{\Lambda_N} \Big[1\wedge (\hat{\phi}^2\ast g_{\eta})\Big]^{\frac{d}{d-2}}\nonumber\\
&\leq 4\eta^{\gamma} \int_{\Lambda_N} |\hat{\phi}|^{2d/(d-2)} +2\eta^{-\gamma\frac{d-2}{2}}
\int_{\Lambda_N} \big[\hat{\phi}^2\ast g_{\eta}\big]^{\frac{d}{d-2}},
\end{align}
where we use that $1\wedge (\hat{\phi}^2\ast g_{\eta})\leq 1$ and that $\frac{d}{d-2}\leq \frac{d}{2}$ for $d\geq 4$.

\medskip\noindent
{\bf c.}
Since $\int_{\Lambda_N}\hat\phi=0$ and $\Lambda_N$ is bounded and convex, we can use the Sobolev-Poincar\'e inequality (see \cite[pp.\ 237--238]{LL97}), which reads as follows. There exists $C_{d,N}<\infty$ depending on $N$ and $d$ such that, for all $f\in H^1(\Lambda_N)$ with $\bar{f}=0$,
\begin{equation*}
\|f\|^2_{2d/(d-2)} \leq C_{d,N} \|\nabla f\|^2_2.
\end{equation*}
There is no one-to-one correspondence between $\phi$ and $\hat{\phi}$. However, $\nabla\phi=\nabla\hat\phi$. Hence
\begin{equation}
\label{e19*}
\int_{\Lambda_N} |\hat{\phi}|^{2d/(d-2)} \leq \big(C_{d,N}\big)^{\frac{d}{d-2}} \|\nabla \phi\|^{\frac{2d}{d-2}}_2.
\end{equation}

\medskip\noindent
{\bf d.}
In order to bound the integral in the right-hand side of \eqref{e17*}, we use Young's inequality for convolutions (see \cite[p.\ 99-101]{LL97}), which reads as follows. Let $1\le p<\infty$, $1\le q<\infty$ with $\frac{1}{p}+\frac{1}{q}=1+\frac{1}{r}$. If $f\in L^p(\R^d)$, $g\in L^q(\R^d)$, then $f\ast g\in L^r(\R^d)$, and
\[
\|f\ast g\|_r\le \|f\|_p\|g\|_q.
\]
We choose
\[
p=\frac{d}{d-2},\quad q=1,\quad r=\frac{d}{d-2},\quad f=\hat{\phi}^2,\quad g=g_{\eta}.
\]
This gives, by the Sobolev-Poincar\'e inequality \eqref{e19*} and \eqref{e9*} (which gives $\|g_\eta\|_1\leq\frac14\eta^2\leq\eta^2$),
\begin{equation}
\label{e22*}
\int_{\Lambda_N} \big[\hat{\phi}^2\ast g_{\eta}\big]^{d/(d-2)}
\leq \Big(\|\hat{\phi}^2\ast g_{\eta}\|_{d/(d-2)}\Big)^{\frac{d}{d-2}}
\leq \Big(\|\hat{\phi}^2\|_{d/(d-2)}\|g_{\eta}\|_1\Big)^{\frac{d}{d-2}}
\leq \big(C_{d,N}\big)^{\frac{d}{d-2}}\|\nabla \phi\|^{\frac{2d}{d-2}}_2\eta^{\frac{2d}{d-2}}.
\end{equation}

\medskip\noindent
{\bf e.}
Putting \eqref{e17*}, \eqref{e19*} and \eqref{e22*} together, we obtain
\begin{equation}
\label{e23*}
4 \int_{\Lambda_N} \hat{\phi}^2\,\Big[1\wedge (\hat{\phi}^2\ast g_{\eta})\Big]
\leq 4\big(C_{d,N}\big)^{\frac{d}{d-2}}\|\nabla \phi\|^{\frac{2d}{d-2}}_2\eta^{\gamma} + 2\eta^{-\gamma\frac{d-2}{2}
+ \frac{2d}{d-2}}\big(C_{d,N}\big)^{\frac{d}{d-2}} \|\nabla \phi\|^{\frac{2d}{d-2}}_2.
\end{equation}
We now choose $\gamma$ such that the two terms in the right-hand side of \eqref{e23*} are of the same order in $\eta$, i.e.,
\[
\gamma = -\gamma\,\frac{d-2}{2}+\frac{2d}{d-2}.
\]
This gives
\[
\gamma = \frac{4}{d-2}
\]
and completes the proof of the claim with
\[
c_{d,N} = 6\big(C_{d,N}\big)^{\frac{d}{d-2}}.
\]
\end{proof}

%%%

\begin{proof}[Lemma~\ref{lemsup}]
For every $f \in H^1(\Lambda_N)$, the function $g = f^2 + |\nabla f|^2$ is in $L^1(\Lambda_N)$ and is non-negative. We extend $g$ to all of $\R^d$ by putting $g(x) = 0$, $x \in \R^d \setminus \Lambda_N$, and denote its extension by $g$. We also extend $\psi_1$ to all of $\R^d$ by putting $\psi_1(x)=0$, $x \in \R^d \setminus B_1(0)$, and denote its extension by $\psi_1$.

First observe that $g \ast \psi_\eta$ inherits, by Lebesgue's dominated convergence theorem, the continuity and differentiability properties of $\psi_1$. Let $c = \|\nabla\psi_1\|_{L^\infty(B_1(0))}$, and let $\chi_\eta$ be $\eta^{-d}$ times the indicator function of $B_\eta(0)$. Since $\nabla\psi_\eta(x) = \eta^{-d-1}(\nabla\psi_1)(x/\eta)$, we have, for every $w \in \R^d$,
\[
| g\ast \nabla\psi_{\eta}|(w) \leq \int_{\Lambda_N} \dd x\,g(x)\, |\nabla \psi_{\eta}(w-x)|
\leq c\, \eta^{-1} (g \ast \chi_\eta)(w).
\]
If $w\in B_\eta(y)$, then $B_\eta(w) \subseteq B_{2\eta}(y)$, and hence $(g \ast \chi_\eta)(w) \leq 2^d (g \ast \chi_{2\eta})(y)$. Therefore, by the mean value theorem applied along the segment from $y$ to $z$, for every $z\in B_\eta(y)$,
\[
(g \ast \psi_\eta)(z) \leq (g \ast \psi_\eta)(y) + |z-y|\,\sup_{w \in B_\eta(y)}| g\ast \nabla\psi_{\eta}|(w)
\leq (g \ast \psi_\eta)(y)+ c\,2^d\,(g \ast \chi_{2\eta})(y),
\]
so that
\[
\sup_{z \in B_\eta(y)} (g \ast \psi_\eta)(z) \leq (g \ast (\psi_\eta + c\,2^d\chi_{2\eta}))(y).
\]
Note that
\[
\int_{\R^d} (\psi_\eta + c\,2^d\chi_{2\eta}) = 1 + c\,2^d\omega_d = 1+C.
\]
Integrating both sides over $y \in \Lambda_N$, we get
\[
\begin{aligned}
\int_{\Lambda_N} \dd y\,\sup_{z\in B_\eta(y)} (g \ast \psi_\eta)(z)
&\leq \int_{\R^d} \dd y\,\big(g \ast (\psi_\eta + c\,2^d\chi_{2\eta})\big)(y)\\
&= (1 + C) \int_{\R^d} \dd y\, g(y) = (1 + C) \int_{\Lambda_N} \dd y\, g(y),
\end{aligned}
\]
which settles the claim.
\end{proof}

%%%%%%%%%%%%%%%%%%%%%%%%%%%%%%%%%%%%%

\appendix

%%%%%%%% APPENDIX A %%%%%%%%%%%%%%%%%%%%%%%%%%%%%

\section{Truncation limit $N\to\infty$}
\label{appO}

The proof of the large truncation limits in Propositions~\ref{propNub2} and \ref{propNlb2} is given in Sections~\ref{trunclim1}--\ref{trunclim2}. The proof of Proposition~\ref{propNub2} is based on a localisation argument in which multiple reflections are used to avoid the walls of $\Lambda_N$ and its shifts. Without these reflections the optimal profile in the variational formula would stick to the walls of $\Lambda_N$ and not stay localised as $N\to\infty$. The proof of Proposition~\ref{propNlb2} is based on a perturbation argument, for which the inequality
\begin{equation}
\label{CVLip}
\Big|\int_{\R^d} c_d\phi^2 u_\phi - \int_{\R^d} c_d\bar\phi^2 u_{\bar\phi}\Big| \leq c_d\,\|\phi^2-\bar\phi^2\|_{L^1}
\end{equation}
is useful.

\begin{remark}
{\rm To prove \eqref{CVLip}, put $\mathcal{C}(V)=\int_{\R^d} Vu_V$ for $V\ge0$, where $u_V$ solves $\Delta u=Vu$, $1-u\in D^1(\R^d)$, and $v_V=1-u_V$. By \eqref{FKform} and $1-\ee^{-a-b}\le(1-\ee^{-a})+(1-\ee^{-b})$, we have $v_{V+W} \le v_V+v_W$, and $V\mapsto v_V$ is non-decreasing. Since $\mathcal C(V)=\int_{\R^d}(-\Delta v_V)=\kappa_d\lim_{|x|\to\infty}|x|^{d-2}v_V(x)$, the functional $\mathcal C$ is non-decreasing and subadditive, and $\mathcal C(V)\le\int_{\R^d} V$. Hence $|\mathcal C(V)-\mathcal C(W)| \le \mathcal C(V\vee W-V)+\mathcal C(V\vee W-W) \le \|V-W\|_{L^1}$. Apply this with $V=c_d\phi^2$ and $W=c_d\bar\phi^2$.}
\end{remark}

\begin{remark}
{\rm With $\mathcal C$ as above, $\Gamma_a(\phi^2)=\mathcal C(c_d\rho_a)$, where $\rho_a=(\sigma_a\phi)^2$ is the density of the image of $\phi^2\,\dd x$ under $f_a$ (extended by $0$ outside $a+\Lambda_N$). Besides the subadditivity of $\mathcal C$ and the bound $\mathcal C(V) \le \int_{\R^d} V$, we use two further consequences of \eqref{FKform}:
\begin{equation}
\label{uVprops}
0 \le v_V \le 1\wedge(G\ast V), \qquad u_{V'+V''}\ge u_{V'}-v_{V''}, \quad V',V''\ge0.
\end{equation}
The latter follows from $\ee^{-x-y}\ge\ee^{-x}-(1-\ee^{-y})$, $x,y\ge0$. With $V'=0$ it reads $u_V\ge1-v_V$. Write $G_{<r}(x,y)=G(x,y)1_{\{|x-y|<r\}}$ and $G_{\ge r}=G-G_{<r}$, and note that $\int_{\R^d} G_{<r}(x,y)\,\dd y=r^2/2(d-2)$ (because $\kappa_d=d(d-2)\omega_d$).}
\end{remark}

%%%

\subsection{Upper bound}
\label{trunclim1}

Throughout this section, $d\ge5$, $b\in(0,\infty)$, $\mathbb{T}=\mathbb{T}_{2N}$ with $N\ge1$, distances on $\mathbb{T}$ are torus distances, and $f_a$, $\sigma_a$, $\Gamma_a$ are as in Section~\ref{ssec:compact}. We begin with four technical lemmas as preparation.

\begin{lemma}
\label{lem:interact}
For $f,g\geq0$ in $L^1(\R^d)$, $A>0$ and $0<r\le\rho$,
\begin{equation*}
\int_{\R^d} f\,\big[1\wedge(G\ast g)\big] \le A^{-2/(d-2)} \int_{\R^d} f^{\frac{d}{d-2}}
+ A\int_{\{f>0\}}(G_{<r}\ast g) + \int_{\R^d} f\,(G_{\ge r}\ast g),
\end{equation*}
and $\int_{\R^d} f\,(G_{\ge r}\ast g) \le \|f\|_1\,\sup_{x\in\R^d}(G_{\ge r}\ast g)(x)$, $\int_{\R^d} f\,(G_{\ge r}\ast g) \le \|g\|_1\,\sup_{x\in\R^d}(G_{\ge r}\ast f)(x)$, with
\begin{equation*}
\sup_{x\in\R^d}\,(G_{\ge r}\ast g)(x) \le \kappa_d^{-1}\Big[r^{2-d} \sup_{x\in\R^d}
\int_{B_\rho(x)}g+\rho^{2-d}\|g\|_1\Big].
\end{equation*}
\end{lemma}

\begin{proof}
Use $1\wedge(G\ast g)\le1\wedge(G_{<r}\ast g)+G_{\ge r}\ast g$. On $\{f>A\}$ estimate $f \times 1\le A^{-2/(d-2)}f^{d/(d-2)}$, and on $\{0<f\le A\}$ estimate $f\,(G_{<r}\ast g)\le A\,(G_{<r}\ast g)$. The bounds on the last term follow from the symmetry of $G$ and from splitting the integral into $\{r\le|x-y|<\rho\}$ and $\{|x-y|\ge\rho\}$.
\end{proof}

\begin{lemma}
\label{lem:torSob}
There is a constant $S'_d$ such that $\int_{\mathbb{T}}|\phi|^{\frac{2d}{d-2}}\le[S'_d(\|\nabla\phi\|_2^2+\|\phi\|_2^2)]^{\frac{d}{d-2}}$ for all $\phi\in H^1(\mathbb{T})$.
\end{lemma}

\begin{proof}
Partition $\mathbb{T}$ into cubes $Q$ with side length in $[1,2)$, and apply the Sobolev inequality on each cube. Since $p=\frac{d}{d-2}>1$, $\sum_Q a_Q^p\le(\sum_Q a_Q)^p$.
\end{proof}

\begin{lemma}
\label{lem:scales}
Let $x_1,\ldots,x_k\in\mathbb{T}$, $k\ge1$, $\ell_0>0$, $K'\ge1$, and $\ell_{s+1}=K'k\,\ell_s$, $s\in\N_0$. Then there exist an $s\in\{0,\ldots,k-1\}$ and a partition of $\{x_1,\ldots,x_k\}$ into clusters such that every cluster has diameter at most $(k-1)\ell_s$, and any two points in different clusters are at distance larger than $\ell_{s+1}$.
\end{lemma}

\begin{proof}
For $s\in\N_0$, let $\mathcal P_s$ be the partition into the equivalence classes of the relation generated by $\{|x_i-x_j|\le\ell_s\}$. Every class of $\mathcal P_s$ has diameter at most $(k-1)\ell_s$. If two classes of $\mathcal P_s$ are at distance at most $\ell_{s+1}$, then they are contained in the same class of $\mathcal P_{s+1}$, so that $\mathcal P_{s+1}$ has strictly fewer classes than $\mathcal P_s$. Since $\mathcal P_0$ has at most $k$ classes, this can happen for at most $k-1$ consecutive values of $s$. Hence some $s\in\{0,\ldots,k-1\}$ has the required property (if $\mathcal P_s$ has a single class, the separation property is void).
\end{proof}

\begin{lemma}
\label{lem:goodoffset}
Let $D',L>0$, $J\in\N_0$ and $c_1,\ldots,c_J\in\mathbb{T}$ with $|c_q-c_{q'}|\ge\sqrt d\,(L+2D')$ for $q\ne q'$. Let $m\ge dJ+J^2+1$ and $N\ge2m(L+2D')$. Then there exists an $a\in A_m$ such that, with $B'_q$ the closed ball of radius $D'$ around $c_q$, the following hold:\\
(i) for every $q$, the restriction of $f_a$ to $B'_q$ is an isometry onto its image,\\
(ii) ${\rm dist}(f_a(B'_q),f_a(B'_{q'}))\ge L$ for $q\ne q'$.
\end{lemma}

\begin{proof}
For $a=\frac{jN}{m}(1,\ldots,1)$, $f_a$ acts coordinatewise as the $1$-dimensional folding map $g$ of $\R/2N\Z$ onto the interval $[a_i-\frac N2,a_i+\frac N2]$, i.e., $g(s)=w-{\rm dist}(s-w,2N\Z)$ with $w=a_i+\frac N2$. The map $g$ is affine with slope $\pm1$ away from the points $w+N\Z$. Moreover, $||\sigma|-|\sigma'||=\min\{|\sigma-\sigma'|,|\sigma+\sigma'|\}$ for $\sigma,\sigma'\in[-N,N]$ implies that
\begin{equation*}
|g(s)-g(s')|\ge\min\big\{|s-s'|_{2N},\,|s+s'-2w|_{2N}\big\},
\end{equation*}
where $|\cdot|_{2N}$ denotes the distance to $2N\Z$.\\
(i) holds as soon as no interval $(c_{q,i}-D',c_{q,i}+D')$ contains a point of $\frac{jN}{m}+\frac N2+N\Z$. Since these points have spacing $N/m>2D'$, for fixed $q$ and $i$ at most one $j$ is excluded, i.e., at most $dJ$ values of $j$ in total.\\
(ii) For $q\ne q'$, pick a coordinate $i$ with $|c_{q,i}-c_{q',i}|_{2N}\ge|c_q-c_{q'}|/\sqrt d\ge L+2D'$. For $y\in B'_q$ and $y'\in B'_{q'}$, we have $|f_a(y)-f_a(y')|\ge|g(y_i)-g(y'_i)|$. Moreover, $|y_i-y'_i|_{2N}\ge L$, while $|y_i+y'_i-2w|_{2N}\ge L$ as soon as $|c_{q,i}+c_{q',i}-\frac{2jN}{m}-N|_{2N}\ge L+2D'$. The points $\frac{2jN}{m}$, $j=0,\ldots,m-1$, have spacing $2N/m>2(L+2D')$ in $\R/2N\Z$, so for each pair at most one $j$ is excluded, i.e., at most $J^2$ values of $j$ in total. Since $m>dJ+J^2$, some $j$ is not excluded.
\end{proof}

\begin{proof}[Proposition~\ref{propNub2}]
Fix $\eps'\in(0,1)$ and put $M=I_d(b)+1$ and $S=[S'_d(M+1)]^{d/(d-2)}$. Let $C_*<\infty$ be a constant depending on $d$ only (to be fixed below). Choose successively $A$ large, $r\in(0,1]$ small, $\rho\ge1$ large and $\theta\in(0,1)$ small, such that
\begin{equation}
\label{Errdef}
C_*\big[A^{-2/(d-2)}S+Ar^2+r^{2-d}\theta+\rho^{2-d}\big]\le\tfrac12\eps'.
\end{equation}
Put $R=2\rho$, $k_0=\lfloor1/\theta\rfloor$ and $m_0=dk_0+k_0^2+1$. Let $m\ge m_0$, and let $L\ge4\sqrt d\,R$ be such that $C_*L^{2-d}\le\frac12\eps'$. Put $\ell^*=L(20dk_0)^{k_0}$ and $D^*=k_0\ell^*+2\sqrt dR+L$, and let $N\ge2m(L+2D^*)$. We show that
\begin{equation}
\label{offgoal}
\widehat I^{A_m}_{d,N}(b)\ge\min\big\{M,\,I_d(b+\eps')-4L^{-2}\big\}.
\end{equation}
Since $m_0$ does not depend on $L$, we may let $N\to\infty$ and afterwards $L\to\infty$. This gives the lower bound $\liminf_{N\to\infty}\widehat I^{A_m}_{d,N}(b)\ge I_d(b+\eps')$ for all $m\ge m_0(\eps')$. Since $b\mapsto I_d(b)$ is continuous (Theorem~\ref{thm:standard}(ii)), by letting $\eps'\downarrow0$ we settle the proposition.

To prove \eqref{offgoal}, let $\phi\in H^1(\mathbb{T})$ with $\|\phi\|_2=1$, $\|\nabla\phi\|_2^2\le M$ and $\max_{a\in A_m}\Gamma_a(\phi^2)\le b$. (If no such $\phi$ exists, then $\widehat I^{A_m}_{d,N}(b)\ge M$.) It suffices to show that $I_d(b+\eps')\le\|\nabla\phi\|_2^2+4L^{-2}$.

\medskip\noindent
{\bf 1.} Tile $\mathbb{T}$ by cubes of side $R_N\in[R,2R)$, and call a cube $Q$ \emph{heavy} when $\int_Q\phi^2\ge\theta$. There are $k\le k_0$ heavy cubes, with centres $x_1,\ldots,x_k$.

If $k\ge1$, then apply Lemma~\ref{lem:scales} with $\ell_0=L$ and $K'=20d$. This gives $s$ and clusters $\mathcal K_1,\ldots,\mathcal K_J$, $J\le k$. Pick $c_q\in\mathcal K_q$, and put $D=k\ell_s+2\sqrt dR$ and $D'=D+L$. Since $\ell_s\le\ell^*$, we have $D'\le D^*$.
\begin{itemize}
\item
Every heavy cube whose centre lies in $\mathcal K_q$ is contained in $B_D(c_q)$, because the cluster has diameter at most $(k-1)\ell_s$ and the cube lies within distance $\sqrt dR_N\le2\sqrt dR$ of its centre.
\item
For $q\ne q'$, $|c_q-c_{q'}|>\ell_{s+1}=20dk\ell_s\ge\sqrt d(L+2D')$, because $L+2D'=3L+2k\ell_s+4\sqrt dR\le6k\ell_s$ (recall $\ell_s\ge L\ge4\sqrt dR$). In particular, the balls $B_{D'}(c_q)$ are pairwise disjoint.
\end{itemize}
Let $h(s)=1$ for $s\le D$, $h(s)=\cos(\frac{\pi(s-D)}{2L})$ for $D\le s\le D+L$, and $h(s)=0$ for $s\ge D+L$. Put $\chi_q(x)=h(|x-c_q|)$, $1\le q\le J$, and $\chi_0=(1-\sum_{q=1}^J\chi_q^2)^{1/2}$. Then $\chi_0$ equals $\sin(\frac{\pi(|x-c_q|-D)}{2L})$ on the annulus around $c_q$, and equals $0$ or $1$ elsewhere. Hence $\sum_{q=0}^J\chi_q^2=1$ and $\sum_{q=0}^J|\nabla\chi_q|^2\le\pi^2/4L^2$. (If $k=0$, then put $J=0$ and $\chi_0\equiv1$.) Let $\phi_q=\chi_q\phi$ and $m_q=\|\phi_q\|_2^2$, so that $\sum_{q=0}^Jm_q=1$. By the Ismagilov-Morgan-Sigal localisation formula (the cross terms cancel because $\sum_q\chi_q^2=1$),
\begin{equation}
\label{IMS}
\sum_{q=0}^J\|\nabla\phi_q\|_2^2=\|\nabla\phi\|_2^2+\int_{\mathbb{T}}\phi^2\sum_{q=0}^J|\nabla\chi_q|^2\le\|\nabla\phi\|_2^2+\pi^2/4L^2.
\end{equation}
The remainder $\phi_0$ is \emph{light}: $\int_Q\phi_0^2<\theta$ for every cube $Q$ of the tiling, because $\chi_0=0$ on the heavy cubes.

\medskip\noindent
{\bf 2.} By Lemma~\ref{lem:goodoffset}, applied with $J\le k_0$ and with $D'$ (note that $N\ge2m(L+2D^*)$ and $m\ge m_0$), there is an $a\in A_m$ such that (i) and (ii) hold for the balls $B'_q=B_{D'}(c_q)\supseteq{\rm supp}(\phi_q)$, $1\le q\le J$.

\medskip\noindent
{\bf 3.} Let $V_q$ be $c_d$ times the density of the image of $\phi_q^2\,\dd x$ under $f_a$, $0\le q\le J$, and $V=\sum_{q=0}^JV_q=c_d\rho_a$. By (i), for $q\ge1$, $V_q=c_d\tilde\phi_q^2$, where $\tilde\phi_q\in H^1(\R^d)$ is the isometric image of $\phi_q$, and so $\mathcal C(V_q)=\mathcal C(c_d\tilde\phi_q^2)$. By (ii), the supports of $V_q$ and $V_{q'}$ are at distance at least $L$ for $1\le q\ne q'\le J$. By \eqref{uVprops},
\begin{equation*}
\begin{aligned}
\Gamma_a(\phi^2) &= \mathcal C(V) = \sum_{q=1}^J \int_{\R^d} V_qu_V + \int_{\R^d} V_0u_V\\
&\ge \sum_{q=1}^J\Big[\mathcal C(V_q) - \int_{\R^d} V_q\big[1\wedge G\ast(V-V_q)\big]\Big]+\int_{\R^d} V_0
- \int_{\R^d} V_0\big[1\wedge(G\ast V)\big].
\end{aligned}
\end{equation*}
We estimate the error terms with Lemma~\ref{lem:interact}, using the following facts.
\begin{itemize}
\item
$\|V\|_1=c_d$, $\int V_0=c_dm_0$, and, by Lemma~\ref{lem:torSob} and $(\sum_{i\le n}y_i)^p\le n^{p-1}\sum_{i\le n}y_i^p$ with $n=2^d$,
\begin{equation*}
\sum_{q=0}^J\int V_q^{\frac{d}{d-2}}\le C_dc_d^{\frac{d}{d-2}}\int_{\mathbb T}|\phi|^{\frac{2d}{d-2}}\le C_dc_d^{\frac{d}{d-2}}S.
\end{equation*}
\item
The pre-image under $f_a$ of a ball of radius $\rho$ is contained in $2^d$ cubes of side $2\rho=R\le R_N$, each of which meets at most $2^d$ cubes of the tiling. Hence $\sup_x\int_{B_\rho(x)}V_0\le4^dc_d\theta$, and so, by Lemma~\ref{lem:interact},
\begin{equation*}
\sup_x\,(G_{\ge r}\ast V_0)(x)\le\kappa_d^{-1}c_d\big[4^dr^{2-d}\theta+\rho^{2-d}\big].
\end{equation*}
\item
For $q\ge1$, $G_{<r}\ast V_{q'}=0$ on ${\rm supp}(V_q)$ for $q'\notin\{0,q\}$ (because $r\le L$), and $G_{\ge r}\ast V_{q'}\le\kappa_d^{-1}L^{2-d}\|V_{q'}\|_1$ on ${\rm supp}(V_q)$. Moreover, the supports of $V_q$, $q\ge1$, are disjoint, so that
\begin{equation*}
\sum_{q\ge1}\int_{{\rm supp}(V_q)}(G_{<r}\ast V_0) \le \int_{\R^d} (G_{<r}\ast V_0)\le c_dr^2/2(d-2).
\end{equation*}
\end{itemize}
For $q\ge1$ we apply Lemma~\ref{lem:interact} with $f=V_q$ and $g=V-V_q$, and for the last term with $f=V_0$ and $g=V$, using the bound $\|g\|_1\sup_x(G_{\ge r}\ast f)$ for the far part. Summing up, we obtain, for a suitable choice of $C_*$ in \eqref{Errdef},
\begin{equation}
\label{Gammaalb}
\Gamma_a(\phi^2)\ge\sum_{q=1}^J\mathcal C(c_d\tilde\phi_q^2)+c_dm_0-\eps'.
\end{equation}

\medskip\noindent
{\bf 4.} Translate the functions $\tilde\phi_q$, $1\le q\le J$, so that their supports are pairwise disjoint. Choose $\psi_0\in H^1(\R^d)$ with $\|\psi_0\|_2^2=m_0$, $\|\nabla\psi_0\|_2^2\le L^{-2}$ and support disjoint from the others (e.g.\ a spread-out bump $\psi_0(x)=\sqrt{m_0}\,\lambda^{d/2}h_0(\lambda(x-x_0))$ with $\lambda$ small). Put $\psi=\sum_{q=1}^J\tilde\phi_q+\psi_0$. Then $\|\psi\|_2^2=\sum_{q=0}^Jm_q=1$, and, by \eqref{IMS} (dropping $\|\nabla\phi_0\|_2^2\ge0$),
\begin{equation*}
\|\nabla\psi\|_2^2\le\sum_{q=1}^J\|\nabla\phi_q\|_2^2+L^{-2}\le\|\nabla\phi\|_2^2+4L^{-2}.
\end{equation*}
By the subadditivity of $\mathcal C$, the bound $\mathcal C(c_d\psi_0^2)\le c_dm_0$, \eqref{Gammaalb} and the constraint on $\phi$,
\begin{equation*}
\int_{\R^d}c_d\psi^2u_\psi=\mathcal C(c_d\psi^2)\le\sum_{q=1}^J\mathcal C(c_d\tilde\phi_q^2)+c_dm_0\le\Gamma_a(\phi^2)+\eps'\le b+\eps'.
\end{equation*}
Hence $\psi\in\Phi_d(b+\eps')$, and $I_d(b+\eps')\le\|\nabla\phi\|_2^2+4L^{-2}$, which proves \eqref{offgoal}.
\end{proof}

%%%

\subsection{Lower bound}
\label{trunclim2}

\begin{proof}
Fix $b \in (0,\infty)$. It is again clear that
\begin{equation}
\label{rflb}
\widetilde{I}_{d,N}(b) \geq I_d(b) \qquad \forall\, N>0,
\end{equation}
because the infimum over $\phi$ runs over a smaller set on $\Lambda_N$ than on $\R^d$. To get a reverse approximation, for $\eps>0$ choose $\phi_\eps \in H^1(\R^d)$ such that
\begin{equation*}
\int_{\R^d} \phi_\eps^2 = 1, \qquad \int_{\R^d} c_d\,\phi_\eps^2\,u_{\phi_\eps} \leq b,
\qquad \int_{\R^d} |\nabla\phi_\eps|^2 \leq I_d(b) + \eps.
\end{equation*}
Let $\phi_{\eps,N} \in H^1(\Lambda_N)$ be the function that is equal to $\phi_\eps$ on $\Lambda_{N-1}$ and that linearly interpolates along radial lines in $\Lambda_N \setminus \Lambda_{N-1}$, between the value of $\phi_\eps$ on $\partial \Lambda_{N-1}$ and the value $0$ on $\partial \Lambda_N$. Clearly, $\phi_{\eps,N}$ satisfies the killing boundary condition. Moreover, because $\lim_{N\to\infty} \int_{\R^d \setminus \Lambda_N} \phi_\eps^2 = 0$, there exist $\delta_N = \delta_N(\phi_\eps)$ with $\lim_{N\to\infty} \delta_N = 0$ such that
\begin{equation*}
\int_{\Lambda_N} \phi_{\eps,N}^2 = 1 -\delta_N.
\end{equation*}
Put
\begin{equation*}
\phi^*_{\eps,N} = \frac{\phi_{\eps,N}}{\sqrt{1-\delta_N}}.
\end{equation*}
Then
\begin{equation*}
\int_{\Lambda_N} \phi_{\eps,N}^{*\,2} = 1.
\end{equation*}
Furthermore, there also exist $\delta'_N = \delta'_N(\phi_\eps)$ and $\delta''_N = \delta''_N(\phi_\eps)$ with $\lim_{N\to\infty} \delta'_N = 0$ and $\lim_{N\to\infty} \delta''_N = 0$ along a subsequence of $N$ such that
\begin{equation*}
\int_{\Lambda_N} \phi_{\eps,N}^{*\,2}\,u_{\phi^*_{\eps,N}}
\leq  \int_{\R^d} \phi_\eps^2\,u_{\phi_\eps} + \delta'_N,
\qquad  \int_{\Lambda_N} |\nabla \phi^*_{\eps,N}|^2
\leq \int_{\R^d} |\nabla \phi_\eps|^2 + \delta''_N.
\end{equation*}
Consequently,
\begin{equation*}
\widetilde{I}_{d,N}(b+\delta'_N) \leq \int_{\Lambda_N} |\nabla \phi^*_{\eps,N}|^2
\leq \int_{\R^d} |\nabla \phi_\eps|^2 + \delta''_N \leq I_d(b) + \epsilon + \delta''_N.
\end{equation*}
Here, $\delta'_N \to 0$ follows from \eqref{CVLip}. For $\delta''_N \to 0$ we need $\int_{\partial\Lambda_{N-1}}\phi_\eps^2\,\dd S\to0$ and $\int_{\Lambda_N\setminus\Lambda_{N-1}}|\nabla\phi_\eps|^2\to0$, which hold along a subsequence of $N$ because $\phi_\eps\in H^1(\R^d)$. A subsequence suffices because $N\mapsto\widetilde I_{d,N}(b)$ is non-increasing. Now let $N\to\infty$ followed by $\eps \downarrow 0$, to get
\begin{equation}
\label{rfub}
\limsup_{N\to\infty} \widetilde{I}_{d,N}(b+) \leq I_d(b).
\end{equation}
Again, since $b \mapsto I_d(b)$ is non-increasing and left-continuous on $(0,\infty)$ by Theorem~\ref{thm:standard}(ii) (apply the above with $b$ replaced by $b-\eta'$ and let $\eta'\downarrow0$), \eqref{rflb} and \eqref{rfub} combine to prove that $\lim_{N\to\infty}\widetilde{I}_{d,N}(b) = I_d(b)$ for all $b \in (0,\infty)$.
\end{proof}

%%%%%%%%%% APPENDIX B %%%%%%%%%%%%%%%%%%%%%%%%%%%%%%%%%%

\section{Exponential moments of the capacity}
\label{appA}

In this appendix we prove \eqref{expmomgeq5} and \eqref{capcutgeq5} for $d \geq 5$. The proof uses the following lemma.

\begin{lemma}
\label{Le_cap_expon_moment}
For $d\geq3$ and all $c \in (0,\infty)$,
\begin{equation*}
\E\left(\ee^{c\,\cC_1}\right)  <  \infty.
\end{equation*}
\end{lemma}

\begin{proof}
Consider the successive times at which $\beta$ moves out of a ball of radius $1$ around its last location:
\begin{equation*}
\sigma_{0}=0,\ \sigma_{k+1} = \inf\left\{s>\sigma_{k}\colon\,\beta_s \notin
B_1\big(\beta_{\sigma_k}\big)\right\}, \qquad k\in\N_0.
\end{equation*}
Define $\tau_k=\sigma_{k+1}-\sigma_k$, $k\in\N_0$, and
\begin{equation*}
N=\sup\left\{n\in\N_0\colon\,\sum_{k=0}^{n-1} \tau_k \leq1\right\}.
\end{equation*}
By the subadditivity property of capacity, for every $n\in\N_0$, on the event $\{N=n\}$ we have $\cC_1 \leq (n+1)\kappa_d\,2^{d-2}$ (the path up to time $1$ is covered by the balls $B_1(\beta_{\sigma_k})$, $0\le k\le n$, so $W_1\subseteq\cup_{k=0}^nB_2(\beta_{\sigma_k})$), and so
\begin{equation}
\E\left(\ee^{c\,\cC_1}\right) \leq \sum_{n\in\N_0} \ee^{(n+1)c\kappa_d\,2^{d-2}} \P(N=n).
\label{C1est1}
\end{equation}
Moreover, for every $n\in\N_0$ and $\lambda>0$,
\begin{equation}
\P(N=n) \leq \P\left(\sum_{k=0}^{n-1} \tau_k \leq 1\right)
\leq \ee^\lambda \E\left(\exp\left[-\lambda\sum_{k=0}^{n-1} \tau_k\right]\right)
= \ee^\lambda \left(\E\big(\ee^{-\lambda\tau_1}\big)\right)^n.
\label{C1est2}
\end{equation}
Substituting \eqref{C1est2} into \eqref{C1est1}, we find
\begin{equation*}
\E\left(\ee^{c\,\cC_1}\right) \leq \ee^{c\kappa_d\,2^{d-2} + \lambda}
\sum_{n\in\N_0} \left[\ee^{c\kappa_d\,2^{d-2}}\E\left(\ee^{-\lambda\tau_1}\right)\right]^n
= \ee^{c\kappa_d\,2^{d-2} + \lambda} \left[1-\ee^{c\kappa_d\,2^{d-2}}\E\left(\ee^{-\lambda\tau_1}\right)\right]^{-1},
\end{equation*}
provided $\ee^{c\kappa_d\,2^{d-2}}\E(\ee^{-\lambda\tau_1})<1$. Since the latter is true for $\lambda$ large enough,
we find that $\E(\ee^{c\,\cC_1})<\infty$.
\end{proof}

From Lemma~\ref{Le_cap_expon_moment} we get \eqref{expmomgeq5} and \eqref{capcutgeq5} as follows. Let $t\ge1$, $n=\lceil t\rceil\le t+1$, and $X_k=\cp(W[k-1,k])$, $1\le k\le n$, which are i.i.d.\ with the law of $\cC_1$. By subadditivity, $\cC_t\le\sum_{k=1}^nX_k$, and hence, for $c>0$,
\begin{equation*}
\E\big(\ee^{(c/t)\cC_t}\big)\le\big(\E\,\ee^{(c/t)\cC_1}\big)^{n}\le\big(\E\,\ee^{(c/t)\cC_1}\big)^{t}\,\E\,\ee^{(c/t)\cC_1}\le\big(\E\,\ee^{c\,\cC_1}\big)^2,
\end{equation*}
where we use Jensen's inequality in the form $(\E\,Y^{1/t})^t\le\E\,Y$ for $t\ge1$ and $Y\ge0$. This proves \eqref{expmomgeq5} for $d\ge3$ (it is non-trivial only for $d\ge5$ because of \eqref{capSLLNgeq5}). With $c=2\zeta$, the right-hand side tends to $1$ as $\zeta\downarrow0$ by dominated convergence, which proves \eqref{capcutgeq5}. (Note that $\cC_t/t$ is in general \emph{not} stochastically smaller than $\cC_1$.)

%%%%%%%%%% APPENDIX C %%%%%%%%%%%%%%%%%%%%%%%%%%%%%%%%%%%

\section{Capacity of the Brownian bridge}
\label{appB}

In this appendix we prove \eqref{limcapextest} for $d \geq 5$.

\begin{proof}
The proof comes in 4 Steps.

\medskip\noindent
{\bf 1.} We first show that, for fixed $K \in (0,\infty)$, uniformly in $0 \leq |z| \leq K<\infty$,
\begin{equation}
\label{condexpresult}
\lim_{T\to\infty} \E\left(\left|\frac{\cC_T}{T} -c_d\right| ~\bigg|~ \beta_T = z \sqrt{T}\,\right) = 0.
\end{equation}
Pick $\zeta>0$ and estimate
\begin{equation*}
%\label{splitthree}
\left|\frac{\cC_T}{T} -c_d\right| \leq (1-\zeta) \left|\frac{\cC_{(1-\zeta)T}}{(1-\zeta)T} -c_d\right|
+ \zeta \left|\frac{\cC_T-\cC_{(1-\zeta)T}}{\zeta T}\right| + \zeta c_d.
\end{equation*}
We deal with the two differences in the right-hand side separately and let $\zeta \downarrow 0$ afterwards. By conditioning on $\beta_{(1-\zeta)T}$, we can write
\[
\mathbb{E}\left(
\left\vert \frac{\mathcal{C}_{(1-\zeta )T}}{(1-\zeta )T} - c_d\right\vert ~\bigg|~\beta _T = z\sqrt{T}\,\right)
= \frac{\mathbb{E}\left[ \mathbb{E}\left(\left\vert
\frac{\mathcal{C}_{(1-\zeta )T}}{(1-\zeta )T} - c_d \right\vert ~\Big|~ \beta_{\left( 1-\zeta \right)T}\right)
p_{\zeta T}(z\sqrt{T}-\beta _{(1-\zeta )T})\right] }{p_{T}(z\sqrt{T})},
\]
where $p_t(x)$, $x \in \R^d$, $t\geq 0$, is the time-$t$ heat kernel from the origin. We have
\[
\frac{p_{\zeta T}(z\sqrt{T}-\beta_{(1-\zeta )T})}{p_{T}(z\sqrt{T})}
\leq \zeta ^{-d/2} \mathrm{e}^{|z|^{2}/4} \leq \zeta ^{-d/2}\mathrm{e}^{K^{2}/4}
\]
uniformly in $\beta _{(1-\zeta )T}$, and so
\[
\mathbb{E}\left( \left\vert \frac{\mathcal{C}_{(1-\zeta )T}}{(1-\zeta )T}-c_{d}\right\vert
~\Bigg|~\beta _T = z\sqrt{T}\,\right)
\leq \zeta ^{-d/2} \mathrm{e}^{K^{2}/4}\,
\mathbb{E}\left( \left\vert \frac{\mathcal{C}_{(1-\zeta)T}}{(1-\zeta )T}-c_d\right\vert \right) \to 0,  \qquad T \to \infty,
\]
by the strong law of large numbers in \eqref{capSLLNgeq5} in combination with the exponential moment bound in \eqref{expmomgeq5}.

Similarly, by using the subadditivity property of capacity, we have
\[
\left\vert \frac{\mathcal{C}_{T}-\mathcal{C}_{(1-\zeta )T}}{\zeta T}
\right\vert \leq \left\vert \frac{\mathcal{C}_{(1-\zeta )T,T}}{\zeta T}\right\vert
\]
and the conditional expectation in the right-hand side given $\beta _{T} = z\sqrt{T}$ can be handled in the same way as above, by an additional conditioning given $\beta_{(1-\zeta)T}$. This leads in the same way as above to
\[
\limsup_{T \to \infty} \mathbb{E}\left(\left\vert \frac{\mathcal{C}_T}{T}-c_d\right\vert ~\Big|~\beta_T = z\sqrt{T}\,\right)
\leq \zeta c_d \left[(1-\zeta )^{-d/2}\mathrm{e}^{K^{2}/4}+1\right]
\]
if $\left\vert z\right\vert \leq K$. Now let $\zeta \downarrow 0$ to get the claim in \eqref{condexpresult}.

\medskip\noindent
{\bf 2.}
To get the same claim for $C_{[\zeta T,(1-\zeta)T]}$ instead of $C_T$, with $c_d$ replaced by $(1-2\zeta)c_d$, use the Markov property of $\beta$ at times $\zeta T$ and $(1-\zeta)T$.

\medskip\noindent
{\bf 3.}
To get \eqref{condexpresult} under the constraint $\beta_{[0,T]} \subset B_{K\sqrt{T}\,}(0)$ rather than $\beta_T \in B_{K\sqrt{T}\,}(0)$, we argue as follows. Write
\begin{equation}
\label{sub1}
\E\left(\left|\frac{\cC_T}{T}-c_d\right| \,\Bigg|\, \beta_{[0,T]} \subset B_{K\sqrt{T}\,}(0)\right)
= \E\left(\left|\frac{\cC_T}{T}-c_d\right|\,1_{\{\beta_{[0,T]} \subset B_{K\sqrt{T}\,}(0)\}}\right)
\Big(\P\left(\beta_{[0,T]} \subset B_{K\sqrt{T}\,}(0)\right)\Big)^{-1}.
\end{equation}
Estimate
\begin{equation*}
\E\left(\left|\frac{\cC_T}{T}-c_d\right|\,1_{\{\beta_{[0,T]} \subset B_{K\sqrt{T}\,}(0)\}}\right)
\leq \E\left(\left|\frac{\cC_T}{T}-c_d\right|\,1_{\{\beta_T \in B_{K\sqrt{T}\,}(0)\}}\right)
\leq \E\left(\left|\frac{\cC_T}{T}-c_d\right|\,\Bigg|\,\beta_T \in B_{K\sqrt{T}\,}(0)\right)
\end{equation*}
and write
\begin{equation*}
\P\left(\beta_{[0,T]} \subset B_{K\sqrt{T}\,}(0)\right) = 1 - \P\left(\max_{s \in [0,T]} |\beta_s| > K\sqrt{T}\,\right).
\end{equation*}
Use L\'evy's maximal inequality \cite[Theorem 3.6.5]{S79} to estimate
\begin{equation*}
\begin{aligned}
&\P\left(\max_{s \in [0,T]} |\beta_s| >K\sqrt{T}\,\right)
\leq 2\,\P\left(|\beta_T| > K\sqrt{T}\,\right)
= \frac{2}{(4\pi T)^{d/2}} \int_{\{|x|>K\sqrt{T}\}}  \dd x\,\ee^{-|x|^2/4T}\\
&\leq \frac{2}{(4\pi T)^{d/2}}\,\ee^{-K^2/8} \int_{\{|x|>K\sqrt{T}\}}  \dd x\,\ee^{-|x|^2/8T}
\leq \frac{2}{(4\pi T)^{d/2}}\,\ee^{-K^2/8} \int_{\R^d} \dd x\,\ee^{-|x|^2/8T}
= 2^{(d+2)/2} \ee^{-K^2/8}.
\end{aligned}
\end{equation*}
Combining the last three displays with \eqref{sub1}, we get, for $K$ large enough,
\begin{equation*}
\E\left(\left|\frac{\cC_T}{T}-c_d\right| ~\Bigg|~ \beta_{[0,T]} \subset B_{K\sqrt{T}\,}(0)\right)
\leq (1-2^{(d+2)/2} \ee^{-K^2/8})^{-1}
\E\left(\left|\frac{\cC_T}{T}-c_d\right| ~\Biggl|~ \beta_T \in B_{K\sqrt{T}\,}(0)\right).
\end{equation*}
Now use \eqref{condexpresult} to get the desired extension.

\begin{remark}
{\rm What is needed in \eqref{limcapextest} is the combination of the bridge condition and the confinement, i.e., conditioning on $\{\beta_T=z\sqrt T\}$ and $\{\beta_{[0,T]}\subseteq B_{K\sqrt T}(\tfrac12z\sqrt T)\}$. This follows in the same way from \eqref{condexpresult}, because by Remark~\ref{rem:Jprob} the conditional probability of the confinement given the bridge condition is at least $\delta_d>0$, uniformly in $|z| \le K$ and $K \ge 1$. Hence $\E(X\mid\text{bridge},\text{confined}) \le \delta_d^{-1}\,\E(X\mid\text{bridge})$ for $X\ge0$.}
\end{remark}

\medskip\noindent
{\bf 4.}
The extension to $C_{[\zeta T,(1-\zeta)T]}$ instead of $C_T$, with $c_d$ replaced by $(1-2\zeta)c_d$, runs similarly as in part 2.
\end{proof}

%%%%%%%% APPENDIX D %%%%%%%%%%%%%%%%%%%%%%%%

\section{Stability under mollification of the LDP for the empirical distribution of the skeleton}
\label{appstabmol}

Appendix~\ref{ss:molstab} states a key proposition saying that the LDP is stable under mollification (Proposition \ref{Prop_MainL1}). Appendix~\ref{ss:prep} collects a few facts that are needed in the proof. Appendix~\ref{ss:threelem} formulates and proves three preparatory lemmas that are needed in the proof of the proposition. Appendix~\ref{ss:stabproof} provides the proof. Appendix~\ref{ss:stabappl} gives a corollary.

\begin{remark}
{\rm We pretend that the excursions between the skeleton points are Brownian bridges. Under the constraints involving $K$ and $\eta$, this is not strictly true. However, the deviation is controlled as follows. Given $\X_{\tau,\eps}$, the excursions are independent Brownian bridges (for the reflecting boundary and images of free bridges under the folding map, see Remark~\ref{rem:coup}, with boundary effects handled by Remark~\ref{rem:boundary}). The property of being $(K,\zeta,\eta)$-good is $\sigma(\X_{\tau,\eps})$-measurable and therefore does not affect the law of the bridges, while the constraint $i\in J^K_{\tau,\eps}$ conditions the $i$-th bridge on an event of conditional probability at least $\delta_d>0$ (see Remark~\ref{rem:Jprob}). Hence the law of a retained excursion has a density at most $\delta_d^{-1}$ with respect to the bridge law, and all upper bounds derived below for bridges carry over at the cost of a factor $\delta_d^{-1}$. Moreover, the excursions that are removed form a fraction that is negligible on the scale of interest by Sections~\ref{sec:badex} and \ref{sec:removeclumps}, and $\P_{\tau,\eps}(i\in J^K_{\tau,\eps})\to1$ uniformly as $K\to\infty$, so that also the identities (as opposed to upper bounds) used below hold up to errors that vanish as $\eta\downarrow0$ and $K\to\infty$.}
\end{remark}

%%%

\subsection{Stability of the LDP under mollification}
\label{ss:molstab}

For $x,y\in\Lambda_N$, let $P_{x,y}^{\varepsilon,\mathrm{br}}$ be the law of the Brownian bridge $(\mathfrak{b}_t)_{0\leq t\leq \varepsilon}$ of length $\varepsilon$ starting at $x$ and ending at $y$ (as defined in Appendix~\ref{app:clumpBM3}), and let $\widehat{P}_{x,y}^{\zeta,\varepsilon,\mathrm{br}}$ be the law of the trimmed path $(\mathfrak{\widehat{b}}_t)_{0\leq t\leq(1-2\zeta)\varepsilon}$ with $\mathfrak{\widehat{b}}_t = \mathfrak{b}_{\zeta\varepsilon+t}$ (without recentring: the trimmed path keeps its absolute position, as in Lemma~\ref{Le_split} below). Write
\begin{itemize}
\item
$\widehat{W}^{\tau,\eps,\zeta}$ for the $r_\tau=\tau ^{-1/(d-4)}$-neighbourhood of the path $(\mathfrak{\widehat{b}}_t)_{0\leq t\leq (1-2\zeta) \varepsilon}$,
\item
$\mathrm{infl}_{\delta} (\widehat{W}^{\tau,\eps,\zeta})$ for the $\widehat{r}_\tau = \tau^{-1/(d-4)+\delta}$-neighbourhood.
\end{itemize}
We assume that $0 \leq \delta < 1/(d-4)$, so that even the inflated neighbourhood shrinks to $(\mathfrak{\widehat{b}}_t)_{0\leq t\leq (1-2\zeta)\varepsilon}$ as $\tau\to\infty$.

For a fixed path $\mathfrak{b}$, consider an auxiliary Brownian motion $\bar{\beta}$, starting according to the normalised equilibrium distribution on $\partial\widehat{W}^{\tau,\eps,\zeta}$ and conditioned not to return to $\widehat{W}^{\tau,\eps,\zeta}$. (This process is properly defined in Appendix~\ref{app:clumpBM}.) Let $\tau_\partial$ be the hitting time of $\partial\,\mathrm{infl}_{\delta}(\widehat{W}^{\tau,\eps,\zeta})$ by $\bar{\beta}$, and write $\nu_{\mathfrak{b}}^{\tau,\delta}$ for the law of $\bar{\beta}_{\tau_\partial}$. Put
\begin{equation*}
\Pi_{x,y}^{\tau,\varepsilon,\zeta,\delta}(\dd z) = \int_{\mathcal{W}} \widehat{P}_{x,y}^{\zeta,\varepsilon,\mathrm{br}}(d\mathfrak{b})\,
\nu_{\mathfrak{b}}^{\tau,\delta}(\dd z)
\end{equation*}
with $\mathcal{W}$ the Wiener space for the trimmed Brownian bridge. (This is the law of the locally escaped auxiliary Brownian motion.) It is evident (and will be made precise shortly) that $\Pi _{x,y}^{\tau,\varepsilon,\zeta,\delta}$ is absolutely continuous with respect to
Lebesgue measure with a continuous density. Since $\zeta,\delta$ will be fixed throughout the sequel, we suppress them from notation, and write $\Pi_{x,y}^{\tau,\varepsilon}$.

Let
\begin{equation}
\label{hatLtauepsdef}
\widehat{L}^{(1)}_{\tau,\varepsilon}(\dd z) = \frac{1}{\tau/\varepsilon} \sum_{i=1}^{\tau/\varepsilon}
\Pi_{\beta _{(i-1)\varepsilon},\beta_{i\varepsilon}}^{\tau,\varepsilon}(\dd z)
= \int_{\Lambda_N \times \Lambda_N}  L_{\tau,\varepsilon}^{(2)}(\dd x,\dd y)\,\Pi_{x,y}^{\tau,\varepsilon}(\dd z).
\end{equation}
The main result of this section is the following proposition.

\begin{proposition}
\label{Prop_MainL1}
For every $C\subset L^1(\Lambda_N)$ that is closed in the norm topology,
\begin{equation*}
\limsup_{\varepsilon \downarrow 0} \limsup_{\tau \to \infty} \frac{1}{\tau} \log
\mathbb{P}(\widehat{L}^{(1)}_{\tau,\varepsilon} \in C) \leq - I_{\mathrm{reflect}}(C),
\end{equation*}
where
\begin{equation*}
I_{\mathrm{reflect}}(C) = \inf \left\{\left\Vert\nabla f\right\Vert _{2}^{2}\colon\,
f \in H_{1}^{\mathrm{reflect}}(\Lambda_N),\, f^{2} \in C,\, \|f\|_ 2=1\right\}
\end{equation*}
with $H_{1}^{\mathrm{reflect}}(\Lambda_N)$ the Sobolev space of differentiable functions with derivatives in $L^2(\Lambda_N)$ and with zero boundary conditions for the gradient at $\partial\Lambda_N$. A similar statement holds for killing boundary conditions instead of reflecting boundary conditions.
\end{proposition}

%%%

\subsection{Preparations: two lemmas}
\label{ss:prep}

The proof of Proposition~\ref{Prop_MainL1} requires some preparations. In this appendix we state and prove two lemmas that will be needed later on.

\medskip\noindent
{\bf 1.} The first lemma collects information on the smoothness of $\Pi _{x,y}^{\tau,\varepsilon}$.

\begin{lemma}
\label{Le_split}
(a) For $0<\sigma^2<\tfrac12\zeta-\zeta^2$, let $Z$ be a $d$-dimensional random variable with distribution $\phi_{\varepsilon\sigma^{2}}$, the centered Gaussian with covariance matrix $\varepsilon \sigma^2 I_d$. Then $(\mathfrak{b}_{\zeta\varepsilon},\mathfrak{b}_{(1-\zeta)\varepsilon})$ can be represented in law as
\begin{equation*}
(x^{\prime}+Z+\xi_{\zeta\varepsilon},y^{\prime}+Z+\xi _{(1-\zeta) \varepsilon}),
\end{equation*}
where $x^{\prime} = (1-\zeta ) x+\zeta y,\ y^{\prime} = (1-\zeta ) y+\zeta x$, and $(\xi_{\zeta \varepsilon},\xi_{(1-\zeta) \varepsilon})$ is a centered Gaussian $\mathbb{R}^{d} \times \mathbb{R}^{d}$-valued random vector that is independent of $Z$.\\
(b) The trimmed path $\mathfrak{\widehat{b}}^{\zeta}$ can be represented in law as
\begin{equation*}
\mathfrak{\widehat{b}}_{t}^{\zeta} =^{\mathcal{L}} Z + \widetilde{\mathfrak{b}}_{t}^{\zeta},
\qquad 0\leq t\leq (1-2\zeta) \varepsilon,
\end{equation*}
for independent $Z$ and $\widetilde{\mathfrak{b}}$, with the latter sum having law
\begin{equation*}
\widetilde{P}_{x,y} = \int_{\R^d \times \R^d}
\mathbb{P}\Big((\xi_{\zeta \varepsilon},\xi_{(1-\zeta) \varepsilon}) \in (\dd u,\dd v)\Big)\,
P_{x^{\prime}+u,y^{\prime}+v}^{(1-2\zeta) \varepsilon,\mathrm{br}}.
\end{equation*}
Consequently,
\begin{equation*}
\Pi _{x,y}^{\tau,\varepsilon}(\dd z) = (\widehat{\Pi}_{x,y}^{\tau,\varepsilon} \ast \phi _{\varepsilon \sigma^{2}})(\dd z),
\end{equation*}
with
\begin{equation*}
\widehat{\Pi}_{x,y}^{\tau,\varepsilon}(\dd z) = \int_{\mathcal{W}} \widetilde{P}_{x,y}(\dd \mathfrak{b})\,
\nu_{\mathfrak{b}}^{\tau,\delta}(\dd z).
\end{equation*}
\end{lemma}

\begin{proof}
(a) If $\mathfrak{b}^{0}$ denotes the bridge with $\mathfrak{b}_{0}^{0} = \mathfrak{b}_{\varepsilon}^{0}=0$, then $\mathfrak{b}$ can be written as
\begin{equation*}
\mathfrak{b}_{t} = \mathfrak{b}_{t}^{0} + x + \frac{t}{\varepsilon}(y-x),\qquad 0\leq t\leq \varepsilon.
\end{equation*}
Therefore the covariance matrix of $\mathfrak{b}$ does not depend on $x,y$, and equals the one of $\mathfrak{b}^{0}$:
\begin{equation*}
\E(\mathfrak{b}_{i,s}^{0}\mathfrak{b}_{j,t}^{0}) = 2\delta_{ij}\left(\min(s,t)-\frac{st}{\varepsilon}\right)
\end{equation*}
(the factor $2$ comes from the generator $\Delta$). Hence it suffices to prove the claim for $x=y=0$. We also can restrict the proof to one component, e.g.\ the first component. The covariance matrix of $(\mathfrak{b}_{1,\zeta\eps}^{0},\mathfrak{b}_{1,(1-\zeta)\eps}^{0})$ is
$$
2\left(
\begin{array}{cc}
\zeta (1-\zeta) &\zeta^2 \\
\zeta^{2} &\zeta (1-\zeta)
\end{array}
\right) \varepsilon.
$$
If $\sigma^{2}<\zeta$ and $\zeta<\tfrac12$ (which holds under the assumption in (a)), then
\begin{equation*}
\left(
\begin{array}{cc}
2\zeta (1-\zeta)-\sigma^{2} &2\zeta^{2}-\sigma^{2} \\
2\zeta^2-\sigma^2 &2\zeta (1-\zeta) -\sigma^2
\end{array}
\right) \varepsilon
\end{equation*}
is positive definite (its eigenvalues are $(2\zeta-2\sigma^2)\eps$ and $2\zeta(1-2\zeta)\eps$). Therefore, if $Z$ is centered Gaussian with variance $\sigma^2\varepsilon $ and $(X,Y)$ is centered Gaussian with covariance matrix as above and is independent of $Z$, then $(X+Z,Y+Z)$ has the same distribution as $(\mathfrak{b}_{1,\zeta\eps}^{0},\mathfrak{b}_{1,(1-\zeta)\eps}^{0})$.\\
(b) The claim follows from (a) and the following translation invariance:
\begin{equation*}
P_{x+a,y+a}^{\varepsilon,\mathrm{br}}(a+\dd \gamma) = P_{x,y}^{\varepsilon,\mathrm{br}}(\dd \gamma),
 \qquad a\in \mathbb{R}^{d}.
\end{equation*}
\end{proof}

\noindent
\emph{Note}: The translation invariance in (b) holds on $\R^d$, but not on $\Lambda_N$. However, the Brownian bridges live on scale $\sqrt{\eps}$, and so the difference is seen only in a region of width of order $\sqrt{\eps}$ around the boundary of $\Lambda_N$. Below we ignore this boundary effect, which is justified by Remark~\ref{rem:boundary}.

Lemma~\ref{Le_split} implies that $\Pi_{x,y}^{\tau,\varepsilon}$ has a smooth density for every $x,y$. Consequently, also $\widehat{L}^{(1)}_{\tau,\varepsilon}$ has a smooth density almost surely.

\medskip\noindent
{\bf 2.}
Note that $\widehat{\Pi}_{x,y}^{\tau,\varepsilon}$ depends on $\tau$ through the path measure $\nu _{\mathfrak{b}}^{\tau,\delta}$. Put $\widehat{\pi}^{\tau,\varepsilon}(\cdot) = \int_{\R^d} \widehat{\Pi}_{0,y}^{\tau,\varepsilon}(\cdot)\,\phi_{\varepsilon}(\dd y)$, which is a probability measure. No convergence of $\widehat{\pi}^{\tau,\varepsilon}$ as $\tau\to\infty$ is needed below: in the proof of Lemma~\ref{Le_approx} the $\tau$-dependence is removed by a compactness argument. We will also use the bounded Lipschitz metric on $\mathcal{P}(\Lambda_{N})$ (and, with the same formula, on sub-probability measures on $\Lambda_N$),
\begin{equation*}
d_{\mathrm{BL}}(\mu,\nu) = \sup\nolimits_{\|f\| _{\mathrm{Lip}} \leq 1}
\left\vert \int_{\Lambda_N} f \dd \mu - \int_{\Lambda_N} f \dd \nu\right\vert,
\end{equation*}
which metrises the weak topology on $\mathcal{P}(\Lambda _{N})$.

\medskip\noindent
{\bf 3.}
A key ingredient in the proof of Proposition~\ref{Prop_MainL1} is an approximation of $\widehat{L}^{(1)}_{\tau,\varepsilon}$ by a random measure $\check{L}^{(1)}_{\tau,\varepsilon}$ that is simpler and easier to analyse. To define this measure, observe that $\Delta _{i}^{\varepsilon} = \beta _{i\varepsilon}-\beta_{(i-1)\varepsilon}$ is centered Gaussian with covariance matrix $2\varepsilon I_d$. We write $\phi _{\varepsilon}$ to denote its distribution. Define
\begin{equation*}
\check{L}^{(1)}_{\tau,\varepsilon}(\dd z) = \int_{\Lambda_N} L^{(1)}_{\tau,\varepsilon}(\dd x)
\int_{\Lambda_N} \Pi_{x,x+y}^{\tau,\varepsilon}(\dd z)\, \phi _{\varepsilon}(\dd y).
\end{equation*}
Putting
\begin{equation*}
\pi^{\tau,\varepsilon}(\dd z) = \int_{\Lambda_N} \Pi _{0,0+y}^{\tau,\varepsilon}(\dd z)\,\phi_{\varepsilon}(\dd y),
\end{equation*}
we have
\begin{equation*}
\check{L}^{(1)}_{\tau,\varepsilon} = L^{(1)}_{\tau,\varepsilon} \ast \pi^{\tau,\varepsilon},
\end{equation*}
and, with the definition of $\widehat{\pi}^{\tau,\varepsilon}$, we can write
\begin{equation}
\check{L}^{(1)}_{\tau,\varepsilon} = L^{(1)}_{\tau,\varepsilon} \ast \widehat{\pi}^{\tau,\varepsilon} \ast \phi_{\varepsilon \sigma^2}.
\label{Ltil_rep}
\end{equation}
Our second lemma shows that $\check{L}^{(1)}_{\tau,\varepsilon}$ is close to $\widehat{L}^{(1)}_{\tau,\varepsilon}$.

\begin{lemma}
\label{Le_decoupl}
For any $a>0$,
\begin{equation*}
\lim_{\varepsilon \downarrow 0} \limsup_{\tau \to \infty} \frac{1}{\tau} \log
\mathbb{P}(\|\check{L}^{(1)}_{\tau,\varepsilon} - \widehat{L}^{(1)}_{\tau,\varepsilon}\|_1 \geq a) = -\infty.
\end{equation*}
\end{lemma}

\begin{proof}
For $1 \leq i \leq \tau/\varepsilon$, abbreviate
\begin{equation*}
X_{i}(y,\dd x) = \Pi_{\beta _{(i-1)\varepsilon},\beta_{(i-1)\varepsilon}+y}^{\tau,\varepsilon}(\dd x),\qquad
\widehat{X}_{i}(y,\dd x) = \widehat{\Pi}_{\beta_{(i-1)\varepsilon},\beta_{(i-1)\varepsilon}+y}^{\tau,\varepsilon}(\dd x).
\end{equation*}
For $\xi$ a random variable that is independent of $\beta _{i\varepsilon}$, define
\begin{equation*}
X_{i}^{\mathrm{cent}}(\xi,\dd x) = X_{\beta_{(i-1)\varepsilon},\beta_{(i-1)\varepsilon}+\xi}^{\tau,\varepsilon}(\dd x)
- \E_{\xi}\big(X_{\beta_{(i-1)\varepsilon},\beta_{(i-1)\varepsilon}+\xi}^{\tau,\varepsilon}(\dd x)\big),
\end{equation*}
and similarly for $\widehat{X}_{i}^{\mathrm{cent}}(\xi,\dd x)$. Estimate
\begin{equation*}
\begin{aligned}
\|\check{L}^{(1)}_{\tau,\varepsilon}-\widehat{L}^{(1)}_{\tau,\varepsilon}\|_1
&= \sup_{\|g\|_\infty \leq 1}
\int_{\Lambda_N} g(x) \big[\check{L}^{(1)}_{\tau,\varepsilon}-\widehat{L}^{(1)}_{\tau,\varepsilon}\big] (\dd x)\\
&= \sup_{\|g\|_\infty \leq 1} \frac{1}{\tau/\varepsilon} \sum_{i=1}^{\tau /\varepsilon}
\int_{\Lambda_N} g(x)\,X_{i}^{\mathrm{cent}}(\Delta _{i}^{\varepsilon},\dd x)\\
&= \sup_{\|g\|_\infty \leq 1} \frac{1}{\tau/\varepsilon} \sum_{i=1}^{\tau /\varepsilon}
\int_{\Lambda_N} (g \ast \phi_{\varepsilon\sigma^2})(x)\,\widehat{X}_{i}^{\mathrm{cent}}(\Delta_{i}^{\varepsilon},\dd x),
\end{aligned}
\end{equation*}
where $\Delta_{i}^{\varepsilon} = \beta_{i\eps}-\beta_{(i-1)\eps}$. Note that
\begin{equation*}
\mathcal{M}_{\varepsilon} = \left\{g\ast \phi_{\varepsilon \sigma^2}\colon\,\|g\|_\infty \leq 1\right\} \subset C(\Lambda _{N})
\end{equation*}
is a compact subset in the sup-norm topology. Therefore, for any $a>0$, there exists a finite subset $\mathcal{M}_{\varepsilon,a} \subset
\mathcal{M}_{\varepsilon}$ with
\begin{equation*}
\sup_{f\in \mathcal{M}_{\varepsilon}} \min_{h \in \mathcal{M}_{\varepsilon,a}} \|f-h\|_\infty \leq \tfrac12 a.
\end{equation*}
Hence
\begin{equation*}
\begin{aligned}
\mathbb{P}(\|\check{L}^{(1)}_{\tau,\varepsilon}-\widehat{L}^{(1)}_{\tau,\varepsilon}\|_1 \geq a)
&\leq \mathbb{P}\Big(\max_{h \in \mathcal{M}_{\varepsilon,a}} \frac{1}{\tau/\varepsilon}
\sum_{i=1}^{\tau/\varepsilon} \int_{\Lambda_N} \dd x\,h(x)\,
\widehat{X}_{i}^{\mathrm{cent}}(\Delta _{i}^{\varepsilon},\dd x) \geq \tfrac12 a\Big) \\
&\leq \left\vert \mathcal{M}_{\varepsilon,a}\right\vert \max_{h\in \mathcal{M}_{\varepsilon,a}}
\mathbb{P}\Big (\frac{1}{\tau /\varepsilon} \sum_{i=1}^{\tau /\varepsilon}\int_{\Lambda_N} \dd x\, h(x)\,
\widehat{X}_{i}^{\mathrm{cent}}(\Delta _{i}^{\varepsilon},\dd x) \geq \tfrac12 a\Big)
\end{aligned}
\end{equation*}
and hence
\begin{equation*}
\begin{aligned}
&\limsup_{\tau \to \infty}\frac{1}{\tau}\log \mathbb{P}(\|\check{L}^{(1)}_{\tau,\varepsilon}
-\widehat{L}^{(1)}_{\tau,\varepsilon}\|_1 \geq a) \\
&\qquad \leq \sup_{f\in \mathcal{M}_{\varepsilon}} \limsup_{\tau \to \infty}\frac{1}{\tau}
\log \mathbb{P}\Big (\frac{1}{\tau /\varepsilon}
\sum_{i=1}^{\tau/\varepsilon} \int_{\Lambda_N} f(x) \widehat{X}_{i}^{\mathrm{cent}}(\Delta_{i}^{\varepsilon},\dd x)
\geq \tfrac12 a\Big).
\end{aligned}
\end{equation*}
For any $\lambda>0$, we can estimate
\begin{equation*}
\begin{aligned}
&\mathbb{P}\left(\frac{1}{\tau /\varepsilon}\sum\nolimits_{i=1}^{\tau/\varepsilon}
\int_{\Lambda_N} f(x) \widehat{X}_{i}^{\mathrm{cent}}(\Delta _{i}^{\varepsilon},\dd x) \geq \tfrac12 a\right)  \\
&\qquad \leq \exp\left[-\lambda \tau a/2\varepsilon\right]\,
\mathbb{E}\left(\exp \left[\lambda \sum\nolimits_{i=1}^{\tau /\varepsilon}
\int_{\Lambda_N} f(x) \widehat{X}_{i}^{\mathrm{cent}}(\Delta _{i}^{\varepsilon},\dd x) \right]\right).
\end{aligned}
\end{equation*}
Let $t \geq 0$, let $\mathcal{F}_{t} = \sigma (\beta_{s}\colon\,0\leq s\leq t) $. Then
\begin{equation*}
\begin{aligned}
&\mathbb{E}\left(\exp\left[\lambda \sum\nolimits_{i=1}^{\tau/\varepsilon}
\int_{\Lambda_N} f(x) \widehat{X}_{i}^{\mathrm{cent}}(\Delta _{i}^{\varepsilon},\dd x)\right]\right) \\
&= \mathbb{E}\Bigg(\exp\left[\lambda \sum\nolimits_{i=1}^{\tau/\varepsilon -1}
\int_{\Lambda_N} f(x) \widehat{X}_{i}^{\mathrm{cent}}(\Delta _{i}^{\varepsilon},\dd x) \right]
\mathbb{E}\Bigg(\exp\left[\lambda \int_{\Lambda_N} f(x) \widehat{X}_{\tau/\eps}^{\mathrm{cent}}
(\Delta _{\tau/\varepsilon}^{\varepsilon},\dd x) \right] ~\Bigg|~ \mathcal{F}_{\tau -\varepsilon}\Bigg)\Bigg)
\end{aligned}
\end{equation*}
and
\begin{equation*}
\mathbb{E}\Bigg(\exp\left[ \lambda \int_{\Lambda_N} f(x)
\widehat{X}_{\tau/\eps}^{\mathrm{cent}}(\Delta_{\tau/\varepsilon}^{\varepsilon}, \dd x) \right]
~\Bigg|~ \mathcal{F}_{\tau -\varepsilon}\Bigg)
= \int_{\Lambda_N} \exp \left[ \lambda \int_{\Lambda_N} f(x) \widehat{X}_{i}^{\mathrm{cent}}(y,\dd x) \right]
\phi_{\varepsilon}(\dd y).
\end{equation*}
Because $|\mathrm{e}^{x}-1-x| \leq \tfrac12 x^{2}\mathrm{e}^{|x|}$ and $\widehat{X}_{i}^{\mathrm{cent}}(y,\dd x)$ is a signed random measure that in total variation is bounded by $2$, we have
\begin{equation*}
\left\vert \int_{\Lambda_N} f(x) \widehat{X}_{i}^{\mathrm{cent}}(y,\dd x) \right\vert \leq 2\|f\|_\infty \leq 4.
\end{equation*}
Since $\int_{\Lambda_N} \widehat{X}_{i}^{\mathrm{cent}}(y,\dd x) \phi_{\varepsilon}(\dd y) = 0$, it follows that
\begin{equation*}
\begin{aligned}
&\left\vert \int_{\Lambda_N} \phi _{\varepsilon}(\dd y)
\exp \left[ \lambda \int_{\Lambda_N} f(x) \widehat{X}_{i}^{\mathrm{cent}}(y,\dd x) \right] -1\right\vert  \\
&\qquad \leq \tfrac12 \int_{\Lambda_N} \phi_{\varepsilon}(\dd y)\,\left[\lambda \int_{\Lambda_N}
f(x) X_{i}^{\mathrm{cent}}(y,\dd x)\right]^2
\exp \left[ \left\vert \lambda \int_{\Lambda_N} f(x) X_{i}^{\mathrm{cent}}(y,\dd x) \right\vert \right]
\leq 8\lambda^2\mathrm{e}^{4\lambda},
\end{aligned}
\end{equation*}
and so
\begin{equation*}
\begin{aligned}
&\mathbb{E}\left(\exp \left[ \lambda \sum\nolimits_{i=1}^{\tau/\varepsilon}
\int_{\Lambda_N} f(x) X_{i}^{\mathrm{cent}}(\Delta_{i}^{\varepsilon},\dd x) \right] \right)  \\
&\qquad \leq (1+8\lambda^2\mathrm{e}^{4\lambda})\,
\mathbb{E}\left(\exp\left[ \lambda \sum\nolimits_{i=1}^{\tau /\varepsilon-1}
\int_{\Lambda_N} f(x) X_{i}^{\mathrm{cent}}(\Delta_{i}^{\varepsilon},\dd x) \right]\right).
\end{aligned}
\end{equation*}
Iterating the last estimate, we get
\begin{equation*}
\mathbb{E}\left(\exp \left[ \lambda \sum\nolimits_{i=1}^{\tau /\varepsilon}
\int f(x) X_{i}^{\mathrm{cent}}(\Delta_{i}^{\varepsilon},\dd x) \right] \right)
\leq (1+8\lambda^2 \mathrm{e}^{4\lambda})^{\tau /\varepsilon}
\leq \exp \left[8\frac{\tau}{\varepsilon}\lambda^2\mathrm{e}^{4\lambda}\right].
\end{equation*}
Collecting the above estimates, we obtain
\begin{equation*}
\limsup_{\tau \to \infty} \frac{1}{\tau} \log \mathbb{P}(\|\check{L}^{(1)}_{\tau,\varepsilon}
- \widehat{L}^{(1)}_{\tau,\varepsilon}\|_1 \geq a)
\leq \frac{1}{\varepsilon}\left(8\lambda^{2}\mathrm{e}^{4\lambda}-\tfrac12 \lambda a\right).
\end{equation*}
For any $a>0$ we can choose $\lambda$ small enough so that $8\lambda^2 \mathrm{e}^{4\lambda}-\tfrac12\lambda a<0$, which implies the claim. (In the last displays, $X^{\rm cent}_i$ stands for $\widehat X^{\rm cent}_i$. The independence of $\Delta^\eps_i$ from $\mathcal F_{(i-1)\eps}$ holds for free Brownian motion. For the reflecting boundary we use the coupling in Remark~\ref{rem:coup}.)
\end{proof}

Because of Lemma~\ref{Le_decoupl}, it suffices to prove the statement in Proposition \ref{Prop_MainL1} for $\check{L}^{(1)}_{\tau,\varepsilon}$ instead of $\widehat{L}^{(1)}_{\tau,\varepsilon}$. This is done in a series of three further lemmas.

%%%

\subsection{Three further lemmas}
\label{ss:threelem}

{\bf 1.}
The first lemma is a standard LDP upper bound for the empirical distribution $L^{(1)}_{\tau,\varepsilon}$ defined below \eqref{Lemp}.

\begin{lemma}
\label{lem:LDPubprep}
For any weakly closed subset $C\subset \mathcal{P}(\Lambda_N)$,
\begin{equation*}
\limsup_{\varepsilon \downarrow 0} \limsup_{\tau \to \infty} \frac{1}{\tau}
\log \mathbb{P}(L^{(1)}_{\tau,\varepsilon} \in C) \leq -I_{\mathrm{reflect}}(C), \qquad I_{\mathrm{reflect}}(C) = \inf_{\nu \in C} I_{\mathrm{reflect}}(\nu).
\end{equation*}
\end{lemma}

\begin{proof}
We know that $L^{(1)}_{\tau,\varepsilon}$ satisfies the LDP with rate function
\begin{equation*}
I_{\varepsilon}(\mu ) = -\inf_{u\in \mathcal{U}} \int_{\Lambda_N} \log \left(\frac{\pi_{\varepsilon}u}{u}\right) \dd \mu,
\end{equation*}
where $\mathcal{U}$ is the set of non-negative $C^{\infty}$-functions on $\Lambda _N$ that are bounded away from $0$ (with $\partial_nu=0$ on $\partial\Lambda_N$ for the reflecting boundary, so that the expansion below holds uniformly up to the boundary), and $\pi_{\varepsilon}u$ is the convolution of $u$ with $\phi_{\varepsilon}$. For any $u\in \mathcal{U}$,
\begin{equation*}
\pi_{\varepsilon}u - u = \varepsilon\Delta u+o(\varepsilon),
\end{equation*}
and so
\begin{equation*}
V^u_{\varepsilon} = \log \left(\frac{\pi _{\varepsilon}u}{u}\right)
\end{equation*}
satisfies
\begin{equation*}
V^u_{\varepsilon} = \varepsilon\frac{\Delta u}{u}+o(\varepsilon).
\end{equation*}
From the Markov property we have that, for any $u\in \mathcal{U}$,
\begin{equation*}
\mathbb{E}\left(\exp\left[-\frac{\tau}{\varepsilon} \int_{\Lambda_N} V_{\varepsilon}(x)\,
L^{(1)}_{\tau,\varepsilon}(\dd x)\right]\right) \leq K_{u}<\infty
\end{equation*}
with $K_{u}>0$ depending on $u$, but not on $\tau,\varepsilon$. Therefore
\begin{equation*}
\mathbb{E}\left(\exp\left[-\frac{\tau}{\varepsilon} \int_{\Lambda_N} V_{\varepsilon}(x)\,
L^{(1)}_{\tau,\varepsilon}(\dd x)\right]\right)
= \mathbb{E}\left(\exp\left[-\tau \int_{\Lambda_N} \frac{\Delta u}{u} L^{(1)}_{\tau,\varepsilon}(\dd x)
+ \tau o_{\varepsilon}(1)\right]\right)
\end{equation*}
with $o_{\varepsilon}(1) \to 0$ as $\varepsilon \downarrow 0$, i.e.,
\begin{equation*}
\mathbb{E}\left(\exp\left[-\tau \int_{\Lambda_N} \frac{\Delta u}{u} L^{(1)}_{\tau,\varepsilon}(\dd x) \right] \right)
\leq K_{u}\exp \left[\tau o_{\varepsilon}(1)\right].
\end{equation*}
Therefore, for any measurable $C \subset \mathcal{P}(\Lambda_N)$,
\begin{equation*}
\mathbb{P}(L^{(1)}_{\tau,\varepsilon}\in C) \leq K_{u} \exp\left[\tau \sup_{\mu \in C} \int_{\Lambda_N}
\frac{\Delta u}{u}\mu (\dd x) + \tau o_{\varepsilon}(1) \right],
\end{equation*}
from which it follows that
\begin{equation*}
\limsup_{\tau \to \infty} \frac{1}{\tau} \log \mathbb{P}(L^{(1)}_{\tau,\varepsilon}\in C) \leq
\inf_{u \in \mathcal{U}} \sup_{\mu \in C} \int_{\Lambda_N}
\frac{\Delta u}{u}\mu (\dd x) + o_{\varepsilon}(1)
\end{equation*}
and hence
\begin{equation*}
\limsup_{\varepsilon \downarrow 0}\limsup_{\tau \to \infty} \frac{1}{\tau} \log \mathbb{P}(L^{(1)}_{\tau,\varepsilon}\in C)
\leq \inf_{u\in \mathcal{U}} \sup_{\mu \in C} \int_{\Lambda_N} \frac{\Delta u}{u}\mu(\dd x).
\end{equation*}
If $C$ is closed, i.e., compact, then by a standard argument (see \cite{DV75I,DV75II}) we get
\begin{equation*}
\inf_{u \in \mathcal{U}} \sup_{\mu \in C} \int_{\Lambda_N} \frac{\Delta u}{u} \mu (\dd x)
= - \inf_{f^{2}\dd x \in C} \|\nabla f\|_2^2,
\end{equation*}
which settles the claim.
\end{proof}

\medskip\noindent
{\bf 2.}
The second lemma transforms Lemma~\ref{lem:LDPubprep} into an LDP upper bound for $\check{L}^{(1)}_{\tau,\varepsilon}$.

\begin{lemma}
\label{Le_weak}
For any weakly closed subset $C\subset \mathcal{P}(\Lambda_N)$,
\begin{equation*}
\limsup_{\varepsilon \downarrow 0} \limsup_{\tau \to \infty}\frac{1}{\tau} \log
\mathbb{P}(\check{L}^{(1)}_{\tau,\varepsilon} \in C) \leq - I_{\mathrm{reflect}}(C),
\end{equation*}
where, for $A \subset \mathcal{P}(\Lambda _{N})$,
\begin{equation*}
I_{\mathrm{reflect}}(A) = \inf\nolimits_{\nu \in A} I_{\mathrm{reflect}}(\nu).
\end{equation*}
\end{lemma}

\begin{proof}
From the fact that $\beta_{i\varepsilon}-\beta_{(i-1)\varepsilon}$, $1 \leq i\leq \tau/\varepsilon$, are i.i.d.\ Gaussian with covariance matrix $2\varepsilon I_{d}$, and $\|\mathfrak{b}^{0}\|_\infty$ has Gaussian tails on scale $\sqrt{\varepsilon}$, it follows that, for any $a>0$,
\begin{equation*}
\lim_{\varepsilon \downarrow 0} \limsup_{\tau \to \infty}\frac{1}{\tau} \log
\mathbb{P}(d_{\mathrm{BL}}(\check{L}^{(1)}_{\tau,\varepsilon},L^{(1)}_{\tau,\varepsilon}) \geq a) = -\infty.
\end{equation*}
Therefore, if $C^{a}$ denotes the $a$-neighbourhood of $C$ (relative to $d_{\mathrm{BL}}$), then, for any $a>0$,
\begin{equation*}
\limsup_{\varepsilon \downarrow 0} \limsup_{\tau \to \infty}\frac{1}{\tau}
\log \mathbb{P}(\check{L}^{(1)}_{\tau,\varepsilon} \in C)
\leq - I_{\mathrm{reflect}}(C^{a}).
\end{equation*}
From the lower semicontinuity of $I_{\mathrm{reflect}}$ it follows that the right-hand side tends to $I_{\mathrm{reflect}}(C)$ as $
a \downarrow 0$.
\end{proof}

\medskip\noindent
{\bf 3.}
The third lemma shows that the large deviations of $\check{L}^{(1)}_{\tau,\varepsilon}$ are stable under mollification.

\begin{lemma}
\label{Le_approx}
For any $a>0$,
\begin{equation*}
\lim_{\eta \da 0} \limsup_{\varepsilon \downarrow 0} \limsup_{\tau \to \infty} \frac{1}{\tau}
\log \mathbb{P}(\|\check{L}^{(1)}_{\tau,\varepsilon} \ast \phi_{\eta}
- \check{L}^{(1)}_{\tau,\varepsilon}\|_1\geq a) = -\infty.
\end{equation*}
\end{lemma}

\begin{proof}
Using \eqref{Ltil_rep} and writing
\begin{equation*}
L_{\tau,\varepsilon}^{\Box} = L^{(1)}_{\tau,\varepsilon}\ast \widehat{\pi}^{\tau,\varepsilon},
\end{equation*}
we have
\begin{equation*}
\mathbb{P}\left(\| L_{\tau,\varepsilon}^{\Box} \ast \phi_{\varepsilon \sigma^2} \ast \phi _{\eta}
- L_{\tau,\varepsilon}^{\Box} \ast \phi_{\varepsilon \sigma^2}\|_1 \geq a\right)
= \mathbb{P}\left(\sup_{\|g\|_\infty \leq 1} \int_{\Lambda_N}
\left[g \ast \phi_{\varepsilon \sigma^2+\eta} - g \ast \phi_{\varepsilon \sigma^2}\right]
\dd  L_{\tau,\varepsilon}^{\Box} \geq a\right).
\end{equation*}
Let
\begin{equation*}
\mathcal{M}_{\varepsilon,\eta} = \left\{g \ast \phi _{\varepsilon \sigma^2+\eta}-g\ast \phi_{\varepsilon \sigma^2}
\colon\,\|g\|_\infty \leq 1\right\} \subset C(\Lambda_N)
\end{equation*}
and note that $\|V\|_\infty \leq 2$ for all $V\in \mathcal{M}_{\varepsilon,\eta}$. As usual, we can find a finite subset $\mathcal{M}_{\varepsilon,\eta,a}$ of $\mathcal{M}_{\varepsilon,\eta}$ with
\begin{equation*}
\sup_{V \in \mathcal{M}_{\varepsilon,\eta}} \min_{V^{\prime} \in \mathcal{M}_{\varepsilon,\eta,a}} \|V^{\prime}-V\|_\infty \leq \tfrac13 a.
\end{equation*}
Therefore
\begin{equation*}
\mathbb{P}\left(\sup_{\|g\|_\infty \leq 1} \int_{\Lambda_N} \left[g \ast \phi_{\varepsilon \sigma^2+\eta}
-g \ast \phi_{\varepsilon \sigma ^{2}}\right] \dd L_{\tau,\varepsilon}^{\Box} \geq a\right)
\leq |\mathcal{M}_{\varepsilon,\eta,a}| \sup_{V\in \mathcal{M}_{\varepsilon,\eta}}
\mathbb{P}\left(\int_{\Lambda_N} V\dd L_{\tau,\varepsilon}^{\Box} \geq \tfrac23 a\right),
\end{equation*}
i.e.,
\begin{equation*}
\begin{aligned}
&\limsup_{\tau \to \infty} \frac{1}{\tau}\log \mathbb{P}\left(\| L_{\tau,\varepsilon}^{\Box}
\ast \phi_{\varepsilon \sigma ^{2}+\eta} - L_{\tau,\varepsilon}^{\Box} \ast \phi _{\varepsilon\sigma^2}\|_1 \geq a\right)\\
&\qquad \leq \limsup_{\tau \to \infty} \frac{1}{\tau} \log \max_{V \in \mathcal{M}_{\varepsilon,\eta,a}}
\mathbb{P}\left(\int_{\Lambda_N} V\dd  L_{\tau,\varepsilon}^{\Box} \geq \tfrac23 a\right)\\
&\qquad = \max_{V \in \mathcal{M}_{\varepsilon,\eta,a}} \limsup_{\tau \to \infty} \frac{1}{\tau} \log
\mathbb{P}\left(\int_{\Lambda_N} V\dd L_{\tau,\varepsilon}^{\Box}\geq \tfrac23 a\right).
\end{aligned}
\end{equation*}
and
\begin{equation*}
\begin{aligned}
\mathbb{P}\left(\int_{\Lambda_N} V\dd L_{\tau,\varepsilon}^{\Box} \geq \tfrac23 a\right)
&= \mathbb{P}\left(\exp\left[\theta \tau \int_{\Lambda_N} V\dd L_{\tau,\varepsilon}^{\Box}\right]
\geq \exp \left[2\theta \tau a/3\right]\right)\\
&\leq \exp \left[-2\theta \tau a/3\right]
\mathbb{E}\left(\exp\left[\theta\tau \int_{\Lambda_N} V\dd L_{\tau,\varepsilon}^{\Box}\right]\right).
\end{aligned}
\end{equation*}
and
\begin{equation*}
\begin{aligned}
&\limsup_{\tau \to \infty}\frac{1}{\tau} \log \mathbb{P}\left(\int_{\Lambda_N}
V\dd L_{\tau,\varepsilon}^{\Box} \geq \tfrac23 a\right)\\
&\qquad \leq -\tfrac23 \theta a + \frac{1}{\varepsilon} \limsup_{\tau \to \infty} \frac{\varepsilon}{\tau}
\log \mathbb{E}\left(\exp\left[ \theta \varepsilon \frac{\tau}{\varepsilon }
\int_{\Lambda_N} V\dd L_{\tau,\varepsilon}^{\Box}\right]\right) \\
&\qquad = - \tfrac23 \theta a + \frac{1}{\varepsilon} \limsup_{\tau \to \infty} \frac{\varepsilon}{\tau}
\log \mathbb{E}\left(\exp\left[\theta \varepsilon \frac{\tau}{\varepsilon}
\int_{\Lambda_N} V_{\tau,\varepsilon}^{\Box}\dd L^{(1)}_{\tau,\varepsilon}\right]\right)
\end{aligned}
\end{equation*}
with $V_{\tau,\varepsilon}^{\Box} = V\ast \widehat{\pi}^{\tau,\varepsilon}$. Write $V=g\ast k$ with $\|g\|_\infty\leq1$ and $k=\phi_{\varepsilon\sigma^2+\eta}-\phi_{\varepsilon\sigma^2}$, so that $V_{\tau,\varepsilon}^{\Box}=h_\tau\ast k$ with $h_\tau=g\ast\widehat{\pi}^{\tau,\varepsilon}$ and $\|h_\tau\|_\infty\leq1$. The set
\begin{equation*}
\mathcal{M}^{\Box}_{\varepsilon,\eta}=\big\{h\ast k\colon\,\|h\|_\infty\leq1\big\}\subset C(\Lambda_N)
\end{equation*}
is bounded by $2$ in the supremum norm and uniformly Lipschitz with constant $\|\nabla k\|_1<\infty$, and hence is totally bounded in the supremum norm (Arzel\`a-Ascoli). Put $b=a/6$, and let $V_1,\ldots,V_J\in\mathcal{M}^{\Box}_{\varepsilon,\eta}$, $V_j=h_j\ast k$ with $\|h_j\|_\infty\leq1$, be a finite $b$-net. For every $\tau$ there is a $j(\tau)$ with $\|V_{\tau,\varepsilon}^{\Box}-V_{j(\tau)}\|_\infty\leq b$, and so
\begin{equation*}
\mathbb{E}\left(\exp\left[\theta\tau \int_{\Lambda_N}V_{\tau,\varepsilon}^{\Box} \dd L^{(1)}_{\tau,\varepsilon}\right]\right)
\leq \ee^{\theta\tau b}\sum_{j=1}^J\mathbb{E}\left(\exp\left[\theta\tau \int_{\Lambda_N}V_j \dd L^{(1)}_{\tau,\varepsilon}\right]\right).
\end{equation*}
Since $J$ does not depend on $\tau$ and each $V_j$ is bounded and continuous, Varadhan's lemma (upper bound) and Proposition~\ref{prop:LDPempcontr} give
\begin{equation*}
\begin{aligned}
\limsup_{\tau \to \infty} \frac{1}{\tau} \log \mathbb{P}\left(\int_{\Lambda_N}
V\dd L_{\tau,\varepsilon}^{\Box}\geq \tfrac23 a\right)
&\leq - \tfrac23 \theta a + b\theta + \max_{1\leq j\leq J}\sup_{\mu} \left[\theta \int_{\Lambda_N} V_j\dd \mu
- \widetilde{I}_{\varepsilon}(\mu) \right]\\
&= - \tfrac12 \theta a + \max_{1\leq j\leq J}\sup_{\mu} \left[\theta \int_{\Lambda_N} V_j\dd \mu
- \widetilde{I}_{\varepsilon}(\mu) \right]
\end{aligned}
\end{equation*}
with $\widetilde{I}_{\varepsilon}(\mu) = \varepsilon^{-1} I_{\varepsilon}(\mu)$. Since $|\int_{\Lambda_N} V_j\dd \mu| \leq 2$, $\phi_{\varepsilon\sigma^2+\eta}=\phi_{\varepsilon\sigma^2}\ast\phi_\eta$ and $\|h_j\ast\phi_{\varepsilon\sigma^2}\|_\infty\leq1$, we can estimate
\begin{equation*}
\begin{aligned}
&\limsup_{\tau \to \infty} \frac{1}{\tau} \log \mathbb{P}\left(\int_{\Lambda_N}
V\dd L_{\tau,\varepsilon}^{\Box}\geq \tfrac23 a\right) \\
&\qquad \leq -\tfrac12 \theta a + \max_{1\leq j\leq J}\sup_{\mu\colon\,\widetilde{I}_{\varepsilon}(\mu) \leq 2\theta} \theta
\int_{\Lambda_N} \left[(h_j \ast \phi_{\varepsilon \sigma^2})\ast\phi_\eta
- h_j \ast \phi_{\varepsilon \sigma^2}\right] \dd \mu\\
&\qquad \leq -\tfrac12 \theta a + \sup_{\mu\colon\,\widetilde{I}_{\varepsilon}(\mu) \leq 2\theta}
\theta \| \phi _{\eta}\ast \mu -\mu\|_{\mathrm{tv}}.
\end{aligned}
\end{equation*}
Take any $s$ of the form $s=2^{k}\varepsilon$, to get
\begin{equation*}
\begin{aligned}
\|\phi_{\eta} \ast \mu - \mu\|_{\mathrm{tv}}
&\leq \| \phi_{\eta} \ast \mu - \phi _{\eta} \ast \phi_{s} \ast \mu \|_{\mathrm{tv}}
+ \| \phi _{\eta +s}\ast \mu -\phi _{s}\ast \mu \|_{\mathrm{tv}}
+ \| \phi _{s} \ast \mu -\mu \|_{\mathrm{tv}}\\
&\leq 2 \|\mu - \phi_{s} \ast \mu \|_{\mathrm{tv}}
+ \| \phi _{\eta +s}-\phi _{s} \|_{1}.
\end{aligned}
\end{equation*}
For $\widetilde{I}_{\varepsilon}(\mu) \leq 2\theta $, we have
\begin{equation*}
\| \mu - \mu \ast \phi _{s} \| _{\mathrm{tv}} \leq 8\sqrt{s\widetilde{I}_{s}(\mu)}
\leq 8 \sqrt{s\widetilde{I}_{\varepsilon}(\mu)} \leq 8\sqrt{2s\theta}.
\end{equation*}
Given $M>0$, choose $\theta = 2(M+3)/a$. Then there exists a $\varepsilon_0=\varepsilon_{0}(M,a)$ such that for $0<\varepsilon \leq \varepsilon_{0}$ we can choose $k\in\mathbb{N}$ such that $s=2^{k}\varepsilon$ satisfies
\begin{equation}
\frac{1}{256\,\theta^3} \leq s\leq \frac{1}{128\,\theta^3}.
\label{s_interval}
\end{equation}
With this choice we get, for $0 < \varepsilon \leq \varepsilon_{0}(M,a)$,
\begin{equation*}
\limsup_{\tau \to \infty} \frac{1}{\tau} \log \mathbb{P}\left(\int_{\Lambda_N} V
\dd L_{\tau,\varepsilon}^{\Box} \geq \tfrac23 a\right)
\leq - M - 3 + \theta\,16\sqrt{2s\theta} + \theta\,\|\phi_{\eta +s}-\phi_{s}\|_1
\leq - M -1 + \theta\,\|\phi_{\eta +s}-\phi _{s}\|_1,
\end{equation*}
where we use that $\theta\,16\sqrt{2s\theta}\le16\,\theta^{3/2}\sqrt{2/(128\,\theta^3)}=2$ by \eqref{s_interval}. But, uniformly in $s$ satisfying \eqref{s_interval} (which depends on $M$ and $a$ only), we have
\begin{equation*}
\lim_{\eta \downarrow 0} \theta\,\|\phi_{\eta +s}-\phi _{s}\|_1=0,
\end{equation*}
which implies that
\begin{equation*}
\lim_{\eta \da 0} \limsup_{\varepsilon \downarrow 0} \limsup_{\tau \to \infty} \frac{1}{\tau} \log
\mathbb{P}(\| \check{L}^{(1)}_{\tau,\varepsilon} \ast \phi_{\eta}
- \check{L}^{(1)}_{\tau,\varepsilon}\|_1 \geq a)
\leq - M.
\end{equation*}
Since $a$ and $M$ are arbitrary, this settles the claim.
\end{proof}

%%%

\subsection{Proof of the proposition}
\label{ss:stabproof}

We are now ready to prove Proposition~\ref{Prop_MainL1}.

\begin{proof}
The map $K_{\eta}\colon\,\mathcal{P}(\Lambda_N) \to L^{1}(\Lambda_N)$ defined by $K_{\eta}(\mu ) = \mu \ast \phi_{\eta}$ is continuous from the weak topology on $\mathcal P(\Lambda_N)$ to the norm topology on $L^1(\Lambda_N)$. Therefore, if $C \subset L^{1}(\Lambda)$ is closed, then $K_{\eta}^{-1}(C) $ is closed and hence
compact. By Lemma~\ref{Le_weak},
\begin{equation*}
\limsup_{\varepsilon \downarrow 0} \limsup_{\tau \to \infty} \frac{1}{\tau} \log
\mathbb{P}\big(\check{L}^{(1)}_{\tau,\varepsilon} \ast \phi_{\eta}\in C)
\leq - I_{\mathrm{reflect}}\big(K_{\eta}^{-1}(C)\big).
\end{equation*}
For $\eta ^{\prime}>0$ and $C\subset L^{1}(\Lambda_N)$, let $U_{\eta ^{\prime}}(C)$ be the $\eta^{\prime}$-neighbourhood of $ C$ (with respect to the $L^{1}$-norm). Then
\begin{equation*}
\limsup_{\varepsilon \to 0} \limsup_{\tau \to \infty} \frac{1}{\tau} \log
\mathbb{P}\Big(\check{L}^{(1)}_{\tau,\varepsilon} \ast \phi_{\eta} \in \mathrm{cl}(U_{\eta^{\prime}}(C))\Big)
\leq -I_{\mathrm{reflect}}\big(K_{\eta}^{-1}(\mathrm{cl}(U_{\eta^{\prime}}(C)))\big).
\end{equation*}
For any closed set $C$,
\begin{equation*}
\begin{aligned}
&\limsup_{\varepsilon \downarrow 0} \limsup_{\tau \to \infty}\frac{1}{\tau} \log
\mathbb{P}(\check{L}^{(1)}_{\tau,\varepsilon} \in C) \\
&\quad \leq - I_{\mathrm{reflect}}\big(K_{\eta}^{-1}(\mathrm{cl}(U_{\eta ^{\prime}}(C)))\big)
\vee \limsup_{\tau \to \infty} \frac{1}{\tau} \log \mathbb{P}\big(\|\check{L}^{(1)}_{\tau,\varepsilon} \ast \phi _{\eta}
- \check{L}^{(1)}_{\tau,\varepsilon}\|_1 \geq \eta ^{\prime}\big)\\
&\quad = - I_{\mathrm{reflect}}\big(K_{\eta}^{-1}(\mathrm{cl}(U_{\eta^{\prime}}(C)))\big),
\end{aligned}
\end{equation*}
where we use Lemma~\ref{Le_approx} (the second term is $-\infty$ only after $\limsup_{\eps\downarrow0}$ and $\eta\downarrow0$, which is how the estimate is used below). It therefore suffices to prove that
\begin{equation*}
\limsup_{\eta,\eta^{\prime} \downarrow 0} I_{\mathrm{reflect}}\big(K_{\eta}^{-1}(\mathrm{cl}(U_{\eta ^{\prime}}(C)))\big)
\geq I_{\mathrm{reflect}}(C).
\end{equation*}
To prove the latter, let $(f_n)_{n\in\mathbb{N}}$ be a sequence in $L^2(\Lambda_N)$ such that $\int_{\Lambda_N} f_n^2\dd x=1$,
$K_{\eta_n}(f_n^2) \in \mathrm{cl}(U_{\eta _n^{\prime}}(C))$ and
\begin{equation*}
\|\nabla f_{n}\|_2^2 \to \alpha
\end{equation*}
with $\eta_n,\eta_n^{\prime} \downarrow 0$. We have to show that
\begin{equation*}
\inf_{f^2 \in C} \|\nabla f\|_2^2 \leq \alpha.
\end{equation*}
For $\alpha =\infty$ there is nothing to prove. For $\alpha<\infty$ we have $\|\nabla f_n\|_2^2 \leq \alpha +1<\infty$ for $n$ large enough. Because
\begin{equation*}
\left\{f^2\colon\,\| f\|_2=1,\,\|\nabla f\|_2^2 \leq \alpha +1\right\}
\end{equation*}
is compact in $L^1(\Lambda_N)$ and $f \mapsto \|\nabla f\|_2^2$ is lower semicontinuous, the claim follows.
\end{proof}

%%%

\subsection{A corollary}
\label{ss:stabappl}

We apply Proposition \ref{Prop_MainL1} to get the following result.

\begin{corollary}
\label{cor:Lxvsx}
For $x \in \Lambda_N$ and $\eta>0$, let $H_{x,\eta }^{(i)}$, $i=1,2$, be random variables taking values in $[0,1]$. If
\begin{equation}
\label{assH}
\limsup_{\eta \downarrow 0} \limsup_{\tau\to\infty} \frac{1}{\tau} \log
\P\left(\int_{\Lambda_N} \dd x\,| H_{x,\eta}^{(1)} - H_{x,\eta}^{(2)} | \geq \delta\right) = - \infty
\qquad \forall\,\delta>0,
\end{equation}
then also
\begin{equation}
\label{propH}
\lim_{\eta \da 0} \limsup_{\eps \downarrow 0} \limsup_{\tau\to\infty} \frac{1}{\tau}
\log \P\left(\int_{\Lambda_N} \widehat L^{(1)}_{\tau,\eps}(\dd x)\,
|H_{x,\eta }^{(1)} - H_{x,\eta }^{(2)}| \geq \delta\right) = -\infty \qquad \forall\,\delta>0.
\end{equation}
\end{corollary}

\begin{proof}
Let $L^{1}_{+}(\Lambda_N)$ be the set of non-negative functions in $L^{1}(\Lambda_N)$, which is a closed subset of $L^{1}(\Lambda_N)$. For any $a>0$, the mapping
\begin{equation*}
g \in L^{1}_{+}(\Lambda_N) \mapsto \int_{\Lambda_N} \dd x\,g(x)\,1_{\{g(x) \geq a\}} \in \R
\end{equation*}
is upper semicontinuous and therefore, for any $\rho>0$,
\begin{equation*}
\left\{g\in L^{1}_{+}(\Lambda_N)\colon\,\int_{\Lambda_N} \dd x\,g(x)\,1_{\{g(x) \geq a\}} \geq \rho \right\}
\end{equation*}
is closed in $L^{1}_{+}(\Lambda_N)$. Hence, by Proposition \ref{Prop_MainL1},
\begin{equation*}
\begin{aligned}
&\limsup_{\eps \downarrow 0} \limsup_{\tau\to\infty} \frac{1}{\tau}
\log \P\left(\int_{\Lambda_N} \dd x\,\widehat{L}^{(1)}_{\tau,\eps}(x)\,
1_{\left\{\widehat{L}^{(1)}_{\tau,\eps}(x) \geq a\right\}} \geq \rho \right) \\
&\qquad \leq -\inf \left\{\|\nabla f\|_{2}^{2}\colon\,
\int_{\Lambda_N} \dd x\,f^{2}(x)\,1_{\{f^{2}(x) \geq a\}} \geq \rho \right\}.
\end{aligned}
\end{equation*}
Consequently, for any $K>0$,
\begin{equation*}
\begin{aligned}
&\P\left(\int_{\Lambda_N} \dd x\,\widehat L^{(1)}_{\tau,\eps}(x)
|H_{x,\eta }^{(1)} - H_{x,\eta }^{(2)}|\geq \delta\right) \\
&\qquad \leq \P\left(\int_{\Lambda_N} \dd x\,\widehat L^{(1)}_{\tau,\eps}(x)\,
1_{\{\widehat{L}^{(1)}_{\tau,\eps} < K\}}
|H_{x,\eta }^{(1)} - H_{x,\eta }^{(2)}| \geq \tfrac12\delta\right)  \\
&\qquad\qquad +\P\left(\int_{\Lambda_N} \dd x\,\widehat L^{(1)}_{\tau,\eps}(x)\,
1_{\{\widehat{L}^{(1)}_{\tau,\eps}\geq K\}}
|H_{x,\eta }^{(1)} - H_{x,\eta }^{(2)}| \geq \tfrac12\delta\right)  \\
&\qquad \leq \P\left(\int_{\Lambda_N} \dd x\,|H_{x,\eta}^{(1)} - H_{x,\eta}^{(2)}|
\geq \tfrac12\delta \tfrac{1}{K}\right) \\
&\qquad\qquad + \P\left(2\int_{\Lambda_N} \dd x\,\widehat{L}^{(1)}_{\tau,\eps}(x)\,
1_{\{\widehat{L}^{(1)}_{\tau,\eps}\geq K\}}
\geq \tfrac12 \delta\right).
\end{aligned}
\end{equation*}
By \eqref{assH}, we have
\begin{equation*}
\limsup_{\eta \downarrow 0} \limsup_{\tau\to\infty} \frac{1}{\tau} \log \P\left(\int_{\Lambda_N} \dd x\,| H_{x,\eta}^{(1)} - H_{x,\eta}^{(2)}| \geq \tfrac12\delta \tfrac{1}{K}\right) = - \infty \qquad \forall\,\delta,K>0.
\end{equation*}
Moreover, by Proposition \ref{Prop_MainL1},
\begin{equation*}
\begin{aligned}
&\limsup_{\eps \downarrow 0} \limsup_{\tau\to\infty} \frac{1}{\tau}
\log \P\left(2\int_{\Lambda_N} \dd x\,\widehat L^{(1)}_{\tau,\eps}(x)\,
1_{\{\widehat{L}^{(1)}_{\tau ,\eps}\geq K\}} \geq \tfrac12\delta\right)\\
&\qquad \leq -\inf \left\{\|\nabla f\|_{2}^{2}\colon\,\int_{\Lambda_N} f^{2}(x)\,1_{\{f^{2}(x) \geq K\}}
\, \dd x \geq \tfrac14\delta\right\}.
\end{aligned}
\end{equation*}
For any $\delta>0$, the right-hand side tends to $-\infty$ as $K\to\infty $, by the same Sobolev argument employed before.
Hence the claim in \eqref{propH} follows.
\end{proof}

%%%%%%%%%%%%%%%%% APPENDIX E %%%%%%%%%%%%%%%%%%

\section{Clumping and local escape of the auxiliary Brownian motion}
\label{app:clumpBM}

In this appendix we derive estimates that were used in Section~\ref{locesc} for the local escape. Appendix~\ref{app:clumpBM1} derives clumping estimates for Brownian motion. Appendix~\ref{app:clumpBM2} offers extensions of the latter. Appendix~\ref{app:clumpBM3} derives clumping estimates for Brownian bridge. Appendix~\ref{app:clumpBM4} analyses the escape of the auxiliary Brownian motion from the boundary of the inflated sausage. Appendix~\ref{app:clumpBM5} derives a bound on the intersection of the auxiliary Brownian motion with the inflated sausage.

It is notationally convenient in this appendix to scale space and time such that the radius of the sausage is $1$. This means that $x,y$ are
replaced by $x^{\prime} =\tau^{1/(d-4)} x,y^{\prime} =\tau^{1/(d-4)}y$, and the time length $\eps$ by $ T=\eps\tau^{2/(d-4)}$. The condition $|x-y| \leq K\sqrt{\eps}$ transforms into
\begin{equation*}
|x^{\prime}-y^{\prime}| =\tau^{1/(d-4)} |x-y| \leq K\tau^{1/(d-4)}\sqrt{\eps} = K\sqrt{T}.
\end{equation*}
As always, we let $\tau \to \infty $ with $\eps>0$ fixed, so we still have $T\to \infty$. We write $x,y$ instead of $x^{\prime},y^{\prime}$, and write $P_{x,y}^{T,\mathrm{br}}$ for the law of the bridge, and $P_{x,y}^{T,\zeta,\mathrm{br}}$ for the truncated bridge. We still write $\mathfrak{b} = (\mathfrak{b}_t) _{t \in [0,T]}$ for the rescaled bridge, and $\mathfrak{b}^{\zeta} = (\mathfrak{b}_t)_{t \in [\zeta T,(1-\zeta)T]}$ for the truncated bridge. We ignore the boundary effects near $\partial\Lambda _N$ on the law of the bridge, because these occur in a region of size $\sqrt{\eps}$ around the boundary and are negligible as $\eps \downarrow 0$ (see Remark~\ref{rem:boundary}).

%%%

\subsection{Clumping estimates for Brownian motion}
\label{app:clumpBM1}

We start with estimates for the Brownian motion $(\beta_t)_{t\geq 0}$ with generator $\Delta$ (recall Section~\ref{subsec:def}), for which $\beta_t$ has covariance matrix $2t\,I_d$ and the mean exit time from $B_1$ equals $1/2d$. Define the $1$-skeleton times
\begin{equation*}
\sigma_0 = 0, \quad \sigma_{k+1} =\inf \left\{s > \sigma_k \colon \,|\beta _s-\beta _{\sigma_k}| = 1\right\}.
\end{equation*}
Set
\begin{equation*}
S_k = \beta_{\sigma_k},\quad  k\in \N_0.
\end{equation*}
The following lemma controls the tail of the total number of $1$-skeleton points that fall inside $B_r$, the ball of radius $r$ centred at $0$:
\begin{equation*}
N_r = |\left\{k\in \N_{0}\colon \,|S_k| \leq r\right\}|.
\end{equation*}

\begin{lemma}
\label{Le_exp_moment}
There exist $c,C>0$ such that
\begin{equation*}
\P(N_r \geq m) \leq C\, \ee^{-c m r^{-2}}, \qquad r \geq 1,\, m \in \N.
\end{equation*}
\end{lemma}

\begin{proof}
We use the well-known fact that
\begin{equation*}
\P(|\beta _{s}|\leq 1\,\,\forall \,s\in [0,t])\leq C\,\ee^{-\lambda _d t}, \qquad t \geq 0,
\end{equation*}
with $\lambda _d$ the principal Dirichlet eigenvalue of $-\Delta$ on $B_1$ (recall Theorem~\ref{thm:scal}), and $C>0$ some constant. By Brownian scaling, the same bound holds with $t$ replaced by $t/R^2$ when $B_1$ is replaced by $B_R$.

\medskip\noindent
{\bf 1.}
Let $\xi_{i} = \sigma_i-\sigma_{i-1}$, $i \in \N$. Then $\{\xi_{i}\}$ is an i.i.d.\ sequence of random variables with $\E[\xi_{i}] =1/2d$. Let $\rho_{r} = \inf\{k\in\N_0\colon\,|S_k| \geq r\}$. Then, for $r \geq 1$,
\begin{equation*}
\begin{aligned}
\P(\rho_r \geq m)
&\leq \P(\beta_{[0,\sigma_m]} \subset B_{r+1}) \leq \P(\sigma_m \leq m/4d) + \P(\beta_{[0,m/4d]} \subset B_{r+1}) \\
&\leq \P\bigg(\frac{1}{m} \sum_{i=1}^{m} \left[\xi_{i}-\frac{1}{2d}\right] \leq -\frac{1}{4d}\bigg) + C \exp\Big[-\frac{\lambda _d m}{4d(r+1)^2}\Big].
\end{aligned}
\end{equation*}
By Cram\'er's theorem, the first summand decays exponentially fast in $m$ because $\xi_i \geq 0$. So
\begin{equation}
\label{exp_moment_1}
\P\left(\rho _r \geq m\right) \leq C \ee^{-cmr^{-2}}
\end{equation}
for some $c>0$ small enough (henceforth we assume that $c \leq 1$). Define
\begin{equation*}
\chi _r(\lambda) = \sum_{m \in \N} \ee^{\lambda mr^{-2}} \P(\rho_r = m),\qquad \lambda > 0,
\end{equation*}
which is trivially $\geq 1$. We will show that
\begin{eqnarray}
&&\sup_{r \geq 1} \chi_r(\lambda) \leq C<\infty \text{ for } 0 < \lambda < c \text{ with } c \text{ small enough},
\label{exp_moment_2} \\[0.2cm]
&&\lim_{\lambda \downarrow 0}\sup_{r\geq 1}\chi _{r}(\lambda )=1.
\label{exp_moment_3}
\end{eqnarray}

\medskip\noindent
{\bf 2.}
For $D>0$, split
\begin{equation*}
\chi_r(\lambda)=\phi _{1}(\lambda ,r,D)+\phi _{2}(\lambda ,r,D)
\end{equation*}
with
\begin{equation*}
\phi _{1}(\lambda,r,D) = \sum_{m=1}^{Dr^{2}} \ee^{\lambda mr^{-2}}\P(\rho _{r}=m),
\qquad \phi _{2}(\lambda,r,D) = \sum_{m=Dr^{2}+1}^{\infty} \ee^{\lambda mr^{-2}}\P(\rho _{r}=m),
\end{equation*}
where for simplicity we pretend that $Dr^2 \in \N$. Trivially,
\begin{equation*}
\phi_1(\lambda,r,D) \leq \ee^{\lambda D}.
\end{equation*}
Moreover,
\begin{eqnarray*}
\phi_{2}(\lambda,r,D) &=& \sum_{m=Dr^{2}+1}^{\infty} \ee^{\lambda mr^{-2}}
\left[\P(\rho_r \geq m) - \P(\rho_r \geq m+1)\right] \\
&=&\ee^{\lambda(D+r^{-2})}\,\P(\rho _r \geq Dr^{2}+1)
+ \sum_{m=Dr^2+2}^{\infty} \ee^{\lambda mr^{-2}} \left(1-\ee^{-\lambda r^{-2}}\right)\,\P(\rho_r \geq m).
\end{eqnarray*}
By \eqref{exp_moment_1}, for $\lambda \leq c/2$ the first sum is bounded from above by
\begin{equation*}
C\ee^{(\lambda-c)(D+r^{-2})} \leq C\,\ee^{-(c-\lambda)D}
\end{equation*}
and the second sum by
\begin{equation*}
\frac{\lambda}{r^{2}} \sum_{m=Dr^{2}+2}^{\infty} \exp \left[(\lambda-c)r^{-2}m\right]
= \frac{C\lambda\,\ee^{(\lambda-c)(D+2r^{-2})}}{r^{2}[1-\ee^{(\lambda-c)r^{-2}}]}.
\end{equation*}
Consequently, $\lim_{D \to \infty} \phi_2(\lambda,r,D)=0$ uniformly in $r\geq 1$ and $\lambda \leq c/2$. Since $\limsup_{\lambda\to 0} \phi_1(\lambda,r,D) \leq 1$ for any $D$, and uniformly in $r$, \eqref{exp_moment_2}--\eqref{exp_moment_3} follow.

\medskip \noindent
{\bf 3.}
Next, consider the successive times at which the Brownian motion at the skeleton points exits a $3r$-ball and returns to the $
r$-ball. To that end, we define the stopping times
\begin{equation*}
\tau_0 = 0, \qquad \eta_0 = \min\left\{k\in \N_{0}\colon\,|S_{k}|>3r\right\},
\qquad \tau_1 = \inf \left\{k>\eta_0\colon\,|S_{k}|<r\right\},
\end{equation*}
and, on $\{\tau_{1}<\infty\}$,
\begin{equation*}
\eta_{1}=\min \big\{k>\tau_1\colon \,|S_{k}-S_{\tau_{1}}|>3r\big\}.
\end{equation*}
Clearly, $\P(\tau_1<\infty) \in (0,1)$, and $\eta_1<\infty$ a.s.\ on $\{\tau_1<\infty\}$. Recursively, on $\{\tau_{j}<\infty\}$ we
define
\begin{equation*}
\eta_j = \min \big\{k>\tau_j\colon \,|S_k-S_{\tau_j}|>3r\big\},
\end{equation*}
and
\begin{equation*}
\tau_{j+1}=\inf \big\{k>\eta_j\colon \,|S_k|<r\big\}.
\end{equation*}
Put $\mathcal{F}_k =\sigma(S_j\colon\,j\leq k)$. Evidently,
\begin{equation*}
\P\left(\eta_k-\tau_k = m \mid \mathcal{F}_{\tau_k} \cap \left\{\tau_k<\infty\right\} \right)
= \P(\rho_{3r}=m).
\end{equation*}
Put, for $s<t$,
\begin{equation*}
\alpha(s,t) = \P_x\left(\inf_{u \geq 0} |\beta _{u}| \leq s\right),\qquad  |x| =t.
\end{equation*}
Then
\begin{equation*}
\P\left(\tau_1<\infty \mid \mathcal{F}_{\eta_0}\right) \leq \alpha(r,|S_{\eta_0}|) \leq \alpha(r,3r)
\end{equation*}
and, for $k \in \N$,
\begin{equation*}
\P\left(\tau_{k+1} < \infty \mid \mathcal{F}_{\eta_k }\cap \left\{\eta_k<\infty \right\} \right)
\leq \alpha(r,2r).
\end{equation*}
The latter holds because $|S_{\eta_k}|\ge|S_{\eta_k}-S_{\tau_k}|-|S_{\tau_k}|>3r-r=2r$, so the left-hand side is bounded by the probability that a Brownian motion starting outside $B_{2r}$ hits $B_r$. Evidently, $\alpha(r,3r)<\alpha (r,2r) = \alpha = 2^{-(d-2)}<\tfrac12$. (Hitting probabilities do not depend on the speed of the Brownian motion.)

\medskip\noindent
{\bf 4.}
As
\begin{equation*}
N_r \leq \sum_{k\in \N_0} 1_{\{\tau_k<\infty\}}(\eta_k-\tau_k),
\end{equation*}
we obtain from Step 3 that the distribution of $N_r$ is stochastically smaller than
\begin{equation*}
\mu_r = (1-\alpha) \sum_{k\in \N_0} \alpha^k R_{3r}^{\ast(k+1)},
\end{equation*}
with $R_{3r}(\cdot) = \P(\rho_{3r} \in \cdot)$. For $\lambda>0$,
\begin{equation*}
\sum_{m \in \N} \ee^{\lambda mr^{-2}} \mu_r(m) = (1-\alpha) \sum_{k \in \N_0} \alpha^k
\bigg(\sum_{m\in \N} \ee^{\lambda mr^{-2}} R_{3r}(m)\bigg)^{k+1}.
\end{equation*}
Using the estimate in \eqref{exp_moment_3}, we have
\begin{equation*}
\sum_{m\in \N} \ee^{\lambda mr^{-2}} R_{3r}(m) \leq 1+ \frac{1}{2\alpha}
\end{equation*}
for $\lambda>0$ small enough, independently of $r$. Therefore
\begin{equation*}
\sup_{r \geq 1} \sum_{m \in \N} \ee^{\lambda mr^{-2}} \mu_r(m) < \infty,
\end{equation*}
which settles the claim.
\end{proof}

%%%

\subsection{Extensions}
\label{app:clumpBM2}

There are some easy extensions of Lemma~\ref{Le_exp_moment}. First, consider a Brownian motion defined on a finite time interval $[0,T]$ with $T\in (0,\infty )$. Then the $\sigma_k$ are defined (and finite) only up to the random number
\begin{equation*}
K_T = \max \left\{k \in \N_{0}\colon \,|\beta_t-\beta_{\sigma_k}| <1\,\,\forall \,t \in [\sigma_k,T]\right\},
\end{equation*}
i.e., the index of the last $1$-skeleton point occurring prior to time $T$. The following lemma controls the tail of $K_T$.

\begin{lemma}
\label{lemlocprep}
There exists a constant $c>0$, depending only on $d$, such that
\begin{equation*}
\P(K_T \geq 4dT) \leq \exp[-cT].
\end{equation*}
\end{lemma}

\begin{proof}
Note that $\xi_j = \sigma_j - \sigma_{j-1}$, $j \in \N$, are i.i.d.\ positive random variables with expectation $1/2d$. Therefore, by a standard large deviation estimate, for $x<1/2d$, with
\begin{equation*}
i(x) = \sup_{\lambda \in \R}\left[\lambda x-\log\E(\ee^{\lambda\xi})\right],
\end{equation*}
we have
\begin{equation*}
\P(K_T \geq 4dT) \leq \P\bigg(\frac{1}{4dT} \sum_{j=1}^{4dT} \xi_j \leq \tfrac{1}{4d}\bigg)
\leq \exp\left[ -4dT i(\tfrac{1}{4d})\right].
\end{equation*}
Since $i(\tfrac{1}{4d})>0$, the claim follows.
\end{proof}

For $1 \leq k \leq M$, let
\begin{equation*}
N_{r,M,k} = \#\left\{1 \leq j \leq M\colon\, |S_j-S_k| \leq r\right\}.
\end{equation*}

\begin{corollary}
There exist $c,C>0$ such that, for $0<\kappa \leq \tfrac12$ and $T,r\geq 1$,
\begin{equation*}
\P\bigg(\bigcup_{k=0}^{K_T} \left\{N_{r,K_{T},k} \geq r^2 T^{\kappa}\right\}
\cup \{K_T \geq 4dT\}\bigg) \leq CT \,\exp[-cT^{\kappa}].
\end{equation*}
\end{corollary}

\begin{proof}
By Lemma \ref{lemlocprep},
\begin{equation*}
\P(K_T \geq 4dT) \leq \exp[-cT].
\end{equation*}
By Lemma \ref{Le_exp_moment},
\begin{equation*}
\begin{aligned}
\P\bigg(\bigcup_{k=0}^{4dT} \left\{N_{r,4dT,k} \geq r^2 T^{\kappa}\right\} \bigg)
&\leq (4dT+1) \sup_{k\leq 4dT} \P\left(N_{r,4dT,k} \geq r^2 T^{\kappa}\right) \\
&\leq 8dT \P\left(N_r \geq r^2 T^{\kappa}\right) \leq CT \exp[-cT^{\kappa}],
\end{aligned}
\end{equation*}
which proves the claim because we assumed that $\kappa \leq \tfrac12$.
\end{proof}

%%%

\subsection{Clumping estimates for Brownian bridge}
\label{app:clumpBM3}

We continue with estimates for the Brownian bridge $\mathfrak{b}$ conditioned to satisfy $\mathfrak{b}_{0}=x$, $\mathfrak{b}_{T}=y$ with $|x-y| \leq K\sqrt{T}$ for $K$ fixed, which can be constructed from a Brownian motion $(\beta _t)_{t \in [0,T]}$ (with generator $\Delta$) as
\begin{equation*}
\mathfrak{b}_t = x+\beta _t -\frac{t}{T}(\beta_T-y+x).
\end{equation*}
The law $P_{x,y}^{T,\mathrm{br}}$ of $\mathfrak{b}$ is singular with respect to the law of the Brownian motion. However, we are only interested in
the bridge $\mathfrak{b}^{\zeta}$ with the restricted time interval $[\zeta T,(1-\zeta)T]$. Let $\widehat{T} = T(1-2\zeta)$, and $\mathfrak{\widehat{b}}_t = \mathfrak{b}_{\zeta T+t}-\mathfrak{b}_{\zeta T}$, $t \in [0,\widehat{T}]$, with law $\widehat{P}_{x,y}^{\zeta,\widehat{T},\mathrm{br}}$. We always assume that $|x-y| \leq K\sqrt{T}$.  Note that $\widehat{P}_{x,y}^{\zeta,\widehat{T},\mathrm{br}}$ depends only on $y-x$, so that we can assume $x=0$ and write $\widehat{P}_{y}^{\zeta,\widehat{T},\mathrm{br}}$.

\begin{lemma}
\label{Le_BM_versus_bridge}
(a) Let $P_{\widehat{T}}$ be the law of the Brownian motion on the time interval $[0,\widehat{T}]$. If $\zeta \in (0,\tfrac14)$ and $|y| \leq K\sqrt{T}$, then $\widehat{P}_{y}^{\zeta,\widehat{T},\mathrm{br}}$ is absolutely continuous with respect to $P_{\widehat{T}}$, and
\begin{equation*}
\left| \frac{\dd \widehat{P}_{y}^{\zeta,\widehat{T},\mathrm{br}}}{\dd P_{\widehat{T}}} \right|_{\infty} \leq c(K,\zeta ) < \infty.
\end{equation*}
(b) The law of $\mathfrak{b}^{\zeta}$ is absolutely continuous with respect to the law of $(\beta_t) _{t \in [\zeta T,(1-\zeta)T]}$ with bounded density as above.
\end{lemma}

\begin{proof}
(a) The conditional law of $\widehat{P}_{y}^{\zeta,\widehat{T},\mathrm{br}}$ given $\{\mathfrak{\widehat{b}}_{\widehat{T}}=z\}$ is the same as the conditional law of $P_{\widehat{T}}$ given $\{\beta_{\widehat{T}}=z\}$. Therefore, it suffices to compare $\widehat{P}_{y}^{\zeta,\widehat{T},\mathrm{br}}(\mathfrak{b}_{\widehat{T}}^{\zeta})^{-1}$ with $P_{\widehat{T}}\beta_{\widehat{T}}^{-1}$. Now, $\beta_{\widehat{T}}$ under $P_{\widehat{T}}$ is Gaussian with mean $0$, and covariance matrix $2(1-2\zeta)T\,\mathrm{id}_{d}$, with $\mathrm{id}_{d}$ the $d \times d$ identity matrix, whereas $\mathfrak{b}_{\widehat{T}}^{\zeta}$ under $\widehat{P}_{y}^{\zeta,\widehat{T},\mathrm{br}}$ is Gaussian with mean $y(1-2\zeta)$ and covariance matrix $2[(1-2\zeta )-(1-2\zeta )^2]\,T\,\mathrm{id}_{d}$. Since $|y| \leq K\sqrt{T}$, it follows that $\widehat{P}_{y}^{\zeta,\widehat{T},\mathrm{br}}(\mathfrak{b}_{\widehat{T}}^{\zeta})^{-1} \leq c(K,\zeta) P_{\widehat{T}}\beta _{\widehat{T}}^{-1}$, which settles the claim.\\
(b) The proof is similar.
\end{proof}

We keep the notation $\sigma_k,S_k,K_{\widehat{T}}$ also for the (shortened) bridge case.

\begin{corollary}
\label{Cor_N_est_bridge}
For $\zeta \in (0,\tfrac14)$ and $K>0$ there exist $C_{K,\zeta}>0$ and $c>0$ (the latter independent of $K,\zeta$) such that, uniformly in $T$ and $x,y$ with $|x-y| \leq K\sqrt{T}$,
\begin{equation*}
\widehat{P}_{x,y}^{\zeta,\widehat{T},\mathrm{br}}\bigg(\bigcup_{k=0}^{K_{\widehat{T}}}
\left\{N_{r,K_{\widehat{T}},k} \geq r^2 T^{\kappa}\right\} \cup \{K_{\widehat{T}}\geq 4d\widehat{T}\}\bigg)
\leq C_{K,\zeta}T\,\ee^{-cT^{\kappa}}.
\end{equation*}
\end{corollary}

%%%

\subsection{Escape from the boundary of the inflated sausage}
\label{app:clumpBM4}

$W^{\zeta}$ is the $1$-neighbourhood of $\mathfrak{b}^{\zeta}$ and we consider an inflated sausage $\mathrm{infl}_{\delta}W^{\zeta}$ of radius $T^{\delta}$ with $\delta >0$. Let also $\bar{\beta}$ be a Brownian motion, independent of $\mathfrak{b}$, and write $\bar\P_{z}$ for its law when the Brownian motion starts at $z$. In this appendix we prove that, starting from the boundary of $\mathrm{infl}_{\delta}W^{\zeta}$, there is only a small probability that $\bar{\beta}$ hits the original sausage $W$, and this probability vanishes in the limit as $T\to \infty$.

\begin{proposition}
\label{Prop_escape_from_inflated}
Let $K>0$, $\zeta \in (0,\tfrac14)$ and $\delta>0$. There are constants $C,c>0$, depending on $K,\zeta$ only, such that, for all $T$ large enough,
\begin{equation*}
\P_{\widehat{T},y}^{\zeta}\bigg(\sup_{z\in \partial \mathrm{infl}_{\delta}W^{\zeta}}\,
\mathbb{\bar{P}}_{z}\left(\bar{\beta}_{[0,\infty)} \cap W^{\zeta} \neq \emptyset \right)
\leq CT^{-\delta\left(d-\tfrac{9}{2}\right)}\bigg) \geq 1-\exp\left[-cT^{\delta /2}\right].
\end{equation*}
Here, $\P^\zeta_{\widehat T,y}=\widehat P^{\zeta,\widehat T,\mathrm{br}}_y$, and the constants also depend on $d$ and $\delta$.
\end{proposition}

\begin{proof}
We will prove that there are events $A_{T,\delta} \in \sigma((\mathfrak{b}_s)_{s \in [0,T]})$ such that, for $|y| \leq K\sqrt{T}$ and $T$ large enough,
\begin{equation*}
\P_{\widehat{T},y}^{\zeta}(A_{T,\delta}) \geq 1-\exp \left[-cT^{\delta/2}\right]
\end{equation*}
and
\begin{equation*}
\mathbb{\bar{P}}_{z}\left(\bar{\beta}_{[0,\infty)} \cap W^{\zeta} \neq \emptyset \right)
\leq CT^{-\left(d-\tfrac{9}{2}\right) \delta} \qquad \forall \,z\in \partial \mathrm{infl}_{\delta}W^{\zeta} \quad \text{on } A_{T,\delta}.
\end{equation*}
The construction of $A_{T,\delta}$ goes as follows. Define $\{S_{k}\}_{0 \leq k \leq K_{\widehat{T}}}$ with respect to $(\mathfrak{b}_s^{\zeta})_{s \in [0,\widehat{T}]}$, and let
\begin{equation}
\label{ATDelta}
A_{T,\delta} = \left\{K_{\widehat{T}} \leq 4d \widehat{T}\right\} \cap \bigcap_{m=0}^{(1-\delta)\log _{2}T}
\bigcap_{0 \leq k \leq 4d\widehat{T}} \left\{N_{2^m T^{\delta},K_{\widehat{T}},k} \leq 2^{2m}T^{5\delta /2}\right\}.
\end{equation}
By Corollary \ref{Cor_N_est_bridge},
\begin{equation*}
\P(A_{T,\delta}^{c}) \leq CT\log T \,\exp\left[-cT^{\delta /2}\right].
\end{equation*}
Let $\omega \in A_{T,\delta}$ and $z\in \partial \mathrm{infl}_{\delta}W^{\zeta}$. Choose $k$ such that $S_k$ is closest to $z$, implying that $|z-S_k| \leq T^{\delta}+1$ and $|z-S_j| \geq T^{\delta}$ for all $0 \leq j \leq K_{\widehat{T}}$. With $\bar{\tau}_{A}$ being the first hitting time of a set $A$ by $\bar{\beta}$, we have
\begin{equation*}
\begin{aligned}
\mathbb{\bar{P}}_z(\bar{\tau}_{B_2(S_k)} < \infty) &\geq cT^{-(d-2)\delta}, \\
\mathbb{\bar{P}}_z(\bar{\tau}_{B_2(S_j)} < \infty) &\leq CT^{-(d-2)\delta} \qquad \forall \,0 \leq j \leq K_{\widehat{T}}.
\end{aligned}
\end{equation*}
Define
\begin{equation*}
\begin{aligned}
J_{0} &= \left\{0 \leq j \leq K_{\widehat{T}}\colon\, |S_{j}-S_{k}|\leq T^{\delta}\right\}, \\
J_{m} &= \left\{0 \leq j \leq K_{\widehat{T}}\colon\, 2^{m-1}T^{\delta} < |S_j-S_k| \leq 2^m T^{\delta}\right\}, \quad m \in \N.
\end{aligned}
\end{equation*}
If $\omega \in A_{T,\delta}$, then
\begin{equation*}
|J_m| \leq 2^{2m} T^{5\delta /2} \qquad \forall \,m \in \N_0
\end{equation*}
(for $m>(1-\delta)\log_2T$ this follows from $|J_m|\le K_{\widehat T}+1\le4d\widehat T+1\le2^{2m}T^{5\delta/2}$ for $T$ large). For $j\in J_m$ we use $|z-S_j|\ge\max\{T^\delta,\,2^{m-1}T^\delta-T^\delta-1\}\ge c\,2^mT^\delta$. Furthermore, for $j \in J_m$,
\begin{equation*}
\bar\P_z(\bar{\tau}_{B_2(S_j)}<\infty) \leq CT^{-\delta(d-2)} 2^{-(m-1)(d-2)}.
\end{equation*}
Therefore
\begin{equation*}
\begin{aligned}
&\bar\P_z(\bar{\tau}_W<\infty) \leq \bar\P_z\bigg(\bigcup_{m \in \N_0}
\bigcup_{j \in J_{m}} \{\bar{\tau}_{B_2(S_j)} <\infty\} \bigg) \\
&\leq C |J_0| T^{-\delta(d-2)} + C\sum_{m \in \N} |J_{m}| T^{-\delta(d-2)} 2^{-(m-1)(d-2)} \\
&\leq CT^{-\delta\left(d-\tfrac{9}{2}\right)} \bigg(1+\sum_{m\in \N} 2^{2m} 2^{-(m-1)(d-2)}\bigg)
\leq CT^{-\delta\left(d-\tfrac{9}{2}\right)},
\end{aligned}
\end{equation*}
which settles the claim.
\end{proof}

%%%

\subsection{Bound on the intersection of the auxiliary Brownian motion with the inflated sausage}
\label{app:clumpBM5}

Consider the normalised equilibrium measure $\pi_{\partial W}$ on $\partial W$, and the Brownian motion $\widetilde{\beta}$ starting from
this distribution and conditioned on $\{\widetilde{\beta}_t \notin W\,\,\forall \,t>0\}$, as defined in Lemma \ref{lem_time_reversal}.

\begin{proposition}
\label{Prop_small_intersection}
For $\delta >0$, put $\delta^{\ast}=2\delta\,\frac{(d-1)(d-3)}{(d-2)(d-4)}>0$. Then
\begin{equation*}
\P_{\widehat{T},y}^{\zeta}\left(\widetilde{\P}\left(\mathrm{infl}_{\delta}W^{\zeta}
\cap \widetilde{\beta}\subset B_{T^{\delta^{\ast}}}(\widetilde{\beta}_{0})\right)
\geq 1-CT^{-\delta/2}\right) \geq 1-\exp[-cT^{\delta /2}].
\end{equation*}
\end{proposition}

To prove Proposition~\ref{Prop_small_intersection} we need Lemma~\ref{Le_prep} below. To state this lemma, we express $\mathrm{infl}_{\delta}W^{\zeta} \cap \widetilde{\beta}$ in terms of $\bar{\beta}$, starting the latter in a far away point $x$. Let $\tau $ be the first hitting time of $W^{\zeta}$ by $\bar{\beta}$, and $\tau^{\prime}$ be the first hitting time of $\mathrm{infl}_{\delta}W^{\zeta}$. The distribution of $\bar{\beta}_{\tau}$ conditional on $\{\tau <\infty \}$ converges in the limit as $|x| \to \infty $ to the normalised equilibrium distribution $\pi_{\partial W}$ on $\partial W$. Evidently,
\begin{equation*}
\mathrm{infl}_{\delta} W^{\zeta} \cap \widetilde{\beta} =^{\mathcal{L}}
\mathrm{infl}_{\delta} W^{\zeta} \cap \{\bar{\beta}_t\}_{t\in [\tau^{\prime},\tau]},
\end{equation*}
under the condition $\{\tau <\infty\}$ and in the limit as $|x| \to \infty $. In particular,
\begin{equation*}
\widetilde{\P}\left(\mathrm{infl}_{\delta} W^{\zeta} \cap \widetilde{\beta} \subset B_{T^{\delta^{\ast}}} (\widetilde{\beta}_0)\right)
= \lim_{|x| \to \infty} \bar\P_x\left(\mathrm{infl}_{\delta} W^{\zeta} \cap \bar{\beta}_{[\tau^{\prime},\tau]}
\subset B_{T^{\delta^{\ast}}}(\bar{\beta}_{\tau}) \mid \tau <\infty \right).
\end{equation*}
In order to describe the law of the path $(\bar{\beta}_t)_{t \in [\tau^{\prime},\tau]}$ conditional on $\{\tau <\infty\}$ (which implies $
\{\tau^{\prime}<\infty\}$), consider a Brownian motion $\widehat{\beta}$ starting at $y\in \partial \mathrm{infl}_{\delta} W^{\zeta}$
conditional on $\{\tau<\infty\}$. Write $\widehat{\P}_y$, $y \in \partial \mathrm{infl}_{\delta}W^{\zeta}$, to denote its law.

\begin{lemma}
\label{Le_prep}
Suppose that $\delta^{\prime} = \delta\,\frac{d-1}{d-4}>0$. Then, on $A_{T,\delta}$ defined in \eqref{ATDelta}, for $T$ large enough,
\begin{equation*}
\sup_{y\in \partial \mathrm{infl}_{\delta} W^{\zeta}} \widehat{\P}_y\left(\widehat{\beta}_{\tau} \notin B_{T^{\delta^{\prime}}}
(\widehat{\beta}_0)\right) \leq CT^{-\delta/2}.
\end{equation*}
\end{lemma}

\begin{proof}
For $y\in \partial \mathrm{infl}_{\delta} W^{\zeta}$ we choose, as before, $k=k(y)$ such that $S_k$ is closest to $y$, implying that $
|S_k-y| \leq T^{\delta}+1$. This gives
\begin{equation*}
\bar{\P}_y(\tau<\infty) \geq \bar{\P}_y\left(\bar{\tau}_{B_1(S_k)} <\infty\right) \geq cT^{-\delta(d-2)}.
\end{equation*}
Choose $m_0\in \N$ the smallest number such that
\begin{equation*}
2^{m_0}>2T^{\frac{3\delta}{d-4}}.
\end{equation*}
Note that, with our choice of $\delta^{\prime}$, we have
\begin{equation*}
2T^{\delta^{\prime}} < 2^{m_0}T^{\delta}.
\end{equation*}
If $\omega \in A_{T,\delta}$, then on the event $\{\bar\beta_\tau\notin B_{T^{\delta'}}(y)\}$ the hitting point lies in some $B_2(S_j)$ with $j\in J_m$ and $m\ge m_0-2$, where $J_m$ is defined relative to $S_k$ as in the proof of Proposition~\ref{Prop_escape_from_inflated}, and $|J_m|\le2^{2m}T^{5\delta/2}$. Lowering $m_0$ by $2$ only changes constants, which we absorb. This implies
\begin{equation*}
\begin{aligned}
\bar{\P}_y\left(\bar{\beta}_{\tau} \notin B_{T^{\delta^{\prime}}}(\widehat{\beta}_0)\right)
&\leq \sum_{m=m_0}^{\infty} 2^{2m}T^{5\delta/2}T^{-\delta(d-2)}2^{-(m-1)(d-2)} \\
&\leq T^{-\delta\left(d-\tfrac{9}{2}\right)} \sum_{m=m_0}^{\infty} 2^{2m}2^{-(m-1)(d-2)} \\
&\leq T^{-\delta\left(d-\tfrac{9}{2}\right)} 2^{-(d-4)m_0} \leq T^{-\delta\left(d-\tfrac{3}{2}\right)}.
\end{aligned}
\end{equation*}
Therefore
\begin{equation*}
\bar{\P}_y\left(\bar{\beta}_{\tau} \notin B_{T^{\delta^{\prime}}}(\widehat{\beta}_{0}) \mid \tau <\infty \right)
\leq \frac{\bar{\P}_y(\bar{\beta}_{\tau} \notin B_{T^{\delta^{\prime}}}(\widehat{\beta}_0))}
{\bar{\P}_y(\tau <\infty)} \leq CT^{-\delta/2}.
\end{equation*}
\end{proof}

\begin{proof}[Proposition \protect\ref{Prop_small_intersection}]
Consider again a Brownian motion $\bar{\beta}$ starting in $y\in\partial\mathrm{infl}_{\delta} W^{\zeta}$, and let $\tau^{\ast} = \inf \{t\geq 0\colon\,|\bar{\beta}_t-y| = T^{\delta^{\ast}}\}$. As usual, we write $\tau$ for the first hitting time of $W^{\zeta}$. We will show that
\begin{equation*}
\sup_{y \in \partial \mathrm{infl}_{\delta} W^{\zeta}} \bar{\P}_y(\tau^{\ast} <\tau \mid \tau <\infty)
\leq 2CT^{-\delta /2},\qquad T\to \infty,
\end{equation*}
on $A_{T,\delta}$ with $C$ from Lemma~\ref{Le_prep}. Indeed, because $\tau^{\ast}<\infty $ a.s., we have on $A_{T,\delta}$, with $k=k(y)$ as above,
\begin{equation*}
\begin{aligned}
\bar{\P}_y\left(\tau^{\ast} <\tau \mid \tau < \infty \right)
&= \frac{\bar{\P}_y(\tau^{\ast} <\tau < \infty)}{\bar{\P}_y(\tau <\infty)} \\
&\leq CT^{\delta(d-2)} \Big[\bar{\P}_y\big(\bar{\beta}_{\tau} \notin B_{T^{\delta^{\prime}}}(y)\big)
+ \sup_{z \in \partial B_{T^{\delta^\ast}}(y)} \bar{\P}_z(\bar\tau_{B_{T^{\delta'}}(y)} <\infty)\Big] \\
&\leq CT^{-\delta/2} + CT^{\delta(d-2)} \sup_{z\in\partial B_{T^{\delta^\ast}}(y)}
\bar{\P}_z(\bar\tau_{B_{T^{\delta'}}(y)}<\infty) \\
&\leq CT^{-\delta /2} + CT^{\delta(d-2)} \Big(\frac{T^{\delta^{\prime}}}{T^{\delta^{\ast}} -T^{\delta'}}\Big)^{d-2}
\leq 2CT^{-\delta/2},
\end{aligned}
\end{equation*}
which settles the claim. (After $\tau^*$, a path that hits $W^\zeta$ at a point in $B_{T^{\delta'}}(y)$ must hit the ball $B_{T^{\delta'}}(y)$. The other case, $\bar\beta_\tau\notin B_{T^{\delta'}}(y)$, is covered by Lemma~\ref{Le_prep}.)
\end{proof}

%%%%%%%% REFERENCES %%%%%%%%%%%%%%%

%%%%%%%%%%%%%%%%%%%%%%%%%%%%%%%%%%%%%

\end{document}